\documentclass[11pt]{amsart}

\IfFileExists{preamble.sty}{\usepackage{preamble}}{%
\usepackage{amsfonts, amssymb, amscd}

\usepackage{upgreek}

\usepackage{verbatim}
\usepackage{amssymb}
\usepackage{mathrsfs}
\usepackage{graphicx}
\usepackage{bm}
\usepackage[all]{xy}
\usepackage{tikz}
\usetikzlibrary{cd}
\usepackage{subcaption}
\usepackage{subfiles}
\usepackage[toc,page]{appendix}
\usepackage{mathtools}
\usepackage{comment}
\usepackage{enumerate}
\usepackage{enumerate}

\usepackage{graphicx}
\graphicspath{ {images/} }

\usepackage{hyperref}
\hypersetup{
  colorlinks=true,
  linkcolor=blue!75!black,
  citecolor=blue!75!black,
  urlcolor=blue!75!black
}

\setlength\parskip{.8mm} 

\newcommand{\Zz}{\mathbb{Z}}
\newcommand{\Cc}{\mathbb{C}}
\newcommand{\Pp}{\mathbb{P}}
\newcommand{\Rr}{\mathbb{R}}
\newcommand{\Qq}{\mathbb{Q}}

\newcommand{\De}{\Delta}

\newcommand{\dto}{\dashrightarrow}
\newcommand{\ti}{\tilde}

\newcommand{\spec}{\operatorname{Spec}}

\newcommand{\Conv}{\operatorname{Conv}}
\newcommand{\Cone}{\operatorname{Cone}}

\newcommand{\Supp}{\operatorname{Supp}}
\newcommand{\Hom}{\operatorname{Hom}}

\newcommand{\Ker}{\operatorname{Ker}}
\newcommand{\Ima}{\operatorname{Im}}

\newcommand{\pr}{\operatorname{pr}}

\newcommand{\Int}{\operatorname{Int}}

\newcommand{\mult}{\operatorname{mult}}

\newcommand{\di}{\operatorname{div}}

\newcommand{\GL}{\operatorname{GL}}

\newcommand{\Eff}{\operatorname{Eff}}
\newcommand{\bEff}{\overline{\operatorname{Eff}}}

\newcommand{\Nef}{\operatorname{Nef}}

\newcommand{\Mov}{\operatorname{Mov}}
\newcommand{\bMov}{\overline{\operatorname{Mov}}}

\newcommand{\Aut}{\operatorname{Aut}}
\newcommand{\bAut}{{\bf{Aut}}}
\newcommand{\PsAut}{\operatorname{PsAut}}
\newcommand{\Pic}{\operatorname{Pic}}

\newcommand{\Id}{\operatorname{Id}}
\newcommand{\Gal}{\operatorname{Gal}}

\newcommand{\la}{\langle}
\newcommand{\ra}{\rangle}

\newcommand{\Aa}{\mathcal{A}}

\newcommand{\Dd}{\mathcal{D}}

\newcommand{\Oo}{\mathcal{O}}

\newcommand{\Ee}{\mathcal{E}}

\newcommand{\Tt}{\mathcal{T}}

\numberwithin{equation}{subsection}

\newtheorem{theorem}{Theorem}[section]
\newtheorem{lemma}[theorem]{Lemma}
\newtheorem{proposition}[theorem]{Proposition}
\newtheorem{definition}[theorem]{Definition}
\newtheorem{example}[theorem]{Example}
\newtheorem{corollary}[theorem]{Corollary}
\newtheorem{remark}[theorem]{Remark}

\newtheorem{definition-proposition}[theorem]{Definition-Proposition}

 \usepackage{todonotes}
 
 \setcounter{tocdepth}{1}

\usepackage[T1]{fontenc}
\usepackage{lmodern,microtype,enumitem,longtable,array}
\setlist[enumerate]{label=\textup{(\arabic*)},leftmargin=*}
\setcounter{tocdepth}{2}
\newcommand{\Kern}{\mathcal K}

\newcommand{\tr}{\operatorname{tr}}
\newcommand{\NS}{\operatorname{NS}}
\newcommand{\Alb}{\operatorname{Alb}}
\newcommand{\End}{\operatorname{End}}
\newcommand{\Sym}{\operatorname{Sym}}
\newcommand{\Span}{\operatorname{Span}}
\newcommand{\Mat}{\operatorname{Mat}}
\newcommand{\res}{\operatorname{res}}
\newcommand{\Tr}{\operatorname{Tr}}

\newcommand{\Nm}{\operatorname{Nm}}

\newcommand{\Bl}{\operatorname{Bl}}

\newcommand{\Vor}{\operatorname{Vor}}

\newcommand{\Stab}{\operatorname{Stab}}

\newcommand{\Frac}{\operatorname{Frac}}

\newcommand{\Char}{\operatorname{char}}

\usepackage{needspace}
}

\usepackage{lineno}
\usepackage[headheight=15pt,headsep=15pt,footskip=27pt,
 bottom=2.4cm,left=2.4cm,right=2.4cm]{geometry}

\title[On the relative Morrison-Kawamata cone conjecture (III)]{On the relative Morrison-Kawamata cone conjecture (III): fundamental domains for degenerate cones}
\author{Zhan Li}
\address[Zhan Li]{Department of Mathematics, Southern University of Science and Technology,
1088 Xueyuan Rd, Shenzhen 518055, China}
\email{lizhan@sustech.edu.cn, lizhan.math@gmail.com}
\author{Ziyang Zheng}
\address[Ziyang Zheng]{Department of Mathematics, Southern University of Science and Technology,
1088 Xueyuan Rd, Shenzhen 518055, China}
\email{12531044@mail.sustech.edu.cn}
\date{15 December 2026}
\hypersetup{
  pdftitle={On the relative Morrison-Kawamata cone conjecture (III): fundamental domains for degenerate cones},
  pdfauthor={Zhan Li and Ziyang Zheng},
  pdfsubject={Rational polyhedral fundamental domains for movable and effective cones}
}
\begin{document}
\begin{abstract}
  We study rational polyhedral fundamental domains under group actions on possibly degenerate convex cones. We prove that cones of polyhedral type still admit rational polyhedral fundamental domains under some additional structure. This structure is verified for the effective and
movable cones of klt Calabi-Yau fibrations and of Morrison-Kawamata dream fiber spaces.
\end{abstract}
\maketitle
\enlargethispage{2pt}
\tableofcontents

\section{Introduction}\label{sec:notation}

A standard conjectural picture in the minimal model program predicts that every variety is birational to a (log) Calabi-Yau fibration. The birational geometry of Calabi-Yau fibrations is expected to be largely governed by the relative Morrison-Kawamata cone conjecture (see \cite{Mor93,Mor96,Kaw97,Tot09}). Roughly speaking, the conjecture predicts that the movable cone and the nef cone admit rational polyhedral fundamental domains under the actions of the birational automorphism group and the automorphism group, respectively. It has a number of important finiteness consequences, including the finiteness of minimal models and contraction morphisms, as well as finiteness properties of automorphism groups. These finiteness consequences play a crucial role in moduli problems for Calabi-Yau varieties (see \cite{FHS25,EFGMS25}).

The construction of rational polyhedral fundamental domains is a classical problem in reduction theory. As explained in \cite[Chapter~II]{AMRT10}, it goes back to Minkowski's construction of a polyhedral fundamental domain under the action of ${\rm GL}(n,\mathbb Z)$ on the cone of positive-definite quadratic forms; it was later developed in the work of Weyl and others, while Borel introduced Siegel sets for arithmetic groups. In the setting of self-dual cones, Ash constructed rational polyhedral fundamental domains (see \cite{AMRT10}). Looijenga further generalized this result to \emph{nondegenerate} convex cones under suitable group actions (see \cite{Loo14}). However, for \emph{degenerate} convex cones, namely cones containing affine lines, Looijenga’s conclusions on rational polyhedral fundamental domains and the Siegel property can be easily false in general.

Totaro applied Looijenga's result to the Morrison-Kawamata cone conjecture for log surfaces (see \cite{Tot09}). Inspired by \cite{Kaw97}, \cite{LZ25,Li26} combined Shokurov polytopes with Looijenga's result in the study of the relative Morrison-Kawamata cone conjecture. This approach has since been developed further in several directions (see, for example, \cite{Xu24,GLSW24,HPX24}). 

However, for a Calabi-Yau fiber space, the relevant cones are usually degenerate. Consequently, the arguments in \cite{LZ25,Li26} could only use a weaker form of the existence of rational polyhedral fundamental domains deduced from \cite{Loo14}. This weaker statement suffices for some finiteness results. To extend the fundamental-domain construction of \cite{Loo14} to these \emph{degenerate} cones, we use the translation structure of the movable and effective cones. This structure also yields further properties of the group actions.

From a different perspective, \cite{CLLZ25} axiomatized fiber spaces satisfying the relative Morrison-Kawamata cone conjecture and developed the theory of Morrison-Kawamata dream fiber spaces, an analogue of Mori dream spaces (see \cite{HK00}) in the presence of birational automorphism group actions. In this paper, 
we show that the movable and effective cones of such fiber spaces
admit rational polyhedral fundamental domains. Moreover, using the weak Siegel property established in this setting, we can refine the definition of Morrison-Kawamata dream fiber spaces, reinforcing its analogy with Mori dream spaces.

\subsection{Statements of the main results}

Let \(f:(X,\De)\to S\) be a \(\Qq\)-factorial klt Calabi-Yau fibration. In the space \(N^1(X/S)_\Rr\) of
real numerical divisor classes over \(S\), let \(\Eff(X/S)\) and
\(\Mov(X/S)\) be the cones generated by effective and movable divisors,
respectively. We write \(\bMov(X/S)\) for the closure of \(\Mov(X/S)\)
and define its effective part by
\[
  \bMov^e(X/S)\coloneqq\bMov(X/S)\cap\Eff(X/S).
\]
The pseudo-automorphisms of \(X\) over \(S\), namely the birational
self-maps over \(S\) that are isomorphisms in codimension one, act by
pushforward on \(N^1(X/S)_\Rr\). We write \(\Gamma\) for their numerical
image and \(\Gamma(X/S,\De)\) for the image of those preserving
\(\Supp\De\). See Section~\ref{subsec:varieties} for a detailed explanation.

For the movable cone, let \(W\coloneqq \bMov(X/S)\cap(-\bMov(X/S))\) be the
largest vector subspace of \(\bMov(X/S)\). We use the quotient map
\[
  p\colon N^1(X/S)_\Rr\longrightarrow N^1(X/S)_\Rr/W,
  \qquad x\longmapsto x\bmod W.
\]
See Section~\ref{subsec: fun for mov} for a detailed explanation of the
quotient by \(W\) and the induced group action.

For the effective cone, let \(E\coloneqq\bEff(X/S)\cap(-\bEff(X/S))\) be the
largest vector subspace of the pseudoeffective cone \(\bEff(X/S)\).
The quotient by \(E\) is given by restriction to the generic fiber \(X_\eta\),
\[
  \res\colon N^1(X/S)_\Rr\longrightarrow N^1(X_\eta)_\Rr,
  \qquad [D]\longmapsto [D|_{X_\eta}].
\]
The projected cones \(p(\bMov(X/S))\) and \(\res(\bEff(X/S))\) are
closed and nondegenerate.
We refer to Section~\ref{subsec: fun for eff} for a detailed explanation of the
restriction map.

For a closed cone \(D\), let \(D_+\) denote the convex hull of its
rational points. An action on \(D_+\) is of polyhedral type if the
translates of some polyhedral cone in \(D_+\) cover \(\Int D\)
(see Definition~\ref{def: polyhedral type}). For a group action on a cone,
a rational polyhedral subcone \(\Pi\) is a fundamental domain if its
translates cover the cone and \(g\Pi\cap\Int\Pi=\varnothing\) for every
nonidentity group element \(g\) (see Definition~\ref{def:domain}).
See Section~\ref{subsec: cones} for a detailed explanation.

\begin{theorem}[Fundamental domains for movable and effective cones]\label{thm:intro-fundamental-domains}
Let \(f\colon (X,\De)\to S\) be a \(\Qq\)-factorial klt Calabi-Yau
fibration. With the notation above, the following assertions hold.
\begin{enumerate}
\item \textup{(Theorem~\ref{thm:movable-fundamental-domain} (Movable cone))}
If \(p(\bMov^e(X/S))=p(\bMov(X/S))_+\) and the induced action of \(\Gamma\)
on this cone is of polyhedral type, then \(\bMov^e(X/S)\) admits a
rational polyhedral fundamental domain under the action of \(\Gamma\).
\item \textup{(Theorem~\ref{thm:effective-fundamental-domain} (Effective cone))}
If \(\res(\Eff(X/S))=\res(\bEff(X/S))_+\) and the induced action of \(\Gamma\)
on this cone is of polyhedral type, then \(\Eff(X/S)\) admits a
rational polyhedral fundamental domain under the action of \(\Gamma\).
\end{enumerate}

Both assertions also hold with \(\Gamma\) replaced throughout by \(\Gamma(X/S,\De)\).
\end{theorem}

Morrison-Kawamata dream fiber spaces (MKD fiber spaces) were introduced
in \cite{CLLZ25} to study the cone structures of Fano and Calabi-Yau
varieties in a common setting. They can also be viewed as analogues of
Mori dream spaces (see \cite{HK00}) in the presence of pseudo-automorphism
actions. In analogy with the Calabi-Yau case, we also prove that for every MKD
fiber space, its effective cone and movable cone each admit
a rational polyhedral fundamental domain. For the definition of MKD fiber
spaces and the precise statement of the fundamental domain theorem, see
Appendix~\ref{sec:mkd}, specifically Definition~\ref{mkd:def:fiber-space} and Theorem~\ref{mkd:thm:main}.

Under the hypotheses of either part of Theorem~\ref{thm:intro-fundamental-domains}, we also prove that \(\Gamma\) is
finitely presented (see Corollaries~\ref{cor:f.p. of Gamma} and~\ref{cor:f.p. of Gamma effective}).
For both \(\Qq\)-factorial klt Calabi-Yau fibrations and MKD fiber spaces,
we establish a weak Siegel property for effective cones (see Corollary~\ref{cor:geometric-interior} and Proposition~\ref{mkd:prop:siegel}), analogous to
Looijenga's Siegel property for nondegenerate cones
(see \cite[Theorem~3.8]{Loo14}).
The weak Siegel property is used to refine the definition of an MKD fiber space so that
such a space can be viewed as a gluing of Mori dream spaces at the level of
its cone decomposition (see Theorem~\ref{mkd:thm:globalization}).

\subsection{Idea of the proof}\label{subsec: idea of proof}

We give a rough idea of the proof of Theorem~\ref{thm:intro-fundamental-domains}.

First, we introduce a \emph{polarized translation presentation}
(see Definition~\ref{def:translation-presentation}).
With some hindsight, we explain the reason for introducing this notion
in Section~\ref{subsec:role of AI}.
Let \(D\subset Q\) be a full-dimensional convex cone in a real vector
space with a rational structure. We work in the direct sum
\(\Rr^r\oplus Q\), with the lattice \(\Zz^r\) in the first summand.
A presentation over \(D\) specifies a rational linear family of symmetric
forms \(B\colon Q\to\Sym_r(\Rr)\) and a group \(H\) of rational linear
automorphisms of \(\Rr^r\oplus Q\). The form
\((x,y)\mapsto x^{\mathsf T}B(q)y\) is positive semidefinite for \(q\in D\)
and positive definite for \(q\in\Int D\). The same matrix \(B(q)\)
determines a cone $\mathcal C_B(D)$ and translations $t_n$ for $n\in \Zz^r$ on the fiber over $q$ by the formulae
\[
  \mathcal C_B(D)\coloneqq \{(w,q)\mid q\in D,\ w\in\Ima B(q)\},\qquad
  t_n(w,q)\coloneqq (w+B(q)n,q)\quad(n\in\Zz^r).
\]
The group \(H\) preserves the cone $\mathcal C_B(D)$ and it acts on
the base via \(p(w,q)=q\). The kernel \(\Kern\coloneqq\Ker(H\to\GL(Q))\)
contains the translation lattice \(T\coloneqq\{t_n\mid n\in\Zz^r\}\) as a normal
subgroup of finite index.

Next, we explain that the above polarized translation presentation admits a rational polyhedral fundamental domain under the action of $H$ given that the base cone \(D\) admits a rational polyhedral fundamental domain
\(F\subset D\) under the induced action. A natural idea is to take the inverse image $\mathcal C_B(F)$ of \(F\) in \(\mathcal C_B(D)\). But \(k\mathcal C_B(F)=\mathcal C_B(F)\) for every \(k\in\Kern\).
Thus a nonidentity element can preserve the entire region, as allowed
for a weak fundamental domain in \cite[Definition~3.4 and Proposition~3.8]{LZ25}.
To obtain a genuine fundamental domain, it suffices to cut down
\(\mathcal C_B(F)\) along the fibers to a fundamental domain under the action of \(\Kern\)
(see Theorem~\ref{thm:common-domain}).

Suppose that \(\Kern=T\) for simplicity. Over \(q\in F\), the quadratic form defines a metric
on \(\Ima B(q)\) by \(\|B(q)x\|_q^2\coloneqq x^{\mathsf T}B(q)x\). Over \(q\), 
we take the region which  consists of those \(w\in\Ima B(q)\) that is nearest to \(B(q)\Zz^r\). This is called the
Voronoi cell used in \cite{Voronoi1908}. This becomes
\begin{equation}\label{eq:intro-voronoi-comparison}
  \|w\|_q^2\leq\|w-B(q)n\|_q^2  \quad (n\in\Zz^r)
  \quad\Longleftrightarrow\quad
  2n^{\mathsf T}w\leq n^{\mathsf T}B(q)n \quad (n\in\Zz^r).
\end{equation}
Since \(B(q)\) depends linearly on \(q\), the right-hand inequality is
rational linear in \((w,q)\). Furthermore, one can show that it suffices to take finitely many \(n\) to obtain the Voronoi cell (see Lemma~\ref{lem:dickson}).
Thus the cells fit together to form a rational polyhedral cone
(see Theorem~\ref{thm:translation-domain}).

We explain that the polarized translation presentation structure can be realized for the effective cone of a klt Calabi-Yau fibration. The case for the movable cone is similar. 

Let
\(Y=X_\eta\) be the generic fiber and \(K=k(S)\) be the field of rational functions on \(S\).  Under the above notation for polarized translation presentation, we will have \(Q=N^1(Y)_\Rr\), \(D=\Eff(Y)\), and \(\mathcal C_B(D)=\Eff(X/S)\) (technically speaking, we need to further quotient by the space of vertical divisors, but let us ignore this issue for simplicity). Then the map $p$  
is the restriction 
\([D] \mapsto [D|_Y]\) (see Theorem~\ref{thm:polarization for effective cone}(2)).
Under the hypotheses of Theorem~\ref{thm:intro-fundamental-domains}(2),
the quotient action on \(D\) is of polyhedral type, so \(D\) admits the
required fundamental domain (see Theorem~\ref{thm:looijenga-polyhedral-type}). 

We also need to explain how to obtain the translation group $T$ and the quadratic form \(B(q)\) for $q\in N^1(Y)_\Rr$.

The translation group \(T\) is obtained from the connected automorphism group of the generic fiber \(Y\). Indeed, 
Kawamata had used translations of the generic fiber in the elliptic case
(see \cite[Lemma~3.5]{Kaw97}). In our setting, the connected automorphism
group \(\bAut^0_K(Y,\De_\eta)\) is an abelian variety by
\cite[Theorem~4.5]{Xu20}. Its translations account for $T$ up to
finite index (see Step~3 of the proof of Theorem~\ref{thm:polarization for effective cone}).

For an effective line bundle \(L\) on \(Y\), the fiber
over \(q=[L]\in N^1(Y)_\Rr\) is spanned by
\[
  \theta_L(b)=b_*L-L\qquad (b\in \bAut^0_K(Y,\De_\eta)(K)),
\]
where $b$ is a $K$-point of \(\bAut^0_K(Y,\De_\eta)\) and \(b_*L\) is the pushforward of \(L\) by the translation \(b\) 
(see Theorem~\ref{thm:picard}(1) and Step~2 of the proof of
Theorem~\ref{thm:polarization for effective cone}). 
For a fixed ample line bundle \(H_\eta\) on $Y$, the operator
\[\alpha_q\coloneqq\theta_{H_\eta}^{-1}\theta_L\]
is self-adjoint with respect to the Rosati involution of Theorem~\ref{thm:picard}(3).
To obtain the desired quadratic form, one first chooses a positive definite
symmetric bilinear form $g$ compatible with the Rosati involution.
Then \(g(\alpha_q x,y)\) is a symmetric semidefinite form whose matrix is \(B(q)\)
(see Lemma~\ref{lem:module} and \eqref{eq:eff-symmetric-family}). 
Prendergast-Smith used the Rosati
description of the ample cone of an abelian variety
(see \cite[Theorem~4.3]{PS12}) to establish the cone conjecture for abelian varieties.
But the use of the Rosati involution here is different.

Without going into the details of the paper, it is really difficult to
explain why we consider a semidefinite form on the fiber (we give one
reason in Section~\ref{subsec:role of AI}) and why we use the Rosati
involution to construct it. Besides giving a metric on the fiber,
semidefiniteness plays a crucial role at several other places. Moreover, the quadratic form constructed from the Rosati involution is far from unique.

Finally, we have to point out that there are several technical issues to address in order to apply the above construction.

\begin{enumerate}
\item The assumption above that $\Kern=T$ is an oversimplification. Indeed, the best one can expect is a normal subgroup \(T \subset \Kern\) of finite index. Hence, it is unknown how the elements of \(\Kern\setminus T\) act on the fibers.

\item For the effective cone, the actual splitting takes the form
\(N^1(X/S)_\Rr/U\simeq\Rr^r\oplus N^1(Y)_\Rr\)
(see \eqref{eq:eff-picard-coordinates}). We must then lift the fundamental
domain from this quotient to \(\Eff(X/S)\)
(see Theorems~\ref{thm:polarization for effective cone}(1)
and~\ref{thm:finite kernel fun domain}).

\item For an MKD fiber space, the geometric realization is more involved. For one thing, \(\bAut^0_K(Y)\) need not be an abelian
variety. We show that its anti-affine subgroup is an abelian variety
(see Lemma~\ref{mkd:lem:anti}). Moreover, unlike in the Calabi-Yau case, some nontrivial subgroup may give the zero
numerical translation. We need to split the Picard variety into a factor that gives faithful numerical translations and a complementary factor that gives zero numerical translations (see Proposition~\ref{mkd:prop:picard-splitting}(3)
and Lemma~\ref{mkd:lem:picard-kernel}).
\end{enumerate}

\subsection{Role of AI and reflections}\label{subsec:role of AI}

This project began in September 2025 when we wanted to use the fact that the subgroup scheme \(\bAut_{[H_\eta]}(Y)\) fixing the
numerical class of an ample divisor \(H_\eta\) on the generic fiber
\(Y=X_\eta\) has only finitely many connected components. In other words,
\(\bAut_{[H_\eta]}(Y)/\bAut^0(Y)\) is finite. Jinsong Xu told us about
this result (see \cite[Remark~2.6]{MZ18}) during a conference at ShanghaiTech University in October 2024. From \cite{Li26} we knew why this
\(\bAut_{[H_\eta]}(Y)\) mattered. A pseudo-automorphism acting trivially on
\(N^1(Y)_\Rr\) restricts to an element of \(\bAut_{[H_\eta]}(Y)\), but it can
still move a relative numerical class by a vector in
\(\bEff(X/S)\cap(-\bEff(X/S))\). We thought that the \(K\)-points of
\(\bAut^0(Y)\) extended to elements of \(\bAut^0(X)\). Since
\(\bAut^0(X)\) acts trivially on numerical classes, this would have
left us with only a finite group to deal with in the kernel. We even
wrote a ``proof'' of this extension and built the paper around it.
In June 2026, when the paper was nearly finished, we realized that
Kawamata's example contradicted this conclusion (see
\cite[Example~3.8(2)]{Kaw97} whose global version is given in
Section~\ref{subsec:example}). 

Around the
same time we were beginning to see what AI could do in mathematical
research. We gave the unfinished paper to ChatGPT 5.6. It identified
the mistake and suggested a way to approach the problem.
A working note dated 7 August 2026 records an example that ChatGPT
suggested in our discussions about choosing fundamental domains in the
fibers. If \(P_q=\{w\mid(w,q)\in P\}\) is the slice of a convex cone
\(P\) over \(q\), then \(P_{q_1}+P_{q_2}\subseteq P_{q_1+q_2}\), as the
picture illustrates.

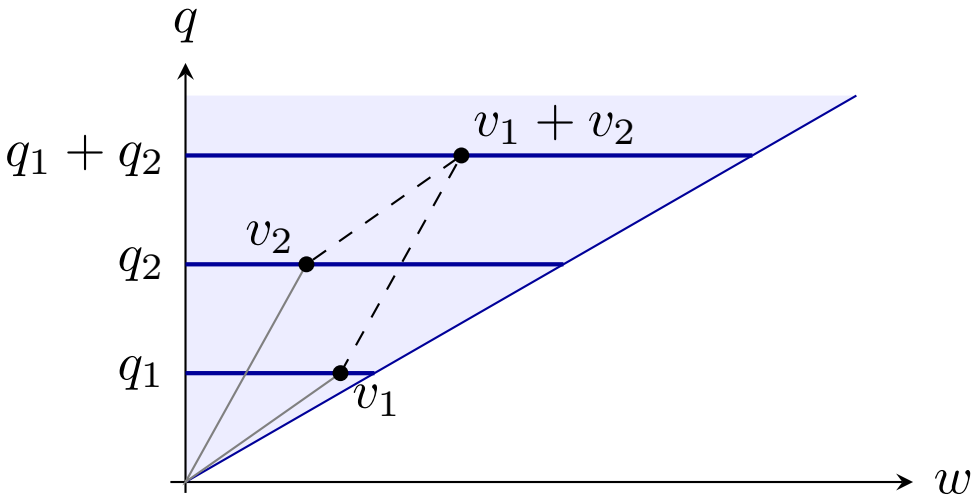
\begin{center}
\begin{tikzpicture}[x=1.25cm,y=.72cm,>=stealth,font=\small]
  \fill[blue!7] (0,0)--(0,3.55)--(3.55,3.55)--cycle;
  \draw[->] (-.08,0)--(3.85,0) node[right] {$w$};
  \draw[->] (0,-.10)--(0,3.85) node[above] {$q$};
  \draw[blue!60!black] (0,0)--(3.55,3.55);
  \foreach \h in {1,2,3}
    \draw[blue!60!black,thick] (0,\h)--(\h,\h);
  \node[left] at (0,1) {$q_1$};
  \node[left] at (0,2) {$q_2$};
  \node[left] at (0,3) {$q_1+q_2$};
  \coordinate (vone) at (.82,1);
  \coordinate (vtwo) at (.64,2);
  \coordinate (vsum) at (1.46,3);
  \draw[thin,gray] (vone)--(0,0)--(vtwo);
  \draw[dashed] (vone)--(vsum)--(vtwo);
  \fill (vone) circle (1.5pt) (vtwo) circle (1.5pt) (vsum) circle (1.5pt);
  \node[below right,inner sep=2pt] at (vone) {$v_1$};
  \node[above left,inner sep=2pt] at (vtwo) {$v_2$};
  \node[above right,inner sep=2pt] at (vsum) {$v_1+v_2$};
\end{tikzpicture}
\end{center}

In the translation action we were considering, an element
\(n\in\Zz^r\) sends \((w,q)\) to \((w+A(q)n,q)\), where \(A(q)\)
depends linearly on \(q\). Thus the translation vectors in the fiber
over \(q\) form the group \(\Lambda_q=A(q)\Zz^r\). When this is a
lattice in \(\Ima A(q)\), we can choose a fundamental cell for it in
that fiber.

It was natural to ask whether we could choose these cells so that
they would glue to a single convex fundamental domain. Here is what
went wrong even in a simple example.

Let \(e_1,e_2\) be the standard basis of \(\Rr^2\), put
\(D=\Rr_{\geq0}e_1+\Rr_{\geq0}e_2\), and let \(J(x,y)=(-y,x)\).
For \(q=se_1+te_2\in D\), take \(A(q)=sI+tJ\). The cone on which
\(\Zz^2\) acts is
\[
  C=\{(w,q)\in\Rr^2\times D\mid w\in\Ima A(q)\}.
\]
Over both \(e_1\) and \(e_2\) the lattice is \(\Zz^2\), so we can
take the unit square \(S=[-\tfrac12,\tfrac12]^2\) in each fiber.
Convexity then forces the cell over \(e_1+e_2\) to contain the dashed
square \(S+S=[-1,1]^2\) below. In this fiber the same \(n\) translates
by \(n+Jn\), so the blue square \((I+J)S\) on the right is a fundamental domain of
area \(\det(I+J)=2\).
More generally, convex fundamental cells over \(e_1\) and \(e_2\) have
area \(1\) each, so their sum has area at least \(4\) by the
Brunn-Minkowski inequality.

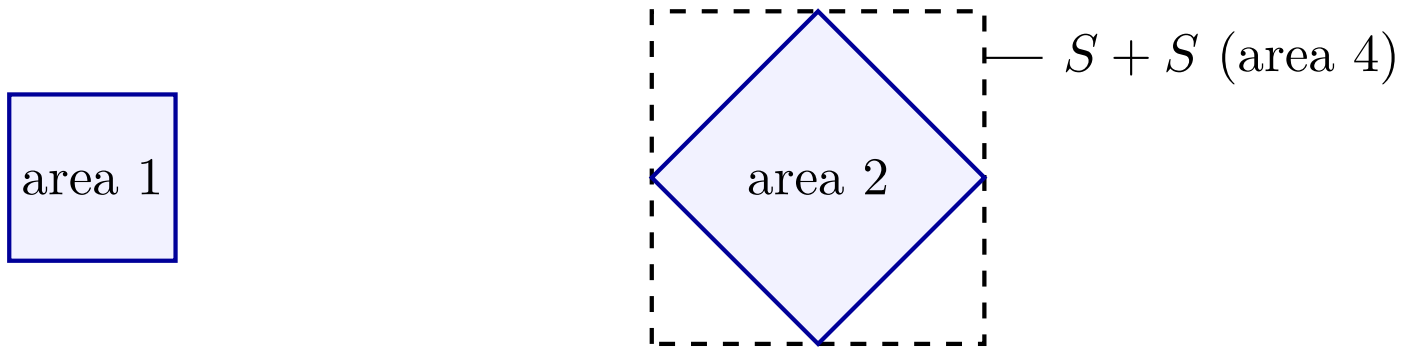
\begin{center}
\begin{tikzpicture}[x=1.1cm,y=1.1cm,font=\small,
    fundamental cell/.style={fill=blue!5!white,draw=blue!60!black,thick}]
  \begin{scope}[xshift=-2.5cm]
    \filldraw[fundamental cell]
      (-.5,-.5) rectangle (.5,.5);
    \node at (0,0) {area \(1\)};
    \node[below,align=center] at (0,-1.1)
      {Fundamental domain \(S\)\\in the fibers over \(e_1\) and \(e_2\)};
  \end{scope}
  \begin{scope}[xshift=2.3cm]
    \draw[dashed,thick] (-1,-1) rectangle (1,1);
    \filldraw[fundamental cell]
      (0,1)--(1,0)--(0,-1)--(-1,0)--cycle;
    \node at (0,0) {area \(2\)};
    \draw[thin] (1,.72)--(1.35,.72)
      node[right] {\(S+S\) (area \(4\))};
    \node[below,align=center] at (0,-1.1)
      {Fundamental domain \((I+J)S\)\\in the fiber over \(e_1+e_2\)};
  \end{scope}
\end{tikzpicture}
\end{center}

The cone we hoped would be a fundamental domain was
\[
  \Pi=\Cone\bigl((S\times\{e_1\})\cup(S\times\{e_2\})\bigr).
\]
For \(q=se_1+te_2\), its slice is \(\Pi_q=sS+tS\). By the above discussion, at \(e_1+e_2\), the slice $\Pi_{e_1+e_2}=S+S$ is not a fundamental domain for the fiber $C_{e_1+e_2}$.

To see what positivity changes in this picture, keep \(I\) on the first
ray and replace \(J\) on the second by a symmetric positive semidefinite
matrix \(M\) of determinant \(1\). In each of the two fibers, a fundamental
domain has area \(1\).
The eigenvalues of \(M\) are \(\lambda\) and \(\lambda^{-1}\) for
some \(\lambda>0\), so a fundamental domain in the fiber over
\(e_1+e_2\) now has area
\[
  \det(I+M)=(1+\lambda)(1+\lambda^{-1})\geq 4.
\]
Thus the lower bound of \(4\) for the area no longer gives a contradiction.
For instance, when \(M=I\), the dashed square \(S+S=2S\) is exactly
a fundamental domain for the lattice \(2\Zz^2\) over \(e_1+e_2\).

We still need a rule for choosing the cells so that they fit together.
In our construction, \(B(q)n\) is the translation vector and
\(n^{\mathsf T}B(q)n\) is its squared length in the fiber metric. If \(w_i\) lies in the Voronoi cell over \(q_i\),
then we have
\(2n^{\mathsf T}w_i\leq n^{\mathsf T}B(q_i)n\) for every
\(n\in\Zz^r\) (see \eqref{eq:intro-voronoi-comparison}). Adding the
two inequalities for the same \(n\) gives
\[
  2n^{\mathsf T}(w_1+w_2)
  \leq n^{\mathsf T}\bigl(B(q_1)+B(q_2)\bigr)n
  = n^{\mathsf T}B(q_1+q_2)n,
\]
where the last equality uses the linearity of \(B\) in \(q\). Thus \(w_1+w_2\)
lies in the Voronoi cell over \(q_1+q_2\), exactly as convexity requires.

The suggestion that ChatGPT 5.6 made in the August note was to look
for a symplectic, polarization (i.e., positive semidefinite), or determinant identity coming from
\(\bAut^0(Y)\) that might force compatibility between the fibers. The note left open how to
obtain the required family \(B(q)\) on the fibers.

On 20 September 2026, we put the same problem to the newer model,
ChatGPT 6.
Within a few hours it found the family of positive semidefinite forms
and the corresponding Voronoi domains in a first special case, where
the generic fiber was an abelian variety and every vertical divisor
was numerically trivial over \(S\). 
This was the first version of the polarized translation presentation.
In the discussions that followed, it found a way to pass to the
quotient by the space of vertical divisor classes and lift the
domain back to the original cone. We then asked it to work on MKD fiber
spaces, and it found an argument there too.

As explained in Section~\ref{subsec: idea of proof}, this construction
requires a splitting of \(N^1(X/S)_\Rr\). We already had a lifting
result in \cite[Theorem~4.9]{Li26}, but to obtain the splitting we
needed a uniform choice of lifts. ChatGPT 6 found such a choice
(see Theorem~\ref{thm:picard}(1)). It also suggested using the Rosati
involution to construct the quadratic form on the translation lattice,
an idea that was entirely new to us. We already knew from our earlier
work that vertical divisor classes could cause trouble. In
\cite[Proposition~4.5(3)]{LZ25}, we used the \(\Qq\)-factoriality of
the base \(S\) and of \(X\), together with the vanishing
\(R^1f_*\Oo_X=0\), to rule out lines in \(\bMov(X/S)\). In the present
paper, ChatGPT 6 found a systematic way to handle the problem.
Even with these ideas in hand, it still took a tremendous amount of work
to bring them together into a coherent theory. ChatGPT 6 and 6.2 did most of that work.

In retrospect, the result we had obtained in our initial project was
close to Theorem~\ref{thm:finite kernel fun domain}. Given the scope of
the present paper, this is only a small and simple part of it. Although we did not
blindly pick a problem, hand it over to an AI model, and then simply pray
for an answer, we believe the main contributions in this paper came from AI.
In the appendix of \cite{CLS11}, Cox, Little, and Schenck note an observation from the ``social history'' of modern mathematics: the foundational works on toric varieties were written in English, French, German, and Russian, whereas most mathematics today is published in English (see \cite[p.~794]{CLS11}). It is amusing that in less than two decades, Large Language Models might be a new language in mathematical research.

This paper is not intended for publication, especially given the current
chaos in the mathematical community. Instead, we want to circulate the
results the old-fashioned way. This subsection can also be viewed as
both testimony to and documentation of the early days of AI use in
mathematical research.

\subsection{Structure of the paper}

Section~\ref{sec:preliminaries} collects the background and notation
used throughout the paper, including group actions on convex cones,
relative divisor cones, and the relation between Picard groups and
numerical classes. In Section~\ref{sec:linear}, we introduce cones with polarized
translation presentations and construct rational polyhedral fundamental domains for such cones.
Section~\ref{sec:geometry} gives geometric realizations of polarized
translation presentations for effective cones and movable cones of Calabi-Yau fibrations. In Section~\ref{sec:fun doms}, we deduce the existence
of rational polyhedral fundamental domains for the movable and effective
cones and prove that \(\Gamma\) is finitely presented. We illustrate
the construction by giving an example of an elliptic fibration. Section~\ref{sec:translation-covers}
proves a weak Siegel property and deduces a finite-subcover theorem for
polyhedral subcones of the effective cone.
Appendix~\ref{sec:mkd} constructs fundamental domains for the movable
and effective cones of MKD fiber spaces. The weak Siegel property allows
us to refine the definition of an MKD fiber space.

\subsection{Acknowledgements}
We thank Jinsong Xu for bringing \cite{MZ18} to our attention, and
Zhicheng Feng for discussions on finitely presented groups. This work was partially supported by the NSFC (No.~12471041) and the Guangdong Basic and Applied Basic
Research Foundation (No.~2024A1515012341).
We thank Aur\'elien Faucher for pointing out the gap concerning
the finite-index subgroup fixing the boundary in \cite[Lemma~2.6]{Li26}.
The boundary-fixing step is included in Lemma~\ref{lem:extend}. The material of the paper substantially relies on ChatGPT and its use is detailed in Section \ref{subsec:role of AI}.

\section{Preliminaries}\label{sec:preliminaries}

\subsection{Geometry of convex cones}\label{subsec: cones}

By a lattice, we mean a free abelian group of finite rank. Let $V(\Zz)$ be a lattice, and set
$$
V(\Qq) \coloneqq V(\Zz)\otimes_{\Zz}\Qq, \qquad V \coloneqq V(\Qq)\otimes_{\Qq}\Rr.
$$
A subset $C\subset V$ is called a cone if, for any $x\in C$ and any $\lambda\in \Rr_{>0}$, we have $\lambda x\in C$. It is full-dimensional if $\Span_{\Rr}C=V$.
A cone $C\subset V$ is called nondegenerate if it does not contain an affine line. This is equivalent to saying that its closure $\overline{C}$ does not contain a nontrivial vector subspace. Then $\overline{C} \cap (-\overline{C})$ is the maximal vector subspace contained in $\overline{C}$. We use $\Int(C)$ to denote the relative interior of $C$ and call $\Int(C)$ a relatively open cone. A cone is called a polyhedral cone (resp. rational polyhedral cone) if it is a closed convex cone generated by finitely many vectors (resp. finitely many rational vectors). If $S\subset V$ is a subset, then $\Conv(S)$ denotes the convex hull of $S$, and $\Cone(S)$ denotes the closed convex cone generated by $S$. Since we are concerned only with convex cones in this paper, we shall simply call them cones.

In what follows, let $\Gamma$ be a group and let $\rho \colon \Gamma \to \GL(V)$ be a group homomorphism. We let $\Gamma$ act on $V$ via $\rho$. For $\gamma \in \Gamma$ and $x \in V$, we write $\gamma \cdot x$, or simply $\gamma x$, for this action. For a subset $S \subset V$, set
\[
\Gamma \cdot S \coloneqq \{\gamma \cdot x \mid \gamma \in \Gamma,\ x \in S\}.
\]
Suppose that this action preserves both a convex cone $C$ and the lattice $V(\Zz)$. We further assume that $\dim C=\dim V$. The following definition slightly generalizes \cite[Proposition-Definition~4.1]{Loo14} (see also \cite[Definition~3.1]{Li26}).

\begin{definition}\label{def: polyhedral type} 
Retain the above notation and assumptions.
\begin{enumerate}
\item Suppose that $C \subset V$ is a convex cone (possibly degenerate). Let
\[
C_+ \coloneqq \Conv(\overline C \cap V(\Qq))
\] be the convex hull of rational points in $\bar C$. 

\item We say that $(C_+, \Gamma)$ is of polyhedral type if there is a polyhedral cone $\Pi \subset C_+$ such that $\Gamma \cdot \Pi \supset \Int(C)$.
\end{enumerate}
\end{definition}

The following proposition is essentially contained in \cite[Proposition-Definition~4.1]{Loo14} (see also \cite[Proposition~3.2]{Li26}).

\begin{proposition}[{see \cite[Proposition-Definition~4.1]{Loo14}}]\label{prop: prop-def}
Under the above notation and assumptions, if $C$ is an open nondegenerate cone, then the following conditions are equivalent:
\begin{enumerate}
\item there exists a polyhedral cone $\Pi \subset C_+$ with $\Gamma \cdot  \Pi = C_+$;
\item there exists a polyhedral cone $\Pi \subset C_+$ with $\Gamma \cdot  \Pi \supset C$;
\item there exists a polyhedral cone $\Pi \subset C_+$ with $\Gamma \cdot  \Pi \supset C\cap V(\Qq)$.
\end{enumerate}
Moreover, in case (2), we necessarily have $\Gamma \cdot  \Pi = C_+$.
\end{proposition}

\begin{definition}\label{def:domain}
Let $\rho: \Gamma \hookrightarrow {\rm GL}(V)$ be an injective group homomorphism and $C \subset V$ be a cone (not necessarily open). Let $\Pi \subset C $ be a (rational) polyhedral cone. Suppose that $\Gamma$ acts on $C$. Then $\Pi$ is called a weak (rational) polyhedral fundamental domain for $C$ under the action of $\Gamma$ if 
\begin{enumerate}
\item $\Gamma \cdot \Pi = C$, and
\item for each $\gamma \in \Gamma$, either $\gamma \Pi = \Pi$ or $\gamma\Pi \cap \Int(\Pi) = \varnothing$.
\end{enumerate}

Moreover, let $\Gamma_\Pi\coloneqq \{\gamma \in \Gamma \mid \gamma \Pi = \Pi\}$. If $\Gamma_\Pi=\{{\rm Id}\}$, then $\Pi$ is called a (rational) polyhedral fundamental domain.
\end{definition}

See \cite[Lemma~3.5]{LZ25} for the following application of {\cite[Theorem~3.8 and Application~4.14]{Loo14}}.

\begin{theorem}[{see \cite[Theorem~3.8 and Application~4.14]{Loo14}}]\label{thm:looijenga-polyhedral-type}
Under the notation and assumptions of Definition~\ref{def: polyhedral type}, suppose that $\rho: \Gamma \hookrightarrow {\rm GL}(V)$ is injective. Let $(C_+, \Gamma)$ be of polyhedral type with $C$ nondegenerate. Then $C_+$ admits a rational polyhedral fundamental domain under the action of $\Gamma$.
\end{theorem}

The following Siegel property is established in \cite[Theorem~3.8]{Loo14}. We emphasize that the pair $(C_+,\Gamma)$ is not assumed to be of polyhedral type.

\begin{theorem}[Siegel property]\label{thm: Loo14 Siegel}
Let $C$ be an open nondegenerate convex cone. Let $\Gamma$ be a subgroup of $\GL(V)$ which leaves $C$ and a lattice in $V(\mathbb Q)$ invariant. Then $\Gamma$ has the Siegel property in $C_+$: if $\Pi_1$ and $\Pi_2$ are polyhedral cones in $C_+$, then the collection
\[
\{ \gamma \Pi_1 \cap \Pi_2 \mid \gamma \in \Gamma\}
\]
is finite. Moreover, if $F_i$ denotes the face of $C_+$ whose relative interior contains the relative interior of $\Pi_i$, then the set
\[
\{\gamma \in \Gamma \mid \gamma \Int{\Pi}_1 \cap \Int{\Pi}_2 \neq \varnothing\}
\]
is a finite union of right $Z_\Gamma(F_1)$-cosets, hence also a finite union of left $Z_\Gamma(F_2)$-cosets, where $$Z_\Gamma(F_i)\coloneqq \{\gamma \in \Gamma \mid \gamma(x)=x ~ \text{for all}~ x\in F_i\}$$ is the stabilizer of $F_i$. In particular, $\Gamma$ acts properly discontinuously on $C$.
\end{theorem}

In some sense, the Siegel property is orthogonal to the existence of a rational polyhedral fundamental domain. Indeed, in view of Proposition~\ref{prop: prop-def}, the larger the group $\Gamma$ is, the more likely it is that a polyhedral fundamental domain exists; by contrast, the smaller $\Gamma$ is, the more likely it is to satisfy the Siegel property.

Next, we turn to a possibly degenerate convex cone $C$. Let $W \subset \overline{C}$ be the maximal $\Rr$-linear subspace. We say that $W$ is defined over $\Qq$ if
$$
W = W(\Qq)\otimes_{\Qq}\Rr,
$$
where $W(\Qq)\coloneqq W\cap V(\Qq)$. In this case,
$$
V/W=(V(\Qq)/W(\Qq))\otimes_{\Qq}\Rr
$$
inherits a natural lattice structure. Let 
\begin{equation}\label{eq:p-V/W=Q}
  p: V \longrightarrow V/W
\end{equation} be the natural quotient map which is defined over $\Qq$. Then $p(C)$ is a nondegenerate convex cone in $V/W$. By \cite[Lemma~3.7]{LZ25},
$$
p(C)_+=p(C_+).
$$ Moreover, we have \(p(\Int C)=\Int p(C)\) and
\(C_+=p^{-1}(p(C)_+)\). Since $W$ is maximal, it is $\Gamma$-invariant. Therefore, $V/W$ and $p(C)$ carry natural $\Gamma$-actions.

\begin{proposition}[{see \cite[Proposition~3.6]{Li26}}]\label{prop: lift cone}
Let $W \subset \overline C$ be the maximal vector space. Suppose that $W$ is defined over $\Qq$. Let $\bar \Gamma$ be the image of the natural group homomorphism $\Gamma \to {\rm GL}(V/W)$. If $(p(C)_+, \bar\Gamma)$ is of polyhedral type, then there is a rational polyhedral cone $\Pi \subset C_+$ such that $\Gamma \cdot \Pi = C_+$, and for each $\gamma \in \Gamma$, either $\gamma \Pi\cap \Int(\Pi) = \varnothing$ or $\gamma \Pi = \Pi$. Moreover, 
\[
\{\gamma \in \Gamma \mid \gamma \Pi = \Pi\} = \{\gamma \in \Gamma \mid \gamma \text{~acts trivially on ~}V/W\}.
\]
\end{proposition}

\subsection{Cones inside N\'eron-Severi spaces}\label{subsec:varieties}
Unless another field is specified, varieties are over the field of complex numbers $\Cc$. A fibration is a projective surjective morphism
with connected fibers between normal quasi-projective varieties.
We write $(X/S,\Delta)$ for a log pair where $X\to S$ is a fibration and $\Delta$ is an effective divisor on $X$. Throughout the paper, we write $K=k(S)$ for the field of rational functions, $\eta=\spec K$, and
$Y=X_\eta$ for the generic fiber.

A \emph{klt Calabi-Yau fibration} is a log pair $(X/S,\Delta)$  
with klt singularities such that the $\Rr$-Cartier divisor $K_X+\De$ is $\Rr$-linearly trivial over $S$, that is,
 \[
 K_X+\Delta\sim_{\Rr}0/S.
 \] See \cite{KM98} for the definition of klt singularities. 

Let $W(X)$ be the free abelian group generated by $\Qq$-Cartier Weil divisors. Define the lattice
\[
N^1(X/S)_\Zz \coloneqq W(X)/{\equiv},
\]
where $\equiv$ denotes numerical equivalence over $S$. For $\mathbb K=\Qq$ or $\Rr$, set
\[
N^1(X/S)_{\mathbb K} \coloneqq N^1(X/S)_\Zz \otimes_\Zz \mathbb K.
\] If $D$ is an $\Rr$-Cartier divisor, then $[D] \in N^1(X/S)_\Rr$ denotes the corresponding divisor class. To abuse the terminology, we also call $[D]$ an $\Rr$-Cartier divisor.

The group $\PsAut(X/S, \De)$ consists of birational maps $g: X \dto X$ over $S$ which
are isomorphisms in codimension one satisfying $\Supp g_*\De= \Supp \De$, where $g_*\De$ denotes the pushforward of the divisor $\De$ and $\Supp$ denotes the support of a divisor. If $X$ is $\Qq$-factorial, then the full group $\PsAut(X/S)$ acts on $N^1(X/S)_{\Zz}$ via pushforward of divisors, inducing the homomorphism
\[
 \rho:\PsAut(X/S)\longrightarrow\GL(N^1(X/S)_{\Zz}),
 \qquad \rho(g)([D])=[g_*D].
\]
Its restriction to the subgroup preserving $\Supp\De$ is
\[
 \rho|_{\PsAut(X/S,\De)}:\PsAut(X/S,\De)
 \longrightarrow\GL(N^1(X/S)_{\Zz}).
\]
Set
\[
 \Gamma\coloneqq\Ima(\rho),\qquad
 \Gamma(X/S,\De)\coloneqq\rho\bigl(\PsAut(X/S,\De)\bigr).
\]
We call $\Gamma$ the \emph{full numerical pseudo-automorphism group}
of $X/S$. Its subgroup $\Gamma(X/S,\De)$ is the numerical image of
the pseudo-automorphisms preserving $\Supp\De$.

Let $\Eff(X/S) \subset N^1(X/S)_{\Rr}$ be the cone generated by effective divisors with closure $\bEff(X/S)$, and let $\Mov(X/S) \subset N^1(X/S)_{\Rr}$ be the cone generated by movable divisors with closure $\bMov(X/S)$. Here a divisor $D$ is called \emph{movable} over $S$ if the base locus of the relative $\Rr$-linear system $|D/S|_\Rr$ has codimension at least two in $X$. The group $\Gamma$ preserves the cones $\Eff(X/S), \bEff(X/S), \Mov(X/S)$ and $\bMov(X/S)$. We use the standard notation
\[
 \bMov^e(X/S)\coloneqq\bMov(X/S)\cap\Eff(X/S),\qquad
 W\coloneqq\bMov(X/S)\cap(-\bMov(X/S)),
\]
where $W$ is the maximal $\Rr$-vector subspace of $\bMov(X/S)$. By \cite[Proposition~3.15]{CLLZ25}, if $X$ is $\Qq$-factorial and every effective $\Rr$-Cartier divisor admits a good minimal
model$/S$, then $W$ is defined over $\Qq$. Therefore, the quotient map
\[
p: N^1(X/S)_{\Rr}\longrightarrow N^1(X/S)_{\Rr}/W
\]
is also defined over $\Qq$. Similarly, let 
\[
E \coloneqq \bEff(X/S)\cap(-\bEff(X/S))
\] be the maximal $\Rr$-vector subspace of $\bEff(X/S)$. By \cite[Proposition~3.15]{CLLZ25}, $E$ is always defined over $\Qq$.

\subsection{Picard and numerical classes}

Let $Z$ be a projective variety over a characteristic-zero field $K$ with algebraic closure $\bar K$. We write $\Pic(Z)$ for the Picard group of $Z$ and set
\[
 \Pic^0(Z)\coloneqq\{L\in\Pic(Z)\mid [L_{\bar K}]\in\Pic^0_{Z_{\bar K}/\bar K}(\bar K)\},
\]
where the superscript $0$ on the right denotes the identity component of the Picard scheme. Let $\NS(Z)=\Pic(Z)/\Pic^0(Z)$ be the N\'eron-Severi group of $Z$. See \cite[\S~9.4, \S~9.5]{Kle05} for detailed discussions.

\begin{lemma}[Numerical and algebraic triviality]\label{lem:numerical-algebraic}
Let $Z$ be a projective variety over a characteristic-zero field.
For a line bundle $L$ on $Z$, the following are equivalent:
\[
 L\equiv0,\qquad [L]\text{ is torsion in }\NS(Z),\qquad
 L^{\otimes m}\in\Pic^0(Z)\text{ for some }m>0.
\]
Thus, for the numerical class map $\nu$, we have
\begin{equation}\label{eq:picard-background-exact}
 0\longrightarrow\Pic^0(Z)_{\Qq}\longrightarrow\Pic(Z)_{\Qq}
 \xrightarrow{\nu}N^1(Z)_{\Qq}\longrightarrow0.
\end{equation}
\end{lemma}

Every integral curve on $Z_{\bar K}$ is defined over a finite extension of $K$, so the projection formula gives $L\equiv0$ if and only if $L_{\bar K}\equiv0$. By \cite[Theorem~9.6.3]{Kle05}, this holds if and only if $(L_{\bar K})^{\otimes m}$ is algebraically trivial for some $m>0$. Since $(L_{\bar K})^{\otimes m}=(L^{\otimes m})_{\bar K}$, this is precisely the condition $L^{\otimes m}\in\Pic^0(Z)$.

For a projective variety $Z$ over $K$, we write $\bAut_K(Z)$
for its automorphism group scheme and
\[
 \Aut_K(Z)=\bAut_K(Z)(K)
\]
for the abstract group of $K$-automorphisms. The superscript $0$
denotes the identity component of the group scheme. Thus
$\bAut^0_K(Z)(K)\subset\Aut_K(Z)$ is the subgroup of $K$-points
of that component. We use the same distinction for automorphisms
preserving a boundary or a numerical class. If $Z$ is normal, these
$K$-points act trivially on $\Pic^0(Z)$ and on $N^1(Z)$:
\begin{equation}\label{eq:connected-picard-invariance}
 g^*|_{\Pic^0(Z)}=\Id,\qquad g^*|_{N^1(Z)}=\Id
 \quad(g\in\bAut^0_K(Z)(K)).
\end{equation}
This can be deduced from \cite[Lemma~2.8]{Brion} by base change to the algebraic closure of the ground field as before.

\section{A fundamental domain under the action of a translation kernel}\label{sec:linear}
In this section, we prove the abstract construction of a rational polyhedral fundamental domain under certain conditions. The construction is a variation of the classical Dirichlet-Voronoi construction
(see \cite{Voronoi1908}). These conditions will be verified in the geometric setting in Section~\ref{sec:geometry}. 

First, we prepare some lemmas. 

\begin{lemma}\label{lem:compact-stabilizer}
Let $E$ be a finite-dimensional real vector space, let
$C\subset E$ be a closed nondegenerate full-dimensional convex cone,
and let $h\in\Int C$. Put
\[
G_h\coloneqq\{g\in\GL(E)\mid gC=C,\ gh=h\}.
\]
Then
\begin{enumerate}
\item $G_h$ is compact.
\item For every full lattice $L\subset E$, the group
      $G_h\cap\GL(L)$ is finite.
\item If $g\in \GL(E)$ has finite order and is unipotent (i.e., $(g-I)^n=0$ for some $n>0$), then $g=I$. In particular, every unipotent element of $G_h\cap\GL(L)$ is the identity.
\end{enumerate}
\end{lemma}
\begin{proof}
Fix a norm $\|\cdot\|$ on $E$. The set
\[
I_h\coloneqq\{x\in E\mid h+x\in C,\ h-x\in C\}
\]
is closed and contains a ball centered at $0$.
If it were unbounded, we could choose $x_i\in I_h$ with
$\|x_i\|\to\infty$ and, after passing to a subsequence,
$x_i/\|x_i\|\to x$ with $\|x\|=1$.
Since $C$ is a cone,
\[
\frac{h+x_i}{\|x_i\|},\quad\frac{h-x_i}{\|x_i\|}\in C.
\]
These vectors tend to $x$ and $-x$. As $C$ is closed, we have
$x,-x\in C$, contradicting $C\cap(-C)=\{0\}$.

If $g\in G_h$ and $x\in I_h$, then
$h\pm gx=g(h\pm x)\in C$. Applying this also to $g^{-1}$ gives
$g(I_h)=I_h$. Choose $\epsilon,R>0$ with
$B_\epsilon\subset I_h\subset B_R$, where $B_r$ denotes the open ball of radius $r$ centered at $0$. For a unit vector $v$ and $0<t<\epsilon$,
\[
tv\in I_h,\qquad g(tv)\in I_h,\qquad t\|gv\|\leq R.
\]
Letting $t\uparrow\epsilon$ and using the operator norm
$\|g\|\coloneqq\sup_{\|v\|=1}\|gv\|$, we obtain
\begin{equation}\label{eq:stabilizer-norm-bounds}
\|g\|\leq R/\epsilon,\qquad \|g^{-1}\|\leq R/\epsilon.
\end{equation}
The second bound follows by the same argument for $g^{-1}$.
The bounds in \eqref{eq:stabilizer-norm-bounds} and closedness
give (1). 

As $\GL(L)$ is discrete, the intersection $G_h\cap\GL(L)$ is a bounded discrete set and thus finite. This proves (2).

For (3), let $g^m=I$ and $(g-I)^n=0$.
The minimal polynomial $\mu_g(t)$ of $g$ satisfies
\begin{equation}\label{eq:finite-order-unipotence}
\mu_g(t)\mid\gcd(t^m-1,(t-1)^n)=t-1.
\end{equation}
Thus \eqref{eq:finite-order-unipotence} gives $g=I$.
Every element of the finite group in (2) has finite order,
so this applies to its unipotent elements.
\end{proof}

For $\mathbb K=\Qq$ or $\Rr$, let
\[
\Sym_r(\mathbb K)\coloneqq
\{A\in\Mat _{r\times r}(\mathbb K)\mid A^{\mathsf T}=A\}
\]
be the space of symmetric matrices, where the superscript $\mathsf T$
denotes transpose. The quadratic form associated with $A$ is
\[
Q_A(x)\coloneqq x^{\mathsf T}Ax.
\]
We write $A\geq0$ if $x^{\mathsf T}Ax\geq0$ for all $x$ (i.e., $A$ is positive semidefinite), and $A>0$ if
$x^{\mathsf T}Ax>0$ for all $x\ne0$ (i.e., $A$ is positive definite).

\begin{lemma}\label{lem:psd}
Let $A_1,\ldots,A_m\in\Sym_r(\Rr)$ be positive semidefinite,
and let $a_i\geq0$. Then
\[
\Ker\Bigl(\sum_i a_iA_i\Bigr)=\bigcap_{a_i>0}\Ker A_i,\qquad
\Ima\Bigl(\sum_i a_iA_i\Bigr)=\sum_{a_i>0}\Ima A_i.
\]
In particular, if $A_i\in \Sym_r(\Qq)$ for each $i$, then the above spaces are defined over the rationals.
\end{lemma}
\begin{proof}
  Put $I\coloneqq\{i\mid a_i>0\}$. Orthogonal diagonalization of $A \geq 0$ gives
$x^{\mathsf T}Ax=0\Longleftrightarrow Ax=0$. Hence
\[
x^{\mathsf T}\Bigl(\sum_i a_iA_i\Bigr)x=0 \Longleftrightarrow x^{\mathsf T}A_ix=0\quad(i\in I)
\Longleftrightarrow A_ix=0\quad(i\in I).
\]
For a symmetric matrix $B$, under the quadratic form $\la x, y\ra \coloneqq x^{\mathsf T}y$, we have $\Ima B=(\Ker B)^\perp$. Therefore, we have
\[
\Ima\Bigl(\sum_i a_iA_i\Bigr)=\Bigl(\bigcap_{i\in I}\Ker A_i\Bigr)^\perp
 =\sum_{i\in I}(\Ker A_i)^\perp
  =\sum_{i\in I}\Ima A_i.
\] This shows the second equality. Taking the other orthogonal complement of 
\[
\Ima\Bigl(\sum_i a_iA_i\Bigr)=\Bigl(\bigcap_{i\in I}\Ker A_i\Bigr)^\perp
 \] gives the first equality.
\end{proof}

\subsection{A uniform finite set of inequalities}
For $\alpha,\beta\in\Zz_{\geq0}^m$, write $\alpha\preceq\beta$
if $\alpha_j\leq\beta_j$ for every $j$.
An element $\alpha\in A\subset\Zz_{\geq0}^m$ is minimal if
$\beta\in A$ and $\beta\preceq\alpha$ imply $\beta=\alpha$.

\begin{lemma}[Dickson's lemma]\label{lem:dickson-order}
Let $A\subset\Zz_{\geq0}^m$ be a subset.
Then $A$ has finitely many minimal elements, and every
$\alpha\in A$ dominates a minimal element of $A$.
\end{lemma}
For the proof of Dickson's lemma in the above form, see \cite[Theorem~1.1(1)]{AichingerAichinger}.

The following is one of the three main lemmas used in the
fundamental-domain construction. It gives a finite set of
inequalities independent of the nonnegative coefficients.

\begin{lemma}\label{lem:dickson}
Let $B_1,\ldots,B_m\in\Sym_r(\Qq)$ be positive semidefinite,
with $\sum_jB_j>0$. Let $\mathcal D\subset\Qq^r$ be a finite
union of cosets of $\Zz^r$ containing $\Zz^r$.
For $\boldsymbol b=(b_1,\ldots,b_m)\in\Rr_{\geq0}^m$, put
\begin{equation}\label{eq:dickson-parameter-matrix}
B(\boldsymbol b)\coloneqq\sum_{j=1}^m b_jB_j.
\end{equation}
There exists a finite set $\mathscr E\subset\mathcal D$ such that,
for every $\boldsymbol b\in\Rr_{\geq0}^m$,
\begin{equation}\label{eq:infinite}
\begin{aligned}
\{z\in\Rr^r\mid 2d^{\mathsf T}z\leq d^{\mathsf T}B(\boldsymbol b)d
                    \text{ for every }d\in\mathcal D\}=
\{z\in\Rr^r\mid 2d^{\mathsf T}z\leq d^{\mathsf T}B(\boldsymbol b)d
                    \text{ for every }d\in\mathscr E\}.
\end{aligned}
\end{equation}
The set $\mathscr E$ depends only on the $B_j$ and $\mathcal D$ but is independent of $\boldsymbol b$.
\end{lemma}
\begin{proof}
\noindent Step 1. Normalize to integer-valued quadratic forms.

Choose positive integers $N,c$ such that
$\mathcal D\subset N^{-1}\Zz^r$ and all $cB_j$ are integral.
Put
\begin{equation}\label{eq:integer-quadratic-forms}
m_0\coloneqq cN^2,\qquad Q_j(x)\coloneqq m_0x^{\mathsf T}B_jx,\qquad
Q_0(x)\coloneqq\sum_jQ_j(x).
\end{equation}
Then $Q_j(d)\in\Zz_{\geq0}$ for $d\in\mathcal D$.
The form $Q_0$ is positive definite because $\sum_jB_j>0$.
Let
\[
\mathscr L\coloneqq\{\delta+2\Zz^r\mid\delta\in\mathcal D\}.
\]
This is a finite collection because $\Dd$ is a finite union of $\Zz^r$-cosets  and each $\Zz^r$-coset is a finite union of $2\Zz^r$-cosets.

\medskip
\noindent Step 2. Choose the finite set.

For $L\in\mathscr L$, put
\[
A_L\coloneqq\{(Q_1(d),\ldots,Q_m(d))\mid d\in L\} \subset \Zz_{\geq0}^m,
\]
and let $A_L^{\min}$ be its set of minimal elements which is a finite set by Lemma~\ref{lem:dickson-order}. Define
\begin{equation}\label{eq:minimal-vector-set}
\mathscr E_L\coloneqq
\bigcup_{\alpha\in A_L^{\min}}
\{d\in L\mid Q_j(d)=\alpha_j\ (1\leq j\leq m)\},
\qquad
\mathscr E\coloneqq\bigcup_{L\in\mathscr L}\mathscr E_L.
\end{equation}
We claim that $\mathscr E$ is finite. Indeed, as $Q_0$ is positive definite, there exists $\lambda>0$ such that $Q_0(x)\geq\lambda\|x\|^2$ for all $x\in\Rr^r$. Hence, for a fixed $\alpha=(\alpha_1, \ldots, \alpha_m)$, if $d\in L$ with $Q_j(d)=\alpha_j$ for all $j$, then
\[
Q_0(d)=\sum_jQ_j(d)=\sum_j\alpha_j\geq \lambda\|d\|^2.
\]
Therefore, we have
$\|d\|^2\leq\lambda^{-1}\sum_j\alpha_j$.
Since $L$ is discrete, it has only finitely many such $d$.
Thus $\mathscr E$ is finite as $A_L^{\min}$ and $\mathscr L$ are both finite.

\medskip
\noindent Step 3. Prove the equality \eqref{eq:infinite} by induction.

The left-hand set in \eqref{eq:infinite} is contained in the
right-hand set. For the converse, fix $\boldsymbol b\geq0$,
put $B\coloneqq B(\boldsymbol b)$ for simplicity, and fix $z$ in the right-hand set. It suffices to prove the assertion that for each integer $k\geq0$,
\[
\mathcal P(k):\quad
d\in\mathcal D,\ Q_0(d)=k\ \Longrightarrow\ 2d^{\mathsf T}z\leq d^{\mathsf T}Bd.
\]
If $k=0$, positive definiteness of $Q_0$ gives $d=0$, so
the assertion holds. Let $k>0$, assume $\mathcal P(\ell)$ holds for
every $0\leq\ell<k$, and take $d\in\mathcal D$ with $Q_0(d)=k$.
If $d\in\mathscr E$, the inequality certainly holds by the choice of $z$.
Otherwise, by the choice of $\mathscr E$ in \eqref{eq:minimal-vector-set},  the tuple 
\[
(Q_1(d), \ldots, Q_m(d))
\]
is not
minimal. Assume that $d\in L$ with $L\in \mathscr L$. Then by Lemma~\ref{lem:dickson-order}, $(Q_1(d), \ldots, Q_m(d))$ dominates some element in $A_L^{\min}$. Hence, there exists $d'\in L$ such that
\begin{equation}\label{eq:smaller-quadratic-tuple}
Q_j(d')\leq Q_j(d)\quad(1\leq j\leq m),\qquad Q_0(d')<k.
\end{equation}
Set $u\coloneqq(d-d')/2$ and $v\coloneqq(d+d')/2$. Then
\begin{equation}\label{eq:induction-decomposition}
u\in\Zz^r\subset\mathcal D,\qquad
v=d-u\in d+\Zz^r\subset\mathcal D,\qquad u+v=d.
\end{equation}
Moreover,
\[
Q_0(u)+Q_0(v)=\tfrac12(Q_0(d)+Q_0(d'))<k.
\]
Both summands are nonnegative integers, so $Q_0(u)<k$ and $Q_0(v)<k$.
The induction hypothesis applies to $u$ and $v$.
By \eqref{eq:dickson-parameter-matrix},
\eqref{eq:integer-quadratic-forms}, \eqref{eq:smaller-quadratic-tuple}, and $b_j\geq0$,
\[
d'^{\mathsf T}Bd'=m_0^{-1}\sum_jb_jQ_j(d')
\leq m_0^{-1}\sum_jb_jQ_j(d)=d^{\mathsf T}Bd.
\]
Using \eqref{eq:induction-decomposition} and the induction inequalities gives
\[
\begin{aligned}
2d^{\mathsf T}z&=2u^{\mathsf T}z+2v^{\mathsf T}z\\
&\leq u^{\mathsf T}Bu+v^{\mathsf T}Bv
=\tfrac12(d^{\mathsf T}Bd+d'^{\mathsf T}Bd')
\leq d^{\mathsf T}Bd.
\end{aligned}
\]
This proves $\mathcal P(k)$ and hence \eqref{eq:infinite}.
\end{proof}

\subsection{Polarized translation presentations}\label{subsec:polarized translation}

The following is the abstract setting for the construction of a fundamental domain. It describes a cone with a group action. This action consists of two parts: the part on the base and the part on the fibers. Moreover, the action on the fibers contains a finite index normal subgroup of translations by families of positive semidefinite symmetric matrices. Therefore, we call this structure a polarized translation presentation.

\begin{definition}[Polarized translation presentation]\label{def:translation-presentation}
Let \(Q\) be a real vector space with rational structure $Q_\Qq$ and \(D\subset Q\)
a full-dimensional convex cone. A polarized translation presentation
consists of the following data.
\begin{enumerate}
  \item There is a rational linear map \(B:Q\to\Sym_r(\Rr)\) such that $B(q)$ is positive
semidefinite for \(q \in D\) and $B(q)$ is positive definite for \(q \in \Int D\). 
\item There is a subgroup \(H \subset \GL(\Qq^r\oplus Q_\Qq)\) preserving
\begin{equation}\label{eq:polarized-cone}
 \mathcal C_B(D)\coloneqq \{(w,q)\in\Rr^r\oplus Q \mid q\in D,\ w\in\Ima B(q)\}.
\end{equation}
\item The group $H$ also preserves \(\Rr^r\oplus\{0\}\), and thus induces a linear action \[
\bar\rho:H\longrightarrow\GL(Q)
\] through the quotient map \(p:\Rr^r\oplus Q\to Q\). That is, for \(g\in H\) and \((w,q)\in\Rr^r\oplus Q\), we have
\[
 \bar\rho(g)q=p(g(w,q)).
\]
\item The quotient kernel $\Kern\coloneqq\Ker(\bar\rho)$ contains a group of translations
\[
 T\coloneqq \{t_n \mid n\in\Zz^r\},\text{~where~} t_n(w,q)\coloneqq (w+B(q)n,q),
\]
as a normal subgroup of finite index in $\Kern$.
\end{enumerate}

We say that the presentation satisfies the \emph{nondegenerate quotient
conditions} if $\overline D$ is nondegenerate, $D\subseteq D_+$, and
$\bar\rho(H)$ preserves a full lattice in $Q_\Qq$. Here $D_+=\Conv(\overline D\cap Q_\Qq)$.
\end{definition}

Under Definition~\ref{def:translation-presentation}, we see that $\mathcal C_B(D)$ in \eqref{eq:polarized-cone} is a convex cone. Indeed, for $\alpha,\beta\geq0$ and $(w,q),(w',q')\in\mathcal C_B(D)$,
by Lemma~\ref{lem:psd}, we obtain
\[
\alpha w+\beta w'
\in\Ima(\alpha B(q))+\Ima(\beta B(q'))
=\Ima B(\alpha q+\beta q').
\]
For $n, m\in\Zz^r$, we have 
\[
t_nt_m=t_{n+m} \quad \text{~and~} \quad t_n^{-1}=t_{-n}.
\] 
For $(w,q)\in\mathcal C_B(D)$, the equality $t_n(w,q)=(w,q)$ holds if and only if $B(q)n=0$. Hence
\[
 \Stab_T(w,q)=\{t_n\mid n\in\Zz^r\cap\Ker(B(q))\}.
\]
Since $B(q)$ is positive definite for $q\in\Int D$, the action is free over $\Int D$, and $n\mapsto t_n$ identifies $\Zz^r$ with $T$.

If $r=0$, then $\mathcal C_B(D)=D$, and the groups $T$, $\Ker(\bar\rho)$ are both trivial. This will correspond to the trivial case in our construction of fundamental domains. Therefore, in the discussion below, we always assume $r>0$. For a subset $F\subset D$, we similarly define
\[
\mathcal C_B(F)\coloneqq\{(w,q)\in\Rr^r\oplus Q\mid q\in F,\ w\in\Ima B(q)\}.
\]

\subsection{Fundamental domains under kernel actions}\label{subsec:fun domain for kernel}
Assume that $\mathcal C_B(D)$ has a polarized translation presentation as in Definition~\ref{def:translation-presentation}.
Let $F \subset D$ be a full-dimensional rational polyhedral cone. We will construct a rational polyhedral fundamental domain for $\mathcal C_B(F)$ under the action of $\Kern=\Ker(\bar\rho)$. To motivate the construction, we separate the construction into two cases. First we construct a
fundamental domain under the action of the translation lattice $T$. The fundamental domain is a linear variation of the classical Dirichlet-Voronoi domain. Its geometric meaning will be explained in Step 2 of the proof of Theorem~\ref{thm:translation-domain}; see \eqref{eq:voronoi-cell-definition}. After that, we construct a fundamental domain under the action of the larger group $\Ker(\bar\rho)$. Unfortunately, it seems that the fundamental domain under the action of $\Ker(\bar\rho)$ cannot be directly derived from that under the action of $T$.

\begin{theorem}[Fundamental domain under the action of the translation lattice]
\label{thm:translation-domain}
Under the notation of Definition~\ref{def:translation-presentation},
let \(F\subset D\) be a full-dimensional rational polyhedral cone.
For every $a\in\Qq^r$, the set
\begin{equation}\label{eq:translation-voronoi-cone}
P_F(a)=\left\{(w,q)\ \middle|\ q\in F,\quad
2n^{\mathsf T}(w-B(q)a)\leq n^{\mathsf T}B(q)n\text{ for every }n\in\Zz^r\right\}
\end{equation}
is a rational polyhedral fundamental domain for $\mathcal C_B(F)$ under the action of $T$. 
\end{theorem}
\begin{proof}
\noindent Step 1. We show that $P_F(a)$ is a rational polyhedral cone and that $P_F(a)\subset\mathcal C_B(F)$.

By the definition of $P_F(a)$, it is a convex cone. Write $F=\Cone(e_1,\ldots,e_m)$ where $e_j$ are rational generators.
The matrices $B(e_j)$ are rational and positive semidefinite. For $q\in F$, we have $q=\sum_jb_je_j$ with $b_j\geq0$. Since $F$ is full-dimensional, $\sum_j e_j\in\Int F
\subset\Int D$, and hence $\sum_jB(e_j)>0$.

Apply Lemma~\ref{lem:dickson} with $B_j = B(e_j)$, $\mathcal D=\Zz^r$ and
$z=w-B(q)a$. Then there exists a finite set $\mathscr E\subset\Zz^r$ such that, for every $q\in F$,
\begin{equation}\label{eq:translation-voronoi-finite}
\begin{aligned}
&\{w\in\Rr^r\mid 2n^{\mathsf T}(w-B(q)a)\leq n^{\mathsf T}B(q)n\text{ for every }n\in\Zz^r\}\\
=&
\{w\in\Rr^r\mid 2n^{\mathsf T}(w-B(q)a)\leq n^{\mathsf T}B(q)n\text{ for every }n\in\mathscr E\}.
\end{aligned}
\end{equation}
We emphasize that the set $\mathscr E$ is independent of $q\in F$. Therefore, we have
\[
P_F(a)=\left\{(w,q) \in\Rr^r \times F\mid 2n^{\mathsf T}(w-B(q)a)\leq n^{\mathsf T}B(q)n\text{ for every }n\in\mathscr E\right\}.
\]
As $\mathscr E$ is finite and $F$ is a rational polyhedral cone, $P_F(a)$ is cut out by finitely many rational linear inequalities in $w$ and $q$. Thus $P_F(a)$ is a rational polyhedral cone.

Next, we show that $P_F(a)\subset\mathcal C_B(F)$. 

For $q=\sum_jb_je_j$ with $b_j\geq0$, by Lemma~\ref{lem:psd}, we obtain
\begin{equation}\label{eq:kernel-boundary-rational-kernel}
\Ker B(q)=\bigcap_{b_j>0}\Ker B(e_j).
\end{equation}
Thus $\Ker B(q)$ is defined over $\Qq$. If $(w,q)\in P_F(a)$ and
$n\in \Ker B(q)\cap\Zz^r$, then plugging $n$ and $-n$ into the inequality $2n^{\mathsf T}(w-B(q)a)\leq n^{\mathsf T}B(q)n$ gives
$n^{\mathsf T}(w-B(q)a)=0$. Since $\Ker B(q)$ is defined over $\Qq$, $\Ker B(q)$ is spanned by its integral vectors. We have 
\begin{equation}\label{eq:kernel-boundary-recover-image}
w-B(q)a\in (\Ker B(q))^\perp=\Ima B(q).
\end{equation}
Thus, we have $w \in \Ima B(q)$.
This proves $P_F(a)\subset\mathcal C_B(F)$.

\medskip
\noindent Step 2. $P_F(a)$ is a fiberwise union of Voronoi cells.

For a set $Z$ in a positive semidefinite inner product space and $z_0\in Z$, the Voronoi cell of $z_0$ with respect to $Z$ is defined as
\begin{equation}\label{eq:voronoi-cell-definition}
\Vor (z_0;Z)\coloneqq
\{w\mid\|w-z_0\|^2\leq\|w-z\|^2\text{ for every }z\in Z\}.
\end{equation}

For $q\in F$, we have the orthogonal decomposition
$\Rr^r=\Ima B(q)\oplus \Ker B(q)$. Then $B(q)|_{\Ima B(q)}$ is positive definite and thus invertible. Define $B(q)^+$ as the inverse of $B(q)|_{\Ima B(q)}$ on $\Ima B(q)$ and zero on $\Ker B(q)$. The form
\begin{equation}\label{eq:voronoi-boundary-metric}
\langle u,v\rangle_q=u^{\mathsf T}B(q)^+v\qquad(u,v\in \Ima B(q))
\end{equation}
is positive definite on $\Ima B(q)$. When $B(q)>0$, it is the usual quadratic form associated with the matrix $B(q)^{-1}$. From the definition, we have the identities
\[
B(q)^+B(q)=\pr _{\Ima B(q)}, \qquad B(q)B(q)^+B(q)=B(q).
\]
By the second identity, for $x,y\in\Rr^r$, we have
\begin{equation}\label{eq:coverage-fiber-distance}
\|B(q)x-B(q)y\|_q^2=(x-y)^{\mathsf T}B(q)(x-y).
\end{equation}

For $w\in \Ima B(q)$, expanding the squares gives
\begin{equation}\label{eq:voronoi-boundary-expansion}
\|w-B(q)(a+n)\|_q^2-\|w-B(q)a\|_q^2
=n^{\mathsf T}B(q)n-2n^{\mathsf T}(w-B(q)a).
\end{equation}
Indeed, set $z\coloneqq w-B(q)a\in\Ima B(q)$ and then
$w-B(q)(a+n)=z-B(q)n$. Since $B(q)$ and $B(q)^+$ are symmetric,
\[
\begin{aligned}
\|z-B(q)n\|_q^2-\|z\|_q^2
&=(z-B(q)n)^{\mathsf T}B(q)^+(z-B(q)n)-z^{\mathsf T}B(q)^+z\\
&=-z^{\mathsf T}B(q)^+B(q)n-n^{\mathsf T}B(q)B(q)^+z+n^{\mathsf T}B(q)B(q)^+B(q)n\\
&=-2n^{\mathsf T}B(q)B(q)^+z+n^{\mathsf T}B(q)B(q)^+B(q)n\\
&=-2n^{\mathsf T}z+n^{\mathsf T}B(q)n\\
&=n^{\mathsf T}B(q)n-2n^{\mathsf T}(w-B(q)a).
\end{aligned}
\]
Here $B(q)B(q)^+z=\pr _{\Ima B(q)}z=z$ because $z\in\Ima B(q)$.

Therefore, by \eqref{eq:voronoi-boundary-expansion},
\[
n^{\mathsf T}B(q)n \geq 2n^{\mathsf T}(w-B(q)a)
\] is equivalent to
\[
\|w-B(q)(a+n)\|_q^2 \geq \|w-B(q)a\|_q^2
\]
By the definition of the Voronoi cell \eqref{eq:voronoi-cell-definition}, we obtain
\begin{equation}\label{eq:translation-voronoi-fiber}
P_F(a)\cap p^{-1}(q)
=\Vor \bigl(B(q)a;B(q)(a+\Zz^r)\bigr)\times\{q\}.
\end{equation}

\medskip
\noindent Step 3. Verification of requirements for the fundamental domain.

By \eqref{eq:kernel-boundary-rational-kernel} $\Ima B(q)=\Ker(B(q))^\perp$ is defined over $\Qq$ with $B(q)\Zz^r$ a lattice in $\Ima B(q)$.
Thus the set $B(q)(a+\Zz^r)$ is discrete and every
$w\in \Ima B(q)$ has a nearest element in $B(q)(a+\Zz^r)$. 
For $n\in\Zz^r$, as
\[
\begin{aligned}
  &\{w\mid\|w-B(q)a\|_q^2\leq\|w-B(q)(a+m)\|_q^2\text{ for every }m\in\Zz^r\}\\
  =&\{w-B(q)n\mid\|w-B(q)(a+n)\|_q^2\leq\|w-B(q)(a+n+m)\|_q^2\text{ for every }m\in\Zz^r\}.
\end{aligned}
\] 
Take $(w',q) \in \mathcal C_B(F)$. Then $w'\in \Ima B(q)$. Suppose that $B(q)(a+n)$ is a nearest point to $w'$. Then
\[
w'\in \{w\mid\|w-B(q)(a+n)\|_q^2\leq\|w-B(q)(a+n+m)\|_q^2\text{ for every }m\in\Zz^r\}.
\] Hence
\[
\begin{aligned}
  w'\in  &B(q)n+\{w\mid\|w-B(q)a\|_q^2\leq\|w-B(q)(a+m)\|_q^2\text{ for every }m\in\Zz^r\}\\
  =&B(q)n+\Vor \bigl(B(q)a;B(q)(a+\Zz^r)\bigr)
\end{aligned}
\]
As $t_n(w,q)=(w+B(q)n, q)$, by \eqref{eq:translation-voronoi-fiber}, we have $(w',q)\in t_n(P_F(a))$. Therefore,
\[
\mathcal C_B(F)=\bigcup_{n\in\Zz^r}t_n(P_F(a)).
\]

As $\Zz^r$ is countable, the polyhedral cone $P_F(a)$ is of full dimension. Suppose that $n\ne m$ and
\[
 (w,q)\in\Int(t_nP_F(a))\cap t_mP_F(a).
\]
Since the projection $p:\Rr^r\oplus Q\to Q$ is open, $q\in\Int F$, so $B(q)>0$.
By \eqref{eq:translation-voronoi-fiber}, the section of $t_nP_F(a)$ at $q$ lies in the half-space
\begin{equation}\label{eq:half}
 \{u\in\Rr^r\mid \|u-B(q)(a+n)\|_q^2\leq\|u-B(q)(a+m)\|_q^2\}.
\end{equation}
The two centers are distinct because $B(q)$ is invertible. Since $(w,q)$ is interior to $t_nP_F(a)$, the section contains a neighborhood of $w$. Thus $w$ lies in the interior of \eqref{eq:half}, and
\begin{equation}\label{eq:strict}
 \|w-B(q)(a+n)\|_q^2<\|w-B(q)(a+m)\|_q^2.
\end{equation}
On the other hand, $(w,q)\in t_mP_F(a)$ gives
\[
 \|w-B(q)(a+m)\|_q^2\leq\|w-B(q)(a+n)\|_q^2.
\]
This contradicts \eqref{eq:strict}. In particular, $t_nP_F(a)\cap\Int P_F(a)=\varnothing$ for $n\ne0$.

The above shows that $P_F(a)$ is a fundamental domain under the action of $T$.
\end{proof}

The following example illustrates the construction of the fundamental domain in Theorem~\ref{thm:translation-domain}.

\begin{example}\label{ex:translation-cone}
Take $r=1$, $D=\Rr_{\geq0}$, and $B(q)=q$.
For $T=\{t_n\mid n\in\Zz\}$, with
$t_n(w,q)=(w+nq,q)$, one has
\[
\mathcal C_B(D)=\{(w,q)\in\Rr^2\mid q>0\}\cup\{(0,0)\}.
\]
Take $a=0$ and $F=D$. Then the fundamental domain $P_D(a)$ is
\[
P_D(a) =\{(w,q)\mid q\geq0,\ -q/2\leq w\leq q/2\}
=\Cone((-1,2),(1,2)).
\]
The sections of $t_nP_D(a)$ at $q=1$ are
$[n-\frac12,n+\frac12]$.
They cover $\Rr$ and have disjoint interiors.

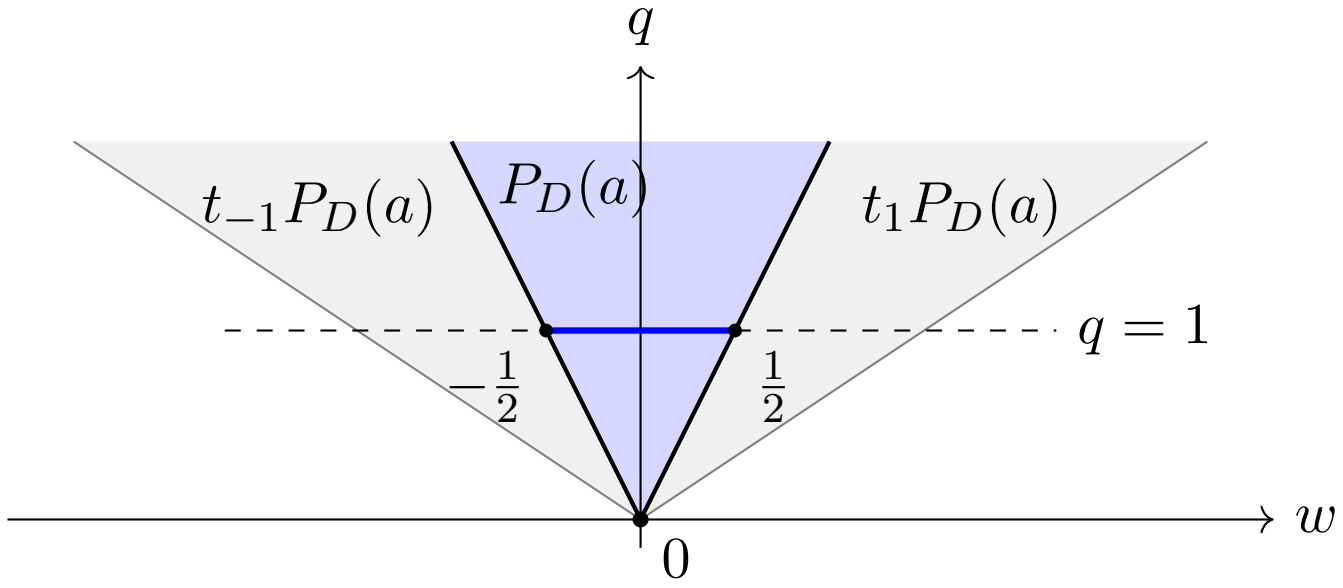
\begin{figure}[ht]
\centering
\begin{tikzpicture}[x=1.25cm,y=1.25cm]
\fill[gray!12] (0,0)--(-3,2)--(-1,2)--cycle;
\fill[blue!16] (0,0)--(-1,2)--(1,2)--cycle;
\fill[gray!12] (0,0)--(1,2)--(3,2)--cycle;
\draw[->] (-3.35,0)--(3.35,0) node[right] {$w$};
\draw[->] (0,-.15)--(0,2.4) node[above] {$q$};
\draw[gray] (0,0)--(-3,2) (0,0)--(3,2);
\draw[thick] (0,0)--(-1,2) (0,0)--(1,2);
\draw[dashed] (-2.2,1)--(2.2,1);
\draw[very thick,blue] (-.5,1)--(.5,1);
\fill (-.5,1) circle (1.3pt);
\fill (.5,1) circle (1.3pt);
\fill (0,0) circle (1.5pt);
\node[below right] at (0,0) {$0$};
\node[below left] at (-.5,1) {$-\frac12$};
\node[below right] at (.5,1) {$\frac12$};
\node[right] at (2.2,1) {$q=1$};
\node at (-.35,1.75) {$P_D(a)$};
\node at (-1.7,1.65) {$t_{-1}P_D(a)$};
\node at (1.7,1.65) {$t_1P_D(a)$};
\end{tikzpicture}
\caption{The fundamental domain
and its two adjacent translates.}
\label{fig:translation-fundamental-domain}
\end{figure}
\end{example}

Next, we construct a fundamental domain under the action of the full kernel $\Kern=\Ker(\bar\rho)$ of the homomorphism $\bar\rho:H\to\GL(Q)$ in Definition~\ref{def:translation-presentation}. The construction is similar to the fundamental domain under the action of the translation lattice $T$ as in Theorem~\ref{thm:translation-domain}. However, it seems that one cannot construct a fundamental domain under the action of $\Kern$ directly from that under the action of $T$. The straightforward approach by considering the action of $\Kern/T$ on the fundamental domain under the action of $T$ might not be a linear action in a reasonable sense. Therefore, we need to construct a fundamental domain under the action of $\Kern$ from scratch. 

Theorem~\ref{thm:kernel-domain} is proved by a series of changes of coordinates. The computation is lengthy and tedious. However, there are only two key ingredients. First, in Steps~1 and~2 we make the metric on each fiber invariant under the action of $\Kern$. The upshot is \eqref{eq:kernel-positive-family} whose right-hand-side is the average which makes the metric $\Kern$-invariant. Second, in order to construct the Voronoi cells, one needs to find a $\Kern$-invariant discrete set in each fiber $\Ima B(q)$. But in order to glue these cells together (hence the fiberwise fundamental domain becomes a global fundamental domain), these sets need to behave uniformly across fibers. This is done in Steps 3 and 4 also using the averaging method. The purpose of averaging is also explained in Remark~\ref{rmk:explain the proof}.

\begin{theorem}[Fundamental domain under the action of the kernel]
\label{thm:kernel-domain}
Under the notation of Definition~\ref{def:translation-presentation}, assume that \(\mathcal C_B(D)\) has a polarized translation
presentation. Let \(F\subset D\) be a
full-dimensional rational polyhedral cone. Then $\mathcal C_B(F)$ admits a rational polyhedral fundamental domain under the action of $\Kern$.
\end{theorem}
\begin{proof}
Steps 1 and 2 choose coordinates in which $\Kern$ acts by
isometries on every fiber. Steps 3, 4 and 5 then refine the translation
domain of Theorem~\ref{thm:translation-domain} using the full $\Kern$-orbit
of a center.

\noindent Step 1. Express the action of $\Kern$ in terms of matrices.

For $g\in \Kern$ and $(w,q)\in \mathcal C_B(D)$, by definition of a polarized translation presentation, we have 
\begin{equation}\label{eq:projection reservation}
p(g(w,q))=\bar\rho(g)q=q.
\end{equation}
Since $\mathcal C_B(D)$ contains $\Rr^r\times\Int D$, it spans the space
$\Rr^r\oplus Q$. Therefore, \eqref{eq:projection reservation} holds for any $(w,q)\in \Rr^r\oplus Q$. Taking $w=0$, we have $g(0,q)=(c_g(q),q)$, where $c_g:Q\to\Rr^r$ is a linear map defined over $\Qq$. Taking $q=0$, we have
$g(w,0)=(L_g(w),0)$, where $L_g \in \GL_r(\Qq)$ is a rational invertible matrix.
Therefore, we have
\begin{equation}\label{eq:kernel-original-action}
g(w,q)=g(0,q)+g(w,0)=(L_gw+c_g(q),q),\quad
L_g\in\GL_r(\Qq),\quad c_g:Q\longrightarrow\Rr^r\text{ rational linear}.
\end{equation}
As $T\subset \Kern$ is a normal subgroup, for $n\in \Zz^r\simeq T$, there exists a unique $m\in \Zz^r$ such that
\[
gt_ng^{-1}=t_m.
\] The above correspondence $n \mapsto m$ gives a group isomorphism $\Zz^r \to \Zz^r$. There exists an invertible matrix $R_g\in\GL_r(\Qq)$ such that $R_gn=m$, that is,
\[
gt_ng^{-1}=t_{R_gn}.
\]
Therefore, for any $(w,q)\in \Rr^r\oplus Q$, we have
\[
gt_n(w,q)=t_{R_gn}g(w,q).
\] As 
\[
\begin{aligned}
&gt_n(w,q)=g(w+B(q)n,q)=(L_gw+L_g(B(q)n)+c_g(q),q), \text{ and }\\
&t_{R_gn}g(w,q)=t_{R_gn}(L_gw+c_g(q),q)=(L_gw+c_g(q)+B(q)R_gn, q)
\end{aligned}
\]
We have
\begin{equation}\label{eq:conjugation}
L_gB(q)=B(q)R_g\qquad(q\in Q).
\end{equation}

Moreover,
\[
\mathcal R \coloneqq \{R_g \mid g\in \Kern\}
\]
is a finite group. Indeed, as $T$ is an abelian group, if $g\in T$, then $R_g = I$. Hence, there is a surjective group homomorphism
\[
\Kern/T \longrightarrow \mathcal R, \qquad [g] \longmapsto R_g.
\]

\medskip
\noindent Step 2. Change coordinates such that the metric on the fiber induced by $B(q)$ is $\Kern$-invariant.

Choose $h\in\Int D\cap Q_{\Qq}$ and put 
\[
B_0=B(h), \qquad
S(q)=B_0^{-1}B(q).
\] Evaluating \eqref{eq:conjugation} at $h$ gives
\begin{equation}\label{eq:L_g}
L_g=B_0R_gB_0^{-1}, \qquad B_0^{-1}L_g=R_gB_0^{-1}.
\end{equation} Multiplying both sides of the second identity by $B(q)$ from the right, we have
\[
B_0^{-1}L_gB(q)=R_gB_0^{-1}B(q)=R_gS(q).
\] Multiplying both sides of \eqref{eq:conjugation} by $B_0^{-1}$ from the left, we have
\[
B_0^{-1}L_gB(q)=B_0^{-1}B(q)R_g=S(q)R_g.
\]
Therefore, we obtain
\begin{equation}\label{eq:RS commutes}
  R_gS(q)=S(q)R_g.
\end{equation}
Set
\[
G=\sum_{R\in\mathcal R}R^{\mathsf T}B_0R,\qquad J=GB_0^{-1}.
\]
The matrix $G$ is rational positive definite and 
\begin{equation}\label{eq:RG}
  R_g^{\mathsf T}GR_g=G.
\end{equation}
Equation \eqref{eq:RS commutes} also gives
\begin{equation}\label{eq:kernel-positive-family}
JB(q)=GS(q)=\sum_{R\in\mathcal R}R^{\mathsf T}B_0RS(q)=\sum_{R\in\mathcal R}R^{\mathsf T}B_0S(q)R=\sum_{R\in\mathcal R}R^{\mathsf T}B(q)R.
\end{equation}
We explain the reason to consider \eqref{eq:kernel-positive-family}. Note that $g\in\Kern$ acts on the fiber $\Ima B(q)$ by 
\[
w \longmapsto L_gw+c_g(q).
\] In order to make the metric on the fiber,
\[
\langle w,u\rangle_q = w^{\mathsf T} B(q)^+u\qquad(w,u\in \Ima B(q)),
\] invariant under the $\Kern$-action (see \eqref{eq:voronoi-boundary-metric} for the definition of $B(q)^+$), we need to average over $L_g$. By \eqref{eq:L_g}, this is equivalent to averaging over $R_g$. Therefore, we need to work with the new matrix
\[
\sum_{R\in\mathcal R}R^{\mathsf T}B(q)R.
\] By some luck, this new matrix can be obtained through a linear transformation $JB(q)$, so there is reason to work with \eqref{eq:kernel-positive-family}.

By \eqref{eq:kernel-positive-family}, we can make the change of variables $\widetilde w\coloneqq Jw$. Let
\[
\theta_J: (w, q) \longmapsto (\tilde w, q)
\] be the corresponding linear isomorphism which is defined over $\Qq$. The group $\Kern$ acts under the new coordinates through
\begin{equation}\label{eq:action}
\ti g \theta_J(w,q)=\theta_J(g(w,q)).
\end{equation} Note that $\ti g$ denotes the same element as $g$ in $\Kern$ with the action induced from the isomorphism $\theta_J$. Set $\widetilde B(q)\coloneqq JB(q)$. The map $q\mapsto\widetilde B(q)$ is again a rational linear family of symmetric matrices,
with the same positivity properties as $B(q)$.
Moreover, $\theta_J$ takes $\mathcal C_B(D)$ onto $\mathcal C_{\widetilde B}(D)$ because
$\Ima\widetilde B(q)=J\Ima B(q)$. Moreover, for $n\in \Zz^r$, let $\ti t_n$ be the element corresponding to $t_n$. By \eqref{eq:action},
we have
\[
\theta_J(t_n(w,q))= \ti t_n(\ti w, q).
\] 
Then, we have
\[
\ti t_n(\ti w, q)=(\ti w+\widetilde B(q)n,q).
\] 
From
\[
\theta_J(g(w,0))=\ti g\theta_J(w,0),
\] we have
\[
(JL_gw,0)=\ti g(Jw,0)=(\widetilde L_g(Jw),0),
\] where $\widetilde L_g$ is the linear part corresponding to $L_g$. Hence, by \eqref{eq:L_g} and \eqref{eq:RG}, we have
\begin{equation}\label{eq:tiL}
\widetilde L_g=JL_gJ^{-1}= GR_gG^{-1}=R_g^{-\mathsf T},
\end{equation} where $R_g^{-\mathsf T} \coloneqq (R_g^{\mathsf T})^{-1}$. Note that this change of variables does not affect the group, so we still have
\[
\ti g\ti t_n\ti g^{-1} =\ti t_{R_gn}.
\] Therefore, the matrix $\widetilde{R}_g$ corresponding to $R_g$ is still $R_g$.

By \eqref{eq:conjugation}, we have
\[
JL_gJ^{-1}JB(q)=JB(q)R_g.
\] Hence,
\[
\widetilde L_g\widetilde{B}(q)=\widetilde{B}(q)R_g,
\] and, by \eqref{eq:tiL}, we have
\[
R_g^{\mathsf T}\widetilde B(q)R_g=\widetilde B(q).
\]

Similarly, by $\theta_J(g(0,q))=\ti g \theta_J(0,q)$, we have
\[
(Jc_g(q), q)=(\widetilde c_g(q),q),
\] where $\widetilde c_g$ is the linear map corresponding to $c_g$. Hence, we have
\[
\widetilde c_g(q)=Jc_g(q).
\] Then \eqref{eq:kernel-original-action} becomes
\begin{equation}\label{eq:kernel-original-action-new}
\ti g(\ti w,q)=\theta_J(g(w,q))=(JL_gw+Jc_g(q),q)=(\widetilde L_g\ti w+\widetilde c_g(q),q),
\end{equation}

As $\theta_J$ is a linear isomorphism defined over $\Qq$, to show the desired rational polyhedral fundamental domain, it suffices to work in these new coordinates. From now on, we replace the action and all its associated data
by their transformed versions and omit tildes. The resulting identities become
\begin{equation}\label{eq:normalized-action-identities}
L_g=R_g^{-\mathsf T},\qquad L_gB(q)=B(q)R_g,\qquad
R_g^{\mathsf T}B(q)R_g=B(q).
\end{equation}

\medskip
\noindent Step 3. Coordinate changes after averaging.

For $s\in \Kern/T$, choose $g_s \in \Kern$ such that $\bar g_s=s$, where $\bar g_s$ denotes the equivalence class of $g_s$ in $\Kern/T$. Moreover, set $g_1=1$. 
As $gg_s$ and $g_{\bar g s}$ correspond to the same equivalence class in $\Kern/T$, there is a unique $n_{g,s} \in \Zz^r$ such that
\[
gg_s=t_{n_{g,s}}g_{\bar g s}.
\]
Expanding the identity by \eqref{eq:kernel-original-action-new} and the translation formula yields
\begin{equation}\label{eq:kernel-coset-shift-identity}
c_g(q)+L_gc_{g_s}(q)=B(q)n_{g,s}+c_{g_{\bar g s}}(q).
\end{equation} 
Indeed, on the one hand,
\[
\begin{aligned}
gg_s(w,q)
&=g\bigl(L_{g_s}w+c_{g_s}(q),q\bigr)\\
&=\bigl(L_g(L_{g_s}w+c_{g_s}(q))+c_g(q),q\bigr)\\
&=\bigl(L_gL_{g_s}w+L_gc_{g_s}(q)+c_g(q),q\bigr).
\end{aligned}
\]
On the other hand,
\[
\begin{aligned}
t_{n_{g,s}}g_{\bar g s}(w,q)
&=t_{n_{g,s}}
  \bigl(L_{g_{\bar g s}}w+c_{g_{\bar g s}}(q),q\bigr)\\
&=\bigl(L_{g_{\bar g s}}w+c_{g_{\bar g s}}(q)
       +B(q)n_{g,s},q\bigr).
\end{aligned}
\]
Equating the first components gives
\[
L_gL_{g_s}w+L_gc_{g_s}(q)+c_g(q)
=
L_{g_{\bar g s}}w+c_{g_{\bar g s}}(q)+B(q)n_{g,s}.
\]
Setting $w=0$ gives
\[
c_g(q)+L_gc_{g_s}(q)
=B(q)n_{g,s}+c_{g_{\bar g s}}(q),
\]
which proves \eqref{eq:kernel-coset-shift-identity}.

Let $N = \#(\Kern/T)$ be the number of elements of the finite group $\Kern/T$. Define
\begin{equation}\label{eq:averges}
a_0(q)=\frac1N\sum_{s\in \Kern/T}c_{g_s}(q),\qquad
b_g=\frac1N\sum_{s\in \Kern/T}n_{g,s}\in\Qq^r.
\end{equation}
For a fixed $g$, averaging
\eqref{eq:kernel-coset-shift-identity} over $s$ gives
\begin{equation}\label{eq:kernel-normalized-shift}
c_g(q)=a_0(q)-L_ga_0(q)+B(q)b_g.
\end{equation}
The above computation uses the fact that $s\mapsto\bar g s$ permutes $\Kern/T$, hence
\[
\frac 1 N \sum_{s\in \Kern/T}c_{g_{\bar g s}}(q)=\frac 1 N \sum_{s\in \Kern/T}c_{g_s}(q)=a_0(q).
\] The reason to do the above averaging will be explained in Remark~\ref{rmk:explain the proof}.

As $g_s(0,q)=(c_{g_s}(q),q) \in \mathcal C_B(D)$, we have $c_{g_s}(q)\in \Ima B(q)$.
Therefore, $a_0(q)\in\Ima B(q)$ for $q\in D$, and the rational linear
coordinate change
\begin{equation}\label{eq:kernel-shift-coordinate-map}
u=w-a_0(q)
\end{equation}
preserves $\mathcal C_B(D)$. 

Let
\[
\theta(w,q)=(w-a_0(q),q),
\qquad
\theta^{-1}(u,q)=(u+a_0(q),q).
\]
As in \eqref{eq:action}, under new coordinates, the action becomes
\begin{equation}
\widehat g \theta(w,q)=\theta(g(w,q)).
\end{equation}
Hence
\[
\begin{aligned}
\widehat g(u,q)
&=\theta\bigl(g(u+a_0(q),q)\bigr)\\
&=\theta\bigl(L_g(u+a_0(q))+c_g(q),q\bigr)\\
&=\bigl(L_gu+L_ga_0(q)+c_g(q)-a_0(q),q\bigr).
\end{aligned}
\]
By \eqref{eq:kernel-normalized-shift}, we have
\[
L_ga_0(q)+c_g(q)-a_0(q)=B(q)b_g.
\]
Consequently,
\[
\widehat g(u,q)=(L_gu+B(q)b_g,q).
\]
For fixed $q$, write the action on $\Ima B(q)$ by
\[
\widehat g_q(u)\coloneqq L_gu+B(q)b_g
\qquad (u\in\Ima B(q)),
\]
and define the affine map
\[
f_g(x)\coloneqq R_gx+b_g
\qquad (x\in\Rr^r).
\]
Using $L_gB(q)=B(q)R_g$ (see \eqref{eq:normalized-action-identities}), we obtain
\[
\begin{aligned}
\widehat g_q(B(q)x)
&=L_gB(q)x+B(q)b_g\\
&=B(q)R_gx+B(q)b_g\\
&=B(q)(R_gx+b_g)\\
&=B(q)f_g(x).
\end{aligned}
\]
This expression is independent of the choice of $x$ representing
$u=B(q)x$. Indeed, if $B(q)x=B(q)x'$, then
\[
\begin{aligned}
B(q)f_g(x)-B(q)f_g(x')
&=B(q)R_g(x-x')\\
&=L_gB(q)(x-x')\\
&=0.
\end{aligned}
\]
In summary, we have the following equations
\begin{equation}\label{eq:coefficient-fiber-action}
\begin{gathered}
\widehat g(u,q)=(L_gu+B(q)b_g,q),\qquad f_g(x)=R_gx+b_g,\\
\widehat g_q(B(q)x)=B(q)f_g(x).
\end{gathered}
\end{equation}

Next, we claim that
\begin{equation}\label{eq:kernel-affine-group-law}
b_{gg'}=b_g+R_gb_{g'},\qquad f_{gg'}=f_g\circ f_{g'},\qquad
f_{t_n}(x)=x+n.
\end{equation}

For $g, g'\in \Kern$, we have
\[
\widehat{gg'}=\widehat g\circ\widehat{g'}.
\]
For any $(u,q)$, the right-hand side is
\[
\begin{aligned}
\widehat g\bigl(\widehat{g'}(u,q)\bigr)
&=\widehat g\bigl(L_{g'}u+B(q)b_{g'},q\bigr)\\
&=\bigl(L_gL_{g'}u+L_gB(q)b_{g'}+B(q)b_g,q\bigr)\\
&=\bigl(L_gL_{g'}u+B(q)(R_gb_{g'}+b_g),q\bigr),
\end{aligned}
\]
where we used $L_gB(q)=B(q)R_g$. On the other hand,
\[
\widehat{gg'}(u,q)
=\bigl(L_{gg'}u+B(q)b_{gg'},q\bigr).
\]
Comparing these expressions at $u=0$ gives
\[
B(q)b_{gg'}=B(q)(b_g+R_gb_{g'}).
\]
For $q\in \Int(D)$, $B(q)$ is positive definite and hence
invertible. We have 
\[
b_{gg'}=b_g+R_gb_{g'}.
\]
Moreover, conjugation on $T$ gives
\[
\begin{aligned}
(gg')t_n(gg')^{-1}
&=g\bigl(g't_n(g')^{-1}\bigr)g^{-1}\\
&=gt_{R_{g'}n}g^{-1}\\
&=t_{R_gR_{g'}n}.
\end{aligned}
\]
By the definition of $R_{gg'}$, the left-hand side is
$t_{R_{gg'}n}$. Since $n\mapsto t_n$ is injective, we obtain
\[
R_{gg'}=R_gR_{g'}.
\]
Consequently,
\[
\begin{aligned}
f_{gg'}(x)
&=R_{gg'}x+b_{gg'}\\
&=R_gR_{g'}x+b_g+R_gb_{g'}\\
&=R_g(R_{g'}x+b_{g'})+b_g\\
&=f_g\bigl(f_{g'}(x)\bigr).
\end{aligned}
\]
Finally, $T$ is abelian, so conjugation by $t_n$ acts trivially
on $T$, giving $R_{t_n}=I$, where $I$ is the identity matrix. For every coset representative $g_s$, we have $g_s=g_{\overline{t_n}s}$ because $\overline{t_n}=1$ in $\Kern/T$. Thus
\[
t_ng_s=t_n g_{\overline{t_n}s}.
\]
This shows that the integer vector
$n_{t_n,s}$ in the coset decomposition is $n$ for every $s$.
By the definition of $b_g$ (see \eqref{eq:averges}),
\[
b_{t_n}=\frac1N\sum_{s\in\Kern/T}n_{t_n,s}
       =\frac1N\sum_{s\in\Kern/T}n=n.
\]
Therefore,
\[
f_{t_n}(x)=R_{t_n}x+b_{t_n}=x+n.
\]
The above establishes the claimed equations in \eqref{eq:kernel-affine-group-law}. 

Moreover, \eqref{eq:kernel-affine-group-law} gives an injective group homomorphism
\[
g \longmapsto f_g.
\] Indeed, if $f_g$ is the identity, then
$R_g=I$, $b_g=0$, hence $L_g=I$ by
\eqref{eq:normalized-action-identities}. By \eqref{eq:coefficient-fiber-action}, we see that $\widehat g$ is the identity. Thus $g$ is also the identity.

Next, fix
$g\in\Kern$ and let $s=\bar g\in\Kern/T$.
Since $g$ and the chosen representative $g_s$ have the same
image in $\Kern/T$, we have
\[
gg_s^{-1}\in T.
\]
There is a unique
$n\in\Zz^r$ such that
\[
gg_s^{-1}=t_n,\qquad\text{hence}\qquad g=t_ng_s.
\]
Set
\[
R_s\coloneqq R_{g_s},\qquad b_s\coloneqq b_{g_s}.
\]
By \eqref{eq:kernel-affine-group-law}, we have
\[
\begin{aligned}
f_g(x)
=f_{t_ng_s}(x)
=(f_{t_n}\circ f_{g_s})(x)
=f_{t_n}(R_sx+b_s)
=R_sx+b_s+n.
\end{aligned}
\]
Equivalently, since $R_{t_n}=I$ and $b_{t_n}=n$, the
above identities give
\[
R_g=R_{t_n}R_{g_s}=R_s,
\qquad
b_g=b_s+n.
\]
In summary, for $g=t_ng_s$, we have
\begin{equation}\label{eq:affine-representative-normal-form}
f_g(x)=R_sx+b_s+n\qquad(s\in\Kern/T,\ n\in\Zz^r),
\end{equation}
where $R_s=R_{g_s}$ and $b_s=b_{g_s}$. There are only finitely many pairs $(R_s,b_s)$, one for each
chosen coset representative.

Again, as $\theta: w \mapsto u=w-a_0(q)$ is a linear isomorphism defined over $\Qq$, to construct the desired rational polyhedral fundamental domain, it suffices to work in the new coordinates $u$.

\medskip
\noindent Step 4. Construct the fundamental domain.

Choose a rational vector $a \in \Qq^r$ with trivial stabilizer for $f$, that is, $f_g(a)=a$ implies that $g$ is the identity element of $\Kern$.
Such a choice exists for the following reason. If
$f_{t_ng_s}(x)=x$ and $\|x\|\leq1$, then
\[
n=(I-R_s)x-b_s,\qquad \|n\|\leq1+\|R_s\|+\|b_s\|,
\]
where $\|-\|$ applies to a matrix by the operator norm.
Therefore, only finitely many pairs $(s,n)$ satisfy these bounds. Recall that $g \mapsto f_g$ is an injective group homomorphism. For $g\ne1$, the fixed locus of $f_g$ is either empty or a proper affine subspace of $\Qq^r$. Only finitely many such loci meet the unit ball, so we can choose $a\in\Qq^r$ with $\|a\|<1$ outside their union. Hence, $f_g(a)=a$ implies that $g=1$.
Thus,
\begin{equation}\label{eq:generic-centre-goal}
f_g(a)=f_{g'}(a)\Longrightarrow g=g'.
\end{equation}
For $g\in \Kern$, let $g$ act on $a$ by $g\cdot a \coloneqq f_g(a)$. Then the $\Kern$ orbit
\begin{equation}\label{eq:orbit-differences-cosets}
S_a\coloneqq \Kern\cdot a=\bigcup_{s\in \Kern/T}(R_sa+b_s+\Zz^r)
\end{equation}
is a finite union of rational lattice cosets and contains $a+\Zz^r$.
Then 
\[
P_F(S_a, a) \coloneqq \left\{(w,q)\ \middle|\ q\in F,\quad
2d^{\mathsf T}(w-B(q)a)\leq d^{\mathsf T}B(q)d\text{ for every }d\in S_a-a\right\}
\]
is a rational polyhedral cone inside $\mathcal C_B(F)$. This can be shown exactly as in Step 1 in the proof of Theorem~\ref{thm:translation-domain}. Moreover, its fiber over $q$ is
\begin{equation}\label{eq:coverage-shifted-fiber}
\mathcal V_q \coloneqq P_F(S_a, a) \cap p^{-1}(q)  =\Vor (B(q)a;Z_q) \times \{q\} \text{ with } Z_q=B(q)S_a,
\end{equation}
where $\Vor (B(q)a;Z_q)$ is the Voronoi cell of $B(q)a$ with respect to $Z_q$. Again this can be shown exactly as in Step 2 in the proof of Theorem~\ref{thm:translation-domain}; see \eqref{eq:translation-voronoi-fiber}.

\medskip
\noindent Step 5.  Verification of requirements for the fundamental domain. 

We show that $P_F(S_a, a)$ is a rational polyhedral fundamental domain of $\mathcal C_B(F)$ under the action of $\Kern$. This step is similar to Step 3 in the proof of Theorem~\ref{thm:translation-domain}. Hence, we just briefly explain the argument.

Just as in \eqref{eq:voronoi-boundary-metric}, we can define a positive definite form
\[
\langle u,v\rangle_q=u^{\mathsf T}B(q)^+v\qquad(u,v\in \Ima B(q))
\] on the fiber $p^{-1}(q)=\Ima B(q)$. By the same computation as in \eqref{eq:coverage-fiber-distance} together with
\eqref{eq:normalized-action-identities}, we have
\[
\|\widehat g_q(B(q)x)-\widehat g_q(B(q)y)\|_q^2
=(R_g(x-y))^{\mathsf T}B(q)R_g(x-y)
=(x-y)^{\mathsf T}B(q)(x-y).
\]
Thus $\widehat g_q$ is an isometry.
Equations \eqref{eq:coefficient-fiber-action} and
\eqref{eq:kernel-affine-group-law} show that $\Kern$ permutes $Z_q$ and
that $Z_q$ is the $\Kern$-orbit of $B(q)a$. Consequently, we have
\begin{equation}\label{eq:coverage-translated-cell}
\widehat g_q(\mathcal V_q)
=\Vor (B(q)f_g(a);Z_q) \times \{q\}.
\end{equation}
Every point of $p^{-1}(q)$ has a nearest element in $Z_q$. That element is $B(q)f_g(a)$ for some $g$. So
\eqref{eq:coverage-shifted-fiber} and \eqref{eq:coverage-translated-cell}
prove that $\Kern P_F(S_a,a)$ covers every fiber, and thus the whole cone $\mathcal C_B(F)$.

If $(u,q)\in\Int(P_F(S_a,a))$, then $q\in\Int F$ and $B(q)>0$.
For $g\ne1$, equation \eqref{eq:generic-centre-goal} gives
$f_g(a)-a\ne0$. The same argument as in \eqref{eq:strict} gives
\[
\|u-B(q)a\|_q^2<\|u-B(q)f_g(a)\|_q^2.
\]
If also $(u,q)\in g P_F(S_a,a)$, equation
\eqref{eq:coverage-translated-cell} gives 
\[
\|u-B(q)a\|_q^2\geq \|u-B(q)f_g(a)\|_q^2.
\]
This contradiction shows that $\Int(P_F(S_a,a)) \cap g P_F(S_a,a) = \varnothing$ unless $g=1$.

The above completes the argument.
\end{proof}

\begin{remark}\label{rmk:explain the proof}
We explain the purpose of the averaging in Step 3 (see the argument from \eqref{eq:averges}). To describe the orbit in a single fiber, fix $q\in D$ and a representative $g_s\in\Kern$ for each $s\in\Kern/T$. Write
\[
g_q(w)=L_gw+c_g(q).
\]
For any $z\in\Ima B(q)$, its orbit in this fiber is
\begin{equation}\label{eq:arbitrary union}
\bigcup_{s\in\Kern/T}
\bigl(L_{g_s}z+c_{g_s}(q)+B(q)\Zz^r\bigr).
\end{equation}
If $g=t_mg_s$, then 
\[
L_gw+c_g(q)=g_q(w)=L_{g_s}w+c_{g_s}(q)+B(q)m.
\]
Thus \eqref{eq:arbitrary union} is already $\Kern$-invariant for every $q\in D$.
For $q\in F$, it is also discrete, since it is a finite union of translates
of the lattice $B(q)\Zz^r$ in $\Ima B(q)$.

The purpose of averaging is to choose these orbits uniformly over $F$.
In the resulting coordinates, fix $a\in\Qq^r$ as in Step~4.
For every $q\in F$, the orbit of $B(q)a$ is $B(q)S_a$, where
$S_a\subseteq\Qq^r$ is the finite union of lattice cosets in
\eqref{eq:orbit-differences-cosets} and is independent of $q$.
\end{remark}

\subsection{Fundamental domains for polarized translation presentations and finite kernels}\label{subsec:fun domain}
Under the notation of Definition~\ref{def:translation-presentation},
let $\mathcal C_B(D)$ be a cone admitting a polarized translation presentation. If $F \subset D$ is a rational polyhedral cone, then Theorem~\ref{thm:kernel-domain} constructs a rational polyhedral fundamental domain under the action of the kernel $\Kern=\Ker(\bar\rho)$. Using this result, we show that if $D$ admits a rational polyhedral fundamental domain under the action of $\bar\rho(H)$, then $\mathcal C_B(D)$ admits a rational polyhedral fundamental domain under the action of $H$.

\begin{theorem}[Common construction and lifting]
\label{lem:quotient}\label{thm:common-domain}
Let
$\mathcal C_B(D) \subset \Rr^r\oplus Q$ be a cone
with an action of $H$ admitting a polarized translation
presentation. Suppose that $D$ admits a rational polyhedral
fundamental domain under the action of $\Ima\bigl(H\to\GL(Q)\bigr)$. Then $\mathcal C_B(D)$ admits a rational polyhedral
fundamental domain under the action of $H$.
\end{theorem}

\begin{proof}
  Suppose that $D$ admits a rational polyhedral
fundamental domain $F$ under the action of $\Ima\bigl(H\to\GL(Q)\bigr)$. Let $\Kern=\Ker\bigl(H\to\GL(Q)\bigr)$. By Theorem~\ref{thm:kernel-domain}, there exists a rational polyhedral fundamental domain $\Pi_F$ of
\(\mathcal C_B(F)\)
under the action of $\Kern$. We claim that $\Pi_F$ is a rational polyhedral
fundamental domain of $\mathcal C_B(D)$ under the action of $H$.

For \(v\in \mathcal C_B(D)\), there exists \(h\in H\) such that $\bar\rho(h)p(v) \in F$, where $\bar\rho: H \to \GL(Q)$ is the natural group homomorphism and $p: \Rr^r\oplus Q \to Q$ is the projection. Hence, we have
\[
p(hv)=\bar\rho(h)p(v)\in F.
\] Therefore, we have $hv \in \mathcal C_B(F)$. As $\Pi_F$ is  a rational polyhedral
fundamental domain for $\mathcal C_B(F)$ under the action of $\Kern$, there exists
\(g\in\Kern\) such that \(ghv\in\Pi_F\).
Thus, we have \[H\Pi_F=\mathcal C_B(D).\]
If \(x\in h\Pi_F\cap\Int\Pi_F\), openness of projection $p$ gives
\[
 p(x)\in\bar\rho(h) F\cap\Int F.
\]
Hence \(\bar\rho(h)=\Id\) as $F$ is a fundamental domain under the action of $\Ima\bigl(H\to\GL(Q)\bigr)$. Thus, we have $h\in \Kern$. As $\Pi_F$ is a fundamental domain under the action of $\Kern$, we have $h=\Id$. This shows that $\Pi_F$ is a rational polyhedral fundamental domain of $\mathcal C_B(D)$ under the action of $H$.
\end{proof}

We will also need the following result which asserts that if the kernel is a finite group (but may not have the polarized translation presentations), then there still exists a fundamental domain.

\begin{theorem}[Fundamental domain for finite kernels]\label{thm:finite kernel fun domain}
Let \(V\) be an $\Rr$-vector space defined over $\Qq$. Suppose that \(U\subset V\) is a subspace which is also defined over $\Qq$. Let
\(E\subset V\) be a full-dimensional convex cone with \(E+U=E\).
Assume that \(\Gamma\subset\GL(V_\Qq)\) preserves \(E,U\), and put
\[
\sigma:V\longrightarrow V/U, \quad \Gamma_U\coloneqq \Ima(\Gamma\longrightarrow\GL(V/U)).
\]
Suppose \(\Ker(\Gamma\to\Gamma_U)\) is finite.
If \(\sigma(E)\) admits a rational polyhedral fundamental domain
under the action of \(\Gamma_U\), then \(E\) also admits a rational polyhedral fundamental domain
under the action of \(\Gamma\).
\end{theorem}
\begin{proof}
Let \(A \coloneqq \Ker(\Gamma\to\Gamma_U)\). Suppose that $s_0: V/U \to V$ is a linear map defined over $\Qq$ such that $\sigma\circ s_0=\Id$. That is, $s_0$ is a rational section of the surjective map $\sigma$. Averaging \(s_0\) over \(A\) gives an $A$-invariant rational section,
\[
 s(q)=|A|^{-1}\sum_{a\in A}a s_0(q),\qquad \sigma \circ s=\Id,\quad as=s\quad(a\in A).
\]
Thus we obtain the direct sum 
\begin{equation}\label{eq:direct sum}
  V=s(V/U)\oplus U
\end{equation} The action of \(A\) on \(U\) is faithful. To prove faithfulness, take \(a\in A\) whose restriction to \(U\) is the identity, and put \(N=a-I\).
Since \(a\in A\), it acts trivially on \(V/U\), so \(N(V)\subseteq U\). Our choice of \(a\) gives \(N|_U=0\). 
This implies \(N^2=0\). Hence, if $m$ is the order of the group $A$, then we have
\[(I+N)^m=I+mN=I.\] Thus $mN=0$ which implies $N=0$. Therefore, we have \(a=I\).

Choose a rational positive definite inner product on $U_\Qq$ and denote its real extension to $U$ by $\la u,v\ra$. Replacing it by
\[
\sum_{a\in A} \la au, av\ra,
\] we may assume that it is $A$-invariant and rational on $U_\Qq$. Choose $v\in U_\Qq$ such that $av\ne v$ for every $a\ne\Id$ in $A$. Such a choice exists because the fixed subspaces of the nonidentity elements of $A$ are proper and a finite union of proper subspaces cannot cover $U_\Qq$. Define
\[
 F_U\coloneqq \{u \in U \mid \langle u,v\rangle\geq\langle u,av\rangle\ \text{for all }a\in A\}.
\] This set can also be interpreted as the Voronoi cell of $v$ with respect to $Av$; see \eqref{eq:voronoi-cell-definition}. That is,
\begin{equation}
 F_U=\Vor (v;Av)=
 \{u\in U\mid\|u-v\|^2\leq\|u-av\|^2\text{ for every }a\in A\}.
\end{equation}
Indeed, as the inner product is $A$-invariant,
\[
\begin{aligned}
\|u-v\|^2\leq\|u-av\|^2 \Longleftrightarrow \langle u,v\rangle\geq\langle u,av\rangle.
\end{aligned}
\] 

As $F_U$ is cut out by finitely many rational linear inequalities, it is a rational polyhedral cone. Moreover, given \(u \in U\), there exists $b\in A$ such that $\|u-bv\|$ is minimal in the finite set \[\{\|u-av\| \mid a\in A\}.\] Hence,
\[
\|b^{-1}u-v\|^2 = \|u-bv\|^2 \leq \|u-bav\|^2 = \|b^{-1}u-av\|^2 \quad (a\in A).
\] Thus, $u\in b\Vor (v;Av)= bF_U$. This implies 
\begin{equation}\label{eq:F_U covers}
AF_U=U.
\end{equation} Next, if
\(u\in bF_U\cap\Int F_U\), then 
\[
\langle u,bv\rangle\geq\langle u,v\rangle
\] as $u\in bF_U$. As $a$ lies in the interior of $F_U$, we have
\[
\langle u,v\rangle>\langle u,bv\rangle
\] unless $v=bv$. By the choice of $v$, we have $b=\Id$.

By assumption, let $F \subset \sigma(E)$ be a rational polyhedral fundamental domain
under the action of \(\Gamma_U\).
The cone \(F\) is full-dimensional as its translates under the countable group $\Gamma_U$ cover the full-dimensional cone $\sigma(E)$.
Set
\[
 \Pi\coloneqq s(F)+F_U.
\] Then $\Pi$ is a rational polyhedral cone. We show below that $\Pi$ is a fundamental domain for $E$ under the action of $\Gamma$.

As $E+U=E$, we have \(E=\sigma^{-1}(\sigma(E))\). Hence \(\Pi\subset E\).
For \(z\in E\), choose \(\bar\gamma \in \Gamma_U\) with
\(q=\bar\gamma^{-1}\sigma(z)\in F\). Let $\gamma\in \Gamma$ which maps to \(\bar\gamma\), and write
\(\gamma^{-1}z=s(q)+u\). As 
\[
\sigma(\gamma^{-1}z-s(q))=\bar\gamma^{-1}\sigma(z)-q=0,
\] we have $u\in U$. By \eqref{eq:F_U covers}, choose \(a\in A\) with \(a^{-1}u\in F_U\).
Since \(as=s\), we have
\[
 a^{-1}\gamma^{-1}z=s(q)+a^{-1}u\in\Pi.
\]
Thus \(\Gamma\Pi=E\).

By \eqref{eq:direct sum}, we have
\(\Int\Pi=s(\Int F)+\Int F_U\).
If \(x=\gamma y\in\Int\Pi\) with \(y\in\Pi\), then
\[\sigma (x)\in\bar\gamma F\cap\Int F.\] As $F$ is a fundamental domain for $\sigma(E)$, we have $\bar\gamma=\Id$ and thus
\(\gamma\in A\). Moreover,
\[
\sigma(x)=\sigma(\gamma y) = \bar\gamma\sigma(y)=\sigma(y).
\]
Write \(x=s(q)+u\), \(y=s(q)+u'\) with $q\in F$ and $u, u'\in F_U$. We obtain
\(u=\gamma u'\in\gamma F_U\cap\Int F_U\), hence \(\gamma=1\).
This shows that $\Pi$ is a rational polyhedral fundamental domain for $E$ under the action of $\Gamma$.
\end{proof}

\section{The geometric realizations of the polarized translation presentations}
\label{sec:geometry}
Throughout this section $(X/S,\Delta)$ is a $\Qq$-factorial klt
Calabi-Yau fibration; see Section \ref{subsec:varieties} for the definition. 
There is a $\Qq$-Cartier divisor $\De'$ such that $\Supp\De'=\Supp \De$ and $(X/S, \De')$ is still a $\Qq$-factorial klt
Calabi-Yau fibration (see \cite[\S~2]{Li26}). This modification preserves effective cones and movable cones. Moreover, we have $\PsAut(X/S, \De')=\PsAut(X/S, \De)$ by definition. In other words, all the ingredients in the subsequent discussion are unchanged under this modification. 
Therefore, we can always assume that $\De$ is a $\Qq$-Cartier divisor.

Let $N^1(X/S)_\Rr$ be the N\'eron-Severi space of
Section~\ref{sec:preliminaries}. Then the integral Weil divisor classes in $N^1(X/S)$ form a lattice of $N^1(X/S)_\Rr$. Moreover, this lattice is invariant under 
\[
\Gamma \coloneqq \Ima\left(\PsAut(X/S) \longrightarrow \GL(N^{1}(X/S)_\Rr)\right).
\] It has the subgroup
\[
\Gamma(X/S,\De) \coloneqq \Ima\left(\PsAut(X/S,\De) \longrightarrow \GL(N^{1}(X/S)_\Rr)\right).
\]
Set
\begin{equation}\label{eq:U}
   U\coloneqq\Span_{\Rr}\{[E] \in N^1(X/S)_\Rr \mid E\text{ a prime divisor},\ f(E)\ne S\}.
\end{equation}
Recall that
\[
 W\coloneqq\bMov(X/S)\cap(-\bMov(X/S))
\]
is the maximal $\Rr$-vector subspace of $\bMov(X/S)$. By \cite[Proposition~3.8]{Li26}, $W$ is defined over $\Qq$. Unlike in the general case, for a klt Calabi-Yau fibration, this result does not require the assumption on the existence of good minimal
models (see \cite[Proposition~3.15]{CLLZ25} for comparison). Set 
\begin{equation}\label{eq:vertical trivial divisor}
  W_0\coloneqq U\cap W,
\end{equation}
which is also defined over $\Qq$.
It consists of numerical classes of effective vertical divisors $E$ such that both $E$ and $-E$ are movable over $S$. These are special types of divisors which we need to deal with only when $S$ is not $\Qq$-factorial. By assumption, we have $U\subset\Eff(X/S)$ and thus \[W_0 \subset \bMov^e(X/S).\]
Let
\begin{equation}\label{eq:map to V_0}
  \pi_0:N^1(X/S)_{\Rr}\longrightarrow V_0\coloneqq N^1(X/S)_{\Rr}/W_0
\end{equation}
 be the natural quotient map.
Then we have
\[
 \bMov^e(X/S)=\pi_0^{-1}( \pi_0(\bMov^e(X/S))).
\]

Let $\eta \in S$ be the generic point and $Y \coloneqq X_\eta$ be the generic fiber. For a Weil divisor $D=\sum a_i D_i$ which is a sum of its prime components, set $D_\eta \coloneqq \sum a_i D_{i,\eta}$.
The generic restriction 
\[
\res: N^1(X/S)_{\Rr}\longrightarrow N^1(Y)_{\Rr}, \qquad [D] \longmapsto [D_\eta]
\] is a well-defined surjective rational linear map (see \cite[Proposition~4.3]{LZ25}).
This map sends $\bMov(X/S)$ into the nondegenerate pseudoeffective cone of $Y$.
Consequently
\begin{equation}\label{eq:lineality-restricts-to-zero}
 w\in W\quad\Longrightarrow\quad
 \res(w),-\res(w)\in\bEff(Y)
 \quad\Longrightarrow\quad\res(w)=0.
\end{equation}

First, we prepare several lemmas.

\begin{lemma}\label{lem:vertical}
Under the above notation, $\Gamma$ acts faithfully on $ V_0=N^1(X/S)_{\Rr}/W_0$. If $\Pi_0$ is a rational polyhedral fundamental domain of $\bMov^e(X/S)/W_0$ under the action of $\Gamma$ (resp. $\Gamma(X/S,\De)$), then $\pi_0^{-1}(\Pi_0)$ is a rational polyhedral fundamental domain of $\bMov^e(X/S)$ under the action of $\Gamma$  (resp. $\Gamma(X/S,\De)$).
\end{lemma}

\begin{proof}
  As $W_0 \subset \bMov^e(X/S)$, we have $\pi_0^{-1}(\Pi_0) \subset \bMov^e(X/S)$, and $\pi_0^{-1}(\Pi_0)$ is still a rational polyhedral cone.

\noindent Step 1. $W_0$ comes from the non-$\Qq$-factorial loci of $S$.

By the canonical bundle formula for $(X/S,\Delta)$, there exists a $\Qq$-divisor $B$ such that $(S, B)$ has klt singularities (see
\cite[Theorem~0.2]{Amb05}). By \cite{BCHM10}, there exists a small projective $\Qq$-factorialization
$\sigma:S'\to S$. By \cite[Proposition~2.9]{Fil}, there exists a
small $\Qq$-factorial crepant model
$\phi: X'\dashrightarrow X$ and a morphism $f':X'\to S'$. Denote the small crepant birational map by
$\phi:X'\dashrightarrow X$. These maps fit into the
following commutative diagram:
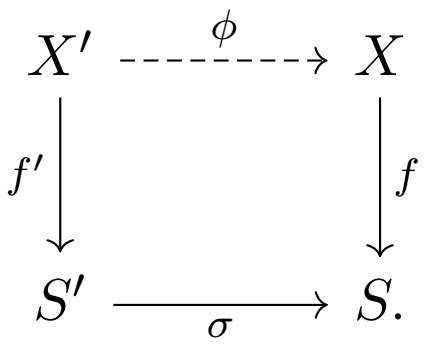
\[
\begin{tikzcd}[column sep=large, row sep=large]
X' \arrow[r, dashed, "\phi"] \arrow[d, "f'"']
  & X \arrow[d, "f"] \\
S' \arrow[r, "\sigma"']
  & S.
\end{tikzcd}
\]

Define
\[
A\coloneqq (f')^*N^1(S'/S)_{\Rr}\subset N^1(X'/S)_{\Rr}\simeq N^1(X/S)_{\Rr}.
\]
We claim
\begin{equation}\label{eq:wzero}
                         W_0\subset A.
\end{equation}
For any effective divisor $E$ with $[E] \in W_0$, let $E'=\phi^{-1}_*E$ be its strict transform on $X'$. Thus, $E' \geq 0$ and $\pm [E'] \in \bMov(X'/S)$. Hence, we have $\pm [E'] \in \bMov(X'/S')$. By the standard argument (see, for example, the argument for \cite[Proposition~4.5(3)]{LZ25}), we have
\[
E'=f'^*B',
\] where $B'$ is a $\Qq$-Cartier divisor on $S'$. The construction of $B'$ uses that $S'$ is $\Qq$-factorial. This shows \eqref{eq:wzero}.

\medskip
\noindent Step 2. Faithfulness after quotienting by $W_0$.

Let $g \in \PsAut(X/S)$ which acts
identically on $N^1(X/S)_{\Rr}/W_0$. Under the small birational map $\phi: X' \dto X$, $g$ is naturally identified with an element $g'\in \PsAut(X'/S)$. Since $g$ is over $S$ and $S'\to S$ is birational, we have $g'\in \PsAut(X'/S')$. Choose an $S$-ample Cartier divisor $H$ on $X'$.
By \eqref{eq:wzero},
\[
 g'([H])-[H]\in  A=(f')^*N^1(S'/S)_{\Rr}.
\]
Thus, we have
\[
g'[H] = [H] \in N^1(X'/S')
\] 
A small birational map $g'$ between $\Qq$-factorial varieties that sends an ample$/S'$ divisor to an ample divisor$/S'$ must be an isomorphism. Hence, we have
\begin{equation}\label{eq: inside iso}
  g'\in\Aut(X'/S') \text{ and thus } g'\in\Aut(X'/S).
\end{equation} 
It follows that $g'((f')^*D)=(f')^*D$ for every divisor $D$ on $S'$,
so $g'$ fixes $A$ pointwise.
Let $N\coloneqq g'-I$ act on $N^1(X'/S)$ by
\[
N([D])=g'[D]-[D].
\] Then, we have
\[
N(N^1(X'/S)_{\Rr})\subset W_0\subset A,\qquad N(A)=0.
\] Therefore, we have \[N^2=0.\]
For all $n\in\Zz$, $(g')^n([H])=[H]+nN([H])$ is an $S$-nef divisor class. We have
\[
\lim_{n\to\infty}\frac{g^{n}([H])}{n}=N([H])\in\Nef(X'/S),\qquad
 \lim_{n\to\infty}\frac{g^{-n}([H])}{n}=-N([H])\in\Nef(X'/S),
\]
where $\Nef(X'/S)$ is the relative nef cone of $X'/S$. As 
$\Nef(X'/S)$ is nondegenerate, we have $N([H])=0$ for every ample $H$.
As the ample cone spans $N^1(X/S)_{\Rr}$, we have $N=0$. That is, $g'$ acts identically on $N^1(X'/S)$. Thus $g$ also acts identically on $N^1(X/S)_\Rr$.

\medskip
\noindent Step 3. Lifting the fundamental domain.

If $\Pi_0$ is a rational polyhedral fundamental domain of $\bMov^e(X/S)/W_0$ under the faithful action of $\Gamma$, then $\Pi \coloneqq \pi_0^{-1}(\Pi_0)$ is a rational polyhedral cone in $\bMov^e(X/S)$. Moreover, we have
\[
\Gamma \cdot \Pi = \bMov^e(X/S).
\] If $\Int \Pi \cap g \Pi \neq \varnothing$, then we have $\Int \pi_0(\Pi) \cap g \pi_0(\Pi)\neq\varnothing$ as the linear projection $\pi_0$ is an open map. Moreover, we have $\pi_0(\Pi)=\Pi_0$. Therefore, $g$ acts trivially on $\Pi_0$ as $\Pi_0$ is the fundamental domain. By the fact that $\Gamma$ acts on $N^1(X/S)/W_0$ faithfully, we see that $g=\Id$. This shows that $\Pi$ is a rational polyhedral fundamental domain of $\bMov^e(X/S)$ under the faithful action of $\Gamma$. Finally, the analogous claim for $\Gamma(X/S,\De)$ can be shown by the same argument.
\end{proof}

\begin{remark}\label{rem:qfactorial-base-wzero}
If \(S\) is \(\Qq \)-factorial, then
\begin{equation*}
 W_0=U\cap W=\{0\}.
\end{equation*}
Indeed, we can take $S'=S$ in the proof of Lemma~\ref{lem:vertical}. Then
$W_0\subset f^*N^1(S/S)_{\Rr}=0$ by \eqref{eq:wzero}. 
\end{remark}

\begin{remark}\label{rmk:reason to quotient further}
  Lemma~\ref{lem:vertical} allows us to carry out the
fundamental-domain construction on the quotient by \(\bMov^e(X/S)/W_0\). The benefit of this reduction is $U/W_0 \cap W/W_0 = (U\cap W)/W_0=\{0\}$.
\end{remark}

We record a consequence of the proof of Lemma~\ref{lem:vertical}.

\begin{lemma}[Finiteness of ample stabilizers]\label{lem:ample-stabilizer}
  Suppose that $X'/S$ is the crepant model of $X/S$ as in the proof of Lemma~\ref{lem:vertical} Step 1. Let $H$ be an ample$/S$ divisor on 
$X'$. Then the stabilizer group of the quotient action
\[
\Gamma_H \coloneqq \{g \in \Gamma \mid g[H]=[H] \in N^1(X/S)_\Rr/W_0\}
\] is finite. In the above, $H$ is identified with a divisor on $X/S$.
\end{lemma}
\begin{proof}
If $g(H)-H\in W_0$, then the argument in
Lemma~\ref{lem:vertical} shows that $g\in\Aut(X'/S')$; see \eqref{eq: inside iso}. Hence, $\Gamma_H$ preserves the nef cone $\Nef(X'/S)$ which is a nondegenerate cone. Moreover, we have $[H] \in \Int(\Nef(X'/S))$. For the small birational map $\phi: X' \dto X$, let $\phi_*\Nef(X'/S)$ be the pushforward image of $\Nef(X'/S)$. Then $\Gamma_H$ still preserves the nondegenerate cone $\phi_*\Nef(X'/S)$.
For $g\in\Gamma_H$, put $\delta=g[H]-[H]\in W_0$. By \eqref{eq:wzero},
$\delta\in(f')^*N^1(S'/S)_\Rr$. Since $g$ is represented by an
automorphism over $S'$, it fixes every class pulled back from $S'$.
Thus $g\delta=\delta$, and for every $n\geq1$ we have
\[
 g^{\pm n}[H]=[H]\pm n\delta\in\Nef(X'/S).
\]
Dividing by $n$ and letting $n\to\infty$ gives $\pm\delta\in\Nef(X'/S)$
because the nef cone is closed. Its nondegeneracy gives $\delta=0$,
so $g[H]=[H]$ in $N^1(X'/S)_\Rr$.
As $\Gamma_H$ preserves the lattice generated by Weil divisors, we see that $\Gamma_H$ is finite by Lemma~\ref{lem:compact-stabilizer}(2).
\end{proof}

\subsection{Extension of generic connected automorphisms}
For a fibration $f: (X,\De) \to S$, we set $K=k(S)$ to be the field of rational functions of $S$ and $\eta=\spec K$ to be the generic point. For the generic fiber $Y=X_\eta$ with the generic effective divisor $\De_\eta$, let
\[
\bAut_K(Y, \De_\eta)
\] be the scheme that represents the automorphism functor of $Y$ which preserves $\Supp \De_\eta$ (see \cite[\S~5.6.2]{Nit05}). Let
\begin{equation}\label{eq:B=Aut^0(Y,De)}
B \coloneqq \bAut^0_K(Y, \De_\eta)
\end{equation} be its connected component of the identity. Then the set of $K$-points of $B$, $B(K)$, is a subgroup of the automorphism group of $Y$ over $K$. That is,
\[
 B(K)\subset\Aut _K(Y).
\] Note that $B$ is a group scheme while $B(K)$ and $\Aut _K(Y)$ are just abstract groups.

Spread out \(B\) to a group scheme
\(\pi_{\mathcal B}:\mathcal B\to S^\circ\) over a dense open subset
of \(S^\circ \subset S\), with generic fiber \(\mathcal B_\eta=B\).
For each $b\in B(K)$, there exists a section \(b: \spec K \to B\) over $K$.

After shrinking to
a possibly \(b\)-dependent dense open subset \(S_b\subset S^\circ\),
there is a section
\begin{equation}\label{eq:generic-group-section}
 s_b:S_b\longrightarrow\mathcal B|_{S_b},\qquad
 \pi_{\mathcal B}\circ s_b=\Id _{S_b},\qquad
 (s_b)_\eta=b.
\end{equation}
One can likewise spread out the generic action after shrinking.

Recall that
\[
   U\coloneqq\Span_{\Rr}\{[E] \in N^1(X/S)_\Rr \mid E\text{ a prime divisor},\ f(E)\ne S\}
\] is the subspace generated by vertical divisors; see \eqref{eq:U}.

\begin{lemma}\label{lem:extend}
There is a subgroup $B_1\leq B(K)$ of finite index whose elements
extend to relative pseudo-automorphisms preserving $\Delta$ and
fixing elements of $U$.
\end{lemma}

\begin{proof}
\noindent Step 1. Subgroup that preserves the discrepancies of divisorial valuations.

For the klt Calabi-Yau fibration $f: (X,\De) \to S$, choose $m>0$, a rational $m$-canonical form $\sigma$, and a
divisor $L$ on $S$ with
\[
\di (\sigma)+m\Delta=f^*L.
\]
Let $\sigma_\eta$ be the rational $m$-canonical form
on $Y$ induced by $\sigma$. Then
\[
V_m\coloneqq
H^0\bigl(Y,\Oo_Y(m(K_Y+\Delta_\eta))\bigr)
=K\sigma_\eta.
\]
Let $\bar K$ be an algebraic closure of $K$, and put
\[
\bar Y=Y_{\bar K},\qquad
\bar\Delta=(\Delta_\eta)_{\bar K},\qquad
\bar B=B_{\bar K}.
\]
Since $\bar B$ is connected and preserves
$\Supp\bar\Delta$, it fixes every irreducible component of
$\Supp\bar\Delta$. Thus
\[
b^*\bar\Delta=\bar\Delta
\qquad(b\in\bar B(\bar K)).
\]
We have
\[
\bar V_m\coloneqq
H^0\bigl(\bar Y,\Oo_{\bar Y}(m(K_{\bar Y}+\bar\Delta))\bigr)
\simeq V_m\otimes_K\bar K,
\qquad
\dim_{\bar K}\bar V_m=1.
\]

The group $\bar B(\bar K)$ acts on $\bar V_m$ by pullback
of log pluricanonical forms. Hence this defines an algebraic
representation
\[
\rho_m:\bar B\longrightarrow\GL_{\bar K}(\bar V_m),
\qquad
\rho_m(b)(\tau)=b^*\tau.
\]
Since $\bar V_m$ is one-dimensional, this representation is
an algebraic character
\[
\chi:\bar B\longrightarrow\mathbb G_{m,\bar K}.
\]
As the variety $\bar B$ is proper and connected, $\chi$ is constant.
It follows that every element of $\bar B(\bar K)$ fixes
$\bar V_m$ pointwise. In particular, for $b\in B(K)$, we have the equality
\[
b^*\sigma_\eta=\sigma_\eta.
\] 
Consequently, the induced birational
self-map $b$ fixes $\sigma$ and $f^*L$.
For a prime divisor $P$ over $X$, let $a(P; X, \De)$ be the discrepancy of $P$ with respect to $(X, \De)$. Precisely, if $\mu: W \to X$ is a birational morphism such that $P$ is a divisor on $W$, then
\[
a(P; X, \De) \coloneqq \mult_P(K_W-\mu^*(K_X+\De)).
\]
For a birational map $g: X \dto X$, $g$ induces an action on the divisorial valuation $v$ as 
\[
(g\cdot v) (s) \coloneqq v (g^*s),
\] where $s\in k(X)$. Therefore, if $v$ is the divisorial valuation corresponding to $P$, then, by the previous discussion, we have
\begin{equation}\label{eq:discrepancy-invariance}
a(b \cdot v;X,\Delta)=a(v;X,\Delta)
\quad(b\in B(K)).
\end{equation}

\medskip
\noindent Step 2. Elements that extend to pseudo-automorphisms.

As $(X, \De)$ is klt, the following set of divisorial valuations is finite:
\[
\mathcal E=\{v\mid v\text{ exceptional over }X,\ a(v;X,\Delta)\leq0\}.
\]

Decompose $\Ee=\Ee^v\sqcup\Ee^h$, where $\Ee^v$ and $\Ee^h$ are the vertical and horizontal exceptional valuations,
respectively. For $g\in B(K)$, the restriction of $g$ to $Y$ is an
automorphism. Hence a horizontal exceptional valuation
remains exceptional over $X$. Together with
\eqref{eq:discrepancy-invariance}, this gives
\[
g\cdot\Ee^h=\Ee^h.
\]

Now fix $v\in\Ee^v$, and let $Z_v\subsetneq S$ be the
closure of the centre of $v|_K$ on $S$.
Since $g$ fixes $K$, we have
\[
(g\cdot v)|_K=v|_K.
\]
Thus every valuation in $B(K)\cdot v$ has the same base
centre $Z_v$. 
If $g\cdot v$ is exceptional over $X$, then
\eqref{eq:discrepancy-invariance} implies
$g\cdot v\in\Ee^v$.
Otherwise, it corresponds to a prime divisor
$P\subset f^{-1}(Z_v)$.
Such a divisor is a codimension-one irreducible component
of the proper closed subset $f^{-1}(Z_v)$, so there are
only finitely many possibilities.

Finally, a prime component $P$ of $\Supp \Delta$ has negative
discrepancy. Let $v$ be the divisorial valuation corresponding to $P$. By \eqref{eq:discrepancy-invariance}, we have $g\cdot v \in \Supp\Delta \cup \Ee$. Identifying components of $\Supp \De$ with their valuations, we conclude that
\begin{equation}\label{eq:finite-valuation-orbit}
\Omega\coloneqq
\bigcup_{v\in\Ee\cup\Supp\Delta}B(K)\cdot v
\end{equation}
is a finite set.

Let $S_\Omega$ be the permutation group on $\Omega$. Then there exists a group homomorphism
\[
B(K) \longrightarrow S_\Omega \qquad g \longmapsto [v \longmapsto g\cdot v].
\] Let $B'$ be the kernel of this group homomorphism.
Then $[B(K):B']<\infty$, and $B'$ fixes each boundary valuation.
We claim that $B' \subset \PsAut(X/S, \De)$. Indeed, if $b\in B'$ contracted a prime $P$ on $X$, then its image valuation
$v=bP$ would be exceptional with
$a(v; X, \De)=a(P; X, \De)\leq0$. Hence $v\in\mathcal E\subset\Omega$.
This is impossible as $B'$ acts trivially on $\Omega$, hence
\[
P=b^{-1}v=v
\]
is exceptional.
Apply the same argument to $b^{-1}$ to exclude
extraction. 
By \eqref{eq:discrepancy-invariance}, we have
$b_*\Delta=\Delta$. Thus, we have $b \in \PsAut(X/S, \De)$.

\medskip
\noindent Step 3. Finite index subgroup that fixes vertical numerical classes.

Choose vertical primes $E_1,\ldots,E_s$ such that 
\[
U =\Span_\Rr\{[E_i] \mid 1 \leq i \leq s\} \subset N^1(X/S)_\Rr.
\]
For each $i$, the strict transforms $b_*E_i$ lie in $f^{-1}(f(E_i))\subset X$. Let
\[
\Theta \coloneqq \{D \text{ prime divisor} \mid D \subset \Supp (f^{-1}(f(E_i))), 1\leq i \leq s \}
\]
As in Step 2, let $S_\Theta$ be the permutation group of $\Theta$. There exists a natural group homomorphism
\[
B' \longrightarrow S_\Theta, \qquad b \longmapsto \bigl(D\longmapsto b_*D\bigr).
\] Let $B_1$ be the kernel of this group homomorphism. Then
\[
[B(K):B_1]=[B(K):B'][B':B_1] <\infty.
\]
Moreover, $B_1$ fixes every class in $U$ by construction.
\end{proof}

\subsection{Abelian varieties, polarizations, and the Rosati involution}
\label{subsec:abelian-background}

We recall relevant constructions for abelian varieties. 

Let $A$ be an abelian variety over a field $K$ of characteristic zero. Its dual abelian variety is
$A^\vee\coloneqq\Pic^0_{A/K}$. For a homomorphism $u:A\to B$, the
dual homomorphism $u^\vee:B^\vee\to A^\vee$ is induced by pullback
of algebraically trivial line bundles. There is a canonical
identification $A^{\vee\vee}=A$, and
$(vu)^\vee=u^\vee v^\vee$. These constructions are compatible
with extension of the ground field.

By \cite[Lemma~4.6]{Li26}, for a normal projective variety
$Z$ over $K$, 
there exists a natural morphism
\[
 \bAut_K(Z)\times_K\Pic_{Z/K}\longrightarrow\Pic_{Z/K}
\] which is exactly the pushforward of line bundles over $K$-points
\[
 (g,[M])\longmapsto[g_*M].
\] Fixing a line bundle $L$ on $Z$, restricting to
$\bAut^0_K(Z)$ and composing with translation by $-L$, we obtain a homomorphism
\begin{equation}\label{eq:Auto-to-Pic}
 \theta_L: \bAut^0_K(Z)\longrightarrow\Pic^0_{Z/K},
\end{equation}
which is given by 
\[
g\longmapsto g_*L-L
\] over $K$-points.

In particular, when $Z=A$ is an abelian
variety, under the identifications $A \simeq \bAut^0_K(A)$ and $A^\vee \simeq \Pic^0_{A/K}$, we have the natural homomorphism
\begin{equation}\label{eq:abelian-polarization-map}
\theta_L: A \longrightarrow A^\vee.
\end{equation} Passing to the algebraic closure $\bar K$, this is exactly
\[
\theta_{L_{\bar K}}: A_{\bar K} \longrightarrow A^\vee_{\bar K}, \qquad a \longmapsto (\tau_a)_*L_{\bar K}-L_{\bar K},
\] where $a\in A_{\bar K}$ is a $\bar K$-point and $\tau_a$ is the translation by $a$.

Note that the convention in \cite{Mum70} is $
 \phi_L(a)\coloneqq\tau_a^*L-L$.
Thus, we have $\theta_L(a)=\phi_L(-a)=-\phi_L(a)$. We use the above convention to match the pushforward action on divisor
classes. For automorphisms $g,h$, with $gh=g\circ h$, we have
\[
 (gh)_*=g_*h_*,\qquad (gh)^*=h^*g^*.
\]
Thus pushforward gives a left action, and $\theta_L(a)$ records
the displacement of $L$ under translation by $a$ for this action.

By \cite[Proposition~7.4.3]{ConradFeng} and \cite[Chapter~II, Section~8]{Mum70}, we have
\begin{equation}\label{eq:abelian-theorem-square}
 \theta_{L+M}=\theta_L+\theta_M,\qquad
 \theta_L^\vee=\theta_L,\qquad
 \theta_L=0\ \Longleftrightarrow\ L\in\Pic^0(A).
\end{equation}
For a homomorphism $u:A\to B$ and a line bundle $L$ on $B$, we have
\[
\theta_{u^*L}=u^\vee\theta_Lu.
\]
See \cite[proof of Theorem~7.6.1, p.~73]{ConradFeng}. If $H$ is ample, then
\[
\lambda\coloneqq-\theta_H
\] is an isogeny, called the polarization
defined by $H$ (see \cite[Chapter~II, Section~6]{Mum70}).

We work in the rational homomorphism
spaces
\[
\Hom^0_K(A,B)\coloneqq\Hom_K(A,B)\otimes_{\Zz}\Qq,
\qquad \End^0_K(A)\coloneqq\End_K(A)\otimes_{\Zz}\Qq.
\]
If $u:A\to B$ is an isogeny, there exist an integer $m>0$ and a
homomorphism $v:B\to A$ with $vu=[m]_A$ and $uv=[m]_B$.
Consequently $u^{-1}=m^{-1}v$ in $\Hom^0_K(B,A)$.
In particular, $u$ induces an isomorphism
$A(K)\otimes\Qq\to B(K)\otimes\Qq$ even when it is not surjective
on $K$-points. Poincar\'e complete reducibility states that an
abelian subvariety $A_0\subset A$ has a complementary abelian
subvariety $A_1$ for which $A_0\times A_1\to A$ is an isogeny.

Fix a polarization $\lambda:A\to A^\vee$. The associated
\emph{Rosati involution} on $\End^0_K(A)$ is
\begin{equation}\label{eq:rosati-notation-definition}
u^\dagger\coloneqq\lambda^{-1}u^\vee\lambda.
\end{equation}
In \eqref{eq:rosati-notation-definition}, $u\in\End^0_K(A)$ is a rational endomorphism from $A$ to itself.
Its dual is $u^\vee:A^\vee\to A^\vee$, so the composite has the form
\[
 A\xrightarrow{\lambda}A^\vee\xrightarrow{u^\vee}A^\vee
   \xrightarrow{\lambda^{-1}}A.
\]
The last arrow is the rational inverse just described.
Duality and $\lambda^\vee=\lambda$ give
\[
(uv)^\dagger=v^\dagger u^\dagger,\qquad
(u^\dagger)^\dagger=u.
\]
An endomorphism $u$ is \emph{Rosati self-adjoint} if $$u^\dagger=u.$$

By \cite[\S~21, Application~III]{Mum70}, over an algebraic closure $\bar K$, the map
\begin{equation}\label{eq:rosati-ns-identification}
N^1(A_{\bar K})_{\Qq}\longrightarrow
\{u\in\End^0_{\bar K}(A_{\bar K})\mid u^\dagger=u\},
\qquad [L]\longmapsto-\lambda^{-1}\theta_L
\end{equation}
is an isomorphism of rational vector spaces. Thus divisor classes give
self-adjoint operators. For example, symmetry of $\theta_L$ yields
\[
(\lambda^{-1}\theta_L)^\dagger
=\lambda^{-1}(\lambda^{-1}\theta_L)^\vee\lambda
=\lambda^{-1}\theta_L\lambda^{-1}\lambda
=\lambda^{-1}\theta_L.
\]
The positivity theorem for the Rosati involution (see \cite[\S~21, Theorem~1]{Mum70}) asserts that
\begin{equation}\label{eq:rosati-trace-positivity}
\langle u,v\rangle_\lambda\coloneqq\Tr (uv^\dagger)
\quad\text{is positive definite on }\End^0_{\bar K}(A_{\bar K}).
\end{equation}
To be precise, for a complex abelian variety of dimension $g$, the rational trace is
the ordinary trace of its action on the $2g$-dimensional vector space
$H_1(A(\Cc),\Qq)$. Over a general field it is defined using a Tate module.
For a prime $\ell$, let
\[
 \Zz_\ell=\varprojlim_n\Zz/\ell^n\Zz,\qquad
 \Qq_\ell=\Frac (\Zz_\ell).
\] be the ring of \(\ell\)-adic integers and its fraction field, respectively. If $\ell\ne\Char K$, put
\[
 A[\ell^n](\bar K)=\Ker([\ell^n]:A(\bar K)\longrightarrow A(\bar K)),\qquad
 T_\ell A=\varprojlim_n A[\ell^n](\bar K),\qquad
 V_\ell A=T_\ell A\otimes_{\Zz_\ell}\Qq_\ell.
\]
The transition maps for $T_\ell A$ are multiplication by $\ell$.
The module $T_\ell A$ is free of rank $2g$ over $\Zz_\ell$, and
$V_\ell A$ has dimension $2g$ over $\Qq_\ell$ (see \cite[\S~18, \S~19]{Mum70}).
An actual endomorphism acts on $T_\ell A$. This extends to an action
of every $u\in\End^0(A)$ on $V_\ell A$. Define
\[
 \Tr (u)=
       \tr _{\Qq_\ell}(u\mid V_\ell A).
\]
The theorem that $\det(tI-u\mid V_\ell A)$ has rational coefficients
and is independent of $\ell$ implies that this trace lies in $\Qq$
and is independent of $\ell$ (see \cite[\S~19, Theorem~4]{Mum70} or
\cite[Part~I, Theorem~10.9 and Proposition~10.20]{Milne}).
For $u\in\End(A)$, \cite[Part~I, Proposition~10.20]{Milne} gives
$\det(u\mid V_\ell A)=\deg(u)$. If $u$ is an isogeny, its degree is a
positive integer. Conversely, if $\deg(u)\ne 0$, then $u$ is an
isogeny, since $\deg(u)=0$ for every nonisogeny endomorphism (see the discussion before \cite[Part~I, Theorem~10.9]{Milne}). Hence
\begin{equation}\label{eq:tate-isogeny-criterion}
 u\text{ is an isogeny}
 \quad\Longleftrightarrow\quad \deg(u)\ne 0
 \quad\Longleftrightarrow\quad \det(u\mid V_\ell A)\ne 0.
\end{equation}
Over $\Cc$,
$V_\ell A\simeq H_1(A(\Cc),\Qq)\otimes_\Qq\Qq_\ell$, so the two traces
agree.

After extension of scalars to $\Rr$, the endomorphism algebra is a
product of matrix algebras over $\Rr$, $\Cc$, and the quaternions $\mathbb H$.
It can be represented so that $\dagger$ is transpose or conjugate
transpose in each factor (see \cite[Theorem~3.4]{PS12}).
Under this identification, a self-adjoint element is positive definite,
respectively positive semidefinite, when each symmetric or Hermitian
matrix factor has that property. To be precise, 
by \cite[\S~21, Application~III, Theorem~6 and its proof]{Mum70},
there is an isomorphism of real algebras
\begin{equation}\label{eq:end to matrix}
 \End^0_{\bar K}(A_{\bar K})\otimes_{\Qq}\Rr
 \simeq\prod_i^N \Mat_{n_i}(F_i),\qquad
 F_i\in\{\Rr,\Cc,\mathbb H\},
\end{equation}
such that
$\dagger$ becomes transpose or conjugate transpose in each factor.
Write $X^*\coloneqq\overline X^{\mathsf T}$, with trivial conjugation
over $\Rr$ and the usual conjugation over $\Cc$ or $\mathbb H$.
A self-adjoint element $u=(u_i)_i$ thus satisfies $u_i^*=u_i$.
It is \emph{positive definite} if
\begin{equation}\label{eq:meaning of positive definite}
 x^*u_i x>0\qquad
 \text{for every }i\text{ and every }0\ne x\in F_i^{n_i}.
\end{equation}
Here $x$ is a column vector, and $x^*u_i x$ is real, also when
$F_i=\mathbb H$, because it is fixed by quaternionic conjugation.
Positive semidefiniteness is
defined by replacing $>0$ with $\geq0$. Note that this is different from the positivity of the trace form in
\eqref{eq:rosati-trace-positivity}.

For a positive semidefinite self-adjoint element $u=(u_i)_i$,
each factor admits a decomposition
\[
 u_i=U_i^*\Lambda_iU_i,\qquad U_i^*U_i=U_iU_i^*=I,\qquad
 \Lambda_i=\operatorname{diag}(\lambda_{i,1},\ldots,\lambda_{i,n_i}),
 \quad \lambda_{i,j}\geq0.
\]
Here $U_i$ is orthogonal when $F_i=\Rr$ and unitary when
$F_i=\Cc$ or $\mathbb H$. The real and complex cases follow from
the spectral theorem. For the quaternionic case, see
\cite[Corollary~6.2, p.~41]{Zha97}. The diagonal entries are nonnegative by
positive semidefiniteness, and strictly positive when $u$ is
positive definite. Thus
\[
 s_i\coloneqq U_i^*\Lambda_i^{1/2}U_i
 \quad\text{satisfies}\quad s_i^*=s_i,\qquad s_i^2=u_i.
\]

For applications (see \eqref{eq:positive-operator-square-root}), 
we further need that $(s_1,\ldots,s_N)$ lies in the real subalgebra generated by $u$ and the identity $I$. To see this, let $\lambda_1,\ldots,\lambda_m$
be the distinct eigenvalues occurring in all the factors, and set
\[
 p(t)\coloneqq\sum_{j=1}^m\sqrt{\lambda_j}
 \prod_{k\ne j}\frac{t-\lambda_k}{\lambda_j-\lambda_k}
 \in\Rr[t].
\]
Then $p(\lambda_j)=\sqrt{\lambda_j}$ for every $j$, so
\[
 p(u_i)=U_i^*p(\Lambda_i)U_i
       =U_i^*\Lambda_i^{1/2}U_i=s_i.
\]
Consequently, we have 
\begin{equation}\label{eq:in the generated subalge}
  s\coloneqq p(u)=(p(u_1),\ldots,p(u_N))\in\Rr[u]\subseteq\End^0_{\bar K}(A_{\bar K})\otimes_{\Qq}\Rr.
\end{equation} 
Moreover, as $u^\dagger=u$ by the choice of $u$, we have
\begin{equation}\label{eq:relation of s}
 s^\dagger=s,\qquad u=s^\dagger s=s^2.
\end{equation}

Finally, under the real extension of \eqref{eq:rosati-ns-identification} and the identification \eqref{eq:end to matrix},
ample classes correspond exactly to positive definite self-adjoint
elements. More explicitly, for $\lambda=\phi_H=-\theta_H$ with $H$
ample, put
\begin{equation}\label{eq:ample is positive definite}
   u_D\coloneqq\phi_H^{-1}\phi_D=-\lambda^{-1}\theta_D.
\end{equation}
Then $D$ is ample if and only if $u_D$ is positive
definite. This is the conclusion of
\cite[\S~21, Application~III, especially the paragraph
after formula~(IV)]{Mum70} (see also \cite[Theorem~4.3]{PS12}).
Mumford calls these elements totally positive in the associated
formally real Jordan algebra.
Taking closures under this real linear identification, we obtain
that $D$ is nef if and only if $u_D$ is positive semidefinite.

\subsection{Picard groups, translations, and splittings of irregular Calabi-Yau varieties}
\label{subsec:picard-background}

We retain the notation $Y=X_\eta$ and $B=\bAut^0_K(Y,\Delta_\eta)$; see \eqref{eq:B=Aut^0(Y,De)}.
A section of the map
\[ 
\nu: \Pic (Z)_{\Qq } \longrightarrow N^1(Z)_{\Qq }
\] in \eqref{eq:picard-background-exact}
is a \(\Qq \)-linear map 
\[
 s:N^1(Z)_{\Qq }\longrightarrow \Pic (Z)_{\Qq }
\] satisfying $\nu s=\Id$. Recall the homomorphism $\theta_L$ from
\eqref{eq:abelian-polarization-map}.
Recall that by \eqref{eq:abelian-theorem-square}, for \(P\in\Pic ^0(A)\), we have
\begin{equation}\label{eq:picard-background-translation-trivial}
 \tau_a^*P\simeq P,\qquad
 \tau_a^*|_{\Pic ^0(A)}=\Id.
\end{equation}
By \cite[Theorem~9.5.11]{Kle05}, the natural tangent-space identification of the Picard scheme $\Pic _{Z/\bar K}$ is 
\begin{equation}\label{eq:picard-background-tangent}
 T_0\Pic _{Z/\bar K}
 \simeq H^1(Z,\mathcal O_Z).
\end{equation}
Differentiating \eqref{eq:picard-background-translation-trivial}
using \eqref{eq:picard-background-tangent} gives
\begin{equation}\label{eq:picard-background-translation-h1}
 \tau_a^*|_{H^1(A,\mathcal O_A)}=\Id .
\end{equation}

For later use, if $M_A$ is a line bundle on $A$ and $M_F$ is a line bundle on $F$, then the external product
\begin{equation}\label{eq:picard-background-external}
 M_A\boxtimes M_F\coloneqq p_A^*M_A\otimes p_F^*M_F
\end{equation}
is a line bundle on $A \times F$, where $p_A$ and $p_F$ are natural projection morphisms. 
After choosing base points $0\in A$, the mixed component of a line
bundle \(M\) on \(A\times F\) is the homomorphism
\begin{equation}\label{eq:picard-background-mixed}
 f_M:A\longrightarrow\Pic ^0(F),\qquad
 a\longmapsto M|_{\{a\}\times F}\otimes
                      M|_{\{0\}\times F}^{-1}.
\end{equation}
The see-saw principle implies that \(f_M=0\) precisely when
\(M\) has the form \eqref{eq:picard-background-external}
(see \cite[Chapter~II, Section~5, Corollary~6]{Mum70}).

For $b\in B(K)$ let $t_b$ be its action on $Y$, and put
$$P\coloneqq\Pic^0_{Y/K}.$$ For a line bundle $L$ on $Y$, by
\eqref{eq:Auto-to-Pic}, we have the homomorphism
\begin{equation}\label{eq:theta-map-definition}
 \theta_L:B\longrightarrow P,
\end{equation} which is given by
\[
 \theta_L(b)\coloneqq(t_b)_*L-L=t_{-b}^*L-L
\] for $b\in B(K)$.
By \eqref{eq:connected-picard-invariance}, we have
\[
 \theta_{L+M}=\theta_L+\theta_M,\qquad
 \theta_M=0\quad(M\in\Pic^0(Y)).
\]
It follows that the construction extends rationally to
\(\Pic (Y)_{\Qq }\) and depends only on the
rational numerical class $d=[L]_{\rm num}$.
Indeed, by Lemma~\ref{lem:numerical-algebraic}, if \(L'-L\) is
numerically trivial, then
\begin{equation}\label{eq:theta-numerical-independence}
 m(L'-L)\in\Pic ^0(Y)
 \Longrightarrow m(\theta_{L'}-\theta_L)=0
 \Longrightarrow \theta_{L'}=\theta_L.
\end{equation}

Fix an ample Cartier divisor $H$ on $Y$.
By Theorem~\ref{thm:picard} below, $\theta_H$ is an isogeny.
We take its inverse in the rational Hom space already defined.
Explicitly, choose \(m>0\) killing \(\Ker\theta_H\).
Multiplication \([m]_B\) factors through the quotient by this
kernel, so there is a homomorphism \(\psi:P\to B\) satisfying
\[
 \psi\circ\theta_H=[m]_B,\qquad
 \theta_H\circ\psi=[m]_P.
\] Set
\begin{equation}\label{eq:theta-rational-inverse}
 \theta_H^{-1}\coloneqq \frac1m\psi
 \in\Hom^0_K(P,B).
\end{equation}
Then we have 
\[
\theta_H^{-1}\theta_H=\Id _B \qquad 
 \theta_H\theta_H^{-1}=\Id _P.
\]
For $L\in\Pic(Y)_{\Qq}$, the normalized operator indexed by
\[d\coloneqq\nu(L)=[L]_{\rm num}\in N^1(Y)_{\Qq}\]
is defined to be
\begin{equation}\label{eq:alpha-normalized-definition}
 \alpha_d\coloneqq \theta_H^{-1}\circ\theta_L
 \in\End^0_K(B).
\end{equation}
It also induces a \(\Qq \)-linear map on \(B(K)\otimes\Qq \).
By definition, we have
\[
 \theta_H\circ\alpha_d=\theta_L,\qquad
 \alpha_{[H]}=\Id _B.
\]
Note that $\alpha_d$ only depends on the numerical equivalence class $d$ by \eqref{eq:theta-numerical-independence}.

We specify the notation used in the
following theorem. 

Fix an algebraic closure $\bar K$ of $K$, and
write $B_{\bar K}=B\times_K\bar K$, and similarly for $Y$ and $P$.
By 
\cite[Theorems~1.1 and~4.5]{Xu20}, there exist a normal projective variety $F$ over $\bar K$ and a finite \'etale $B_{\bar K}$-equivariant cover
\begin{equation}\label{eq:Xu-spliting}
  \mu:B_{\bar K}\times F\longrightarrow Y_{\bar K}
       \simeq(B_{\bar K}\times F)/G,
\end{equation}
where
$G\subset B_{\bar K}$ is a finite subgroup acting by translations
on $B_{\bar K}$ and diagonally on the product. Moreover, we have
\[
h^1(Y_{\bar K},\mathcal O_{Y_{\bar K}})=\dim B_{\bar K}.
\] Choose
$x\in F(\bar K)$, put $y=\mu(0,x)$, and let
\begin{equation}\label{eq:r}
 r_y:B_{\bar K}\longrightarrow Y_{\bar K},\qquad
 r_y(b)=\mu(b,x)=t_b(y),
\end{equation} where $t_b$ denotes the natural action of $b\in B_{\bar K}$ on $Y_{\bar K}$.
For line bundles $H,L$ on $Y$, define
\begin{equation}\label{eq:H}
 H_B\coloneqq r_y^*H_{\bar K},\qquad
 L_B\coloneqq r_y^*L_{\bar K}.
\end{equation}
Thus $H_B,L_B$ are line bundles on $B_{\bar K}$. As $G$ is finite, the map $r_y$ is
finite onto its image. Thus $H_B$ is ample when $H$ is ample.
The notation $\theta_{L_B}:B_{\bar K}\to B_{\bar K}^{\vee}$ refers
to translations on this abelian variety, as in
\eqref{eq:abelian-polarization-map}; in contrast,
$\theta_L:B\to P$ comes from the action on $Y$ as in \eqref{eq:theta-map-definition}.
The proof below shows that pullback
$r_y^*:P_{\bar K}\to B_{\bar K}^{\vee}$ is an isogeny.
Equivariance gives
$r_y^*\circ(\theta_L)_{\bar K}=\theta_{L_B}$.
Consequently, once the isogeny assertion for $\theta_H$ is proved,
the polarization and the normalized operator are related by
\begin{equation}\label{eq:rosati-normalized-polarization}
 \lambda\coloneqq-\theta_{H_B}:B_{\bar K}\longrightarrow B_{\bar K}^{\vee},
 \qquad
 (\alpha_d)_{\bar K}=\theta_{H_B}^{-1}\theta_{L_B}
          =-\lambda^{-1}\theta_{L_B}.
\end{equation}

The following result strengthens \cite[Theorem~4.9]{Li26}.

\begin{theorem}\label{thm:picard}
Let $(X,\Delta) \to S$ be a $\Qq$-factorial klt Calabi-Yau fibration with $\Delta$ a $\Qq$-divisor. Put
\[
 K=\Cc(S),\qquad \eta=\spec K,\qquad
 Y=X_\eta,\qquad \Delta_Y=\Delta|_Y,
\]
and set
\[
 B=\bAut^0_K(Y,\Delta_Y),\qquad P=\Pic^0_{Y/K}.
\]
For a line bundle $L$ on $Y$, let
\[
\theta_L:B\longrightarrow P
\] be the homomorphism defined in \eqref{eq:theta-map-definition}.
 Let
\[
\nu:\Pic(Y)_{\Qq}\longrightarrow N^1(Y)_{\Qq} \qquad D \longmapsto [D]
\] be the numerical class map. Let $H$ be a fixed ample divisor on $Y$.
Then the following hold.
\begin{enumerate}[label=(\arabic*)]
\item There is a $\Qq$-linear section
$s:N^1(Y)_{\Qq}\to\Pic(Y)_{\Qq}$ of $\nu$, satisfying
$\nu\circ s=\Id$, such that every effective line bundle $L$ on $Y$,
with $d=\nu(L)$, satisfies
\begin{equation}\label{eq:picard-image}
                      L-s(d)\in\theta_L(B(K)\otimes\Qq).
\end{equation}

\item The map $\theta_H:B\to P$ is an isogeny. Thus
$\alpha_d=\theta_H^{-1}\theta_L\in\End^0_K(B)$ is well-defined
for $d=\nu(L)\in N^1(Y)_{\Qq}$ and depends only on $d$.

\item After the base change to $\bar K$, each operator
$\alpha_d$ is self-adjoint for the Rosati involution defined
by the polarization $\lambda$ in
\eqref{eq:rosati-normalized-polarization}.
 Extending
$d\mapsto\alpha_d$ $\Rr$-linearly to $N^1(Y)_{\Rr}$, $\alpha_d$ is positive semidefinite for pseudoeffective
$d$ and positive definite for big $d$, in the sense defined in
Section~\ref{subsec:abelian-background} (see \eqref{eq:meaning of positive definite}).
\end{enumerate}
\end{theorem}

\begin{proof}
  The first assertion will be proved in Steps 1--3, and the last two assertions will be proved in Step 4.

\noindent Step 1. Structure of the Picard group of $Y$.

We first pass to \(\bar K\) and suppress the base-change
notation. As explained above (see \eqref{eq:Xu-spliting}), there exists a finite \'etale $B$-equivariant cover
\begin{equation}\label{eq:picard-expanded-cover}
 \mu:B\times F\longrightarrow Y=(B\times F)/G,\qquad
 G\subset B\text{ finite},\qquad
 h^1(Y,\mathcal O_Y)=\dim B,
\end{equation}
such that \(G\) acts by translations on \(B\), and by its given
action on \(F\).

Let $\mathcal E=\mu_*\mathcal O_{B\times F}$.
Since $\mu$ is finite, its higher direct images vanish, and thus
\begin{equation}\label{eq:same H^1}
  H^1(B\times F,\mathcal O_{B\times F})=H^1(Y,\mathcal E).
\end{equation}
Since $\mu\circ g=\mu$ for every $g\in G$, pullback induces an
$\mathcal O_Y$-linear endomorphism
$g^*:\mathcal E\to\mathcal E$.
Thus the averaging operator
\[
 e_G\coloneqq\frac1{|G|}\sum_{g\in G}g^*
 \in\End_{\mathcal O_Y}(\mathcal E)
\]
is well-defined. For a local section $s$ of $\mathcal E$,
$e_G(s)$ is $G$-invariant, and $e_G(s)=s$ whenever $s$ is
already invariant. Hence we have $e_G^2=e_G$ and 
\[
 \mathcal E=\Ima e_G \oplus \Ker e_G = \mathcal O_Y\oplus\Ker e_G, \qquad  \Ima e_G=\mathcal E^G=\mathcal O_Y.
\]
Here $\mathcal E^G=\mathcal O_Y$ follows from
$Y=(B\times F)/G$.

Note that if \(G\) acts linearly on a vector space \(V\) and we define
\[
\ti e_G(v)\coloneqq\frac1{|G|}\sum_{g\in G}g\cdot v,
\]
then we have
\begin{equation}\label{eq: Im=invariant}
  \Ima \ti e_G = V^G,
\end{equation}
where $V^G$ is the subspace of $G$-invariant vectors.
Indeed, for any \(h\in G\),
\[
h\cdot \ti e_G(v)
=\frac1{|G|}\sum_{g\in G}(hg)\cdot v
=\frac1{|G|}\sum_{g'\in G}g'\cdot v
=\ti e_G(v).
\]
Hence
$
\Ima(\ti e_G)\subseteq V^G$.
Conversely, if \(v\in V^G\), then \(g\cdot v=v\) for every \(g\), so
$\ti e_G(v)=v$.

As cohomology preserves the
direct sum, we have
\[
 H^1(Y,\mathcal E)
 \simeq H^1(Y,\mathcal O_Y)\oplus H^1(Y,\Ker e_G).
\]
The induced map $H^1(e_G)$ acts as the identity on the first
summand and as zero on the second. Hence
\[
 \Ima H^1(e_G)=H^1(Y,\mathcal O_Y).
\]
On the other hand, functoriality and linearity give
\[
 H^1(e_G)=\frac1{|G|}\sum_{g\in G}H^1(g^*).
\]
By \eqref{eq: Im=invariant}, we have
\[
 H^1(Y,\mathcal O_Y)
 \simeq\Ima H^1(e_G)=H^1(Y,\mathcal E)^G.
\]
Finally, by \eqref{eq:same H^1}, we have
\begin{equation}\label{eq:picard-expanded-cohomology-descent}
 H^1(Y,\mathcal O_Y)
 \simeq H^1(B\times F,\mathcal O_{B\times F})^G.
\end{equation}
The coherent
K\"unneth formula (see \cite[Tag~0BEC]{Sta22}) gives a
\(G\)-equivariant decomposition, so
\eqref{eq:picard-expanded-cohomology-descent} yields
\begin{equation}\label{eq:picard-expanded-both-invariants}
 H^1(Y,\mathcal O_Y)
 \simeq H^1(B,\mathcal O_B)^G\oplus H^1(F,\mathcal O_F)^G.
\end{equation}
By \eqref{eq:picard-background-translation-h1}, the action on
the first summand is trivial. Since
\(h^1(B,\mathcal O_B)=\dim B\), equations
\eqref{eq:picard-expanded-cover} and
\eqref{eq:picard-expanded-both-invariants} imply
\begin{equation}\label{eq:picard-expanded-invariant-vanishing}
 \dim B=\dim B+\dim H^1(F,\mathcal O_F)^G,\qquad
 H^1(F,\mathcal O_F)^G=0.
\end{equation}

By \eqref{eq:picard-background-tangent}, the tangent space at
zero of the fixed subgroup \((\Pic ^0F)^G\)
is \(H^1(F,\mathcal O_F)^G\). By
\eqref{eq:picard-expanded-invariant-vanishing}, \((\Pic ^0F)^G\) is zero-dimensional, hence finite.

Consider a $G$-invariant line bundle $M$ on $B\times F$.
Put $M_b=M|_{\{b\}\times F}$. In the additive Picard notation of
\eqref{eq:picard-background-mixed},
$f_M(b)=[M_b]-[M_0] \in \Pic^0(F)$ measures the variation of the restriction to $F$.
Write
\[
 g(b,x)=(b+b_g,\gamma_g(x)),
\] where $g\in G$ and $b+b_g$ and $\gamma_g(g)$ correspond to the action of $g$ on $b$ and $x$, respectively.
Then $$(g^*M)_b\simeq\gamma_g^*M_{b+b_g}$$ and thus
$(g^*M)_0\simeq\gamma_g^*M_{b_g}$. Therefore
\begin{equation}\label{eq:picard-expanded-mixed-invariance}
 \begin{aligned}
 f_{g^*M}(b)
 &= [(g^*M)_b]-[(g^*M)_0]\\
 &= \gamma_g^*([M_{b+b_g}]-[M_{b_g}])\\
 &= \gamma_g^*(f_M(b+b_g)-f_M(b_g))\\
 &= \gamma_g^*f_M(b).
 \end{aligned}
\end{equation}
Since $g^*M\simeq M$, equation
\eqref{eq:picard-expanded-mixed-invariance} implies that $f_M(B) \in (\Pic^0(F))^G$. As $B$ is connected and $(\Pic^0(F))^G$ is finite, we have 
 $f_M=0$.
The see-saw principle (see \cite[Chapter~II, Section~5, Corollary~6]{Mum70}) gives 
\begin{equation}\label{eq:split of M}
  M\simeq M_B\boxtimes M_F.
\end{equation}
For $\xi\in\Pic(B\times F)_{\Qq}^G$, choose $r>0$ and $M$ with
$\xi=[M]/r$. Each $g^*M-M$ is torsion. Since $G$ is finite, choose
$n\in\Zz_{>0}$ such that $n(g^*M-M)=0$ in $\Pic(B\times F)$ for every $g\in G$. Then the above argument shows that
\[
 g^*(M^{\otimes n})\simeq M^{\otimes n}\quad(g\in G),\qquad
 M^{\otimes n}\simeq M_B\boxtimes M_F,\qquad
 \xi=\frac1{rn}[M_B\boxtimes M_F].
\]

Let $L$ now be any line bundle on $B$, rather than the preceding
bundle on $B\times F$. By \eqref{eq:abelian-theorem-square}, $\theta_L: B \to B^\vee$ is a homomorphism.
If $a$ has order $n$, then
\[
 n([(\tau_a)_*L]-[L])=n\theta_L(a)=\theta_L(na)=\theta_L(0)=0.
\]
Thus every torsion translation acts trivially on the whole
$\Pic(B)_\Qq$. Since the finite group $G$ acts on $B$ by torsion translations, its
action on $\Pic(B)_\Qq$ is trivial. 

Recall that for a finite \'etale morphism $\pi:Z\to Z'$ and a line bundle $M$,
the norm is the line bundle
\[
 \Nm _\pi(M)\coloneqq
 \det(\pi_*M)\otimes\det(\pi_*\mathcal O_Z)^{-1}\in\Pic(Z').
\]
Equivalently the transition functions of $\Nm _\pi(M)$ are the norms of those of $M$. The norm mapping is a homomorphism on Picard groups, extended $\Qq$-linearly.
See \cite[Tag~0BCX, Lemmas~31.18.2 and~31.18.6]{Sta22}.
For the finite \'etale $G$-cover $\mu$, we have
\begin{equation}\label{eq:picard-expanded-norm}
 \Nm _\mu\mu^*L=|G|L,\qquad
 \mu^*\Nm _\mu M=\sum_{g\in G}g^*M.
\end{equation}
Hence, the pullback $\mu^*$
is injective over \(\Qq \), with image the invariant classes.
By \eqref{eq:split of M} and $G$ acting trivially on $\Pic(B)_\Qq$, we have
\begin{equation}\label{eq:picard-expanded-splitting}
 \Pic (Y)_{\Qq }
 \simeq\Pic (B)_{\Qq }
       \oplus\Pic (F)_{\Qq }^G,\qquad
 \Pic (F)_{\Qq }^G
 \simeq\NS (F)_{\Qq }^G = N^1(F)_{\Qq}^G.
\end{equation}
For the second assertion, take $G$-invariants of
\[
 0\longrightarrow\Pic^0(F)_{\Qq}\longrightarrow\Pic(F)_{\Qq}\longrightarrow\NS(F)_{\Qq}\to0.
\]
As invariants are exact over $\Qq$ and 
\begin{equation}\label{eq:PicFG=0}
  \Pic^0(F)_\Qq^G=0
\end{equation} by \eqref{eq:picard-expanded-invariant-vanishing}, we have the desired equation.

\medskip
\noindent Step 2. Construct the section in (1) over the algebraically closed field.

Let $\iota=[-1]_B$. By \cite[\S~8 (iii) and (iv)]{Mum70}, we have
\begin{equation}\label{eq:action of inverse}
   \iota^*P\simeq P^{-1}\quad(P\in\Pic^0(B)),\qquad
 \iota^*L\otimes L^{-1}\in\Pic^0(B)\quad(L\in\Pic(B)).
\end{equation}
In other words, $\iota^*$ acts as $-\Id_{\Pic^0(B)}$ on $\Pic^0(B)$
and induces $\Id_{\NS(B)}$ on $\NS(B)=\Pic(B)/\Pic^0(B)$, hence on $\NS(B)_\Qq$.

On \eqref{eq:picard-expanded-splitting},
put $J=(\iota^*,\Id_{\Pic(F)_{\Qq}^G})$. By \eqref{eq:action of inverse}, we have
\begin{equation}\label{eq:picard-expanded-involution}
 J^2=\Id_{\Pic(Y)_{\Qq}},\qquad
 J|_{\Pic^0(Y)_{\Qq}}=-\Id_{\Pic^0(Y)_{\Qq}},
 \qquad \nu J=\nu,
\end{equation} where $\nu: \Pic(Y)_\Qq \to N^1(Y)_\Qq$.
For any \(L \in \Pic(Y)_\Qq\) with numerical class \(d\), define
\begin{equation}\label{eq:picard-expanded-section}
 s(d)\coloneqq \tfrac12(L+JL),\qquad L-s(d)=\tfrac12(L-JL).
\end{equation}
If \(L'=L+P\) with \(P\in\Pic ^0(Y)_{\Qq }\),
\eqref{eq:picard-expanded-involution} gives
\[
 \tfrac12(L'+JL')=\tfrac12(L+P+JL-P)=\tfrac12(L+JL).
\]
Thus \eqref{eq:picard-expanded-section} is a well-defined
$\Qq$-linear section on $N^1(Y)_{\Qq}$.

If \(L\) is effective, after replacing it by a positive tensor
power, 
\begin{equation}\label{eq:split of L}
\mu^*L=L_B\boxtimes L_F
\end{equation} by \eqref{eq:split of M}, and
\begin{equation}\label{eq:picard-expanded-effective-factors}
 0\ne H^0(B\times F,L_B\boxtimes L_F)
   =H^0(B,L_B)\otimes H^0(F,L_F)
\end{equation}
by the K\"unneth formula in degree zero. Therefore, $L_B$ and $L_F$  are
effective. 

Now, we show that the section $s$ in \eqref{eq:picard-expanded-section} satisfies the claimed equation \eqref{eq:picard-image} for an effective line bundle
\(M\) on \(B\).

Write \(K_M\coloneqq(\Ker\theta_M)^0\), and
\(i:K_M\hookrightarrow B\). Duality of abelian varieties gives
\begin{equation}\label{eq:picard-expanded-annihilator}
 i^\vee(P)=P|_{K_M},\qquad
 \Ima\theta_M=\Ker(i^\vee:B^\vee\longrightarrow K_M^\vee)^0.
\end{equation}
To see the second equation, note that \(\theta_M i=0\), and
\(\theta_M^\vee=\theta_M\), so
\(i^\vee\theta_M=0\). The image $\Ima\theta_M$ is therefore contained in
$\Ker(i^\vee:B^\vee\to K_M^\vee)^0$. As both identity components have dimension
\(\dim B-\dim K_M\), we have the desired equality.

Moreover, as \(\theta_{i^*M}=i^\vee\theta_M i=0\), by \eqref{eq:abelian-theorem-square}, we have
\begin{equation}\label{eq: in pic0}
  M|_{K_M} \in \Pic(K_M)^0.
\end{equation}
Choose $0\ne s\in H^0(B,M)$ with zero divisor ${\rm div}(s)=D \geq 0$. Choose $b\notin D$.
Then $\tau_b^*s$ is nonzero at $0\in K_M$, since $s(b)\ne0$. Thus, $\tau_b^*s$ restricts to a nonzero section of $(\tau_b^*M)|_{K_M}$, and
\eqref{eq:picard-expanded-annihilator} identifies this bundle with
$M|_{K_M}$. Indeed, we have

\[
 (\tau_b^*M)|_{K_M}
 =M|_{K_M}-\theta_M(b)|_{K_M}
 =M|_{K_M}.
\]
An effective numerically trivial line bundle is trivial. By \eqref{eq: in pic0} and \eqref{eq:action of inverse}, we have
\begin{equation}\label{eq:picard-expanded-restriction-trivial}
 M|_{K_M}\simeq\mathcal O_{K_M},\qquad
 \left.\tfrac12(M-[-1]^*M)\right|_{K_M}=0.
\end{equation}
By \eqref{eq:action of inverse}, put 
\[
P_M \coloneqq M-[-1]^*M\in\Pic^0(B).
\]
Since $[-1]_B i=i[-1]_{K_M}$,
\[
 ([-1]_B^*M)|_{K_M}\simeq[-1]_{K_M}^*(M|_{K_M})\simeq\mathcal O_{K_M}.
\]
Thus \eqref{eq:picard-expanded-restriction-trivial} implies
$P_M|_{K_M}\simeq\mathcal O_{K_M}$, or $i^\vee(P_M)=0$.
By \eqref{eq:picard-expanded-annihilator}, we have
$$nP_M\in\Ima\theta_M$$ for some $n \in \Zz_{>0}$, since 
$\Ker (i^\vee)/\Ker (i^\vee)^0$ is finite. Choose $a\in B(\bar K)$ with
$\theta_M(a)=nP_M$. Then
\begin{equation}\label{eq:picard-expanded-abelian-image}
 \frac12(M-[-1]^*M)=\theta_M\left(a\otimes\frac1{2n}\right)
 \in\theta_M(B(\bar K)\otimes\Qq).
\end{equation}
By \eqref{eq:picard-expanded-effective-factors}, $L_B$ is effective. 
Apply the above to $M=L_B$. Under \eqref{eq:picard-expanded-section} and \eqref{eq:split of L},
\[
 \mu^*(L-s(\nu L))=
 \left(\frac12(L_B-[-1]^*L_B),0\right).
\]
Let $t_b:Y\to Y$ denote the automorphism induced by
$b\in B(\bar K)$. Since $\mu$ is $B$-equivariant, the diagram
\[
\begin{tikzcd}
B\times F
  \arrow[r, "\tau_b\times\operatorname{id}_F"]
  \arrow[d, "\mu"']
&
B\times F \arrow[d, "\mu"]
\\
Y \arrow[r, "t_b"']
&
Y
\end{tikzcd}
\]
commutes. Hence, \[
\begin{aligned}
\mu^*\theta_L(b)
&=\mu^*((t_b)_*L-L)\\
&=(\tau_b\times\operatorname{id}_F)_*(\mu^*L)-\mu^*L\\
&=\bigl((\tau_b)_*L_B-L_B,\,0\bigr)\\
&=(\theta_{L_B}(b),0).
\end{aligned}
\]
Choose $b$ by \eqref{eq:picard-expanded-abelian-image}.
Then
\[
\mu^*(L-s(\nu L)) = (\theta_{L_B}\left(b \otimes \frac{1}{2n}\right), 0)=p^*\theta_{L_B}\left(b \otimes \frac{1}{2n}\right),
\] where $p: B \times F \to B$ is the natural projection. We have the following commutative diagram:
\[
\begin{tikzcd}[column sep=large, row sep=large]
B(\bar K)\otimes\Qq
  \arrow[r, "\theta_L"]
  \arrow[d, "\theta_{L_B}"']
&
\Pic(Y)_{\Qq}
  \arrow[d, hook, "\mu^*"]
\\
\Pic(B)_{\Qq}
  \arrow[r, "p^*"']
&
\Pic(B\times F)_{\Qq}.
\end{tikzcd}
\]
Hence,
\[
\mu^*\theta_L(b \otimes \frac{1}{2n})
=
p^*\theta_{L_B}(b \otimes \frac{1}{2n})
=
\mu^*(L-s(\nu L)).
\]
Since \(\mu^*\) is injective on rational Picard groups, we have
\begin{equation}\label{eq:Cariter equation}
L-s(\nu L)=\theta_L(u).
\end{equation}
This proves
\eqref{eq:picard-image} over $\bar K$ for effective Cartier divisors. Note that if $L$ is a $\Qq$-Cartier divisor such that $NL$ is Cartier, dividing \eqref{eq:Cariter equation} by $N$ gives the desired equality \eqref{eq:picard-image} for $\Qq$-Cartier divisors.

\medskip
\noindent Step 3. Descend the section and show (1).

In this step, we will not drop the subscript for the base change. For example, $Y$ is the original variety over $K$.

Choose a basis $d_1,\ldots,d_a$ of $N^1(Y)_{\Qq}$ and a finite
Galois extension $K'/K$ over which line-bundle representatives of
$r s(d_i)$ are defined for a common $r\in\Zz_{>0}$. Put $m=[K':K]$ and
$\pi:Y_{K'}\to Y$. Define $s_K$ on this basis and extend linearly by
\begin{equation}\label{eq:picard-expanded-galois-average}
 s_K(d_i)\coloneqq\frac1{rm}\Nm _\pi(M_i),\qquad
 [M_i]=r s(d_i),\qquad
 \pi^*s_K(d_i)=\frac1m\sum_{\sigma\in\Gal (K'/K)}
                       \sigma s(d_i),
\end{equation}
where the last equality follows from \eqref{eq:picard-expanded-norm}.
Every conjugate in \eqref{eq:picard-expanded-galois-average} has
numerical class $d_i$, so $\nu s_K=\Id$.

We claim that
\begin{equation}\label{eq:invariant picard}
 \Pic(Y)_{\Qq}\simeq
 \bigl(\Pic(Y_{\bar K})_{\Qq}\bigr)^{\Gal (\bar K/K)}.
\end{equation}

In fact, we will show that pullback induces an isomorphism
\[
\pi^*:\Pic(Y)_{\Qq}
\xrightarrow{\sim}
\bigl(\Pic(Y_{\bar K})_{\Qq}\bigr)^{\Gal(\bar K/K)}.
\]
Its image is contained in the invariant subgroup because every
line bundle on $Y$ is defined over $K$.

We first prove surjectivity. Let
\[
\xi\in\bigl(\Pic(Y_{\bar K})_{\Qq}\bigr)^{\Gal(\bar K/K)}.
\]
Choose $r\in\Zz_{>0}$ and a line bundle $\overline M$ on
$Y_{\bar K}$ such that
\[
[\overline M]=r\xi
\quad\text{in }\Pic(Y_{\bar K})_{\Qq}.
\]
Since a line bundle is of finite presentation, it is defined
over a finite extension of $K$. Taking a Galois closure, we may
choose a finite Galois extension $E/K$ and a line bundle $M$
on $Y_E$ such that
\[
M_{\bar K}\simeq\overline M.
\]
Write $\pi_E:Y_E\to Y$ and $e=[E:K]$. By \eqref{eq:picard-expanded-norm}, we have
\[
\pi^*\Nm_{\pi_E}(M)
\simeq
\sum_{\sigma\in\Gal(E/K)}
\sigma^*\overline M.
\]
Here each $\sigma$ is extended to an element of $\Gal(\bar K/K)$. This gives
\[
\begin{aligned}
\pi^*[\Nm_{\pi_E}(M)]=\sum_{\sigma\in\Gal(E/K)}r\,\sigma^*\xi=re\xi
\qquad\text{in }\Pic(Y_{\bar K})_{\Qq},
\end{aligned}
\]
where the last equality uses the $\Gal(\bar K/K)$-invariance of $\xi$.
Therefore
\[
\eta:=\frac{1}{re}[\Nm_{\pi_E}(M)]
\in\Pic(Y)_{\Qq}
\]
satisfies $\pi^*\eta=\xi$, proving surjectivity.

For injectivity, suppose that $\eta\in\Pic(Y)_{\Qq}$ satisfies
$q^*\eta=0$. Write $\eta=[L]/r$ for a line bundle $L$ on $Y$
and an integer $r>0$. Then $[L_{\bar K}]$ is torsion, so
\[
nL_{\bar K} \sim 0
\]
for some $n \in \Zz_{>0}$. This trivialization is defined over a finite
extension $E/K$. Thus, on $Y_E$, we have
\[
\pi_E^*(nL)\sim 0.
\]
Applying the norm and using
$\Nm_{\pi_E}(\pi_E^*L)=[E:K] L$, we obtain
\[
n[E:K] L \sim 0 
\] on $Y$. This proves \eqref{eq:invariant picard}.

Let $L$ be an effective line bundle on $Y$. Since $\theta_L: B \to P$ is defined over $K$, Galois conjugation preserves
$\Ima\theta_L$. By Step 2, after passing to $\bar K$, we have
\[
(L-s_K(\nu L))_{\bar K}\in \Ima(\theta_L(\bar K)\otimes\Qq)= (\Ima \theta_L)(\bar K)_\Qq.
\]
Since $(L-s_K(\nu L))_{\bar K}$ is $\Gal(\bar K/K)$-invariant, by \eqref{eq:invariant picard},
we have \[y\coloneqq L-s_K(\nu L)\in (\Ima\theta_L)(K)\otimes\Qq.\] Note that in general, we have 
\[
(\Ima\theta_L)(K) \supsetneqq \Ima\theta_L(B(K)).
\] That is, a $K$-point of the image scheme may not be an image of a $K$-point of $B$. To show the equality after tensoring with $\Qq$, take any $y_0\in(\Ima\theta_L)(K)$ with a lift $x\in B(K'')$ over a finite
Galois extension $K''/K$, and set $m'=[K'':K]$. Then we have
\begin{equation}\label{eq:picard-galois-point-lift}
 z\coloneqq\sum_{\sigma\in\Gal (K''/K)}\sigma x\in B(K),
 \qquad\theta_L(z)=[m']y_0,\qquad
 \theta_L\left(z\otimes\frac1{m'r'}\right)=\frac{y_0}{r'},
\end{equation}
where the first equality uses the fact
$
B(K'')^{\Gal(K''/K)}=B(K)$
(see \cite[Tag~023Q, Lemma~35.13.7]{Sta22}).
Therefore,
\[
\theta_L: B(K)_\Qq \longrightarrow (\Ima\theta_L)(K)\otimes\Qq
\] is surjective. In particular, we have
\[
L-s_K(\nu L)\in (\Ima\theta_L)(K)\otimes\Qq = \theta_L(B(K)_\Qq).
\]

This shows (1). We henceforth write $s$ for $s_K$.

\medskip
\noindent Step 4. Self-adjointness and positivity.

We use the  map $r_y$ in \eqref{eq:r} and the line bundles $H_B,L_B$ in \eqref{eq:H} defined
before the theorem. For simplicity, we suppress the base change subscript $\bar K$ as above.
By \eqref{eq:picard-expanded-splitting} and \eqref{eq:PicFG=0}, we have that
$r_y^*:P\to B^\vee$ is an isogeny. As $\mu$ is $B$-equivariant, we have
\[
 r_y^*\theta_H=\theta_{H_B}=-\lambda,\qquad
 r_y^*\theta_L=\theta_{L_B}.
\]
Since $H_B$ is ample, $\lambda$ is an isogeny. The first identity
therefore proves that $\theta_H$ is an isogeny as well. Note that isogeny is a property that is preserved under base changes. Moreover, the well-definedness of $\alpha_d$ is explained in \eqref{eq:alpha-normalized-definition}. Thus, (2) is proved.

Extending
these maps in rational homomorphism spaces gives
\begin{equation}\label{eq:picard-expanded-polarization}
 \lambda=-\theta_{H_B},\qquad
 \alpha_d=\theta_H^{-1}\theta_L=\left((r_y^*)^{-1}\theta_{H_B}\right)^{-1}\left((r_y^*)^{-1}\theta_{H_L}\right)=-\lambda^{-1}\theta_{L_B}.
\end{equation}
By the definition of the Rosati involution and $\theta_{L_B}^\vee=\theta_{L_B}, \lambda^\vee=\lambda$, we have
\begin{equation}\label{eq:alpha_d is sefladjoint}
  \alpha_d^\dagger
 =\lambda^{-1}(-\lambda^{-1}\theta_{L_B})^\vee\lambda
 =-\lambda^{-1}\theta_{L_B}=\alpha_d. 
\end{equation}
By the ample/nef correspondence recalled after
\eqref{eq:ample is positive definite}, $\alpha_d$ is positive definite
when $L_B$ is ample and positive semidefinite when $L_B$ is nef.

For effective \(d\), equation
\eqref{eq:picard-expanded-effective-factors} gives an
effective \(L_B\), which is nef on an abelian variety. Consequently
\begin{equation}\label{eq:picard-expanded-semipositivity}
 d\in\Eff (Y)\Longrightarrow\alpha_d\geq0,
 \qquad
 d\in\bEff(Y)\Longrightarrow\alpha_d\geq0.
\end{equation}
The second implication follows from the first by linearity
and continuity of \eqref{eq:picard-expanded-polarization}.

If $d$ is a big class, then for any fixed ample class \(h\) and sufficiently small
\(\epsilon>0\), the class \(e=d-\epsilon h\) is effective.
Hence
\begin{equation}\label{eq:picard-expanded-big-positive}
 \alpha_d=\epsilon\alpha_h+\alpha_e>0.
\end{equation}
Equation~\eqref{eq:picard-expanded-big-positive} uses
\(\alpha_h>0\). Indeed, because $\mu$ is a finite morphism, by \eqref{eq:split of L}, if $H'$ is an ample divisor with numerical class $h$, then the corresponding $H'_B$ is still ample. Hence $\alpha_h>0$ by the ample/ positive-definite correspondence (see the discussion after \eqref{eq:alpha_d is sefladjoint}).
\end{proof}

\begin{remark}\label{rem:li-comparison}
The isogeny assertion also follows from \cite[Theorem~4.5(2)]{Li26}.
Moreover, \cite[Theorem~4.9]{Li26}
uses Galois averaging to obtain elements in $\Ima\theta_L$ similar to that in (1). However, \cite[Theorem~4.9]{Li26} does not give a single $\Qq$-linear section $s$ satisfying
\eqref{eq:picard-image} for every effective $L$. The present proof supplies
that simultaneous section needed below.
\end{remark}

\subsection{A lattice in the maximal subspace of \texorpdfstring{$\bMov(X/S)$}{the closed movable cone of X/S}}\label{subsec:lattice in W}
For a \(\mathbb Q\)-factorial klt Calabi-Yau fibration $(X,\De) \to S$, recall that in \eqref{eq:U} and \eqref{eq:vertical trivial divisor}, we set
\[
   U\coloneqq\Span_{\Rr}\{[E] \in N^1(X/S)_\Rr \mid E\text{ a prime divisor},\ f(E)\ne S\},
\] and
\[
 W\coloneqq\bMov(X/S)\cap(-\bMov(X/S)),\qquad W_0\coloneqq U\cap W.
\] In \eqref{eq:map to V_0}, set
\[
\pi_0:N^1(X/S)_{\Rr}\longrightarrow V_0\coloneqq N^1(X/S)_{\Rr}/W_0.
\] By Lemma~\ref{lem:vertical}, a rational polyhedral fundamental domain for $\bMov^e(X/S)/W_0$ lifts to one for $\bMov^e(X/S)$ under the action of either $\Gamma$ or $\Gamma(X/S,\De)$. Therefore, we can quotient $V=N^1(X/S)_\Rr$, $W$, $U$ and $\bMov(X/S)$ by $W_0$, and drop the subscript ``$(-)_0$'' for simplicity. In particular, we have 
\begin{equation}\label{eq:UcapV=0}
  U\cap W=0;
\end{equation} see Remark~\ref{rmk:reason to quotient further}.

Choose an $S$-ample Cartier divisor on the small $\Qq$-factorial model $X'$ as in the proof of
Lemma~\ref{lem:vertical} (see Lemma~\ref{lem:ample-stabilizer}), and denote its numerical image by $H$.
Its restriction to $Y$ is also denoted by $H$ when no confusion arises.
For a rational divisor $D=\sum a_iD_i$ on $Y$, put
\[
\overline D=\sum a_i\overline{D_i}
\] on $X'$, where $\overline{D_i}$ is the Zariski closure of the prime divisor $D_i$. Then $\overline{D_i}$ is $\Qq$-Cartier as $X'$ is $\Qq$-factorial. Define
\begin{equation}\label{eq:generic-closure-map}
 c:\Pic(Y)_{\Qq}\longrightarrow {V}_{\Qq}/U_{\Qq}, \qquad c([\mathcal O_Y(D)])\coloneqq[\overline D]\bmod U_{\Qq}
\end{equation} and
\begin{equation}\label{eq:Tt}
\mathcal T\coloneqq c(\Pic^0(Y)_{\Qq}).
\end{equation}
 If
$D-D'=\di _Y(h)$, then
$\overline D-\overline{D'}-\di _{X'}(h)$ is vertical,
so $c$ is well-defined. By \cite[Lemma~3.7]{Li26}, there exists a generic
restriction map
\[
 \res:V\longrightarrow N^1(Y)_{\Rr}, \qquad [D] \longmapsto [D_\eta]
\]
As $U\subset\Ker(\res)$, it further induces
\begin{equation}\label{eq:barres}
  \overline{\res}:V/U\longrightarrow N^1(Y)_{\Rr}.
\end{equation}
By Theorem~\ref{thm:picard}, $c\circ s$ is a section
of $\overline{\res}$.

By Lemma~\ref{lem:extend}, let $B_1\leq B(K)$ be the finite-index subgroup of $B(K)$ whose elements extend to $\PsAut(X/S,\De)$ and fix $U$. Under the natural group homomorphism
\[
\rho: \PsAut(X/S) \longrightarrow \GL(N^1(X/S)_\Qq),
\] let 
\begin{equation}\label{eq:T}
T \coloneqq \rho(B_1)\subset\Gamma
\end{equation} be the
numerical image of $B_1$. The group $T$ is abelian as $B$ is an abelian variety.
As in \eqref{eq:p-V/W=Q},  let 
\[
p:V\longrightarrow V/W
\] be the quotient map, and 
put 
\begin{equation}\label{eq:Q}
  Q\coloneqq V/W.
\end{equation}
This $Q$ will be compatible with the notation in Definition~\ref{def:translation-presentation} after the geometric realization. Let
\begin{equation}\label{eq:T_0}
 \Kern\coloneqq\Ker(\Gamma\longrightarrow\GL(Q)),\qquad
 T_0\coloneqq T\cap \Kern,\qquad T_{0,\Qq}\coloneqq T_0\otimes\Qq.
\end{equation}

Define the evaluation map
\begin{equation}\label{eq:evaluation-map}
 e_H:T\longrightarrow\mathcal T,\qquad
 e_H(t)\coloneqq (t(H)-H)\bmod U\in V_\Qq/U_\Qq.
\end{equation}
We claim that $e_H(t)\in \mathcal T$. Choose $b\in B_1$
whose numerical action is $t=t_b$, where $t_b=\rho(b)$. Writing $H_Y$ for the restriction
of $H$ to the generic fiber, we have
\begin{equation}\label{eq:land-in-Pic^0Y}
 (t_b)_*H_Y-H_Y=\theta_{H_Y}(b)\in\Pic^0(Y)
\end{equation} by \eqref{eq:theta-map-definition}.
Taking the Zariski closure $\overline{\theta_{H_Y}(b)}$, we have  
\[
\overline{\theta_{H_Y}(b)} = t(H)-H \bmod U_{\Qq}.
\] Therefore,
\[
 e_H(t_b)=c\bigl(\theta_{H_Y}(b)\bigr)\in
 c\bigl(\Pic^0(Y)_{\Qq}\bigr)=\mathcal T.
\]
In particular, this expression is independent of the choice of
$b$ inducing $t$.

Moreover, $T$ acts trivially on $\mathcal T$, since the
connected group $B$ acts trivially on $\Pic^0(Y)$ by \eqref{eq:connected-picard-invariance}. Consequently, for $t_1,t_2\in T$, we have
\begin{equation}\label{eq:group law of e_H}
\begin{aligned}
 e_H(t_1t_2)
 &=t_1\bigl(t_2(H)-H\bigr)+t_1(H)-H \bmod U\\
 &=e_H(t_2)+e_H(t_1).
\end{aligned}
\end{equation}
Thus $e_H$ is a homomorphism from $T$. We use the same notation
for its $\Qq$- and $\Rr$-linear extensions. In particular,
\[
 e_H(t\otimes a)=a\bigl((t(H)-H)\bmod U\bigr)
 \qquad(t\in T,\ a\in\Qq).
\]
Set
\begin{equation}\label{eq:Tt_0}
  \mathcal T_0\coloneqq e_H(T_{0,\Qq})\subset\mathcal T.
\end{equation}
Thus $T_{0,\Qq}$ is the rationalization of the group $T_0$,
whereas $\mathcal T_0$ is its image in $V_\Qq/U_\Qq$.
Geometrically, each $t\in T$ acts on the affine subspace
$(H\bmod U)+\mathcal T\subset V/U$ by translation:
\[
 t\bigl((H\bmod U)+v\bigr)
 =(H\bmod U)+v+e_H(t)
 \qquad(v\in\mathcal T).
\]
Hence $e_H(t)$ is the translation vector of this action.

\begin{lemma}\label{lem:translation}
Under the above notation, the group $T$ is a free abelian group of finite rank.
The rational extension of evaluation induces isomorphisms
\[
 e_H:T\otimes\Qq\xrightarrow{\sim}\mathcal T,\qquad
 e_H:T_{0,\Qq}\xrightarrow{\sim}\mathcal T_0.
\]
Reduction modulo $U$ also induces an isomorphism
\[
 W_\Qq\xrightarrow{\sim}\mathcal T_0,\qquad w\longmapsto w\bmod U.
\]
In particular, $\{t(H)-H\mid t\in T_0\}$ is a full lattice in $W$.
\end{lemma}

\begin{proof}
\noindent Step 1. The filtration and nilpotence.

By the above discussion, we have the exact sequence
\begin{equation}\label{eq:ker=c}
0\longrightarrow\mathcal T\longrightarrow {V}_{\Qq}/U_{\Qq}
   \xrightarrow{\overline{\res}}N^1(Y)_{\Qq}\longrightarrow0.
\end{equation}
Indeed, the surjectivity follows by taking the Zariski closure of generic divisors. A numerically
trivial generic line bundle lies in $\Pic^0(Y)_{\Qq}$ by Lemma~\ref{lem:numerical-algebraic}.
Thus the kernel is exactly $\mathcal T$.

Consider the filtration
\begin{equation}\label{eq:translation-filtration}
 0\subset U\subset\Ker(\res)\subset {V}.
\end{equation}
We claim that the action of $T$ on each
successive quotient of \eqref{eq:translation-filtration}
is the identity. Indeed, by writing a divisor as the difference of two ample divisors, we see that $T$ acts trivially on $N^1(Y)$ by \eqref{eq:land-in-Pic^0Y}. Since \({V}/\Ker(\res) \simeq N^1(Y)\), $T$ acts  trivially on \({V}/\Ker(\res)\). By
\eqref{eq:connected-picard-invariance}, $B$ acts trivially on $\Pic^0(Y)$, thus $T$ acts trivially on $\Ker(\res)/U$. Finally, by the construction of $B_1$, we see that $T$ acts trivially on $U$.

For \(t\in T\), set \[A_t \coloneqq t-I \in \End(V_\Qq).\] 
The above implies that \(A_t\) lowers the filtration, that is,
\begin{equation}\label{eq:translation-lowers-filtration}
 A_tV\subset\Ker(\res),\qquad
 A_t(\Ker(\res))\subset U,\qquad A_tU=0.
\end{equation}
Applying \eqref{eq:translation-lowers-filtration} three times,
we have
\begin{equation}\label{eq:translation-mixed-nilpotence}
 A_tA_{t'}A_{t''}=0\quad(t,t',t''\in T),
 \qquad A_t^3=0.
\end{equation}
Thus every \(t\in T\) is unipotent, meaning \(t-I\) is nilpotent.
Because \(W\) is invariant under the action of $\PsAut(X/S)$, we have
\(
A_tW\subseteq W
\). As $W \subset \Ker(\res)$, this implies
\begin{equation}\label{eq:translation-fixes-lineality}
 A_tW\subset U\cap W=0,\qquad t|_W=I.
\end{equation}

\medskip
\noindent Step 2. Evaluation embeds $T$ as a lattice.

By \eqref{eq:group law of e_H}, evaluation
$e_H:T\to\mathcal T$ is a homomorphism. We show that it is
injective and that its image is a lattice spanning $\mathcal T$
over $\Qq$.

By \eqref{eq:picard-galois-point-lift}, $\theta_H: B(K)\otimes\Qq \to P(K)\otimes\Qq$
is surjective. Since $B(K)/B_1$ is a finite group, $B_1\otimes\Qq=B(K)\otimes\Qq$. By \eqref{eq:evaluation-map}, we have $c(\theta_H(B_1))=e_H(T)$. Hence,
\[
 \Span_{\Qq}e_H(T)=\mathcal T.
\]
This proves surjectivity; we now prove injectivity.

If \(e_H(t)=0\), then \(\delta=A_t(H)\in U\) by \eqref{eq:evaluation-map}.
By \eqref{eq:translation-lowers-filtration},
\(A_t\delta=0\), so
\begin{equation}\label{eq:translation-linear-orbit}
 t^n(H)=(A_t+I)^n(H)=H+n\delta\in {\bMov(X/S)}\qquad(n\in\Zz ).
\end{equation}
Note that $H \in \bMov(X/S)$ and thus $t^n(H) \in \bMov(X/S)$ for any $n\in \Zz$.
By \eqref{eq:translation-linear-orbit}, we have
\begin{equation}\label{eq:translation-two-limits}
 \lim_{n\to+\infty}n^{-1}t^n(H)=\delta\in {\bMov(X/S)},\qquad
 \lim_{n\to+\infty}n^{-1}t^{-n}(H)=-\delta\in {\bMov(X/S)}.
\end{equation}
Thus, we have \(\delta\in U\cap W\) which implies $\delta=0$ as $U\cap W=0$. In other words, we have \[t(H)=H.\]
By Lemma~\ref{lem:ample-stabilizer}, $t$ has finite order, while
\eqref{eq:translation-mixed-nilpotence} makes it unipotent.
Thus $t=I$ by Lemma~\ref{lem:compact-stabilizer}(3).
Hence \(e_H\) is injective.

 The above completes the proof that 
\begin{equation}\label{eq:e_H}
e_H: T \otimes \Qq \longrightarrow \Tt
\end{equation} is an isomorphism.
Since $H$ is the numerical class of a Cartier divisor, $e_H(T)$ lies in
the image of the Weil lattice in $V/U$. As $U$ is rational, this image
is a lattice. Thus $e_H$ embeds $T$ into a free abelian group of finite
rank, so $T$ is itself free abelian of finite rank.

\medskip
\noindent Step 3. A full lattice in $W$.

First, $t\in T_0$ implies
$(t-I)H\in W$ by \eqref{eq:T_0}.

Conversely, for \(D\in W_{\Qq }\), by Step 2, there exist \(m>0\) and \(t\in T\) such that $e_H(t)=m(D\bmod U)\in V/U$, that is,
\begin{equation}\label{eq:translation-lineality-lift}
\delta-mD\in U \quad \text{for}  \quad \delta\coloneqq A_t(H) = t(H)-H \in V
\end{equation}
By \eqref{eq:translation-fixes-lineality}, $t$ fixes $D$, and by
\eqref{eq:translation-lowers-filtration}, $t$ fixes $U$ pointwise. Thus
\eqref{eq:translation-lineality-lift} gives \(t\delta=\delta\).
The calculation in \eqref{eq:translation-linear-orbit}
and \eqref{eq:translation-two-limits} applies again and gives
\(\delta\in W\). Therefore
\begin{equation}\label{eq:translation-lineality-exact-lift}
 \delta-mD\in U\cap W=0,\qquad \delta=mD.
\end{equation}
We claim that $t\in T_0$. 
For \(p: V \to Q={V}/W\), equation
\eqref{eq:translation-lineality-exact-lift} implies that
the induced $\bar t$ fixes $p(H)=H+W\in Q$, since
$p(t(H))-p(H)=p(\delta)=0$. The class $H$ lies in $\Int {\bMov(X/S)}$,
so $p(H)$ lies in the interior of the nondegenerate cone $p({\bMov(X/S)})$.
The rationality of $W$ gives a $\Gamma$-invariant quotient lattice in $Q$.
Hence, by Lemma~\ref{lem:compact-stabilizer}(2), $\bar t$ has finite order. Equation~\eqref{eq:translation-mixed-nilpotence} implies
\((\bar t-I)^3=0\). By Lemma~\ref{lem:compact-stabilizer}(3), we have $\bar t=I$. Thus \(t\in T_0=T\cap \Kern\), as required.

Putting the above discussion together, we have
\[
\Span_{\Qq}\{(t-I)H\mid t\in T_0\}=W_{\Qq}.
\]
Restricting the isomorphism \eqref{eq:e_H} gives
\[
 e_H:T_{0,\Qq}\xrightarrow{\sim}\mathcal T_0.
\]
The preceding spanning equality and $U\cap W=0$ show that reduction
modulo $U$ gives an isomorphism $W_\Qq\xrightarrow{\sim}\mathcal T_0$.
Moreover, $\{(t-I)H \mid t\in T_0\}$ forms a full lattice in $W$.
\end{proof}

For $d=[L]_{\rm num}\in N^1(Y)_{\Qq}$, the operator
$\alpha_d=\theta_H^{-1}\theta_L \in \End^0_K(B)$ is well-defined by Theorem~\ref{thm:picard}(2).
Define the map
\begin{equation}\label{eq:module-quotient-map}
 q_H:B(K)\otimes\Qq\longrightarrow\mathcal T,\qquad
 q_H(b)\coloneqq c(\theta_H(b)).
\end{equation}
By Lemma~\ref{lem:translation}, $q_H$ is surjective.

We claim that $q_H$ induces an action of $\alpha_d$ on $\Tt$ by
\begin{equation}\label{eq:module-induced-action}
 \alpha_d^{\mathcal T}(x)\coloneqq q_H(\alpha_db)=c(\theta_L(b))
 \quad\text{for any }b\text{ with }q_H(b)=x \in \Tt.
\end{equation}
In other words, we need to show that the above is independent of
the lift $b$. Suppose $q_H(b)=0$.
Choose $n>0$ so that $nb$ is represented by an actual point
$\beta\in B_1(K)$. Then
\[e_H(t_\beta)=q_H(\beta)=nq_H(b)=0.\]
Injectivity in Lemma~\ref{lem:translation} implies $t_\beta=I_{V} \in \GL(V)$.
If $D$ is a $\Qq$-Cartier divisor on $X/S$ such that $D|_Y=L$, then we have
\[
 n c(\theta_L(b))=c(\theta_L(\beta))
                  =(t_\beta-I)(D)=0 \bmod U.
\]
As $\alpha_d$ is a $\Qq$-linear map, this shows that 
\eqref{eq:module-induced-action} is independent of the lift $b$. 

We henceforth use $\alpha_d$ for the induced operator
on $\mathcal T$ as well.

Let \(\mathcal A\) be the \(\mathbb Q\)-subalgebra of \(\operatorname{End}^0_K(B)\) generated by the identity \(I\) and the operators \(\alpha_d\) for $d \in N^1(Y)_\Qq$. Explicitly, its elements are finite rational linear combinations of \(I\) and products \(\alpha_{d_1}\cdots\alpha_{d_m}\) where $d_j\in N^1(Y)_\Qq$, with multiplication given by composition. By \eqref{eq:alpha_d is sefladjoint}, $\alpha_d$ is Rosati self-adjoint, that is, $\alpha_d^\dagger=\alpha_d$. Since the Rosati involution reverses products, we have
\[
(\alpha_{d_1}\cdots\alpha_{d_m})^\dagger
=\alpha_{d_m}\cdots\alpha_{d_1}\in\mathcal A.
\]
Thus \(\mathcal A\) is stable under \(\dagger\), although its elements need not all be self-adjoint.

The action in \eqref{eq:module-induced-action} extends to the action of \(\mathcal A\) on \(\mathcal T\) through compositions and linear extensions.
In the following, we use this algebra to construct a single bilinear form compatible with all the operators \(\alpha_d\). We retain the previous notation and assumptions. Recall that in \eqref{eq:T_0} and \eqref{eq:Tt_0}, we set
\[
 \Kern=\Ker(\Gamma\longrightarrow\GL(Q)),\qquad
 T_0= T\cap \Kern,\qquad T_{0,\Qq}=T_0\otimes\Qq,\qquad
 \mathcal T_0=e_H(T_{0,\Qq})\subset\mathcal T.
\]

\begin{lemma}[Direct sum decomposition and bilinear form]\label{lem:module}
The operators $\alpha_d$ preserve $\mathcal T_0$.
There exists a rational positive definite symmetric bilinear form $g$
on $\mathcal T$ satisfying
\begin{equation}\label{eq:adjoint under g}
   g(ax,y)=g(x,a^\dagger y)\quad(a\in\mathcal A,\quad x,y\in \Tt).
\end{equation}

For every such form $g$, define
\[
 \mathcal T_0^{\perp_g}\coloneqq
 \{v\in\mathcal T\mid g(v,z)=0\text{ for all }z\in\mathcal T_0\} \quad \text{and}
 \quad b_{d,g}(v,w)\coloneqq g(\alpha_dv,w) \quad (v, w \in \Tt).
\]
Then 
\begin{equation}\label{eq:decomp Tt_0}
  \mathcal T=\mathcal T_0\oplus\mathcal T_0^{\perp_g}
\end{equation} is a rational decomposition such that each summand is invariant under the action of $\Aa$. Moreover, $b_{d,g}$ is a symmetric positive definite (resp. semidefinite) bilinear form for big (resp. pseudoeffective) $d$.
\end{lemma}

\begin{proof}
Let $x\in\mathcal T_0$. By Lemma~\ref{lem:translation}, there exist $m\in \Zz_{>0}$ and
elements $t\in T_0$, $s\in T$ such that
\[
e_H(t)=mx \quad \text{and} \quad e_H(s)=m\alpha_dx.
\]
For a rational divisor class $D$ with $\res(D)=[L]_{\rm num}=d$, put
\begin{equation}\label{eq:translation-operator-evaluation}
 v \coloneqq (t-I)(D)\in W,\qquad\delta \coloneqq (s-I)(H),\qquad\delta-v\in U.
\end{equation}
Indeed $t\in T_0$ gives the first inclusion by Lemma~\ref{lem:translation}.
Choose $\beta\in B_1$ whose numerical action is $t$, so that
$e_H(t)=q_H(\beta)$. By \eqref{eq:module-induced-action},
\begin{equation}\label{eq:action on x}
 \delta\bmod U=e_H(s)=m\alpha_dx=\alpha_de_H(t)
 =c(\theta_L(\beta))=v\bmod U.
\end{equation}
Thus $\delta-v\in U$.

The element $s$ fixes both $W$ and $U$, so $s(\delta)=\delta$.
Applying \eqref{eq:translation-two-limits} to $s^n(H)=H+n\delta$
shows $\delta\in W$. Hence, we have $\delta-v \in W \cap U=0$ which implies that $\delta=v \in W$.
Therefore, the induced $\bar s$ on $V/W$ fixes the interior point $p(H)$ of $\bMov(X/S)/W$ and is
unipotent by \eqref{eq:translation-mixed-nilpotence}. By Lemma~\ref{lem:compact-stabilizer}(2)--(3), $\bar s$ is the identity in $\GL(V/W)$. Thus $s\in T_0$ by Lemma~\ref{lem:translation}, and
\[\alpha_dx=m^{-1}e_H(s)\in\mathcal T_0.\]

Next, we construct a compatible bilinear form over $\Qq$.

For $a, b \in \Aa \subset \End_K^0(B)$, put
\begin{equation}\label{eq:module-trace-form}
 (a,b)_{\mathcal A}\coloneqq\Tr (a^\dagger b).
\end{equation} 
This is a positive definite bilinear form; see \eqref{eq:rosati-trace-positivity}. Consequently, for $a, x, y \in \Aa$, 
\[
 (ax,y)_{\mathcal A}
 =\Tr ((ax)^\dagger y)
 =\Tr (x^\dagger a^\dagger y)
 =(x,a^\dagger y)_{\mathcal A}.
\]
To prove symmetry, recall from Section~\ref{subsec:abelian-background} that
the rational trace of $a\in\End^0_K(B)$ is
\[
 \Tr(a)=\operatorname{tr}_{\Qq_\ell}(a\mid V_\ell B).
\]
Let $e_\ell:V_\ell B\times V_\ell B^\vee\to\Qq_\ell(1)$ be the Weil
pairing, and put $e_\lambda(v,w)=e_\ell(v,\lambda w)$. This pairing is
nondegenerate since $\lambda$ is an isogeny. By functoriality of the
Weil pairing and the identity $a^\vee\lambda=\lambda a^\dagger$, we have
\[
 e_\lambda(av,w)=e_\ell(v,a^\vee\lambda w)=e_\lambda(v,a^\dagger w)
 \qquad (v,w\in V_\ell B)
\]
(see \cite[Part~I, \S\S~13--14]{Milne}). Choose bases of $V_\ell B$ and
of the one-dimensional space $\Qq_\ell(1)$. Let $M_a$ be the matrix of
$a$ on $V_\ell B$ and let $\Omega$ be the matrix of $e_\lambda$. Then
\[
M_a^{\mathsf T}\Omega=\Omega M_{a^\dagger},
\qquad
M_{a^\dagger}=\Omega^{-1}M_a^{\mathsf T}\Omega.
\]
Therefore, we have
\[
\operatorname{Tr}(a^\dagger)
=\operatorname{tr}(M_{a^\dagger})
=\operatorname{tr}(M_a^{\mathsf T})
=\operatorname{tr}(M_a)
=\operatorname{Tr}(a).
\] Consequently,
\begin{equation}\label{eq:symmetry_A}
  \begin{aligned}
(a,b)_{\mathcal A}
&=\operatorname{Tr}(a^\dagger b)\\
&=\operatorname{Tr}\bigl((a^\dagger b)^\dagger\bigr)\\
&=\operatorname{Tr}(b^\dagger a)
=(b,a)_{\mathcal A}.
\end{aligned}
\end{equation}

Thus $(\,\cdot\,,\,\cdot\,)_{\mathcal A}$ is a rational symmetric
positive definite bilinear form on $\mathcal A$. We first use it to construct one such form on $\mathcal T$.
The following construction follows the argument of
\cite[Proposition~8.10]{MilneShimura}.

By Lemma~\ref{lem:translation}, $\mathcal T$ has finite dimension over
$\Qq$. Choose a $\Qq$-basis $x_1,\ldots,x_N$ and define
\[
 \pi:\mathcal A^N\longrightarrow\mathcal T,\qquad
 \pi(a_1,\ldots,a_N)\coloneqq\sum_i a_ix_i,
\] where $a_ix_i$ is the action of $a_i$ on $x_i$ in \eqref{eq:module-induced-action}

For $q_i\in \Qq$, since the identity $I\in\mathcal A$,  a vector $\sum_i q_ix_i \in \Tt$ is the image of
$(q_1I,\ldots,q_NI)$. Thus $\pi$ is surjective.
Moreover, for $c, a_i\in \Aa$, we have 
\begin{equation}\label{eq:Aa-linear}
  \pi(ca_1,\ldots,ca_N)=c\pi(a_1,\ldots,a_N).
\end{equation}
Hence, $J\coloneqq\Ker\pi$ is a left $\mathcal A$-submodule.
Equip $\mathcal A^N$ with
\[
 \langle v,z\rangle\coloneqq\sum_i\Tr (v_i^\dagger z_i),
\] where $v=(v_1, \ldots, v_N)$ and $z=(z_1, \ldots, z_N)$.
It is a symmetric positive definite bilinear form by the previous discussion. Define
\[J^\perp \coloneqq \{v\mid\langle v,z\rangle=0\text{ for every }z\in J\}.\]
Then
\begin{equation}\label{eq:invariant-orthogonal-complement}
 \langle av,z\rangle
 =\sum_i\Tr (v_i^\dagger a^\dagger z_i)
 =\langle v,a^\dagger z\rangle=0
 \quad(v\in J^\perp,\ z\in J).
\end{equation}
In \eqref{eq:invariant-orthogonal-complement}, $a^\dagger z\in J$
because $\mathcal A$ is stable under $\dagger$.
Thus $J^\perp$ is $\Aa$-invariant. The positive definiteness of the bilinear form gives the direct sum decomposition
$\mathcal A^N=J\oplus J^\perp$. Moreover, both summands $J$ and $J^\perp$ are rational as $\pi$ and $\la \cdot, \cdot \ra$ are rational.
The restriction $\pi|_{J^\perp}: J^\perp \to \Tt$ is an isomorphism by construction.
Let $j=(\pi|_{J^\perp})^{-1}$ and define
\[
 g_*(x,y)\coloneqq\langle j(x),j(y)\rangle\quad(x,y\in\Tt).
\]
Then $g_*$ is a rational 
positive definite symmetric bilinear form. By \eqref{eq:Aa-linear}, we have
\[
 g_*(ax,y)=\langle aj(x),j(y)\rangle
 =\langle j(x),a^\dagger j(y)\rangle
 =g_*(x,a^\dagger y).
\]
This proves the existence of a form satisfying
\eqref{eq:adjoint under g}.

We now let $g$ be any rational symmetric positive definite bilinear
form on $\mathcal T$ satisfying \eqref{eq:adjoint under g}; it need
not be the form $g_*$ constructed above. The remaining argument uses
only these properties of $g$.
For $v\in\mathcal T_0^{\perp_g}$, $z\in\mathcal T_0$, and
$a\in\mathcal A$, we have
\[
 g(av,z)=g(v,a^\dagger z)=0,
\]
because $\mathcal T_0$ is $\mathcal A$-invariant and
$a^\dagger\in\mathcal A$. Hence $\mathcal T_0^{\perp_g}$ is
$\mathcal A$-invariant. Positive definiteness of $g$ gives the direct sum decomposition 
$\mathcal T=\mathcal T_0\oplus\mathcal T_0^{\perp_g}$. Moreover, $\Tt_0^{\perp_g}$ is rational because $\Tt_0$ is a rational subspace and $g$ is a rational bilinear form. Moreover, $\alpha_d^\dagger=\alpha_d$ gives
\[
 b_{d,g}(v,w)=g(\alpha_dv,w)=g(v,\alpha_dw)
 =g(\alpha_dw,v)=b_{d,g}(w,v) \qquad (w, v\in \Tt),
\]
so $b_{d,g}$ is symmetric.

For positivity, let $\alpha\in\mathcal A_{\Rr}$ satisfy
$\alpha=\alpha^\dagger\geq0$. By \eqref{eq:in the generated subalge} and \eqref{eq:relation of s}, there exists a polynomial $p(t) \in \Rr[t]$ such that
\begin{equation}\label{eq:positive-operator-square-root}
 \alpha=p(\alpha)^\dagger p(\alpha)=p(\alpha)^2
 \quad\text{in }\mathcal A_{\Rr}.
\end{equation}
For $\alpha=\alpha_d$, it follows that
\begin{equation}\label{eq: g positive}
 b_{d,g}(v,v)=g(\alpha v,v)=g(p(\alpha)v,p(\alpha)v)\geq0.
\end{equation}
If $\alpha>0$, then it is invertible in the finite-dimensional subalgebra $\Aa_\Rr$. By \eqref{eq:positive-operator-square-root}, $p(\alpha)$
is invertible with \[p(\alpha)^{-1}=\alpha^{-1}p(\alpha)=p(\alpha)\alpha^{-1}.\]
Thus \eqref{eq: g positive} is strictly positive for $v\ne0$.
By Theorem~\ref{thm:picard}(3), $\alpha=\alpha_d$ is positive definite (resp. semidefinite) for big (resp. pseudoeffective) $d$. Therefore, the same claim holds for $b_{d,g}$ as well.
\end{proof}

\subsection{Geometric realizations of polarized translation presentations}\label{subsec:geometric realization}
The discussion in previous sections leads to geometric realizations of polarized translation presentations for movable and effective cones. 

For a \(\mathbb Q\)-factorial klt Calabi-Yau fibration $(X,\De) \to S$, we retain the assumptions and notation in Section \ref{subsec:lattice in W}. In particular, we quotient 
\[
V=N^1(X/S)_\Rr, \quad W, \quad U, \quad M=\bMov(X/S) \quad \text{and} \quad \bMov^e(X/S)
\]by $W_0$, and use the same notation for the quotient spaces for simplicity. Note that \[p: V \longrightarrow Q=V/W\] denotes the quotient map. As before, let \(\Gamma\) be the image of the group homomorphism \[\rho: \PsAut(X/S) \longrightarrow \GL(N^1(X/S)_\Qq),\] and let \[\Gamma(X/S,\De) =\rho(\PsAut(X/S,\De)).\] We also retain the notation used in Definition~\ref{def:translation-presentation} for polarized translation presentations.

By Lemma~\ref{lem:translation}, for an ample divisor class $H$, we have
\[
 e_H:T_{0,\Qq}\xrightarrow{\sim}\mathcal T_0,\qquad
 W_\Qq\xrightarrow[\ w\mapsto w\bmod U\ ]{\sim}\mathcal T_0,
\] and $\{t(H)-H\mid t\in T_0\}$ is a full lattice in $W$. Hence, $T_0\subset T$ is a free abelian group of rank $r=\dim W$.

\begin{theorem}[Geometric realizations for movable cones]\label{thm:fibers}
  Let $(X,\De) \to S$ be a \(\mathbb Q\)-factorial klt Calabi-Yau fibration. Under the above notation and convention, 
after choosing a basis \(T_0\simeq\Zz ^r\), there exists a
rational linear isomorphism
\begin{equation}\label{eq:effective-fibers-coordinate-choice}
 {N^1(X/S)_\Rr}\simeq\Rr ^r\oplus Q \quad {with} \quad
 W\simeq\Rr ^r\oplus\{0\},\qquad p(w,q)=q.
\end{equation}
There exists a rational linear map
\(B:Q\to\Sym _r(\Rr )\) to the space of symmetric $(r \times r)$-matrices such that
\begin{gather}
 B(q)\geq0\quad(q\in p({\bMov(X/S)})),\qquad
 B(q)>0\quad(q\in\Int p({\bMov(X/S)})),
 \label{eq:matrix-positive}\\
 t_n(w,q)=(w+B(q)n,q)\quad(n\in\Zz ^r\simeq T_0),
 \label{eq:tzero}\\
 {\bMov^e(X/S)}=\{(w,q)\mid q\in p({\bMov^e(X/S)}),\ w\in\Ima B(q)\}.
 \label{eq:effective-fibers}
\end{gather}

Moreover, $T_0$ has finite index in $\Kern=\Ker(\Gamma \to \GL(Q))$. There exists a finite index subgroup of $T_0$ which is normal in $\Kern$. 
Replacing $T_0$ by this subgroup, the above construction gives a polarized translation presentation for the cone $\mathcal C_B(p(\bMov^e(X/S)))=\bMov^e(X/S)$ and group $\Gamma$.

The above assertions also hold with $\Gamma$ replaced by $\Gamma(X/S,\De)$.
\end{theorem}
\begin{proof}
  The proof of the assertions for $\Gamma(X/S,\De)$ is the same as that for $\Gamma$. Hence, we only prove the assertions for $\Gamma$ and explain in Remark~\ref{rmk:same for Gamma and Gamma(X,De)} the intrinsic reason why the same proof works for $\Gamma(X/S,\De)$.

\noindent Step 1. Direct sum decomposition of $N^1(X/S)$.

By Theorem~\ref{thm:picard}, 
\[c\circ s: N^1(Y)_\Rr \longrightarrow \Pic(Y)_\Rr \longrightarrow V/U\] is a section of
\[\overline{\res}: V/U \longrightarrow N^1(Y)_\Rr;\] see \eqref{eq:barres}.

Let $D\in V_\Qq$ and choose a rational divisor on $X$
representing it, denoted by $B$. The horizontal closure
$\overline{\res(B)}=\overline{B|_Y}$ differs from $B$ by a vertical divisor, so
$[\overline{B|_Y}]=D \in V/ U$. Define
\begin{equation}\label{eq:tau}
 \tau(D)\coloneqq D-c(s(\res(D)))
 \in c(\Pic^0(Y)_\Qq)=\mathcal T\subset V/U.
\end{equation}
It lies in $\mathcal T$ because $\overline\res(D-c(s(\res(D))))=0$ as
$c\circ s$ is a section of $\overline{\res}$.

Fix the positive definite rational bilinear form \(g\) supplied by Lemma~\ref{lem:module}. The decomposition
\begin{equation}\label{eq:decomp Tt_0 perp}
\mathcal T=\mathcal T_0\oplus\mathcal T_0^{\perp_g}
\end{equation}
defines a rational linear projection
\[
\operatorname{pr}_0:\mathcal T\longrightarrow\mathcal T_0,
\qquad
v_0+v_\perp\longmapsto v_0,
\]
where \(v_0\in\mathcal T_0\) and \(v_\perp\in\mathcal T_0^{\perp_g}\). Since both summands are preserved by every \(\alpha_d\) (see Lemma~\ref{lem:module}), this projection satisfies
\[
\operatorname{pr}_0\circ\alpha_d
=\alpha_d\circ\operatorname{pr}_0.
\]

Let
\[
 \pi_U:V\longrightarrow V/U,\qquad D\longmapsto D\bmod U
\]
be the quotient map. The definition of $\tau$ above means
\[
 \tau(D)=\pi_U(D)-c(s(\res(D))).
\]
By Lemma~\ref{lem:translation}, the restriction
$\pi_U|_W:W\to(\mathcal T_0)_\Rr$ is an isomorphism as 
its kernel is $W\cap U=0$. After extending $\tau$ and
$\pr_0$ linearly to $\Rr$, define
\begin{equation}\label{eq:coordinate-projection-explicit}
 \omega \coloneqq (\pi_U|_W)^{-1}\circ\pr_0\circ\tau:V\longrightarrow (\Tt)_\Rr \longrightarrow (\Tt_0)_\Rr \longrightarrow W.
\end{equation}
For $D\in W = \bMov(X/S) \cap (-\bMov(X/S))$, we have $\res(D)=0$ and $\omega(D)=D$.
Thus 
\begin{equation}\label{eq:direct sum of N^1}
  V=W\oplus\Ker\omega,
\end{equation} and \[p|_{\Ker\omega}: \Ker\omega \longrightarrow V/W=Q\] identifies
$\Ker\omega$ with $Q$, as required in
\eqref{eq:effective-fibers-coordinate-choice}. Since $\omega(U)=0$, we have $U \subset \Ker \omega$.

For $D\in V_\Qq$, let $L$ be the restriction to $Y$ of a rational
divisor representing $D$, and put \[d=\res(D)=[L]_{\rm num}.\]
For $t_x\in T_0$, the tensor $t_x\otimes1$ lies in $T_{0,\Qq}$;
write $x=e_H(t_x\otimes1)\in\mathcal T_0$ for its image.
Choose $\beta\in B_1$ whose numerical action is $t_x$.
Then $x=c(\theta_H(\beta))$. For $\alpha_d = \theta_H^{-1} \theta_L$, 
by \eqref{eq:module-induced-action}, we have
\begin{equation}\label{eq:translation-displacement}
\begin{aligned}
 \alpha_dx
 &=c(\theta_H(\alpha_d\beta))\\
 &=c(\theta_L(\beta))=\bigl((t_x-I)(D)\bigr)\bmod U.
\end{aligned}
\end{equation}

\medskip
\noindent Step 2. Construction of a family of symmetric bilinear forms.

Choose a basis $t_1,\ldots,t_r$ of the lattice $T_0$.
The tensors $t_i\otimes1$ form a basis of $T_{0,\Qq}$, their images
$e_H(t_i)$ form a basis of $\mathcal T_0$, and the corresponding
vectors $(t_i-I)H$ form a basis of $W_\Qq$.
Under these bases,
let $G$ be the matrix of the positive definite symmetric bilinear form $g$ of Lemma~\ref{lem:module}
restricted to $\mathcal T_0$.
If $A_d$ is the matrix of $\alpha_d|_{\mathcal T_0}$, then
\[
g(\alpha_dx,y)=g(x,\alpha_d^\dagger y) \quad \text{and} \quad b_{d,g}(u,u)=g(\alpha_du,u)\geq0
 \quad(d\text{ pseudoeffective})
\] implies that
\begin{equation}\label{eq:symmetric-positive-matrix}
 GA_d=A_d^{\mathsf T}G=(GA_d)^{\mathsf T},\qquad
 u^{\mathsf T}GA_du=g(\alpha_du,u)\geq0
 \quad(d\text{ pseudoeffective}).
\end{equation}
Indeed, we have $g(u,v)=u^{\mathsf T}Gv$ and $G^{\mathsf T}=G$.
As $\alpha_d=\alpha_d^\dagger$, we have 
$u^{\mathsf T}A_d^{\mathsf T}Gv=u^{\mathsf T}GA_dv$ for all $u,v$,
so the first equation follows. 

Put
\[
 w_i=(t_i-I)H\in W_\Qq,\qquad x_i=e_H(t_i)\in\mathcal T_0.
\]
The quotient map $\pi_U$ sends $w_i$ to $x_i$. Consequently,
if
\[
 \pr_0(\tau(D))=\sum_{i=1}^r a_i(D)x_i,
\]
then \eqref{eq:coordinate-projection-explicit} gives
\begin{equation}\label{eq:coordinate of w}
  \omega(D)=\sum_{i=1}^r a_i(D)w_i.
\end{equation}
Thus these two vectors have the same coordinate column
$a(D)=(a_1(D),\ldots,a_r(D))^{\mathsf T}$ in the corresponding
bases. Write \[w_{\rm old}(D)=a(D)\] and choose the new coordinate
\begin{equation}\label{eq:coordinate-change}
 w(D)=Ga(D).
\end{equation}
This is a rational invertible coordinate change because $G$ is
rational and positive definite. In the matrix formulas below, we
represent elements of $\mathcal T_0$ by their coordinate columns
in the basis $x_i$; with this convention,
$w(D)=G\pr_0(\tau(D))$.

The purpose of multiplying by $G$ is to make the translation
matrices symmetric. In the old coordinates, the displacement of
$t_x$ is $A_dx$ by \eqref{eq:translation-displacement}; in the new
coordinates it is $GA_dx$. Although $A_d$ need not be symmetric,
\eqref{eq:symmetric-positive-matrix} gives
\[
 (GA_d)^{\mathsf T}=GA_d.
\]
For $q\in N^1(X/S)/W$, we set \[B(q)\coloneqq GA_{\res(q)},\] where we write $\res(q)=q|_Y$ by abuse of notation. This gives a matrix family
\[
B: Q=N^1(X/S)/W \longrightarrow \Sym _r(\Rr ), \quad q \longmapsto B(q)
\] which is
rational linear and symmetric.
For $q\in p({\bMov(X/S)})$, $\res(q)$ is pseudoeffective, and 
for $q\in\Int p({\bMov(X/S)})$, $\res(q)$ is big.
Therefore, by \eqref{eq:symmetric-positive-matrix}, we have
\eqref{eq:matrix-positive}. 

By \eqref{eq:translation-displacement},
we have
\[
 w_{\rm old}(t_x(D))-w_{\rm old}(D)=A_dx,\qquad
 w(t_x(D))-w(D)=GA_dx=B(p(D))x.
\]
This proves \eqref{eq:tzero}.

\medskip
\noindent Step 3. Prove $w(D)\in\Ima B(p(D))$ for effective $D$.

Let $D$ be an effective rational divisor on $X$. Choose an integer
$m>0$ such that $mD$ is Cartier. Its restriction to the generic
fiber is effective, so
\[
 L_m\coloneqq\mathcal O_Y((mD)|_Y)
\]
is an effective line bundle. Write $L=m^{-1}[L_m]\in\Pic(Y)_\Qq$
for the rational Picard class of $D|_Y$, and put
$d=\nu(L)=\res(D)$, where $\nu: \Pic(Y)_\Qq \to N^1(Y)_\Qq$ is the numerical class map.
The section $s$ recalled in Step 1 satisfies $\nu(s(d))=d$ (see Theorem~\ref{thm:picard}).
Hence $L-s(d)$ is algebraically trivial in $\Pic(Y)_\Qq$.
Theorem~\ref{thm:picard}(1) gives the stronger assertion that this
difference belongs to 
$\theta_L(B(K)\otimes\Qq)$. 
Therefore, by \eqref{eq:generic-closure-map}, \eqref{eq:tau} and \eqref{eq:module-induced-action}, we have
\[
 \tau(D)=c(L-s(\nu L))\in\Ima(\alpha_{\res(D)}).
\]

The projection $\pr _0: \Tt \to \Tt_0$ commutes with $\alpha_{\res(D)}$,
by the invariant orthogonal splitting of Lemma~\ref{lem:module}.
Using the lattice coordinates on $\mathcal T_0$, the projection
chosen in \eqref{eq:coordinate-projection-explicit} gives
\[
w(D)=G\pr _0(\tau(D));
\] see \eqref{eq:coordinate of w} and \eqref{eq:coordinate-change}.
Write $\tau(D)=\alpha_dy$. Then
\[
 w(D)=G\pr _0(\alpha_dy)
     =GA_d\pr _0(y)
     =B(p(D))\pr _0(y)\in\Ima B(p(D)).
\]

For an effective $\Rr$-Cartier divisor $D=\sum_i a_iD_i$ with $D_i$ effective Cartier divisors and $a_i \in \Rr_{>0}$, we have
\begin{equation}\label{eq:effective-class-image}
w(D)=\sum_i a_iw(D_i)
 \in\sum_i\Ima B(p(D_i))
 =\Ima\Bigl(\sum_i a_iB(p(D_i))\Bigr)=\Ima B(p(D)).
\end{equation}
The middle equality in \eqref{eq:effective-class-image} uses
Lemma~\ref{lem:psd}.  
This completes the proof that $w(D)\in\Ima B(p(D))$ for every effective real divisor $D$.

\medskip
\noindent Step 4. Establish the fiber description \eqref{eq:effective-fibers}.

Fix $q\in p({\bMov^e(X/S)})$. Step 3 proves the inclusion
${{\bMov^e(X/S)}}\cap p^{-1}(q)\subset\Ima B(q)\times\{q\}$.
For the reverse inclusion, choose $(w_0,q)\in {\bMov^e(X/S)}$.
By $T_0$-invariance and convexity, we have
\begin{equation}\label{eq:convex-translation-orbit}
{{\bMov^e(X/S)}}\cap p^{-1}(q)\supset
 \Conv\{(w_0+B(q)n,q)\mid n\in\Zz^r\}
 =(w_0+\Ima B(q))\times\{q\}.
\end{equation}
By Step 3 and \eqref{eq:effective-class-image}, $w_0\in\Ima B(q)$,
so 
$\Ima B(q)\times\{q\}\subset {{\bMov^e(X/S)}}\cap p^{-1}(q)$.
This shows the opposite inclusion.

\medskip
\noindent Step 5. Construction of a normal finite index subgroup of $\Kern$ and the polarized translation presentation.

Use the Cartier ample class $H$ fixed above.
For $g\in \Kern=\Ker(\Gamma \to \GL(Q))$, \eqref{eq:lineality-restricts-to-zero} gives
\begin{equation}\label{eq:sends ample to ample}
 \res(g(H))=\res(H)  
\end{equation}
because $Q=V/W$ and thus 
\begin{equation}\label{eq:acts in W}
  g(H)-H\in W.
\end{equation} If $\sigma \in \PsAut(X/S)$ is a representative of $g$, then $\sigma|_Y: Y \dto Y$ is an isomorphism as it sends an ample class to an ample class by \eqref{eq:sends ample to ample}. 

The group scheme $\bAut_{K,[\res H]}(Y) \subset \bAut_K(Y)$ preserving the ample numerical class $[\res H]$ has finitely many
connected components (see \cite[Remark~2.6]{MZ18}). In particular, we have
\begin{equation}\label{eq:finite-index-k-points}
  [\bAut_{K,[\res H]}(Y)(K):\bAut^0_K(Y)(K)]<\infty.
  \end{equation}
Let $\widetilde \Kern \coloneqq \rho^{-1}(\Kern)$ be the inverse image of $\Kern$ in $\PsAut(X/S)$, where 
\[
\rho: \PsAut(X/S) \longrightarrow \GL(N^1(X/S))
\] is the natural group homomorphism. Then, all the elements of $\widetilde{\Kern}$ are isomorphisms on $Y$, as just proved. Define
\begin{equation}\label{eq:tilde K'}
 \widetilde \Kern'\coloneqq
 \{g\in\widetilde \Kern\mid g|_Y\in\bAut^0_K(Y)(K)\}.
\end{equation} Then $[\Kern: \rho(\widetilde \Kern')]< \infty$ by \eqref{eq:finite-index-k-points}. Define
\[
 \widetilde \Kern_1\coloneqq
 \{g\in\widetilde \Kern'\mid 
                           g|_U=\Id_U\},\qquad
 \Kern_1\coloneqq\rho(\widetilde \Kern_1).
\]

Since $U$ is the space generated by vertical divisor classes and elements of $ \PsAut(X/S)$ send a vertical divisor to a vertical divisor, we have 
\[
[\widetilde \Kern':\widetilde \Kern_1]<\infty;
\] see the argument for Step 2 in Lemma~\ref{lem:extend}. Therefore, we have
\begin{equation}\label{eq:finite-index-kernel}
[\Kern:\Kern_1]<\infty.
\end{equation} 

Note that $T_0\subset \Kern_1$ by the definition of $T_0$; see \eqref{eq:T_0}. We should emphasize that when $\Gamma$ is replaced by $\Gamma(X/S,\De)$, one still has the corresponding inclusion. Indeed, by 
\eqref{eq:T_0}, $T_0 = T \cap \Kern$ with $T = \rho(B_1)$, where $B_1$ is the finite-index subgroup of $B(K)=\bAut_K^0(Y, \De_\eta)(K)$ (see \eqref{eq:B=Aut^0(Y,De)}) whose elements extend to $\PsAut(X/S,\De)$ and fix $U$; see \eqref{eq:T}. Hence, $T_0 \subset \Kern(X/S,\De)$.

For $g\in\Kern_1$, put $N_g\coloneqq g-I$. Since
$g\in\Kern=\Ker(\Gamma\to\GL(V/W))$, we have $N_g(V)\subseteq W$.
We show that $N_g$ vanishes on $W$.

Choose a representative $\sigma\in\widetilde\Kern_1$ of $g$ and write
$\sigma_\eta=\sigma|_Y$. By construction,
$\sigma_\eta\in\bAut^0_K(Y)(K)$. Let $D\in\Ker(\res)\cap V_\Qq$.
By \eqref{eq:ker=c}, there is $L\in\Pic^0(Y)_\Qq$ such that
$D\bmod U_\Qq=c(L)$. Since $(\sigma_\eta)_*=(\sigma_\eta^{-1})^*$
on $\Pic(Y)_\Qq$, \eqref{eq:connected-picard-invariance} gives
$(\sigma_\eta)_*L=L$. Taking closures modulo vertical classes as in
\eqref{eq:generic-closure-map}, we obtain
\[
 (gD-D)\bmod U_\Qq
 =c\bigl((\sigma_\eta)_*L-L\bigr)=0.
\]
Extending scalars to $\Rr$ gives $N_g(\Ker(\res))\subseteq U$.
Now $W\subseteq\Ker(\res)$ by \eqref{eq:lineality-restricts-to-zero}.
Together with $N_g(V)\subseteq W$ and \eqref{eq:UcapV=0}, this gives
\[
 N_g(W)\subseteq U\cap W=0.
\]

For $g,h\in\Kern_1$, it follows that
$N_gN_h(V)\subseteq N_g(W)=0$. Interchanging $g$ and $h$ also gives
$N_hN_g=0$. Hence
\begin{equation}\label{eq:kernel-additivity}
 gh=(I+N_g)(I+N_h)=I+N_g+N_h=hg.
\end{equation}

By~\eqref{eq:kernel-additivity}, we have 
\[
gh\cdot H=H+N_g(H)+N_h(H).
\] That is, $N_{gh}(H)=N_g(H)+N_h(H)$. Hence, the evaluation $\varepsilon_H(g)\coloneqq N_g(H)$ is additive.
If $\varepsilon_H(g)=0$, then $g$ lies in the finite ample
stabilizer of Lemma~\ref{lem:ample-stabilizer}. Moreover, $g$ is unipotent as $N_g^2=0$. By Lemma~\ref{lem:compact-stabilizer}(3), we obtain $g=I$. This implies that 
\begin{equation}\label{eq:epsiolon_H injective}
\varepsilon_H: \Kern_1 \longrightarrow W
\end{equation}
is an injective group homomorphism. Moreover, since $gH$ is a Weil divisor,
\[
\{\varepsilon_H(g) \mid g\in \Kern_1\} \subset W
\] is a lattice.
By Lemma~\ref{lem:translation}, $\varepsilon_H(T_0)$ is
a full lattice in $W$. Hence, we have
\begin{equation}\label{eq:compare K_1 and T_0}
[\Kern_1:T_0]=[\varepsilon_H(\Kern_1):\varepsilon_H(T_0)]<\infty
\end{equation}
Consequently
\begin{equation}\label{eq:translation-finite-index}
[\Kern:T_0]=[\Kern:\Kern_1][\Kern_1:T_0]<\infty.
\end{equation}
Let $\Kern/T_0$ be the finite set of left cosets.
Left multiplication defines a group homomorphism to the symmetric group on $\Kern/T_0$, that is,
\[
\Kern\longrightarrow S_{(\Kern/T_0)},\qquad
g \longmapsto \bigl(hT_0\longmapsto ghT_0\bigr).
\]
Its kernel 
\begin{equation}\label{eq:normal core}
  T_{\rm nor}\coloneqq\bigcap_{g\in \Kern}gT_0g^{-1}
\end{equation}  is a finite index normal subgroup of $\Kern$.

Replacing $T_0$ by $T_{\rm nor}$, the above construction gives a polarized translation presentation for $\mathcal C_B(p(\bMov^e(X/S)))=\bMov^e(X/S)$.
\end{proof}

\begin{remark}\label{rmk:same for Gamma and Gamma(X,De)}
We explain why the proof of Theorem~\ref{thm:fibers} works for both
$\Gamma$ and $\Gamma(X/S,\De)$. The difference mainly lies in showing that $T_0$ is commensurable with both $\Kern$ and $\Kern(X/S,\De)$. It is easy to show that $T_0$ is commensurable with $\Kern(X/S,\De)$, as $B_1$ is the finite-index subgroup of $B(K)=\bAut_K^0(Y, \De_\eta)(K)$. However, it is not clear at first glance that $T_0$ is commensurable with $\Kern$.
To see this, there are two points to clarify.

First, put $G=\bAut^0_K(Y)$. Its Chevalley decomposition is the
exact sequence of algebraic groups
\[
 1\longrightarrow G_{\rm aff}\longrightarrow G
 \longrightarrow G/G_{\rm aff}\longrightarrow1,
\]
where $G_{\rm aff}$ is the affine part, and $G/G_{\rm aff}$ is an abelian variety. 
Although $G$ need not be an abelian variety, its affine part contributes
no nontrivial element of $\Kern_1$. Indeed, write $H_Y=H|_Y$. The action of $G$ defines a homomorphism of
algebraic groups
\[
 \theta_{H_Y}:G\longrightarrow\Pic^0_{Y/K},\qquad
 a\longmapsto a_*H_Y-H_Y.
\]
As $\Pic^0_{Y/K}$ is an abelian variety, the restriction of $\theta_{H_Y}$ to $G_{\rm aff}$ is the zero map. 
Now let $\widetilde g\in\widetilde\Kern_1$ satisfy
$a\coloneqq\widetilde g|_Y\in G_{\rm aff}(K)$, and put
$g=\rho(\widetilde g)\in\Kern_1$. Then
\[
 (gH-H)\bmod U=c\bigl(\theta_{H_Y}(a)\bigr)=0.
\]
Since $g\in\Kern$, we also have $gH-H\in W$. We have
$gH-H\in U\cap W=0$, and thus
$\varepsilon_H(g)=0$. The argument preceding
\eqref{eq:epsiolon_H injective} now gives $g=I$. Hence elements of
$\widetilde\Kern_1$ whose generic restrictions lie in $G_{\rm aff}(K)$
have trivial numerical action.

Second, given the above discussion, we need to compare the abelian varieties
$G/G_{\rm aff}$ and $B=\bAut_K^0(Y,\De_\eta)$. Work over $\bar K$
and put $\bar Y=Y_{\bar K}$. By \cite[Theorem~4.5(2)]{Xu20}, there exists an isogeny between $B_{\bar K}$ and the Albanese variety of $\bar Y$, denoted by $\Alb(\bar Y)$. The pair $(\bar Y,(\Delta_\eta)_{\bar K})$ is klt and its log anticanonical divisor is numerically trivial, hence nef.
By \cite[Theorem~1.1]{LX26}, applied after identifying $\bar K$ with $\Cc$ as abstract fields, the homomorphism
$G_{\bar K}\to\Alb(\bar Y)$ induced by the action is surjective, and its kernel contains $(G_{\rm aff})_{\bar K}$ with finite index.
Thus $(G/G_{\rm aff})_{\bar K}\to\Alb(\bar Y)$ is an isogeny.
Hence $(G/G_{\rm aff})_{\bar K}$ and $B_{\bar K}$ are isogenous.
\end{remark}

In the following, we establish the geometric realizations of polarized
translation presentations for effective cones.

For a $\Qq$-factorial klt Calabi-Yau fibration \(f:(X,\Delta)\to S\), 
we retain the notation and assumption at the beginning of Section~\ref{subsec:geometric realization}. Let
\[
U=\Span_{\Rr}\{[F]\mid F\text{ a vertical prime divisor}\} \subset N^1(X/S)_\Rr
\] be the subspace generated by vertical divisor classes, and let
\begin{equation}\label{eq:vertical-quotient-map}
\sigma: N^1(X/S)_{\Rr}\longrightarrow N^1(X/S)_{\Rr}/U
\end{equation}
be the natural quotient map. As $U$ is invariant under the action of $\PsAut(X/S)$, we have the natural group homomorphism
\[
\rho_U: \PsAut(X/S) \longrightarrow \GL(N^1(X/S)_{\Rr}/U).
\] We set
\begin{equation}\label{eq:Gamma_U}
\Gamma_U \coloneqq \rho_U(\PsAut(X/S)), \qquad \Gamma_U(X/S,\De) \coloneqq \rho_U(\PsAut(X/S,\De)).
\end{equation}

\begin{theorem}[Geometric realizations for effective cones]\label{thm:polarization for effective cone}
  Under the above notation and convention, we have the following assertions. Consider a $\Qq$-factorial klt Calabi-Yau fibration \(f:(X,\Delta)\to S\).
Set \(r\coloneqq\dim\Ker(\overline{\res})\), where \(\overline{\res}\) is the map in \eqref{eq:barres}. We have
\begin{enumerate}
\item \(\Eff(X/S)=\sigma^{-1}(\sigma (\Eff(X/S)))\), and
\(A=\Ker(\Gamma\to\Gamma_U)\) is finite;
\item there exists an isomorphism \({N^1(X/S)_{\Rr}/U} \simeq \Rr^r\oplus N^1(Y)_{\Rr}\) over the $\Qq$-structure, such that 
\[\sigma (\Eff(X/S))=\mathcal C_B(\Eff(Y))\] admits a polarized translation presentation for \(\Gamma_U\) satisfying the nondegenerate quotient conditions of Definition~\ref{def:translation-presentation}.
\end{enumerate}
Moreover, both assertions also hold with $\Gamma$ and $\Gamma_U$ replaced by $\Gamma(X/S,\De)$ and $\Gamma_U(X/S,\De)$.
\end{theorem}
\begin{proof}
The proof of this theorem is similar to that of Theorem~\ref{thm:fibers}. Indeed, it is even simpler as the maximal linear subspace of the pseudo-effective cone is exactly $\Ker(N^1(X/S)_\Rr \to N^1(Y)_\Rr)$ instead of its subspace $W$. Hence, there is no need to decompose $\Tt$ further into a direct sum as in \eqref{eq:decomp Tt_0 perp}. Moreover, the proof of the assertions for $\Gamma(X/S,\De)$ is the same as that for $\Gamma$, hence we only show the argument for $\Gamma$ (see Remark~\ref{rmk:same for Gamma and Gamma(X,De)}).

\noindent Step 1. We show assertion (1).

As \(U\subset \Eff(X/S)\), we have \(\Eff(X/S)=\sigma^{-1}(\sigma (\Eff(X/S)))\). 

Suppose \(g\in A\) satisfies $g|_U=\Id_U$. Write \(N=g-I\).
For every relatively ample class \(H\), we have
\[
 N(N^1(X/S)_{\Rr})\subset U,\quad N(U)=0,\quad N^2=0,\qquad
 g^n(H)=H+nN(H)\in \bMov(X/S)\quad(n\in\Zz).
\]
The two limits \[\lim_{n \to +\infty} \frac{g^{\pm n}(H)}{n} = \pm N(H) \] give
\(\pm N(H)\in \bMov(X/S)\), so \(N(H)\in U\cap W=W_0\).
Since relatively ample classes span \(N^1(X/S)_{\Rr}\), we have
\[
 N(N^1(X/S)_{\Rr})\subseteq W_0.
\]
Thus \(g\) acts trivially on \(N^1(X/S)_{\Rr}/W_0\).
By Lemma~\ref{lem:vertical}, \(\Gamma\) acts faithfully on this quotient. Hence
 \begin{equation}\label{eq:g=I}
  g=I.
 \end{equation}

 Choose finitely many vertical prime divisors whose classes span \(U\). For a prime vertical divisor $P$, $\Supp f^{-1}(f(P))$ consists of only finitely many irreducible components. Note that an element of $\PsAut(X/S)$ sends $P$ to an irreducible component of $\Supp f^{-1}(f(P))$. Therefore,
 \[
A_U \coloneqq \{g \in A \mid g|_{U} = \Id_U\}
 \] is a finite index subgroup of $A$. By \eqref{eq:g=I}, $A_U$ only consists of the identity element. Hence $A$ is a finite group. This proves (1).

\medskip
\noindent Step 2. We show $\sigma(\Eff(X/S))=\mathcal C_B(\Eff(Y))$.

By Theorem~\ref{thm:picard}(1), we construct a section 
\[
s: N^1(Y)_\Qq \longrightarrow \Pic(Y)_\Qq
\] for the natural map
\[
\Pic(Y)_{\Qq} \xrightarrow{c} N^1(X/S)_{\Qq}/U_{\Qq} \xrightarrow{\overline{\res}} N^1(Y)_{\Qq},
\] where 
\[
 c([\mathcal O_Y(D)])\coloneqq[\overline D]\bmod U_{\Qq}
\] is the map defined in \eqref{eq:generic-closure-map}, and $\overline\res$ is the surjective map obtained by restricting to the generic fiber. Therefore, $c\circ s$ is a section for $\overline\res$ which induces the direct sum decomposition
\begin{equation}\label{eq:eff-picard-coordinates}
 {N^1(X/S)_{\Rr}/U}\simeq \Ker(\overline\res)\oplus N^1(Y)_{\Rr}.
\end{equation} Note that this decomposition is defined over $\Qq$. Moreover, by \eqref{eq:ker=c}, we have \[\Ker(\overline\res)_\Qq= \Tt \coloneqq c(\Pic^0(Y)_\Qq).\]

Choose a rational relatively ample divisor \(H\). 
In \eqref{eq:T}, we have constructed a free abelian subgroup \(T \subset \Gamma_U(X/S,\De)\) which induces an isomorphism
\[
T \otimes \Qq \simeq \Tt, \qquad t \longmapsto t(H)-H
\] by Lemma~\ref{lem:translation}. Moreover,
\(t\mapsto t(H)-H\) identifies \(T\) with a full
lattice in \(\Tt\) (see Step 2 in the proof of Lemma~\ref{lem:translation}). Choosing a basis of this lattice, we have an isomorphism \(T \simeq \Zz^r\). 

In the following, we use the same construction and notation as in Step 2 of the proof of Theorem~\ref{thm:fibers} with $\Tt_0$ replaced by $\Tt$. Under the natural identifications of the bases, by Lemma~\ref{lem:module}, there is a rational
positive definite matrix \(G\) on $\Tt$. Let $A_d$ be the matrix associated to $\alpha_d|_{\Tt}$ with $d\in N^1(Y)$. For \(z\) the \(\Ker(\overline\res)\)-coordinate in
\eqref{eq:eff-picard-coordinates}, set
\begin{equation}\label{eq:eff-symmetric-family}
 w=Gz,\qquad B(d)=GA_d.
\end{equation}
The same argument as in Step 2 of the proof of Theorem~\ref{thm:fibers} shows that \(B(d)\) is symmetric and 
\(B(d)\geq0\) on \(\bEff(Y)\) and \(B(d)>0\) on \(\Int (\bEff(Y))\). Similarly, for $(w,d) \in \Ker(\overline\res)\oplus N^1(Y)$, we also have
\[
 t_n(w,d)=(w+B(d)n,d)\quad(n\in \Zz^r \simeq T).
\]

For every \(d\in\Eff(Y)\), the same argument as in Steps~3 and~4 of the proof of Theorem~\ref{thm:fibers} gives
\[
\sigma(\Eff(X/S)) \cap {\rm pr_2}^{-1}(d)= \Ima(B(d)) \times \{d\},
\] where ${\rm pr_2}: {N^1(X/S)_{\Rr}/U}\simeq \Ker(\overline\res)\oplus N^1(Y) \to N^1(Y)$ is the natural projection to the second summand. In other words, this shows
\[\sigma(\Eff(X/S))=\mathcal C_B(\Eff(Y)).\]

\medskip
\noindent Step 3. Construction of a normal finite index subgroup of the kernel and the polarized translation presentation.

This step is similar to Step 5 of the proof of Theorem~\ref{thm:fibers}. We only give a sketch of the proof.
Let \[\Kern_\eta\coloneqq \Ker(\Gamma_U\longrightarrow\GL(N^1(Y)_{\Rr})).\]
For each $g\in \PsAut(X/S)$ with $\rho_U(g)\in \Kern_\eta$, $g$ induces a regular automorphism on \(Y\) because it sends an ample class to an ample class. As shown in \eqref{eq:finite-index-k-points}, we have
\[
  [\bAut_{K,[\res H]}(Y)(K):\bAut^0_K(Y)(K)]<\infty.
  \]
  Note that such $g$ form a subgroup of $\bAut_{K,[\res H]}(Y)(K)$, and
 after replacing this group by a subgroup of finite index, we can assume that  \(g\in \bAut^0_K(Y)(K)\) and $g$ fixes \(U\). Let \(\Kern_1\subset \Kern_\eta\)
be their numerical image on \({N^1(X/S)_{\Rr}/U}\). Again, we have $T \subset \Kern_1$, where $T$ is the translation
lattice.

Let $H'$ be the ample Cartier class on the marked model $X'/S$
used in Lemmas~\ref{lem:ample-stabilizer} and~\ref{lem:translation}.
Consider the evaluation map
\[
 \varepsilon_{H'}:\Kern_1\longrightarrow\Ker(\overline{\res}),
 \qquad g\longmapsto (g-I)\sigma(H').
\]
Indeed, $g$ acts trivially on $N^1(Y)_\Rr$, so $(g-I)\sigma(H')$
lies in $\Ker(\overline{\res})$. Moreover, $g$ fixes this kernel
pointwise. To see this, recall from \eqref{eq:ker=c} that its
rational classes are $c(\Pic^0(Y)_\Qq)$. A lift of $g$ restricts
on $Y$ to an element of $\bAut^0_K(Y)(K)$, which acts trivially
on $\Pic^0(Y)_\Qq$ by \eqref{eq:connected-picard-invariance}.
Taking closures modulo $U$ gives the claim. Consequently, for
$g,h\in\Kern_1$,
\[
 \varepsilon_{H'}(gh)
 =g\bigl(\varepsilon_{H'}(h)\bigr)+\varepsilon_{H'}(g)
 =\varepsilon_{H'}(h)+\varepsilon_{H'}(g).
\]

Suppose that $\varepsilon_{H'}(g)=0$. By the construction of
$\Kern_1$, choose a lift $\widetilde g\in\PsAut(X/S)$ fixing $U$
pointwise. In $N^1(X/S)_\Rr$, put
$\delta=\widetilde g[H']-[H']$. Since $g$ fixes $\sigma(H')$,
we have $\delta\in U$, and hence $\widetilde g\delta=\delta$.
The class $[H']$ is movable on $X/S$, so
\[
 \widetilde g^{\pm n}[H']=[H']\pm n\delta\in\bMov(X/S)
 \qquad(n\geq1).
\]
Dividing by $n$ and taking limits gives
$\pm\delta\in\bMov(X/S)$. Thus $\delta\in U\cap W=W_0$.
By Lemma~\ref{lem:ample-stabilizer}, the numerical action of
$\widetilde g$ has finite order, and so does its image $g$.
On the other hand, $g-I$ maps $N^1(X/S)_\Rr/U$ into
$\Ker(\overline{\res})$ and vanishes on that kernel. Hence
$(g-I)^2=0$, and Lemma~\ref{lem:compact-stabilizer}(3) gives
$g=I$. This proves that $\varepsilon_{H'}$ is injective.

Since $U$ is rational and $H'$ is integral,
$\varepsilon_{H'}(\Kern_1)$ lies in the lattice induced by the
integral Weil divisor classes modulo $U$. By
Lemma~\ref{lem:translation}, $\varepsilon_{H'}(T)$ is a full
lattice in $\Ker(\overline{\res})$. Therefore
\[
 [\Kern_1:T]
 =[\varepsilon_{H'}(\Kern_1):\varepsilon_{H'}(T)]<\infty.
\]
As a result, we also have
\[
  [\Kern_\eta: T]=[\Kern_\eta: \Kern_1][\Kern_1: T ] <\infty.
\]
Let $T_{\rm nor}$ be the normal core of \(T\) in \(\Kern_\eta\) as in \eqref{eq:normal core}, that is, 
\[
  T_{\rm nor}\coloneqq\bigcap_{g\in \Kern_\eta}gTg^{-1}.
\] Then $T_{\rm nor}$ is a finite index normal subgroup of \(\Kern_\eta\) which is contained in \(T\). This gives the required polarized translation presentation for \(\mathcal C_B(\Eff(Y))=\sigma(\Eff(X/S))\) with the group $\Gamma_U$.

\medskip
\noindent Step 4. Verify the nondegenerate quotient conditions.

Here $D=\Eff(Y)$ and $Q=N^1(Y)_\Rr$. Since $Y$ is projective,
$\overline D=\bEff(Y)$ is nondegenerate. Every effective class on $Y$
is a finite nonnegative linear combination of rational prime-divisor
classes. Hence
\[
  \Eff(Y)\subseteq\Conv\bigl(\bEff(Y)\cap N^1(Y)_\Qq\bigr)
  =\Eff(Y)_+.
\]
Finally, the image in $N^1(Y)_\Qq$ of the lattice of integral Weil
divisor classes on $X$ is a full lattice. The induced action preserves
this lattice, since strict transform preserves integral Weil divisors
and commutes with restriction to the generic fiber. This verifies
the conditions of Definition~\ref{def:translation-presentation}.
\end{proof}

\section{Fundamental domains for movable cones and effective cones}\label{sec:fun doms}

In this section, using the existence of fundamental domains for polarized translation presentations, we construct fundamental domains for movable cones and effective cones of Calabi-Yau fibrations which are of polyhedral type.

Let $f: (X,\De) \to S$ be a \(\Qq\)-factorial klt Calabi-Yau fibration.
As before, let \(\Gamma\) be the image of the group homomorphism $\rho: \PsAut(X/S) \to \GL(N^1(X/S)_\Qq)$, and let $\Gamma(X/S,\De) =\rho(\PsAut(X/S,\De))$.

\subsection{Fundamental domains for movable cones}\label{subsec: fun for mov}
Recall that
\[
 W=\bMov(X/S)\cap(-\bMov(X/S)),\qquad
 p:N^1(X/S)_{\Rr}\longrightarrow N^1(X/S)_{\Rr}/W.
\]
As $W$ is defined over $\Qq$ and invariant under the action of $\PsAut(X/S)$, we have a group homomorphism
\[\bar\rho: \PsAut(X/S) \longrightarrow \GL(N^1(X/S)_\Qq/W_\Qq).\]
Let \(\bar\Gamma\) be the image of \(\bar\rho\)
and \(\bar\Gamma(X/S,\De)=\bar\rho(\PsAut(X/S,\De))\).

\begin{theorem}[Fundamental domain for movable cones]\label{thm:movable-fundamental-domain} Under the above notation and convention, we have the following assertions.
Let $f: (X,\De) \to S$ be a \(\Qq\)-factorial klt Calabi-Yau fibration.
If \[(p(\bMov(X/S)_+),~\bar\Gamma)\] is of polyhedral type and
\(p(\bMov^e(X/S))=p(\bMov(X/S))_+\), then \(\bMov^e(X/S)\) has a rational polyhedral fundamental
domain under the action of \(\Gamma\).

The same assertion holds with $\Gamma$ and $\bar\Gamma$ replaced by $\Gamma(X/S,\De)$ and $\bar\Gamma(X/S,\De)$.
\end{theorem}
\begin{proof}
  We only show the argument for $\Gamma$ and $\bar\Gamma$ as the argument for $\Gamma(X/S,\De)$ and $\bar\Gamma(X/S,\De)$ is the same.

The rationality of \(W\) gives a rational quotient and quotient lattice.
The cone \(p(\bMov(X/S))\) is closed and nondegenerate. As \((p(\bMov(X/S))_+,\bar\Gamma)\) is of polyhedral type with
\[p(\bMov^e(X/S))=p(\bMov(X/S))_+,\] we can apply
Theorem~\ref{thm:looijenga-polyhedral-type} to the nondegenerate cone $p(\bMov(X/S))_+$ and obtain a rational polyhedral fundamental domain \[F\subset p(\bMov(X/S))_+=p(\bMov^e(X/S))\] under the action of \(\bar\Gamma\).

After quotienting by \(W_0=U\cap W\), by Theorem~\ref{thm:fibers},
\[
\mathcal C_B(p(\bMov^e(X/S))) = \bMov^e(X/S)/W_0
\] admits a polarized translation presentation for the group
\[
\Ima \left(\PsAut(X/S) \longrightarrow \GL(N^1(X/S)/W_0)\right)
\] in the sense of Definition~\ref{def:translation-presentation}. 
Note that by the convention before Theorem~\ref{thm:fibers}, we write the quotient
\(\bMov^e(X/S)/W_0\) by $\bMov^e(X/S)$ in Theorem~\ref{thm:fibers}. By Lemma~\ref{lem:vertical}, the action of $\Gamma$ on
$N^1(X/S)_\Rr/W_0$ is faithful, so $\Ima \left(\PsAut(X/S) \to \GL(N^1(X/S)/W_0)\right)=\Gamma$.
By Theorem~\ref{thm:common-domain}, \(\bMov^e(X/S)/W_0\) admits a rational polyhedral fundamental domain under the action of \(\Gamma\). 
By Lemma~\ref{lem:vertical}, \(\bMov^e(X/S)\) admits a rational polyhedral fundamental domain under the action of \(\Gamma\).
\end{proof}

\begin{remark}
The assumption \(p(\bMov^e(X/S))=p(\bMov(X/S))_+\)  is used to guarantee that the rational polyhedral fundamental domain $F$ is inside \(p(\bMov^e(X/S))\). Indeed, by Theorem~\ref{thm:looijenga-polyhedral-type}, the fundamental domain $F$ is contained in \(p(\bMov(X/S))_+\).  
\end{remark}

\begin{corollary}\label{cor:f.p. of Gamma}
Under the notation and assumption of Theorem~\ref{thm:movable-fundamental-domain}, $\Gamma$ is a finitely presented group.
\end{corollary}
\begin{proof}
 As \(p(\bMov^e(X/S))\) admits a rational polyhedral fundamental domain under the action of $\bar\Gamma$, $\bar \Gamma$ is finitely presented by \cite[Corollary~4.15]{Loo14}. By Theorem~\ref{thm:fibers}, $\Kern=\Ker(\Gamma \to \bar\Gamma)$ contains a finite index normal free abelian subgroup of finite rank, thus $\Kern$ is finitely presented. Since finite presentability is preserved under extensions, the exact sequence $1\to\Kern\to\Gamma\to\bar\Gamma\to1$ shows that $\Gamma$ is finitely presented by \cite[Exercise~V.15, pp.~123--124]{dlH00}.
  \end{proof}

\subsection{Fundamental domains for effective cones}\label{subsec: fun for eff}

Recall that
\[
\operatorname{res}\colon N^1(X/S)_{\mathbb R}\longrightarrow N^1(Y)_{\mathbb R},
\qquad [D]\longmapsto[D|_Y]
\] is the natural restriction map to the generic fiber, and 
\[
\Ker(\res)
\] is the maximal linear subspace of \(\overline{\operatorname{Eff}}(X/S)\). As $\res$ is defined over $\Qq$, $\Ker(\res)$ is also defined over $\Qq$. Moreover, $\Ker(\res)$ is invariant under the action of $\PsAut(X/S)$, and we have the natural group homomorphism
\begin{equation}\label{eq:rho-res}
\widetilde\rho: \PsAut(X/S) \longrightarrow \GL(N^1(Y)_{\mathbb R}).
\end{equation}
Let \(\widetilde\Gamma\) be the image of \(\widetilde\rho\)
and \(\widetilde\Gamma(X/S,\De)=\widetilde\rho(\PsAut(X/S,\De))\).

\begin{theorem}[Fundamental domain for effective cones]\label{thm:effective-fundamental-domain} Under the above notation and convention, we have the following assertions.
Let $f: (X,\De) \to S$ be a \(\Qq\)-factorial klt Calabi-Yau fibration.
If \[(\res(\bEff(X/S)_+),~\widetilde\Gamma)\] is of polyhedral type and
\(\res(\Eff(X/S))=\res(\bEff(X/S))_+\), then \(\Eff(X/S)\) has a rational polyhedral fundamental
domain under the action of \(\Gamma\).

The same assertion holds with $\Gamma$ and $\widetilde\Gamma$ replaced by $\Gamma(X/S,\De)$ and $\widetilde\Gamma(X/S,\De)$.
\end{theorem}
\begin{proof}
  We only show the argument for $\Gamma$ and $\widetilde\Gamma$ as the argument for $\Gamma(X/S,\De)$ and $\widetilde\Gamma(X/S,\De)$ is the same.

The rationality of \(\res\) gives a rational quotient and quotient lattice.
The cone \(\res(\bEff(X/S))\) is closed and nondegenerate. As \((\res(\bEff(X/S))_+,\widetilde\Gamma)\) is of polyhedral type with
\[\res(\Eff(X/S))=\res(\bEff(X/S))_+,\] we can apply
Theorem~\ref{thm:looijenga-polyhedral-type} to the nondegenerate cone $\res(\bEff(X/S))_+$ and obtain a rational polyhedral fundamental domain \[F\subset \res(\bEff(X/S))_+=\res(\Eff(X/S))\] under the action of \(\widetilde\Gamma\).

After quotienting by \(U\), by Theorem~\ref{thm:polarization for effective cone},
\[
\mathcal C_B(\res(\Eff(X/S)))=\mathcal C_B(\Eff(Y)) = \Eff(X/S)/U
\] admits a polarized translation presentation for the group
\[
\Gamma_U=\Ima \left(\PsAut(X/S) \longrightarrow \GL(N^1(X/S)/U)\right)
\] in the sense of Definition~\ref{def:translation-presentation}, where $\Gamma_U$ is defined in \eqref{eq:Gamma_U}. Therefore, by Theorem~\ref{thm:common-domain}, \(\Eff(X/S)/U\) admits a rational polyhedral fundamental domain under the action of \(\Gamma_U\).

By Theorem~\ref{thm:polarization for effective cone}(1), the kernel of the group homomorphism \(\Gamma \to \Gamma_U\) is finite. Hence, we can apply Theorem~\ref{thm:finite kernel fun domain} to obtain a rational polyhedral fundamental domain for \(\Eff(X/S)\) under the action of \(\Gamma\).
\end{proof}

Similarly to Corollary~\ref{cor:f.p. of Gamma}, we have the following corollary.

\begin{corollary}\label{cor:f.p. of Gamma effective}
Under the notation and assumption of Theorem~\ref{thm:effective-fundamental-domain}, $\Gamma$ is a finitely presented group.
\end{corollary}
\begin{proof}
  By the same argument as in the proof of Corollary~\ref{cor:f.p. of Gamma}, we can show that $\Gamma_U$ is finitely presented. By Theorem~\ref{thm:polarization for effective cone}(1), the kernel of the group homomorphism \(\Gamma \to \Gamma_U\) is finite. Hence $\Gamma$ is finitely presented by \cite[Exercise~V.15, pp.~123--124]{dlH00}.
  \end{proof}

\subsection{An example of an elliptic fibration with
  \texorpdfstring{$\bMov^e \neq \bMov_+$}{Movᵉ ≠ Mov₊}
  and
  \texorpdfstring{$\Eff \neq \bEff_+$}{Eff ≠ Eff₊}}\label{subsec:example}

In this section, we construct an example of an elliptic fibration $X \to S$ such that $\bMov^e(X/S) \subsetneq \bMov(X/S)_+$ and $\Eff(X/S) \subsetneq \bEff(X/S)_+$. We will show that $\bMov^e(X/S)=\Eff(X/S)$ and that this cone admits a rational polyhedral fundamental domain under the action of $\Gamma$, but the cone $\bMov(X/S)_+=\bEff(X/S)_+$ does not admit a rational polyhedral fundamental domain under the action of $\Gamma$. In particular, this shows that, in the relative setting, the cones considered in the cone conjecture should be $\bMov^e$ and $\Eff$ instead of $\bMov_+$ and $\bEff_+$.

The following example is a global version of
\cite[Example~3.8(2)]{Kaw97}.

Let \(T=\Bl _p\Pp^2\), \(p=(0:0:1)\), \(S=\Pp^2\), and take a sufficiently
general anticanonical hypersurface
\[
 X\in|(-K_T)\boxtimes\mathcal O_S(3)|.
\]
  Then the composition of the inclusion $X \to T \times S$ with the projection to the $S$ factor
\[
 f:X \longrightarrow T \times S \longrightarrow S
\] is an elliptic fibration. Indeed, by the Bertini theorem, $X$ is a smooth
projective threefold with \(K_X\sim0\).

Write \(H,E\) for the restrictions of the line and exceptional classes
on \(T\), and put \(D\coloneqq H-3E\).  Dimension counting shows that
the nonintegral fibers occur at only finitely many points of \(S\).
The morphism is flat with connected genus-one fibers, and consequently
every vertical prime class is zero in \(N^1(X/S)\). By the Lefschetz hyperplane theorem, we have 
\[
 N^1(X/S)_{\Zz}=\Zz D\oplus\Zz E.
\] The
intersection calculation shows
\[
 \deg(D|_{X_\eta})=0,\qquad \deg(E|_{X_\eta})=1.
\]
There are nine exceptional fiber curves \(C_i\) with \(D\cdot C_i=3\).
In particular $[D]$ is non-torsion.

The effective divisor \(E|_{X_\eta}\) has degree one, so it is a rational
point \(O\) over the function field of \(S\). We take \(O\) as the origin
of \(X_\eta\). Inversion about \(O\) sends a point \(P\) to the unique
point \(P'\) such that \(P+P'\sim 2O\) as divisors on \(X_\eta\).
Thus it fixes \(O\) and sends \([P-O]\) to \(-[P-O]\) in
\(\Pic^0(X_\eta)\). In particular, it sends  \(D|_{X_\eta}\) to \(-D|_{X_\eta}\). 
Translation by the
point corresponding to \([D|_{X_\eta}]\) and inversion about \(O\) extend to pseudo-automorphisms $u$ and $r$ in $\PsAut(X/S)$, respectively. Identifying \(xD+tE \in N^1(X/S)_\Zz\) with \((x,t)\), we have
\[
 u(x,t)=(x+t,t),\qquad r(x,t)=(-x,t).
\]
By considering the action of $g\in \PsAut(X/S)$ on $X_\eta$, one can show that $u, r$ generate the full numerical pseudo-automorphism group. That is, 
\begin{equation}\label{eq:dihedral-sec-five}
 \Gamma=\{u^nr^m \mid n, m \in \Zz\}=\{(x,t)\longmapsto(\varepsilon x+nt,t) \mid 
                  \varepsilon=\pm1,\ n\in\Zz\}.
\end{equation}
In these coordinates, we claim that 
\begin{equation}\label{eq:example-cones}
 \Eff(X/S)=\Mov(X/S)=\bMov^e(X/S)=\{t>0\}\cup\{0\},
\end{equation} and thus
\[
\bEff(X/S)_+=\bMov(X/S)_+=\{t\geq0\}.
\]
Indeed, let $L$ be an effective real divisor with class $xD+tE$. Then
$t=\deg(L|_{X_\eta})$. Each horizontal prime component of $L$ has positive
degree on $X_\eta$, and each vertical component has degree zero. Hence
$t\geq0$. If $t=0$, every component of $L$ is vertical, so $[L]=0$. Thus
$\Eff(X/S)\subseteq\{t>0\}\cup\{0\}$.
Conversely, the divisor $A=3H-E=3D+8E$ is globally generated, so
$\tfrac18[A]=(3/8,1)$ is movable. Since $u$ preserves the movable cone,
\[
  u^n\bigl(\tfrac18[A]\bigr)=(n+3/8,1)\in\Mov(X/S)
  \qquad(n\in\Zz).
\]
By convexity, the whole line $t=1$ lies in $\Mov(X/S)$.
For $t>0$, scaling $(x/t,1)$ by $t$ gives $(x,t)\in\Mov(X/S)$. Since
$\Mov(X/S)\subseteq\Eff(X/S)$, both cones equal $\{t>0\}\cup\{0\}$.
In particular, we have 
\[
D \in \bMov(X/S)_+\setminus \bMov^e(X/S)=\bEff(X/S)_+\setminus \Eff(X/S).
\]

Take $\Pi\coloneqq\Cone((0,1),(1,2))$. Then $\Pi$ is a fundamental domain for $\bMov^e(X/S)=\Eff(X/S)$ under the action of $\Gamma$. Moreover, the cone $\Pi \cup r\Pi$ is exactly the fundamental domain $P_D(a)$ in Example~\ref{ex:translation-cone} under the identification $(w,q)=(x,t)$; see  Figure~\ref{fig:translation-fundamental-domain}.

On the other hand, $\bEff(X/S)_+=\bMov(X/S)_+$ does not admit a rational polyhedral fundamental domain under the action of $\Gamma$. 
Otherwise, suppose that $\Sigma$ were such a domain. Since countably many translates of a cone of dimension at most one cannot cover the open half-plane, $\Sigma$ is a two-dimensional polyhedral cone. Take $(x_0,t_0)\in \Int\Sigma$ with $t_0>0$. Moreover, $\Sigma$ must contain one element of 
\[
\Gamma \cdot (1,0)=\{(\pm 1,0)\}.
\] Possibly replacing $\Sigma$ by $r\Sigma$, we can assume that $(1,0)\in \Sigma$.
Since $\Int\Sigma+\Sigma\subseteq\Int\Sigma$, we have
\[
  u\cdot (x_0,t_0)=(x_0+t_0, t_0)=(x_0,t_0)+t_0(1,0)
    \in\Int\Sigma\cap u(\Int\Sigma).
\]
Therefore, $\Int\Sigma\cap u(\Int\Sigma) \neq\varnothing$, and thus $\Sigma$ cannot be a fundamental domain.

\section{A weak Siegel property}\label{sec:translation-covers}

The Siegel property for nondegenerate cones established in \cite[Theorem~3.8]{Loo14} (see Theorem~\ref{thm: Loo14 Siegel}) can be viewed, in a sense, as the opposite of the existence of a rational polyhedral fundamental domain. Indeed, the existence of such a domain requires sufficiently many automorphisms, while the Siegel property expresses a sense in which these automorphisms are sparse. For possibly degenerate cones that admit a polarized translation presentation satisfying the nondegenerate
quotient conditions (see Definition~\ref{def:translation-presentation}), we establish a weak analogue of this property (see Theorem~\ref{thm:translation-interior}).

We recall the notation used in Theorem~\ref{thm: Loo14 Siegel}. Let $V$ be a
finite-dimensional real vector space with rational structure $V(\Qq)$,
and let $C\subset V$ be a nondegenerate cone. Let $\Gamma\subset\GL(V)$
preserve $C$ and a full lattice in $V(\Qq)$. Write
$C_+=\Conv(\overline C\cap V(\Qq))$ for the rational hull of $C$.
As before, $\Int(\Pi)$ denotes the relative
interior of a cone $\Pi$.

\begin{lemma}\label{add:lem:nondegenerate}
Let $V,\Gamma$ be as above with $C \subset V$ a nondegenerate open cone. For any polyhedral cones
$\Pi_1,\Pi_2\subset C_+$, the set
\[
  \{\gamma\in\Gamma\mid\gamma\Pi_1\cap\Pi_2\cap C\ne\varnothing\}
\]
is finite.
\end{lemma}
\begin{proof}
   By Theorem~\ref{thm: Loo14 Siegel},
  \[
  \{\gamma\Pi_1\cap\Pi_2\mid\gamma\in\Gamma\}
  \] is a finite set. Let $P_1,\ldots,P_m$ be the distinct intersections
$\gamma\Pi_1\cap\Pi_2$ that meet $C$. If $m=0$, the assertion is
immediate. For each $j$, choose $x_j\in P_j\cap C$. Since $C$ is
open, there is a full-dimensional simplex $\Delta_j\subset C$
with $x_j\in\Int(\Delta_j)$. Put
\[
 \Pi'_2\coloneqq\Cone\bigl(\Pi_2\cup\Delta_1\cup\cdots\cup\Delta_m\bigr).
\]
This is a polyhedral cone contained in $C_+$, since $\Pi_2\subset C_+$
and each $\Delta_j$ is the convex hull of finitely many points of
$C\subset C_+$.

Now suppose that $\gamma\Pi_1\cap\Pi_2\cap C\ne\varnothing$.
Then $\gamma\Pi_1\cap\Pi_2=P_j$ for some $j$, so $x_j\in\gamma\Pi_1$.
Since $x_j\in\Int(\Delta_j)$, the set $\Int(\Pi'_2)\cap C$ contains
an open neighborhood of $x_j$. As $\gamma\Int(\Pi_1)$ is dense in
$\gamma\Pi_1$, this neighborhood meets $\gamma\Int(\Pi_1)$. Hence
\[
 \gamma\Int(\Pi_1)\cap\Int(\Pi'_2)\cap C\ne\varnothing.
\]
If $\Int(\Pi'_2) \cap C \ne\varnothing$, then the face $F_2'$ of $C_+$ such that $\Int(F'_2) \supset \Int(\Pi'_2)$ is $C_+$.
By Theorem~\ref{thm: Loo14 Siegel},
\begin{equation}\label{eq:finiteset}
\{\gamma \in\Gamma\mid \gamma\Int(\Pi_1)\cap\Int(\Pi'_2)\ne\varnothing\}
\end{equation} is a finite union
of cosets of the form $Z_\Gamma(F'_2)\gamma_j$. Since $C$ is open in $V$, a linear transformation fixing $C_+$ pointwise is the identity. Thus $Z_\Gamma(F'_2)=Z_\Gamma(C_+)=\{1\}$, and \eqref{eq:finiteset} is finite. Since
\[
\{\gamma\in\Gamma\mid\gamma\Pi_1\cap\Pi_2\cap C\ne\varnothing\} \subset \{\gamma \in\Gamma\mid \gamma\Int(\Pi_1)\cap\Int(\Pi'_2)\ne\varnothing\}
\] by construction, this shows the lemma.
\end{proof}

\begin{lemma}\label{lem:bounded-coefficients}
Let \(D\subset Q\) be a convex cone and let
\(B:Q\to\Sym_r(\Rr)\) be linear and positive semidefinite on \(D\).
Let \(P\subset\mathcal C_B(D)\) be any polyhedral cone.
Then there is a finite set \(Z_P\subset\Rr^r\) such that
\begin{equation}\label{eq:bounded-coefficients}
 (w,q)\in P,\ B(q)>0
 \quad\Longrightarrow\quad B(q)^{-1}w\in\Conv(Z_P).
\end{equation}
\end{lemma}
\begin{proof}
Write \(P=\Cone((w_i,q_i)\mid1\leq i\leq m)\), and set
\(B_i=B(q_i)\). As each $B_i$ is a real symmetric positive semidefinite matrix, there exists an $r \times r$ matrix $U_i$ such that 
\[
 B_i=U_i^{\mathsf T}U_i.
\] As \(w_i\in\Ima B_i\), there exists $x_i$ such that
\begin{equation}\label{eq:coefficient-factorizations}
 w_i=B_ix_i=U_i^{\mathsf T}v_i,\quad \text{with} \quad v_i\coloneqq U_ix_i.
\end{equation}
Set
\[
  U\coloneqq\begin{pmatrix} U_1\\ \vdots\\ U_m \end{pmatrix}
    \in\Rr^{mr\times r},\qquad
  v\coloneqq\begin{pmatrix} v_1\\ \vdots\\ v_m \end{pmatrix}
    \in\Rr^{mr}.
\]
For \((w,q)=\sum_{i=1}^m a_i(w_i,q_i)\) with \(a_i\geq0\), set
\[
  D_a\coloneqq
  \begin{pmatrix}
    a_1 I_r &        & 0       \\
            & \ddots &         \\
    0       &        & a_m I_r
  \end{pmatrix}
  \in\Rr^{mr\times mr}.
\]
By \eqref{eq:coefficient-factorizations},
\[
 B(q)=U^{\mathsf T}D_aU,\quad w=U^{\mathsf T}D_av,\qquad
 x=B(q)^{-1}w.
\]
Write \(\delta_k=(D_a)_{kk}\). For a matrix \(M\) with \(mr\) rows and
\(J=\{j_1<\cdots<j_r\}\subseteq\{1,\ldots,mr\}\), let \(M_J\) denote
the matrix formed by rows \(j_1,\ldots,j_r\) of \(M\), in that order.
For the column vector \(v\), this gives the subvector \(v_J\).
Set \(d_J\coloneqq\prod_{k\in J}\delta_k\).

Apply the Cauchy-Binet identity to \(B(q)=U^{\mathsf T}(D_aU)\).
The first factor has size \(r\times mr\) and the second has size
\(mr\times r\). For each \(J\), the identity pairs the columns indexed
by \(J\) in the first factor with the rows indexed by \(J\) in the second.
These form \(U_J^{\mathsf T}\) and \((D_aU)_J\), respectively. Thus
\[
  \det B(q)=\sum_{\substack{J\subseteq\{1,\ldots,mr\}\\ |J|=r}}
    \det(U_J^{\mathsf T})\,\det\bigl((D_aU)_J\bigr).
\]
Since \(D_a\) multiplies row \(k\) of \(U\) by \(\delta_k\), the selected
rows of \(D_aU\) form \(\operatorname{diag}(\delta_{j_1},\ldots,\delta_{j_r})U_J\).
The two determinants are therefore \(\det(U_J)\) and \(d_J\det(U_J)\),
respectively. Substitution gives
\begin{equation}\label{eq:weighted-cauchy-binet}
 \det B(q)=\sum_{\substack{J\subseteq\{1,\ldots,mr\}\\ |J|=r}}d_J\det(U_J)^2.
\end{equation}

For Cramer's rule, let \(U^{(j)}\) be \(U\) with column \(j\)
replaced by \(v\), so
\[
 B(q)^{(j)}\coloneqq U^{\mathsf T}D_aU^{(j)}
\]
is \( B(q)\) with column \(j\) replaced by \(w\). Similarly, the Cauchy-Binet identity gives
\begin{equation}\label{eq: det sum}
 \det  B(q)^{(j)}
 =\sum_{\substack{J\subseteq\{1,\ldots,mr\}\\ |J|=r}}d_J\det(U_J)\det(U_J^{(j)}).
\end{equation}
When \(\det U_J=0\), this summand vanishes. Otherwise, put \(z_J\coloneqq U_J^{-1}v_J\). Cramer's rule gives
\[\det(U_J^{(j)})=\det(U_J)(z_J)_j,\] where $(z_J)_j$ is the $j$-th element of $z_J$. By \eqref{eq: det sum}, applying Cramer's rule to $x=B(q)^{-1}w$, we have
\[
 x=\frac{1}{\det B(q)}
   \bigl(\det(B(q)^{(1)}),\cdots,\det(B(q)^{(r)})\bigr)^{\mathsf T}
   =\sum_{\det U_J\ne0}\lambda_J z_J,
\]
where
\[
 \lambda_J=\frac{d_J\det(U_J)^2}{\det B(q)}\geq0.
 \] Note that by \eqref{eq:weighted-cauchy-binet}, we have
 \[
 \sum_J\lambda_J=1.
\]

Note that the vectors \(z_J\) depend only on the chosen
generators, not on \(a_i\). Thus
\[Z_P\coloneqq \{z_J \mid \det U_J\ne0\}\] is a fixed finite set.
This proves \eqref{eq:bounded-coefficients}.
\end{proof}

\begin{remark}\label{rmk: meaning of {lem:bounded-coefficients}}
  Lemma~\ref{lem:bounded-coefficients} means that, 
for fixed $P$, we have
\(\|B(q)^{-1}w\|\leq K_{P}\) for some constant $K_{P}$ independent of \((w,q)\).
Note that this bound holds even
if \(q\) approaches a face $F$ of $P$ such that \(B(q')\) becomes singular for some $q' \in F$.
\end{remark}

\begin{theorem}[weak Siegel property]\label{thm:translation-interior}
Suppose that \(\mathcal C_B(D)\) with the group \(H\)
has a polarized translation presentation satisfying the nondegenerate
quotient conditions of Definition~\ref{def:translation-presentation}.
Then, for any polyhedral cones \(P,R\subset\mathcal C_B(D)\), the set
\begin{equation}\label{eq:translation-interior-siegel}
 \{g\in H\mid gP\cap R\cap\Int\mathcal C_B(D)\ne\varnothing\}
\end{equation}
is finite. 
\end{theorem}
\begin{proof}
  Throughout the proof, we follow the notation for polarized translation presentation used in Definition~\ref{def:translation-presentation}.

First, recall the coordinates constructed in Steps~2 and~3 of the proof of
Theorem~\ref{thm:kernel-domain}. Step~2 replaces the matrix family by
\eqref{eq:kernel-positive-family} and conjugates the action by
\(\theta_J\) as in \eqref{eq:action}. Step~3 shifts the fiber coordinate
by \(u=w-a_0(q)\) in \eqref{eq:kernel-shift-coordinate-map}.
Both changes are rational linear isomorphisms of the ambient spaces
and preserve the base coordinate \(q\). Thus they carry \(P,R\) to
polyhedral cones and preserve the intersection condition
\eqref{eq:translation-interior-siegel} for the conjugated action.
We write \(B,P,R\) for the transformed data and \(w\) for the shifted
fiber coordinate.

Choose a representative \(g_s\) for each \(s\in\Kern/T\).
Every element of \(\Kern\) is uniquely \(t_ng_s\) for some
\(n\in\Zz^r \simeq T\) and \(s\in\Kern/T\). On a fiber with \(B(q)>0\), put
\(x=B(q)^{-1}w\). By \eqref{eq:coefficient-fiber-action}
and \eqref{eq:affine-representative-normal-form}, \(t_ng_s\) acts by
\begin{equation}\label{eq:translation-kernel-normal-form}
 x\longmapsto R_sx+b_s+n.
\end{equation}
Here \(R_s,b_s\) depend only on the chosen representative.

The projection $p:\Rr^r\oplus Q\to Q$ is open and
$p(\mathcal C_B(D))=D$. Hence $p$ sends interior points of
$\mathcal C_B(D)$ into $\Int D$. Writing $\bar g=\bar\rho(g)$,
we see that an intersection in \eqref{eq:translation-interior-siegel}
gives
\begin{equation}\label{eq:translation-projected-meeting}
  \bar g\,p(P)\cap p(R)\cap\Int D\ne\varnothing.
\end{equation}
Apply Lemma~\ref{add:lem:nondegenerate} with
\[
  V=Q,\qquad C=\Int D,\qquad \Gamma=\bar\rho(H),\qquad
  \Pi_1=p(P),\quad \Pi_2=p(R).
\]
Indeed, $\overline C=\overline D$ is nondegenerate, and the projected
polyhedral cones $p(P)$ and $p(R)$ lie in $D\subseteq D_+=C_+$.
Moreover, $\bar\rho(H)$ preserves $D$ and hence $C$, and it preserves
a full lattice in $Q_\Qq$ by assumption. The lemma therefore gives
only finitely many $\bar g$ satisfying \eqref{eq:translation-projected-meeting}.
Choose a lift \(g_i\) of
each. Every possible element is \(\gamma_0 g_i\) with \(\gamma_0\in \Kern\).

Fix \(i\), and let \(g\) be an element of the set in
\eqref{eq:translation-interior-siegel} with \(\bar\rho(g)=\bar\rho(g_i)\).
Write \(g=\gamma_0g_i\), where \(\gamma_0=gg_i^{-1}\in\Kern\).
Choose \(y\in P\) such that \(gy\in R\cap\Int\mathcal C_B(D)\).
Put \((w,q)=g_i y\in g_iP\). Since \(\gamma_0\) fixes the base
coordinate, \(gy=\gamma_0(w,q)=(\widehat w,q)\) for some \(\widehat w\). 
Hence \(q=p(gy)\in\Int D\), and \(B(q)\) is positive definite.

Apply Lemma~\ref{lem:bounded-coefficients} to the two polyhedral cones
\(g_iP\) and \(R\) in \(\mathcal C_B(D)\). Applied to \(g_iP\), it
gives \[\|x\|\leq c_i\] for \(x=B(q)^{-1}w\). Applied to \(R\), it
gives \[\|\widehat x\|\leq c_R\] for \(\widehat x=B(q)^{-1}\widehat w\).
The constants $c_i$ and $c_R$ depend only on the respective cones. Write
\(\gamma_0=t_ng_s\). By \eqref{eq:translation-kernel-normal-form},
\(\widehat x=R_sx+b_s+n\), and therefore
\begin{equation}\label{eq:bounded-translation-integer}
 \|n\|=\|\widehat x-R_sx-b_s\|
 \leq c_R+\|R_s\|c_i+\|b_s\|.
\end{equation}
For fixed \(i,s\), the right-hand side of
\eqref{eq:bounded-translation-integer} is independent of \(q\) and
the intersection point. Hence only finitely many \(n\in\Zz^r\) occur.
There are finitely many lifts \(g_i\) chosen above and finitely many
\(s\in\Kern/T\). Since \(g=t_ng_sg_i\), the set in
\eqref{eq:translation-interior-siegel} is finite.
\end{proof}

\begin{corollary}\label{cor:geometric-interior}
Let $(X/S,\Delta)$ be a $\Qq$-factorial klt Calabi-Yau fibration.
Let $\Gamma=\rho(\PsAut(X/S))$ be the full numerical
pseudo-automorphism group.
For any polyhedral cones \(P,R\subset \Eff(X/S)\), the set
\begin{equation}\label{eq:geometric-effective-intersections}
 \{g\in\Gamma\mid gP\cap R\cap\Int \Eff(X/S)\ne\varnothing\}
\end{equation}
is finite. 
\end{corollary}
\begin{proof}
Let
$\sigma:N^1(X/S)_\Rr\to N^1(X/S)_\Rr/U$ be the quotient by the space
of vertical divisor classes defined in \eqref{eq:vertical-quotient-map}, and write $g_U\in\Gamma_U$ for the action
induced by $g\in\Gamma$ on this quotient.

By Theorem~\ref{thm:polarization for effective cone}(2),
$\sigma(\Eff(X/S))=\mathcal C_B(\Eff(Y))$ admits a polarized translation
presentation for $\Gamma_U$ satisfying the nondegenerate quotient conditions.
If $x\in gP\cap R\cap\Int\Eff(X/S)$, then we have
\[
  \sigma(x)\in g_U\sigma(P)\cap\sigma(R)\cap\Int\mathcal C_B(\Eff(Y)).
\]
Since $\sigma(P)$ and $\sigma(R)$ are polyhedral, Theorem~\ref{thm:translation-interior}
gives only finitely many possibilities for $g_U$. By
Theorem~\ref{thm:polarization for effective cone}(1), the kernel of
$\Gamma\to\Gamma_U$ is finite, so each such $g_U$ has finitely many
lifts to $\Gamma$. This proves the corollary.
\end{proof}

\begin{theorem}[Finite subcovers on effective cones]\label{add:thm:finite-cover}\label{add:cor:equivalence}
Let $(X/S,\Delta)$ be a $\Qq$-factorial klt Calabi-Yau fibration and
let $\Gamma$ be a subgroup of the numerical image of $\PsAut(X/S)$.
Let $C\subset\Eff(X/S)$ be a full-dimensional $\Gamma$-invariant convex
cone, and fix a polyhedral cone $P\subset C$. If
\begin{equation}\label{add:eq:dense-cover}
  \Int C\cap N^1(X/S)_\Qq\subset\Gamma P,
\end{equation}
then for every polyhedral cone $R\subset C$ there is a finite subset
$S_R\subset\Gamma$ such that
\begin{equation}\label{add:eq:finite-subcover}
  R\subset\bigcup_{g\in S_R}gP.
\end{equation}
In particular, we have the equivalence
\begin{equation}\label{eq:equivalence}
  \Gamma P=C
  \quad\Longleftrightarrow\quad \Int C\subset\Gamma P
  \quad\Longleftrightarrow\quad \Int C\cap N^1(X/S)_\Qq\subset\Gamma P.
\end{equation}
\end{theorem}
\begin{proof}
  Let $N$ be the polyhedral cone which is obtained by
adjoining to the generators of $R$ finitely many rational vectors in
$\Int C$ spanning $N^1(X/S)_\Rr$. Then $N$
is full-dimensional and satisfies
\begin{equation}\label{eq:finite-cover-enlargement}
  R\subset N\subset C\subset\Eff(X/S),\qquad
  \Int N\subset\Int C\subset\Int\Eff(X/S).
\end{equation}
By Corollary~\ref{cor:geometric-interior}, the set
\[
  S_R=\{g\in\Gamma\mid gP\cap\Int N\ne\varnothing\}
\]
is finite. By \eqref{add:eq:dense-cover}, every rational point of
$\Int N$ lies in $gP$ for some $g\in S_R$. These rational points
are dense in $N$, and $\bigcup_{g\in S_R}gP$ is closed as $S_R$ is finite. Thus we have
\[
\bigcup_{g\in S_R}gP \supset N \supset R,
\]
proving \eqref{add:eq:finite-subcover}.

For the equivalence in \eqref{eq:equivalence}, we have
\[
\Gamma P=C  \quad\Longrightarrow\quad \Int C \subset \Gamma P \quad\Longrightarrow\quad \Int C\cap N^1(X/S)_\Qq\subset\Gamma P.
\] Hence, it suffices to show that $\Int C\cap N^1(X/S)_\Qq\subset\Gamma P$ implies $\Gamma P=C $. Apply \eqref{add:eq:finite-subcover} to the ray
generated by each nonzero point of $C$. This gives $C\subset\Gamma P$. As $P \subset C$ and $C$ is $\Gamma$-invariant, we have $\Gamma P\subset C$. Hence, we have  $\Gamma P=C$.
\end{proof}

\begin{remark}
 Theorem~\ref{add:cor:equivalence} can be applied to $C=\Eff(X/S)$ and to $C=\bMov^e(X/S)$.
\end{remark}

\appendix

\section{MKD spaces and globalization of local factoriality}\label{sec:mkd}

Morrison-Kawamata dream fiber spaces (MKD fiber spaces) are defined by
axiomatizing the Morrison-Kawamata cone conjecture (see
\cite[Definition~1.2]{CLLZ25} or Definition~\ref{mkd:def:fiber-space} below).
They are analogues of Mori dream spaces in the presence of birational group
actions. The aim is to give a unified treatment of Calabi-Yau and Fano
varieties through the study of their cones of divisors.

In this appendix, we first construct rational polyhedral fundamental domains
for the movable and effective cones of MKD fiber spaces
(see Theorem~\ref{mkd:thm:main}). We then use the weak Siegel property to
weaken condition~(4) of Definition~\ref{mkd:def:fiber-space}. To be precise, under
conditions~(1)--(3), it suffices to check local factoriality of canonical
models on the rational polyhedral cone $\Pi$ in condition~(3) (see Theorem~\ref{mkd:thm:globalization}). In this
sense, the cone structure of an MKD fiber space can be viewed as a
``gluing'' of Mori dream spaces.

The difficulty in directly extending the Calabi-Yau argument is that, for
an MKD fiber space $X/S$ with generic fiber $X_\eta$ over $K=k(S)$,
the group $\bAut^0_K(X_\eta)$ need not be an abelian variety. This difficulty
already arises for a klt Calabi-Yau pair $(X_\eta,\Delta_\eta)$, but in that
case $\bAut^0_K(X_\eta,\Delta_\eta)$ is an abelian variety
(see \cite[Theorem~4.5]{Xu20} and Remark~\ref{rmk:same for Gamma and Gamma(X,De)}).
The difficulty is more severe for an MKD fiber space because its definition
provides no such boundary $\De_\eta$.
Nevertheless, we show that the anti-affine subgroup of $\bAut^0_K(X_\eta)$
is an abelian variety (see Lemma~\ref{mkd:lem:anti}). Its action on $X_\eta$
supplies the rational translation directions used in the polarized
translation presentations of the effective and movable cones
(see Proposition~\ref{mkd:prop:lattice}).

\begin{definition}[{see \cite[Definition~1.2]{CLLZ25}}]\label{mkd:def:fiber-space}
Suppose that $X\to S$ is a projective morphism between normal
quasi-projective varieties. Then $X/S$ is called a \emph{Morrison-Kawamata
dream fiber space} (MKD fiber space) if
\begin{enumerate}
\item $X$ is a $\Qq$-factorial variety,
\item every effective $\Rr$-Cartier divisor admits a good minimal model over $S$,
\item there exists a rational polyhedral cone $\Pi\subset\Mov(X/S)$ such that
$\PsAut(X/S)\cdot\Pi=\Mov(X/S)$, and
\item $\Eff(X/S)$ satisfies the local factoriality of canonical models over $S$.
\end{enumerate}
If $S$ is a closed point, then $X$ is called a \emph{Morrison-Kawamata
dream space} (MKD space).
\end{definition}

We recall the meaning of condition~(4) (see \cite[Definition~3.1]{CLLZ25}).
Let $D$ be an effective $\Rr$-Cartier divisor on $X$, and let $P$ be any
rational polytope containing $[D]$ whose vertices are classes of
$\Qq$-Cartier divisors effective over $S$. There is an open neighborhood
$U$ of $[D]$ in $P$ such that, for every effective $\Rr$-Cartier divisor
$B$ with $[B]\in U\cap\Eff(X/S)$, the canonical model map
$f_D\colon X\dashrightarrow Z_D$ over $S$ factors through
$f_B\colon X\dashrightarrow Z_B$. In other words, there is a morphism
$h\colon Z_B\to Z_D$ over $S$ such that $f_D=h\circ f_B$.
For simplicity, we refer to local factoriality of canonical models over
$S$ as \emph{local factoriality} in this appendix.

\subsection{Fundamental domains for MKD fiber spaces}

For an MKD fiber space $X/S$, we still use \(\Gamma\) to denote the full
numerical pseudo-automorphism group which is the image of $\PsAut(X/S)$ under the natural group homomorphism $\rho: \PsAut(X/S) \to \GL(N^1(X/S)_\Rr)$. The main result of this section is the following theorem.

\begin{theorem}\label{mkd:thm:main}
Let \(X/S\) be an MKD fiber space and let \(\Gamma\) be the full
numerical pseudo-automorphism group. Both \(\Eff(X/S)\) and
\(\Mov(X/S)\) admit rational polyhedral fundamental domains under the action of
\(\Gamma\).
\end{theorem}

Note that in the definition of an MKD fiber space, $X \to S$ is not assumed to be a fibration. However, we may reduce to the case of a fibration by taking the Stein factorization
$X\to T\to S$ (see \cite[Remark~3.4]{CLLZ25}). Since $T\to S$ is finite,
the curves contracted over $T$ are exactly those contracted over $S$.
Thus $N^1(X/T)=N^1(X/S)$, and under this identification the
effective and movable cones agree over the two bases
(see \cite[proof of Proposition~3.15]{CLLZ25}). The relative good minimal
models and canonical model maps are the same, so local factoriality is
also unchanged.

Every pseudo-automorphism over $S$ induces an $S$-automorphism of $T$
\[\mu: \PsAut(X/S) \longrightarrow \Aut(T/S).\] Indeed, every element of $\PsAut(X/S)$
preserves the integral closure of $\Oo_S$ in $k(X)$, which defines $T$. 
Thus, we have $\PsAut(X/T) = \Ker(\mu)$. As $\Aut(T/S)={\rm Gal}(K(T)/K(S))$
is a finite group, $\PsAut(X/T)$ is a finite index subgroup of $\PsAut(X/S)$.
Definition~\ref{mkd:def:fiber-space}(3) holds over $T$ as well. In fact, we can replace $\Pi$ by the polyhedral cone generated by the
translates of $\Pi$ corresponding to a finite set of representatives for
$\PsAut(X/S)/\PsAut(X/T)$.

Moreover, let $C$ be either $\bMov^e(X/S)$ or $\Eff(X/S)$. Then $C$
admits a polarized translation presentation under $\Gamma$ if and only if
it admits one under $\rho(\PsAut(X/T))$. By \cite[Proposition~4.6]{Loo14},
if $\Gamma'$ and $\Gamma''$ are commensurable groups preserving a
nondegenerate cone, then the cone is of polyhedral type for $\Gamma'$
if and only if it is of polyhedral type for $\Gamma''$. Therefore, to
establish the existence of a rational polyhedral fundamental domain for
$C$, it suffices to show that $C$ admits a polarized translation
presentation under $\rho(\PsAut(X/S))$. Theorems~\ref{thm:common-domain}
and~\ref{thm:finite kernel fun domain} then give the desired rational
polyhedral fundamental domain.

Thus, after passing to the Stein factorization, we may assume that
$X\to S$ is a fibration.

Note that, for any MKD fiber space $X/S$, \cite[Proposition~3.8(1)]{CLLZ25} gives
\[\Mov(X/S)=\bMov^e(X/S).\]
Moreover, the maximal linear subspaces of $\bEff(X/S)$ and $\bMov(X/S)$
are both defined over $\Qq$ by \cite[Proposition~3.15(1) and (2)]{CLLZ25}.

\subsubsection{Anti-affine groups and the action on the generic fiber}
\label{mkd:sec:brion-background}

We recall some results on algebraic groups. See \cite{BSU13} for details.

Let $G$ be a connected algebraic group over a field $K$ of
characteristic zero. By Chevalley's theorem
(see \cite[Theorem~1.1.1 and Remark~1.1.3(i)]{BSU13}), $G$ has a maximal connected
affine normal subgroup $G_{\mathrm{aff}}$, and $G/G_{\mathrm{aff}}$ is an
abelian variety. 
An algebraic group $B$ is called \emph{anti-affine} if
$\mathcal O_B(B)=K$. The largest anti-affine subgroup of $G$, denoted by
$G_{\mathrm{ant}}$, is contained in the center of $G$ and hence commutative
(see \cite[Theorem~1.2.1 and Remark~1.2.2(i)]{BSU13}).
Every finite-dimensional linear representation $B \to \GL_n$ of an anti-affine group $B$
is trivial (see \cite[Proposition~5.1.2]{BSU13}). Indeed, its matrix entries
are global regular functions and hence constant.
By Rosenlicht's decomposition (see \cite[Theorem~1.2.4]{BSU13}),
\[
 G=G_{\mathrm{aff}}G_{\mathrm{ant}},
\]
and $G_{\mathrm{aff}}\cap G_{\mathrm{ant}}$ contains
$(G_{\mathrm{ant}})_{\mathrm{aff}}$ as a normal subgroup with finite quotient.
In particular,
\[
 (G_{\mathrm{aff}}\cap G_{\mathrm{ant}})^0
       =(G_{\mathrm{ant}})_{\mathrm{aff}}.
\]
Consequently,
\begin{equation}\label{eq: iso from Chevalley}
 G_{\mathrm{ant}}/(G_{\mathrm{ant}})_{\mathrm{aff}}
       \longrightarrow G/G_{\mathrm{aff}}
\end{equation}
is an isogeny. Note that \(G_{\mathrm{ant}}\to G/G_{\mathrm{aff}}\) may not
have finite kernel.

To show that $G_{\mathrm{ant}}$ is an abelian variety in our setting,
we use the following equivariant fibration of Brion
(see \cite[Theorem~1.2]{BrionAction}). It is a generalization of Nishi-Matsumura's theorem from smooth varieties to normal quasi-projective varieties (see the remark after \cite[Theorem~2.2.2]{BSU13}).

Over an algebraically closed field,
let a connected algebraic group \(G\) act faithfully on a normal
quasi-projective variety \(Z\). There is an equivariant morphism
\[
 \psi:Z\longrightarrow G/H_{\mathrm{aff}},
\]
where \(H_{\mathrm{aff}}\) is an affine subgroup containing
\(G_{\mathrm{aff}}\) with finite quotient
\(H_{\mathrm{aff}}/G_{\mathrm{aff}}\). If \(F\) is the fiber
over the identity of $G/H_{\mathrm{aff}}$, then
\[
 Z\simeq G\times^{H_{\mathrm{aff}}}F,
\]
where  \(G\times^{H_{\mathrm{aff}}}F\) denotes the quotient of \(G\times F\) by the right action of $H_{\mathrm{aff}}$ given by
\[
(g,f)\cdot h=(gh,h^{-1}f) \qquad\bigl((g,f)\in G\times F,\ h\in H_{\mathrm{aff}}\bigr).
\]

By \cite[Theorem~1.2]{BrionAction}, there is a \(G\)-equivariant embedding
\(Z\hookrightarrow\Pp_A(\mathcal E)\) over \(A=G/H_{\mathrm{aff}}\),
where \(\mathcal E\) is a \(G\)-homogeneous vector bundle on $A$.
We use the quotient convention for \(\Pp_A(\mathcal E)\).
The \(G\)-action on \(\mathcal E\) induces a linearization on the
tautological quotient line bundle \(\mathcal O_{\Pp_A(\mathcal E)}(1)\).

\begin{lemma}\label{mkd:lem:anti}
Let \(Z\) be a normal geometrically integral projective variety over a
characteristic-zero field \(K\). If every effective nef line bundle on
\(Z\) is semiample, then \((\bAut^0_K(Z))_{\mathrm{ant}}\) is an abelian
variety.
\end{lemma}
\begin{proof}
Write \(B=(\bAut^0_K(Z))_{\mathrm{ant}}\). We first construct the
required line bundle over an algebraic closure \(k\) of \(K\).
For this construction, we still use \(Z,B\) to denote their base changes to $k$ for simplicity.
Applying the preceding equivariant embedding to the action of \(B\) on \(Z\),
we obtain
\[
 Z\simeq B\times^{H_{\mathrm{aff}}}F,
 \qquad Z\hookrightarrow\Pp_A(\mathcal E),\qquad A=B/H_{\mathrm{aff}}.
\]
The strategy is to find an effective nef \(B\)-linearized line bundle
that is positive on curves in the fibers over \(A\). Semiampleness
will force the same line bundle to have degree zero on curves in
\(B\)-orbit closures, thereby excluding an affine part.

\noindent Step 1. Construct a nef, relatively ample line bundle.

For \(a\in A(k)\), choose \(b\in B(k)\) mapping to \(a\). The action
of \(b\) on \(\mathcal E\) identifies the fiber over \(x\) with the
fiber over \(x+a\), giving \(\mathcal E\simeq t_a^*\mathcal E\).
Thus \(\mathcal E\) is also a homogeneous vector bundle on the abelian variety $A$. By
\cite[Theorem~1.5.1, (i)\(\Rightarrow\)(ii)]{BSU13}, there exists a
filtration by subbundles
\[
 0=\mathcal E_0\subset\mathcal E_1\subset\cdots\subset\mathcal E_r=\mathcal E,
 \qquad P_i\coloneqq\mathcal E_i/\mathcal E_{i-1}\in\Pic^0(A)
 \quad (1\leq i\leq r).
\]
Each \(P_i\) is a numerically trivial line bundle and hence nef.
An extension of nef vector bundles is nef (see
\cite[Theorem~6.2.12(ii)]{Laz04II}). Applying this to
\(0\to\mathcal E_{i-1}\to\mathcal E_i\to P_i\to0\) successively
shows that \(\mathcal E\) is nef. As $\Ee^\vee$ is also a homogeneous vector bundle, the same argument  shows that \(\mathcal E^\vee\) is nef as well.

By definition of nefness for a vector bundle,
\(\mathcal O_{\Pp_A(\mathcal E)}(1)\) is nef. It is also relatively
ample over \(A\) and \(B\)-linearized. For the natural morphism $\psi: Z \to A$, the restriction
\[
 L=\mathcal O_{\Pp_A(\mathcal E)}(1)|_Z
\]
is therefore nef, \(\psi\)-relatively ample, and \(B\)-linearized.

\medskip
\noindent Step 2. Modify the bundle to be effective by twisting by a character.

Put \(L_F\coloneqq L|_F\). Since \(L_F\) is ample, \(H^0(F,L_F^{\otimes m})\)
is nonzero for some \(m>0\). The linearization on \(L_F\) gives an
action of \(H_{\mathrm{aff}}\) on this space of sections. Since
\(H_{\mathrm{aff}}\) is commutative and \(k\) is algebraically closed,
this representation contains an invariant line
(see \cite[Corollary~16.14 and Proposition~16.2]{MilneAG17}).
Choose a nonzero section \(s\) spanning this line and let
\(\chi:H_{\mathrm{aff}}\to\mathbb G_m\) be its character, so that
\(h\cdot s=\chi(h)s\). Let \(k_{\chi^{-1}}\) denote the one-dimensional \(k\)-vector space
on which \(H_{\mathrm{aff}}\) acts through the character \(\chi^{-1}\),
that is, \(h\cdot z=\chi(h)^{-1}z\) for $z\in k_{\chi^{-1}}$. Set
\[
 M_F=L_F^{\otimes m}\otimes k_{\chi^{-1}},\qquad
 \widetilde s=s\otimes 1.
\]
Then \(h\cdot\widetilde s=\chi(h)s\otimes\chi(h)^{-1}1=\widetilde s\). The section \(\widetilde s\)  pulls back to a section on $B \times F$ which descends to a nonzero section of the associated line bundle
\[L'\coloneqq B\times^{H_{\mathrm{aff}}}M_F\] on \(Z=B\times^{H_{\mathrm{aff}}}F\) by $H_{\mathrm{aff}}$-invariance.

The inverse character determines the line bundle
\(P_{\chi^{-1}}=B\times^{H_{\mathrm{aff}}}k_{\chi^{-1}}\) on \(A\).
Taking associated bundles in the definition of \(M_F\) gives
\[
 L'\simeq L^{\otimes m}\otimes\psi^*P_{\chi^{-1}}.
\]
For any \(a\in A(k)\), choose \(b_0\in B(k)\) mapping to \(a\).
Left multiplication \([b,z]\mapsto[b_0b,z]\) identifies the fiber of
\(P_{\chi^{-1}}\) over \(x\) with its fiber over \(x+a\).
Thus \(t_a^*P_{\chi^{-1}}\simeq P_{\chi^{-1}}\). This shows that $P_{\chi^{-1}}$
is homogeneous and belongs to \(\Pic^0(A)\) by 
\cite[Theorem~1.5.1]{BSU13}. Thus $\psi^*P_{\chi^{-1}}$ is numerically trivial. Therefore, \(L'\) is an effective line bundle which is nef and
\(\psi\)-relatively ample. Moreover, the left multiplication gives its \(B\)-linearization.

\medskip
\noindent Step 3. Prove that \(B_{\mathrm{aff}}=\{\Id\}\) over an algebraically closed field.

Suppose that
\(B_{\mathrm{aff}}\) is positive-dimensional. Since \(B\) acts faithfully
on \(Z\), some point \(z\in Z(k)\) is moved by \(B_{\mathrm{aff}}\).
This subgroup is connected, so its orbit through \(z\) is
positive-dimensional. Its closure in the projective variety \(Z\)
therefore contains an integral curve \(C\).
For the morphism \(\psi:Z\to B/H_{\mathrm{aff}}\), 
since \(B_{\mathrm{aff}}\subseteq H_{\mathrm{aff}}\),
every element of \(B_{\mathrm{aff}}\) acts trivially on \(B/H_{\mathrm{aff}}\).
By equivariance, the orbit of \(z\) and its closure lie in the fiber
\(\psi^{-1}(\psi(z))\). As \(L'\) is ample on this fiber, we have
\(L'\cdot C>0\).

On the other hand, \(L'\) is effective and nef by Step~2, hence semiample
by hypothesis. Choose \(n>0\) such that \(M=(L')^{\otimes n}\) is
globally generated, and let \(\phi:Z\to\Pp^N\) be the morphism defined
by its complete linear system. The \(B\)-linearization of \(M\) induces
a representation of \(B\) on \(H^0(Z,M)\). As $B$ is anti-affine, it is a trivial representation by \cite[Proposition~5.1.2]{BSU13}. Thus \(B\)
acts trivially on the target of \(\phi\), and equivariance gives
\(\phi(bz)=\phi(z)\) for every \(b\in B(k)\). In particular, \(\phi\)
contracts the closure of the \(B_{\mathrm{aff}}\)-orbit of \(z\),
and hence \(C\). Since \(M=\phi^*\mathcal O_{\Pp^N}(1)\), we obtain
\[
 n(L'\cdot C)=\deg(M|_C)=0.
\]
This contradicts \(L'\cdot C>0\). Thus \(B_{\mathrm{aff}}=\{\Id\}\), and
Chevalley's theorem gives that \(B\simeq B/B_{\mathrm{aff}}\) is an abelian variety.

\medskip
\noindent Step 4. Descend the argument to \(K\).

Return to the original \(K\)-variety \(Z\) and \(K\)-group \(B\), and
keep the algebraic closure \(k=\overline K\) fixed in Step~1. Since \(K\)
has characteristic zero, Chevalley's decomposition over \(K\) gives
\begin{equation}\label{eq:commutative of base change}
  (B_{\mathrm{aff}})_k=(B_k)_{\mathrm{aff}}.
\end{equation}
Indeed, after base change the subgroup on the left is smooth, connected
and affine, and its quotient in \(B_k\) is an abelian variety. The
equality follows from uniqueness in Chevalley's theorem
(see \cite[Theorem~1.1.1 and Remark~1.1.3(i)]{BSU13}).

Steps~1 and~2 give a \(B_k\)-linearized line bundle \(L'\) on \(Z_k\)
with a nonzero section. Choose a finite Galois extension
\(K'/K\) inside \(k\) over which \(L'\), its linearization, and its
section are defined. Write \(L_{K'}\) and \(s_{K'}\) for this line
bundle and a nonzero section on \(Z_{K'}\). The Galois group permutes the factors of
\[
 L_{\mathrm{Nm}} \coloneqq \bigotimes_{\sigma\in\Gal(K'/K)}\sigma^*L_{K'}
 \qquad\text{and}\qquad
 s_{\mathrm{Nm}} \coloneqq \bigotimes_{\sigma\in\Gal(K'/K)}\sigma^*s_{K'}.
\]
Thus the line bundle with its linearization and section descends to a
\(B\)-linearized line bundle \(L_{\mathrm{Nm}}\) with a section on \(Z\).
Geometric integrality ensures that \(Z_{K'}\) is integral, so every
conjugate section is nonzero at its generic point. Hence $s_{\mathrm{Nm}}$ is nonzero.
This shows that \(L_{\mathrm{Nm}}\) is effective. It is also nef, since its pullback
to \(k\) is a tensor product of nef line bundles. The hypothesis over
\(K\) now gives semiampleness of \(L_{\mathrm{Nm}}\).

Suppose \((B_k)_{\mathrm{aff}}\ne\{\Id\}\). The orbit construction in
Step~3 gives an integral curve \(C\subset Z_k\) in the closure of a
\((B_k)_{\mathrm{aff}}\)-orbit such that \(L'\cdot C>0\).
In \((L_{\mathrm{Nm}})_k\), the factor indexed by the identity is \(L'\),
and every other factor has nonnegative degree on \(C\). Hence
\((L_{\mathrm{Nm}})_k\cdot C>0\). On the other hand, for a globally
generated positive power of \(L_{\mathrm{Nm}}\), anti-affineness of
\(B\) makes its action on the space of sections over \(K\) trivial.
After base change to \(k\), the resulting morphism is constant on
\(B_k\)-orbits and therefore contracts \(C\). This gives
\((L_{\mathrm{Nm}})_k\cdot C=0\), a contradiction.
Thus \((B_k)_{\mathrm{aff}}=\{\Id\}\). By \eqref{eq:commutative of base change}, we have \(B_{\mathrm{aff}}=\{\Id\}\).
Chevalley's theorem now shows that \(B\) is an abelian variety over \(K\).
\end{proof}

\subsubsection{A full translation lattice}\label{subsec:full translation lattice}
The purpose of this section is to show that an MKD fiber space $X \to S$ admits a full lattice of translations. To be precise, after quotienting by
vertical divisor classes, consider the kernel of the numerical group
action on \(N^1(X_\eta)_{\Rr}\). We show that it has a normal finite-index
subgroup acting by translations on the fibers of the restriction map.
For every \(q\in\Int\Eff(X_\eta)\), the translation vectors on the fiber
over \(q\) form a full lattice in the kernel of the restriction map
(see Proposition~\ref{mkd:prop:lattice}).

We work under conditions~(1) and~(2) of Definition~\ref{mkd:def:fiber-space}
and assume local factoriality on each of finitely many rational polyhedral
cones whose $\Gamma$-translates cover $\Mov(X/S)$.
This allows us to apply Lemma~\ref{mkd:lem:weak-inputs} in the proof of Theorem~\ref{mkd:thm:globalization}.

As for the Calabi-Yau case, we still let $ Y \coloneqq X_\eta$ be the generic fiber, 
\[
 U\coloneqq \Span_{\Rr}\{[D]\mid D\text{ is a vertical prime divisor}\}, \qquad N \coloneqq N^1(X/S)_{\Rr}/U,
\] and
\[
 \qquad
 \res:N\longrightarrow N^1(Y)_{\Rr}, \qquad [D] \longmapsto [D_\eta]
\] be the restriction map with kernel $W_\eta\coloneqq\Ker(\res)$. Note that in \eqref{eq:barres}, $\res$ is denoted by $\overline{\res}$.

\begin{lemma}\label{mkd:lem:weak-inputs}
Let $X\to S$ be a fibration satisfying conditions~(1) and~(2) of
Definition~\ref{mkd:def:fiber-space}, and let $\Gamma=\rho(\PsAut(X/S))$.
Suppose that
$\Pi_1,\ldots,\Pi_s\subseteq\Mov(X/S)$ are rational polyhedral cones
such that
\[
  \Mov(X/S)=\bigcup_{j=1}^s\Gamma\Pi_j
\]
and that local factoriality of canonical models over $S$ holds on each
$\Pi_j$. Then there are finitely many rational polyhedral cones
\(Q_\alpha\subset \Eff(X/S)\) such that
\[
 \Eff(X/S)=\bigcup_\alpha\Gamma Q_\alpha,
\]
and each \(Q_\alpha\) satisfies local factoriality of canonical models over $S$.
\end{lemma}
\begin{proof}
Apply the chamber decomposition of \cite[Theorem~1.4]{CLLZ25} to each
$\Pi_j$. As in \cite[proof of Theorem~1.6, paragraph following
(3.4.6)]{CLLZ25}, each chamber closure $C_{j,k}$ lies in the nef cone
of a marked small $\Qq$-factorial model of $X/S$. Thus
\[
  \Pi_j=\bigcup_{k=1}^{m_j}C_{j,k},\qquad
  \Mov(X/S)=\bigcup_{j=1}^s\bigcup_{k=1}^{m_j}\Gamma C_{j,k}.
\]
For any birational contraction $X\dto Z/S$, the strict transform on $X$
of a general relatively very ample divisor on $Z$ has movable class.
Hence some $\Gamma$-translate of this class lies in a chamber of one
of the $\Pi_j$. Apply the argument of
\cite[proof of Theorem~1.6, (3.4.2)--(3.4.6)]{CLLZ25} to these chambers.
For each small $\Qq$-factorial modification $X\dto X'/S$, the cone
$\Nef(X'/S)\cap\Eff(X'/S)$ admits a rational polyhedral fundamental
domain under the action of $\rho(\Aut(X'/S))$.
There are also finitely many birational contractions $f_i:X\dto Z_i/S$
such that every birational contraction $f:X\dto Z/S$ has the form
\[
  f=\iota\circ f_i\circ g,\qquad
  g\in\PsAut(X/S),\quad \iota: Z_i \simeq Z/S.
\]
The cones $Q_\alpha$ constructed in \cite[proof of Theorem~1.6,
(3.4.11)--(3.4.12)]{CLLZ25} therefore give the required effective cover.
Local factoriality on each $Q_\alpha$ follows as in \cite[proof of Corollary~3.18,
paragraph preceding (3.4.14)]{CLLZ25}.
\end{proof}

The following result is an analogue of Theorem~\ref{thm:polarization for effective cone}(1).

\begin{lemma}\label{mkd:lem:vertical}
Under the hypotheses of Lemma~\ref{mkd:lem:weak-inputs}, the space
\(U\) is rational, \(\Eff(X/S)+U=\Eff(X/S)\), and \(\Gamma\) has finite image
on \(U\). The kernel
\(\Ker(\Gamma\to\GL(N))\) is finite.
\end{lemma}
\begin{proof}
  As $U$ is generated by numerical classes of vertical divisors, it is a rational subspace of $N^1(X/S)_\Qq$ and contained in $\Eff(X/S)$.
Since $\PsAut(X/S)$ permutes vertical divisors over some codimensional $1$ locus of $S$, the natural group homomorphism $\Gamma \to \GL(U)$ has finite image. Let $\Gamma_0$ be its kernel which is a finite index normal subgroup of $\Gamma$.

Put \(W_m=\bMov(X/S)\cap(-\bMov(X/S))\), and \(W_0=U\cap W_m\).
Since \(U\subset\Eff(X/S)\), we have
\(W_0\subset\Eff(X/S)\cap\bMov(X/S)=\Mov(X/S)\)
by the proof of \cite[Proposition~3.8(1)]{CLLZ25}.
Enumerate the cones $C_{j,k}$ in the proof of Lemma~\ref{mkd:lem:weak-inputs}
as $C_i$. For each $i$, choose a marked small
$\Qq$-factorial model $f_i:X\dto X_i/S$ on which the classes in $C_i$ are nef. Write
\(\Gamma=\bigcup_j\Gamma_0g_j\) and let \(C_{i,j}=g_jC_i\). Each \(C_{i,j}\) lies in the nef
cone of the small $\Qq$-factorial model
\[
X \overset{g_j^{-1}}{\dto} X \overset{f_i}{\dto} X_i,
\] and
\[\Mov(X/S)=\bigcup_i\Gamma C_i=\bigcup_{i,j}\Gamma_0 C_{i,j} =\bigcup_{\ell}\Gamma_0 C_{\ell},\]
where $\ell$ indexes the pairs $(i,j)$. We write $C_\ell$ for $C_{i,j}$
and $X_\ell$ for $X_i$ with the marking $f_i\circ g_j^{-1}$.
Since \(\Gamma_0\) fixes \(W_0\) pointwise, it follows that
\[
 W_0=\bigcup_\ell(C_\ell\cap W_0).
\]
Some cone \(F=C_\ell\cap W_0\) spans \(W_0\), since a finite union of
proper linear subspaces cannot cover \(W_0\). In particular
\(F-F=W_0\). Let \(H\) be any rational ample class on the corresponding
marked small model \(X_\ell/S\).

For \(g\in\Ker(\Gamma\to\GL(N))\cap\Gamma_0\), set \(\delta=gH-H\in U\).
Then \(g\delta=\delta\), so \(g^nH=H+n\delta\in \bMov(X/S)\) for all
\(n\in\Zz\). Taking limits after division by \(|n|\) gives
\(\pm\delta\in \bMov(X/S)\), hence \(\delta\in W_0\).
Choose \(u\in F\) with \(u+\delta\in F\). Both
\(H+u\) and \(H+u+\delta=g(H+u)\) are ample on \(X_\ell\).
A pseudo-automorphism carrying an ample class to an ample class
is regular (see \cite[Lemma~2.2(2)]{CLLZ25}). Thus every \(g^nH\)
is nef on \(X_\ell\). The same limit now puts \(\pm\delta \in \Nef(X_\ell/S)\), proving \(\delta=0\).
Thus \(g\) fixes every rational ample class on \(X_\ell/S\). These classes
span \(N^1(X_\ell/S)_\Rr\), which can be identified with
\(N^1(X/S)_\Rr\). Hence
\[
 \Ker(\Gamma\longrightarrow\GL(N))\cap\Gamma_0=\{1\}.
\] Because
\[
\frac{\Ker(\Gamma\longrightarrow\GL(N))}{\Ker(\Gamma\longrightarrow\GL(N))\cap \Gamma_0} \longrightarrow\Gamma/\Gamma_0,
\] is an injective group homomorphism, \(\Ker(\Gamma\to\GL(N))\) is finite.
\end{proof}

As in \eqref{eq:generic-closure-map}, taking the closure of a divisor on
\(Y\) gives the surjective rational linear map
\[
 c:\Pic(Y)_{\Qq}\longrightarrow N_{\Qq}=N^1(X/S)_{\Qq}/U_{\Qq},
 \qquad c([\mathcal O_Y(D)])=[\overline D]\bmod U_{\Qq}.
\]
The image of
$\Pic^0(Y)_{\Qq}$ is $(W_\eta)_{\Qq}$ as a numerically trivial line bundle on a
normal projective variety is algebraically trivial up to torsion by Lemma~\ref{lem:numerical-algebraic}.
By \eqref{eq:invariant picard}, we have
\begin{equation}\label{eq:pic group vs pic}
  \Pic^0(Y)_{\Qq}\simeq\Pic^0_{Y/K}(K)\otimes\Qq,
\end{equation} where $\Pic^0_{Y/K}(K)$ is the group of $K$-points of $\Pic^0_{Y/K}$. 
Indeed, a point $p\in\Pic^0_{Y/K}(K)$ gives a Galois-invariant
algebraically trivial class on $Y_{\bar K}$. By \eqref{eq:invariant picard},
some positive multiple of this class is represented by a line bundle
$L$ on $Y$. Since $L_{\bar K}$ is algebraically trivial, $L\in\Pic^0(Y)$.

The effective cone \(\Eff(Y)\) is nondegenerate and
full-dimensional. It is straightforward to check 
\begin{equation}\label{mkd:eq:generic-fibers}
 \begin{aligned}
 \res(\Eff(X/S)/U)&=\Eff(Y),&
 (\Eff(X/S)/U)\cap W_\eta&=\{0\},\\
 \overline{\Eff(X/S)/U}&=\res^{-1}(\bEff(Y)),&
 \res^{-1}(\Int\bEff(Y))&\subset\Eff(X/S)/U.
 \end{aligned}
\end{equation}

For a Calabi-Yau fibration, Lemma~\ref{lem:translation} identifies the
translation lattice $T$ with a full
lattice in $\Ker(\overline\res)$, where $\overline\res$ is defined in
\eqref{eq:barres}. Step~3 of the proof of
Theorem~\ref{thm:polarization for effective cone} shows that $T$ has
finite index in the kernel of the action of $\Gamma_U$ on $N^1(Y)_\Rr$.
In the MKD case we obtain the full rank lattice from the covering property in Lemma~\ref{mkd:lem:weak-inputs}.

\begin{proposition}[The full translation lattice]\label{mkd:prop:lattice}
Assume the hypotheses of Lemma~\ref{mkd:lem:weak-inputs}.
Let $\Gamma_N$ be the image of $\Gamma$ in $\GL(N)$, and put
$\Kern=\Ker(\Gamma_N\to\GL(N^1(Y)_\Rr))$ and $r=\dim W_\eta$.
There is a normal finite-index subgroup $T\simeq\Zz^r$ of $\Kern$ such that,
for every $t\in T$, the operator $N_t=t-I$ satisfies
\[
 N_t(N)\subset W_\eta,\qquad N_t(W_\eta)=0.
\]
For every $q\in\Int\Eff(Y)$, choose any $D\in N$ with $\res(D)=q$.
Then
\[
 e_q:T\longrightarrow W_\eta,\qquad t\longmapsto tD-D
\]
identifies $T$ with a full
lattice in $W_\eta$. Moreover, $e_q$ is independent of the choice of $D$. Thus $t$ acts on the whole fiber $\res^{-1}(q)$
by
\[
D \longmapsto tD = D+(tD-D), 
\] which is a translation by $e_q(t)$.
\end{proposition}

\begin{proof}
\noindent Step 1. A finite-index subgroup acting by translations.

Fix an $S$-ample Cartier divisor $H$ on $X$.
Let $\widetilde\Kern$ be the inverse image of $\Kern$ in $\PsAut(X/S)$.
Each of its elements fixes $[H_\eta]$ on $Y$, so its restriction to $Y$
is a regular automorphism by \cite[Lemma~2.2(2)]{CLLZ25}. As in Step~3
of the proof of Theorem~\ref{thm:polarization for effective cone},
the stabilizer of $[H_\eta]$ has finitely many geometric connected
components by \cite[Remark~2.6]{MZ18}. Hence the subgroup of
$\widetilde\Kern$ whose restrictions belong to $\bAut^0_K(Y)(K)$ is
normal and of finite index, as in \eqref{eq:finite-index-k-points}.
Intersect it with the subgroup acting trivially on $U$, which is also
normal and of finite index by Lemma~\ref{mkd:lem:vertical}. Let $T$ be
the image of this intersection in $\Kern$. Then $T$ is normal and of
finite index in $\Kern$.

For $t\in T$, we have $(t-I)N\subset W_\eta$ since $t$ acts trivially
on $N^1(Y)_\Rr$. By construction, $t$ has a generic representative in
$\bAut^0_K(Y)(K)$. Its action on $\Pic^0_{Y/K}$ is trivial by \eqref{eq:connected-picard-invariance}. Hence $t$ fixes
$c(\Pic^0(Y)_\Qq)=(W_\eta)_\Qq$ pointwise by \eqref{eq:pic group vs pic}. Therefore, $t$ fixes $W_\eta$
pointwise. This is the filtration argument of
Step~1 in the proof of Lemma~\ref{lem:translation}. If $D,D'$ lie over the
same $q$, then $D-D'\in W_\eta$, so $N_tD=N_tD'$. This shows that $e_q$ is independent of the choice of $D$. Moreover,
$N_tN_{t'}=0$ for $t,t'\in T$. Hence, $N_{tt'}=N_t+N_{t'}$.
Thus $e_q$ is a homomorphism and gives the translation on the fiber.

\medskip
\noindent Step 2. The rank of $T$ is at most $r$.

On the marked model $X_\ell$ chosen in the proof of
Lemma~\ref{mkd:lem:vertical}, take an $S$-ample Cartier divisor $A$.
We first show that $t\mapsto (t-I)[A]$ is injective on $T$, where
$[A]$ is the image in $N$. Suppose that $t$ fixes $[A]$, and choose a
lift $g$ as in Step~1 that fixes $U$ pointwise. Before quotienting by
$U$, the displacement $\delta=gA-A$ lies in $U$. The ample-class
argument of Lemma~\ref{mkd:lem:vertical} applies, and by $\pm \delta \in \Nef(X_\ell/S)$, one has $\delta=0$. Thus $gA=A$ in $N^1(X_\ell/S)_\Rr$. Since $A$ is ample,
$g$ is represented by an automorphism of $X_\ell/S$
by \cite[Lemma~2.2(2)]{CLLZ25}. Its numerical action preserves
the nef cone and the lattice of integral numerical Cartier classes,
and fixes the interior point $A$ of the nef cone. Hence this action
has finite order by Lemma~\ref{lem:compact-stabilizer}(2).
Its induced action $t$ on $N$ also has finite order. Since
$(t-I)N\subseteq W_\eta$ and $(t-I)W_\eta=0$ by Step~1,
we have $(t-I)^2=0$. Thus $t=I$ by
Lemma~\ref{lem:compact-stabilizer}(3).

The integral Weil classes induce a lattice in $N$ because $U$ is
rational. Evaluation at $[A]$ embeds $T$ into the intersection of
this lattice with $W_\eta$. Thus $T$ is a free abelian group of rank at most $r$.

\medskip
\noindent Step 3. The covering property gives full rank on every interior fiber.

Fix $q\in\Int\Eff(Y)$ and write $N_q \coloneqq \res^{-1}(q)$. By
\eqref{mkd:eq:generic-fibers}, the whole affine space $N_q$ lies in
$\Eff(X/S)/U$. Let $P\subset\Eff(X/S)/U$ be the cone generated by the
images of the finitely many cones $Q_\alpha$ of Lemma~\ref{mkd:lem:weak-inputs}.
Then $P$ is rational polyhedral and
$\Eff(X/S)/U=  \Gamma_N P$.

Let $\bar\Gamma$ be the image of $\Gamma_N$ on $N^1(Y)_\Rr$. It
preserves the lattice induced by restriction of integral Weil classes
and the nondegenerate cone $\bEff(Y)$. Apply Lemma~\ref{add:lem:nondegenerate}
to $\res(P)$ and the ray $\Rr_{\geq0}q$. As $q$ is an interior point, there are only finitely many
$\bar g\in\bar\Gamma$ satisfying $q\in\bar g\res(P)$.
Choose one lift for each $\bar g$. Then we have finitely many lifts $g_1,\ldots,g_m\in\Gamma_N$ of these elements. Thus, we have
\[
 N_q=\bigcup_{s\in \Kern}s \left(\bigcup_{i=1}^m(g_iP\cap N_q)\right).
\]
Each slice $g_iP\cap N_q$ is a compact polyhedron. Otherwise, there must be a nonzero element of $W_\eta$ which belongs to $g_iP$. By \eqref{mkd:eq:generic-fibers}, we have $(\Eff(X/S)/U) \cap W_\eta = \{0\}$, which is a contradiction.
Since $T$ has finite index in $\Kern$, after enlarging $\bigcup_{i=1}^m(g_iP\cap N_q)$, there exists a compact subset $P' \subset N_q$ which covers $N_q$ under $T$-translates.

Put $L_q=\Span_\Rr e_q(T)$. Since $TP'=N_q$ and $T$ acts trivially on $N_q/L_q$, this affine quotient is the image of the compact set $P'$.
A compact real affine space is a point. Its translation space $W_\eta/L_q$ is therefore zero, so $L_q=W_\eta$.
By Step~2, $T$ has rank at most $r=\dim W_\eta$. 
Thus $e_q(T)$ is a full lattice.
\end{proof}

\subsubsection{Orbit maps and the splitting of the Picard variety}
\label{mkd:sec:picard-splitting} 
We retain the notation used in Section~\ref{subsec:full translation lattice}.
Let \(G=\bAut^0_K(Y)\). By taking the closure of an effective divisor
on \(Y=X_\eta\) and restricting a good minimal model over \(S\) to \(\eta\),
it is straightforward to see from conditions~(1) and~(2) of
Definition~\ref{mkd:def:fiber-space} that every effective nef line bundle
on \(Y\) is semiample. Hence, by Lemma~\ref{mkd:lem:anti},
\(B=G_{\mathrm{ant}}\) is an abelian variety acting on \(Y\).
For a line bundle \(L\), use the pushforward convention
\[
 \theta_L:B\longrightarrow\Pic^0_{Y/K},\qquad
 b\longmapsto(t_b)_*L-L=t_{-b}^*L-L.
\]
For \(g\in G(K)\), the displacement of \(L\) is
\[
 g_*L-L=[g_*L\otimes L^{-1}]\in\Pic^0_{Y/K}(K).
\]
The homomorphism \(g\mapsto g_*L-L\) vanishes on \(G_{\mathrm{aff}}\),
so it factors through \(\pi:G\to A=G/G_{\mathrm{aff}}\).
By Rosenlicht's decomposition, \(\pi|_B:B\to A\) is surjective.
Its kernel \(B\cap G_{\mathrm{aff}}\) is proper and affine, hence finite.
Thus \(\pi|_B\) is an isogeny, but \(\pi|_B:B(K)\to A(K)\) need not be
surjective. Choose a \(K\)-homomorphism \(u:A\to B\) and an integer
\(n>0\) such that \((\pi|_B)\circ u=[n]_A\). For \(a=\pi(g)\), the
point \(u(a)\in B(K)\) maps to \(na\), so for every line bundle \(L\) we have
\[
 \theta_L(u(a))=n(g_*L-L).
\]
Dividing by \(n\) gives a single \(b_g=u(a)/n\in B(K)\otimes\Qq\)
such that \(\theta_L(b_g)=(g_*L-L)\otimes 1\) for every \(L\).
In particular, if \(g\) represents \(t\in T\) on the generic fiber,
then 
\begin{equation}\label{eq:action of t}
  (t-I)c(L)=c(\theta_L(b_g)).
\end{equation} 
Taking \(L=H_\eta\) for an ample line bundle $H$ on $X/S$ and applying
Proposition~\ref{mkd:prop:lattice} gives
\begin{equation}\label{mkd:eq:span-B}
 (W_\eta)_{\Qq}=c\theta_H\bigl(B(K)\otimes\Qq\bigr).
\end{equation}

For \(y\in Y(\bar K)\), let
\[
 r_y:B_{\bar K}\longrightarrow Y_{\bar K},\qquad b\longmapsto b\cdot y
\]
be the orbit morphism, and let \(a_{Y,y}\) be the Albanese morphism
sending \(y\) to zero. Define
\[
 i_{\bar K}\coloneqq a_{Y,y}\circ r_y:
 B_{\bar K}\longrightarrow\Alb(Y)_{\bar K}.
\]
Since \(\Alb(B)=B\), \cite[Corollary~4.1.7(3)]{Bri17} gives
\begin{equation}\label{eq:from bri17}
  a_{Y,y}(b\cdot z)=i_{\bar K}(b)+a_{Y,y}(z)
\end{equation} 
for every
\(z\in Y(\bar K)\), with \(i_{\bar K}\) a homomorphism.
As \(a_{Y,z}=a_{Y,y}-a_{Y,y}(z)\), we obtain
\(a_{Y,z}\circ r_z=i_{\bar K}\) for every \(z\).
In particular, replacing \(y\) by a Galois conjugate leaves the
composite unchanged, so \(i_{\bar K}\) descends to a homomorphism
\[i:B\longrightarrow\Alb(Y)\] over \(K\).
Its dual is
\begin{equation}\label{eq: i^* and r_y^*}
 i^*:\Pic^0_{Y/K}\longrightarrow B^\vee.
\end{equation}
Here \(\Pic^0_{Y/K}=\Alb(Y)^\vee\), and
\begin{equation}\label{eq:on alg trivial bundle}
i^*=r_y^*|_{\Pic^0_{Y/K}},
\end{equation}
independently
of \(y\).

Let $H_\eta$ be the ample line bundle on $Y$ fixed above, and write
$\theta_H=\theta_{H_\eta}$. The following proposition splits $\Pic^0_{Y/K}$.

\begin{proposition}[Splitting of the Picard variety]\label{mkd:prop:picard-splitting}
Under the above notation, we have the following results.
\begin{enumerate}[label=(\arabic*)]
\item The homomorphism \(i:B\to\Alb(Y)\) has finite kernel. For every
\(y\in Y(\bar K)\), the orbit map \(r_y\) is finite onto its image.

\item Let \(p:Y_{\bar K}\to Y\) be the projection. For every \(y\in Y(\bar K)\),
the line bundle \(M=r_y^*(p^*H_\eta)\) is ample on \(B_{\bar K}\).
The polarization \(\lambda\coloneqq-i^*\circ\theta_H:B\to B^\vee\) satisfies
\[
 \lambda_{\bar K}(b)=[t_b^*M\otimes M^{-1}]
 \quad (b\in B(\bar K)).
\]

\item The addition map
\[
 \Ima\theta_H\times(\Ker i^*)^0\longrightarrow\Pic^0_{Y/K},
 \qquad (p,r)\longmapsto p+r,
\]
is an isogeny. The map $i^*$ admits the rational section
\[
 j\coloneqq-\theta_H\circ\lambda^{-1}:B^\vee\longrightarrow\Pic^0_{Y/K},
 \qquad i^*\circ j=\Id_{B^\vee}.
\]
\end{enumerate}
\end{proposition}

\begin{proof}
For (1), we work over the algebraic closure $\bar K$ and fix $y\in Y(\bar K)$. By
\cite[Theorem~1.2]{BrionAction}, there is a $B_{\bar K}$-equivariant
morphism $\psi:Y_{\bar K}\to B_{\bar K}/F$ for a finite subgroup $F$.
After translating the target, we may assume that $\psi(y)=0$.
Then $\psi$ factors through $a_{Y,y}$ by the universal property of the
Albanese, giving a group homomorphism
\[
 \mu:\Alb(Y)_{\bar K}\longrightarrow B_{\bar K}/F.
\]
As $\psi$ is $B_{\bar K}$-equivariant, the composite morphism
\[
 B_{\bar K}\xrightarrow{r_y}Y_{\bar K}
 \xrightarrow{a_{Y,y}}\Alb(Y)_{\bar K}\xrightarrow{\mu}B_{\bar K}/F
\]
sends $b$ to its quotient class $\bar b$ in $B_{\bar K}/F$. Indeed, we have
\[
 \psi(b\cdot y)=(\mu\circ a_{Y,y})(b\cdot y)
 =\bar b+(\mu\circ a_{Y,y})(y)=\bar b,
\]
as $a_{Y,y}(y)$ is the identity element by construction.
As $i_{\bar K}=a_{Y,y}\circ r_y$, it follows that $\Ker i_{\bar K}\subseteq F$.
Thus $\Ker i$ is finite. The stabilizer $B_y$ lies in $\Ker i_{\bar K}$,
and each nonempty geometric fiber of $r_y$ is a translate of $B_y$.
Hence $r_y$ is proper with finite fibers and is finite onto its image.

Next, we show (2).
The line bundle $p^*H_\eta$ is ample on $Y_{\bar K}$. By (1), its
pullback $M$ along $r_y$ is ample on $B_{\bar K}$. By
\eqref{eq:on alg trivial bundle}, $i_{\bar K}^*$ agrees with $r_y^*$ on
algebraically trivial line bundles. The pushforward convention for
$\theta_H$ and the equivariance of $r_y$ therefore give
\[
 \lambda_{\bar K}(b)
 =i_{\bar K}^*\theta_{p^*H_\eta}(-b)
 =r_y^*\bigl(t_b^*(p^*H_\eta)-p^*H_\eta\bigr)
 =t_b^*M-M.
\]
This is the polarization associated to $M$. In particular, $\lambda$
is an isogeny over $K$.

Finally, we show (3).
By (2), $\lambda^{-1}\in\Hom_K(B^\vee,B)\otimes\Qq$. Hence
$j=-\theta_H\circ\lambda^{-1}$ satisfies
\[
 i^*j=-i^*\theta_H\lambda^{-1}=\lambda\lambda^{-1}=\Id_{B^\vee}.
\]
Since
\[
ji^*\theta_H=j(-\lambda)=\theta_H
\] as an equation over the rationals,
choose $n>0$ such that $nj$ is a
homomorphism. Then $(nj)i^*$ restricts to multiplication by $n$ on
$\Ima\theta_H$ and to zero on $(\Ker i^*)^0$. Hence \(\Ima\theta_H \cap (\Ker i^*)^0\)
is contained in the finite $n$-torsion subgroup of $\Ima\theta_H$.
The kernel of the addition map consists of the pairs $(p,-p)$ for $p$
in this intersection, so it is finite.

Since $i^*\theta_H=-\lambda$ is an isogeny, the restriction of $i^*$ to
$\Ima\theta_H$ is surjective with finite kernel $\theta_H(\Ker\lambda)$.
Hence $\dim\Ima\theta_H=\dim B^\vee$. Surjectivity of $i^*$ also gives
$\dim(\Ker i^*)^0=\dim\Pic^0_{Y/K}-\dim B^\vee$. The image of the
addition map is therefore a closed abelian subvariety of dimension
$\dim\Pic^0_{Y/K}$. This proves that the addition map is an isogeny.
\end{proof}

\subsubsection{Translation operators on \texorpdfstring{$W_\eta$}{Wη} and positive semidefinite forms}

The purpose of this subsection is to prove an analogue of
Lemma~\ref{lem:module} for MKD fiber spaces. More precisely, we construct
operators $A_q$ that determine the translation of any divisor class modulo
vertical classes for $q\in N^1(X_\eta)_\Qq$
(see Proposition~\ref{mkd:prop:translation-operators}(1)). We then apply
the construction of Lemma~\ref{lem:module} to obtain a single rational
inner product $h$ for which the forms $(x,y)\mapsto h(A_qx,y)$ are positive
semidefinite for effective $q$ and positive definite for big $q$
(see Proposition~\ref{mkd:prop:translation-operators}(2)).

\begin{lemma}\label{mkd:lem:pullback}
Let \(c:\Pic(Y)_{\Qq}\to N_{\Qq}\) be the closure map.
For every dominant \(K\)-morphism \(h:Y\to Y\), we have
\[
  h^*(\Ker(c))\subseteq\Ker(c).
\]
\end{lemma}
\begin{proof}
Extend $h$ to a dominant rational map $h':X\dashrightarrow X/S$. Let $p:Z\to X$, $q:Z\to X$ be projective morphisms such that $p$ is birational and $h'=q\circ p^{-1}$. As
$c(h^*L)=(p_*q^*)c(L)$, the claim follows.
\end{proof}

For a Calabi-Yau pair $(X/S,\De)$, the homomorphism
$\theta_H:\bAut^0_K(Y,\Delta_Y)\to\Pic^0_{Y/K}$ is an isogeny by
Theorem~\ref{thm:picard}(2). On passing to numerical actions, let $T$
be the image in \eqref{eq:T} and $T_0$ the subgroup in \eqref{eq:T_0}.
Lemma~\ref{lem:translation} identifies $T_0$ with a full lattice in
the movable lineality space $W$. Moreover,
\eqref{eq:module-induced-action} shows that the operators
$\theta_H^{-1}\theta_L$ descend to $c(\Pic^0(Y)_{\Qq})$.

On the other hand, for an MKD fiber space $X/S$, $\Ima\theta_H$ may be a proper abelian
subvariety of $\Pic^0_{Y/K}$. By
Proposition~\ref{mkd:prop:picard-splitting}(3), its complementary
factor up to isogeny is $(\Ker i^*)^0$. The next lemma shows that
this factor maps to zero under $c$. In terms of divisors, if $D$ is
a Cartier divisor on $X$ with $[D_\eta]\in(\Ker i^*)^0(K)$, then $D$
is numerically equivalent over $S$ to a vertical $\Qq$-divisor.

\begin{lemma}\label{mkd:lem:picard-kernel}
Under the hypotheses of Lemma~\ref{mkd:lem:weak-inputs}, we have the following.
\begin{enumerate}[label=(\arabic*)]
\item $c\bigl((\Ker i^*)^0(K)\otimes\Qq\bigr)=0$.
\item The kernel of $c\theta_H:B(K)\otimes\Qq\to(W_\eta)_{\Qq}$ is
invariant under $\End^0_K(B)$.
\end{enumerate}
\end{lemma}
\begin{proof}
For (1), let $r$ be a $\Qq$-Cartier divisor on $Y$ such that its class lies in $(\Ker i^*)^0(K)\otimes\Qq$. As $r$ is algebraically
trivial, $c(r)\in(W_\eta)_{\Qq}$. By \eqref{mkd:eq:span-B}, there is
$b\in B(K)\otimes\Qq$ such that 
\[
c(r)=c(p)
\] for $p=\theta_H(b)$. To prove that this class is zero, we construct below
a dominant $K$-morphism $F_I:Y\to Y$ whose pullback fixes $r$ and
sends $p$ to $(1+n)p$ for some integer $n>0$. Since $r-p\in\Ker(c)$,
Lemma~\ref{mkd:lem:pullback} gives $F_I^*(r-p)\in\Ker(c)$. Hence
\[
 c(r)=c(F_I^*r)=c(F_I^*p)=(1+n)c(p)=(1+n)c(r).
\]
Thus $c(r)=0$ in $N_{\Qq}$.

We give the construction for any $\beta\in\End^0_K(B)$, so that we
can also use it for (2). First choose a finite Galois extension $K'/K$
of degree $d$ and a point $y\in Y(K')$. Set
\begin{equation}\label{eq:Galois average}
 u_y=(-\theta_H^\vee)_{K'}\circ a_{Y,y}:Y_{K'}\longrightarrow B^\vee_{K'},
 \qquad
 a_{K'}
       =\sum_{\sigma\in\Gal(K'/K)}u_{\sigma(y)}.
\end{equation}
The Galois group permutes the summands, so $a_{K'}$ descends to a
$K$-morphism 
\begin{equation}\label{eq:a}
  a:Y\longrightarrow B^\vee.
\end{equation} For each $\sigma\in\Gal(K'/K)$,
pullback by $a_{Y,\sigma(y)}$ identifies $\Alb(Y)^\vee_{K'}$ with
$\Pic^0_{Y/K}\times_K K'$. Under this identification,
\begin{equation}\label{eq:pullbakc u}
  u_{\sigma(y)}^*=(-\theta_H^\vee)^\vee=-\theta_H
\end{equation} over $K'$.
Moreover, for $b\in B(\bar K)$ and $z\in Y(\bar K)$, \eqref{eq:from bri17} gives
\[
 a_{Y,\sigma(y)}(b\cdot z)-a_{Y,\sigma(y)}(z)=i(b).
\]
Applying $-\theta_H^\vee$ gives
\begin{equation}\label{eq:change of u}
  u_{\sigma(y)}(b\cdot z)-u_{\sigma(y)}(z)=-\theta_H^\vee i(b).
\end{equation}
Since $i^*=i^\vee$, we have $(i^*)^\vee=i$. Dualizing the definition $\lambda=-i^*\theta_H$
therefore gives
\[
 \lambda^\vee=-\theta_H^\vee(i^*)^\vee=-\theta_H^\vee i.
\]
By Proposition~\ref{mkd:prop:picard-splitting}(2), $\lambda$ is an isogeny $B\to B^\vee$ given over $\bar K$ by
$b\mapsto[t_b^*M\otimes M^{-1}]$ for the ample line bundle
$M=r_y^*(H_\eta|_{Y_{\bar K}})$. Thus, $\lambda^\vee=\lambda$ by \cite[Proposition~7.4.3]{ConradFeng}.
By \eqref{eq:change of u}, each summand of $a_{K'}$ in \eqref{eq:Galois average} changes by $-\theta_H^\vee i(b)=\lambda(b)$. For $a: Y \to B^\vee$ defined in \eqref{eq:a}, summing over the $d$ conjugates gives
\[
a(b\cdot z)=a(z)+d\lambda(b).
\] Moreover, by \eqref{eq:pullbakc u}, we have
\[
 a^*=-d\theta_H.
\]

Choose a positive integer $n$ clearing the denominators of $\beta$ and
$(1/d)\beta\lambda^{-1}$. Then $I+n\beta\in\End_K(B)$ and
\[v\coloneqq (n/d)\beta\lambda^{-1}\] is a homomorphism $B^\vee\to B$.
Applying \eqref{eq:tate-isogeny-criterion} to $u=I+n\beta$ on $B$, we see that
$I+n\beta$ is an isogeny if and only if $P(n)\ne 0$, where
\[
 P(t)=\det(I+t\beta\mid V_\ell B).
\]
As $P(0)=1$, $P$ is a nonzero polynomial. After replacing $n$
by a positive multiple we may assume that $I+n\beta$ is an isogeny.

Define a morphism $F_\beta : Y \to Y$ by
\begin{equation}\label{eq:def of F}
F_\beta(z)\coloneqq v(a(z))\cdot z.
\end{equation}
Since $v=(n/d)\beta\lambda^{-1}$, we have $v\circ(d\lambda)=n\beta$.
Using $a(b\cdot z)=a(z)+d\lambda(b)$ and the additive group law on $B$, we obtain
\[
 \begin{aligned}
 F_\beta(b\cdot z)
 &=v(a(b\cdot z))\cdot(b\cdot z)\\
 &=\bigl(v(a(z))+v(d\lambda(b))+b\bigr)\cdot z\\
 &=\bigl(b+(n\beta)(b)\bigr)\cdot\bigl(v(a(z))\cdot z\bigr)\\
 &=\bigl((I+n\beta)b\bigr)\cdot F_\beta(z).
 \end{aligned}
\]
Since $F_\beta(z)$ belongs to the orbit of $z$ and $I+n\beta$ is
surjective, $F_\beta$ maps each geometric $B$-orbit onto itself.
As $F_\beta(z)$ belongs to $B \cdot z$ by \eqref{eq:def of F}, it follows that $F_\beta$ is dominant.

Let $m:B\times Y\to Y$ be the action and $p_1,p_2$ the projections.
For an algebraically trivial class $L$ and $y\in Y(\bar K)$, the restrictions of
$(m^*L)_{\bar K}$ to $B_{\bar K}\times\{y\}$ and $\{0\}\times Y_{\bar K}$
are $r_y^*L_{\bar K}=i_{\bar K}^*L_{\bar K}$ by \eqref{eq:on alg trivial bundle}
and $L_{\bar K}$, respectively. By the product decomposition
\[
 \Pic^0(B_{\bar K}\times Y_{\bar K})\simeq B^\vee(\bar K)\times\Pic^0(Y_{\bar K}),
\]
these restrictions give $m^*L=p_1^*i^*L+p_2^*L$ over $\bar K$.
Pulling back along $z\mapsto(v(a(z)),z)$ and using the injectivity in
\eqref{eq:invariant picard} gives
\[
 F_\beta^*L=L+a^*v^\vee i^*L.
\]
It follows that $F_\beta^*r=r$ for $r\in(\Ker i^*)^0(K)\otimes\Qq$.
For $p=\theta_H(b)$, substituting $i^*\theta_H=-\lambda$ and
$a^*=-d\theta_H$ gives
\[
 F_\beta^*\theta_H(b)
 =\theta_H(b)+d\theta_H(v^\vee\lambda(b))
 =\theta_H\bigl((I+n\beta^\dagger)b\bigr)
 \quad \text{where} \quad \beta^\dagger=\lambda^{-1}\beta^\vee\lambda.
\]
Taking $\beta=I$ gives the two identities used in (1).

\medskip

For (2), let $b\in\Ker(c\theta_H)$. Applying
Lemma~\ref{mkd:lem:pullback} to $\theta_H(b)$ and $F_\beta$, we obtain
\[
 0=c(F_\beta^*\theta_H(b))
  =c\theta_H(b)+n\,c\theta_H(\beta^\dagger b)
  =n\,c\theta_H(\beta^\dagger b).
\]
Thus $\beta^\dagger b\in\Ker(c\theta_H)$. Since the Rosati involution
is a bijection on $\End^0_K(B)$, this proves (2).
\end{proof}

Let $\lambda$ be the polarization of
Proposition~\ref{mkd:prop:picard-splitting}(2). For
$q\in N^1(Y)_{\Qq}$, choose $L\in\Pic(Y)_{\Qq}$ with $[L]=q$ and put
\[
 \lambda_q\coloneqq -i^*\circ\theta_L
 \in\operatorname{Hom}_K(B,B^\vee)\otimes\Qq,\qquad
 \alpha_q\coloneqq\lambda^{-1}\circ\lambda_q\in\End^0_K(B),
\]
where $L\mapsto\theta_L$ is extended $\Qq$-linearly.
Since $\theta_L=0$ for algebraically trivial $L$, both maps depend
only on $q$.

\begin{proposition}[Translation operators and positive semidefinite forms]\label{mkd:prop:translation-operators}
Under the hypotheses of Lemma~\ref{mkd:lem:weak-inputs}, let $T$ be the
translation lattice of Proposition~\ref{mkd:prop:lattice} and retain the
notation above.
\begin{enumerate}[label=(\arabic*)]
\item For $q=[L]\in N^1(Y)_{\Qq}$, the operator $\alpha_q$ induces a
unique operator $A_q$ on $(W_\eta)_{\Qq}$ satisfying
$A_q\circ c\theta_H=c\theta_H\circ\alpha_q$. The assignment $q\mapsto A_q$
is rational linear, $A_{[H_\eta]}=I$, and for every $t\in T$ we have
\begin{equation}\label{mkd:eq:displacement}
 (t-I)c(L)=A_q\bigl((t-I)c(H_\eta)\bigr).
\end{equation}
\item There exists a rational positive definite symmetric bilinear form
$h$ on $(W_\eta)_{\Qq}$ for which every $A_q$ is self-adjoint.
After extension to $\Rr$, the bilinear form $(x,y)\mapsto h(A_qx,y)$
is symmetric for every $q\in N^1(Y)_{\Rr}$. It is positive semidefinite
for $q\in\Eff(Y)$ and positive definite for big $q$.
\end{enumerate}
\end{proposition}
\begin{proof}
For (1), by \eqref{mkd:eq:span-B}, every element of $(W_\eta)_{\Qq}$ has the
form $c(\theta_H(b))$ for some $b\in B(K)\otimes\Qq$. Thus $A_q$ is
uniquely determined by
\[
 A_q\bigl(c(\theta_H(b))\bigr)\coloneqq c\bigl(\theta_H(\alpha_q b)\bigr).
\]
Lemma~\ref{mkd:lem:picard-kernel}(2) shows that $\alpha_q$ preserves
$\Ker(c\theta_H)$, so the right side is independent of the choice of $b$.
Linearity in $q$ follows from additivity of $L\mapsto\theta_L$, and
$\alpha_{[H_\eta]}=I$ gives $A_{[H_\eta]}=I$. Moreover,
\[
 i^*(\theta_L-\theta_H\alpha_q)=-\lambda_q+\lambda\alpha_q=0.
\]
After clearing denominators, the image of this difference lies in
$(\Ker i^*)^0$ because $B$ is connected. By Lemma~\ref{mkd:lem:picard-kernel}(1),
applying $c$ to $\theta_L(b)-\theta_H(\alpha_q b)$ therefore gives zero. Hence
\[
 c(\theta_L(b))=c(\theta_H(\alpha_q b))=A_q\bigl(c(\theta_H(b))\bigr).
\]
For $t\in T$, choose a generic representative $g\in\bAut^0_K(Y)(K)$
as in Step~1 of the proof of Proposition~\ref{mkd:prop:lattice}.
Equation~\eqref{eq:action of t} applied to $L$ and to $H_\eta$ gives
\[
 (t-I)c(L)=c(\theta_L(b_g)),\qquad
 (t-I)c(H_\eta)=c(\theta_H(b_g))
\]
for the same $b_g\in B(K)\otimes\Qq$. Taking $b=b_g$ proves
\eqref{mkd:eq:displacement}.

\medskip

For (2), let $y\in Y(\bar K)$. The same calculation as in
Proposition~\ref{mkd:prop:picard-splitting}(2) gives
\begin{equation}\label{mkd:eq:orbit-polarization}
(\lambda_q)_{\bar K}=-\theta_{r_y^*L_{\bar K}}.
\end{equation}
Thus, under
\eqref{eq:rosati-ns-identification}, the class of $r_y^*L_{\bar K}$
corresponds to $\alpha_q$. In particular, $\alpha_q$ is Rosati
self-adjoint. If $L=\mathcal O_Y(D)$ for an effective divisor $D$,
choose $y$ outside $\operatorname{Supp}(D_{\bar K})$. Since $r_y(0)=y$,
the defining section of $D$ pulls back to a section nonzero at $0$.
Hence $r_y^*L_{\bar K}$ is effective on the abelian variety $B_{\bar K}$
and is therefore nef. By the nef criterion following
\eqref{eq:ample is positive definite} in Section~\ref{subsec:abelian-background},
$\alpha_q$ is positive semidefinite. By linearity in $q$, this proves
positive semidefiniteness for every $q\in\Eff(Y)$. If $q$ is big,
write $q=\varepsilon[H_\eta]+e$ with $\varepsilon>0$ and $e\in\Eff(Y)$.
Since $\alpha_{[H_\eta]}=I$, the operator $\alpha_q=\varepsilon I+\alpha_e$
is positive definite.

To construct a rational positive definite form $h$ on $(W_\eta)_{\Qq}$,
we apply the construction in the proof of Lemma~\ref{lem:module} to
$\mathcal A=\End^0_K(B)$ acting on $(W_\eta)_{\Qq}$ as follows.
For $a\in\mathcal A$ and $x\in(W_\eta)_{\Qq}$, choose
$b\in B(K)\otimes\Qq$ with $x=c(\theta_H(b))$ using \eqref{mkd:eq:span-B}, and put
\[
 a\cdot x\coloneqq c\bigl(\theta_H(a(b))\bigr).
\]
Two lifts of $x$ differ by an element of $\Ker(c\theta_H)$.
By Lemma~\ref{mkd:lem:picard-kernel}(2), $a$ preserves this kernel,
so $a\cdot x$ is independent of the lift. In particular,
$\alpha_q\cdot x=A_q(x)$.
Choose a rational basis $x_1,\ldots,x_m$ of $(W_\eta)_{\Qq}$ and let
\[
 \pi:\mathcal A^m\longrightarrow (W_\eta)_{\Qq},\qquad
 (a_1,\ldots,a_m)\longmapsto\sum_{i=1}^m a_i\cdot x_i.
\]
Take the orthogonal complement of $\Ker(\pi)$ with respect to the sum
of the trace forms \eqref{eq:module-trace-form} on the $m$ factors.
By \eqref{eq:invariant-orthogonal-complement}, this complement is an
$\mathcal A$-submodule, and $\pi$ restricts to an isomorphism from it
onto $(W_\eta)_{\Qq}$. 

For $x,y\in(W_\eta)_{\Qq}$, let $(u_i)$ and
$(v_i)$ be their unique lifts in this complement. Then the required form is
\[
 h(x,y)\coloneqq \sum_{i=1}^m\Tr(u_i^\dagger v_i).
\]
As in \eqref{eq:adjoint under g} of Lemma~\ref{lem:module}, this form satisfies
$h(ax,y)=h(x,a^\dagger y)$ for all $a\in\mathcal A$. Since
$\alpha_q^\dagger=\alpha_q$ and $A_q$ is its action on $(W_\eta)_{\Qq}$,
\[
 h(A_qx,y)=h(x,A_qy)=h(A_qy,x),
\]
where the second equality follows from \eqref{eq:symmetry_A}. Thus $A_q$ is
self-adjoint and $(x,y)\mapsto h(A_qx,y)$ is symmetric. By linearity
in $q$, these identities extend to real classes. Applying the positivity argument
of Lemma~\ref{lem:module} to $\alpha_q$ (see \eqref{eq:positive-operator-square-root}
and \eqref{eq: g positive}) shows that
$(x,y)\mapsto h(A_qx,y)$ is positive semidefinite for effective $q$
and positive definite for big $q$.
\end{proof}

\subsubsection{The polarized translation presentation of the effective cone}\label{mkd:sec:fibers}
Proposition~\ref{mkd:prop:translation-operators}(1) determines the direction of a
translation over a given class $q$. To identify the fiber of the cone
itself, we also need an origin in each fiber, varying linearly with
$q$. This matters on the boundary of $\Eff(Y)$, where $A_q$ may have
a proper image in $W_\eta$. Lemma~\ref{mkd:lem:restriction-section} constructs such a section of
$\res$ using the orbit maps. We then identify the effective fiber over $q$.

Under the hypotheses of Lemma~\ref{mkd:lem:weak-inputs}, fix a finite
Galois extension $K'/K$ and a point $y_0\in Y(K')$. Define
\[
 \mathcal R:\Pic(Y)_{\Qq}\longrightarrow\Pic(B)_{\Qq},\qquad
 \mathcal R(L)\coloneqq \frac1{[K':K]}
       \sum_{\sigma\in\Gal(K'/K)}r_{\sigma(y_0)}^*L_{K'}.
\]
For $P\in\Pic^0_{Y/K}(K)\otimes\Qq$, each summand $r_{\sigma(y_0)}^*P$ equals $i^*P$
after base change by \eqref{eq:on alg trivial bundle}. Hence
$\mathcal R(P)=i^*P$.

On $B$, the map $o(M)\coloneqq\tfrac12(M-[-1]^*M)$ is the projection
onto $\Pic^0(B)_{\Qq}=B^\vee(K)\otimes\Qq$ by \eqref{eq:action of inverse}.
Recall from Proposition~\ref{mkd:prop:picard-splitting}(3) that
$j=-\theta_H\circ\lambda^{-1}$ is a rational section of $i^*$. Set
\[
 \delta(L)\coloneqq cj\bigl(o(\mathcal R(L))\bigr)\in(W_\eta)_{\Qq}.
\]

\begin{lemma}\label{mkd:lem:restriction-section}
With the above notation, the formula
\begin{equation}\label{mkd:eq:section}
 s(q)\coloneqq cL-\delta(L)\qquad(q=[L]\in N^1(Y)_{\Qq}),
\end{equation}
defines a $\Qq$-linear section of $\res:N_{\Qq}\to N^1(Y)_{\Qq}$.
In particular, after extending scalars to $\Rr$, we have
\begin{equation}\label{mkd:eq:section-splitting}
 N=W_\eta\oplus s(N^1(Y)_{\Rr}).
\end{equation}
\end{lemma}

\begin{proof}
Let $P\in\Pic^0_{Y/K}(K)\otimes\Qq$. Since $\mathcal R(P)=i^*P$
is algebraically trivial on $B$, we have $o(\mathcal R(P))=i^*P$.
Thus $\delta(P)=cji^*P$. Since $i^*j=\Id_{B^\vee}$, the difference
$P-ji^*P$ lies in $(\Ker i^*)^0(K)\otimes\Qq$, on which $c$ vanishes
by Lemma~\ref{mkd:lem:picard-kernel}(1). Hence $\delta(P)=cP$.

Any two representatives of $q$ in $\Pic(Y)_{\Qq}$ differ by such a $P$.
By linearity,
\[
 c(L+P)-\delta(L+P)=cL-\delta(L)+cP-\delta(P)=cL-\delta(L).
\]
Thus
\eqref{mkd:eq:section} defines a $\Qq$-linear map on $N^1(Y)_{\Qq}$.
Finally, $\res(cL)=[L]$ and $\delta(L)\in W_\eta=\Ker(\res)$, giving
$\res(s(q))=q$.
\end{proof}

\begin{remark}
Both Lemma~\ref{mkd:lem:restriction-section} and
Theorem~\ref{thm:picard}(1) use inversion on $B$. In the Calabi-Yau
case, the product cover and the vanishing $H^1(F,\mathcal O_F)^G=0$
give an involution $J$ on $\Pic(Y_{\bar K})_{\Qq}$ which acts as $-1$
on $\Pic^0(Y_{\bar K})_{\Qq}$ by \eqref{eq:picard-expanded-involution}.
Thus $\tfrac12(L+JL)$ depends only on the numerical class of $L$
already in $\Pic(Y_{\bar K})_{\Qq}$. In the MKD case, restriction to
a $B$-orbit kills the factor $(\Ker i^*)^0$ of
Proposition~\ref{mkd:prop:picard-splitting}(3). Since the section in
\eqref{mkd:eq:section} takes values in $N_{\Qq}$, it suffices that $c$
vanishes on $(\Ker i^*)^0(K)\otimes\Qq$, as shown in
Lemma~\ref{mkd:lem:picard-kernel}(1). This allows us to use inversion
directly on the orbit pullbacks.
\end{remark}

\begin{lemma}\label{mkd:lem:abelian-boundary}
In the setting of Lemma~\ref{mkd:lem:weak-inputs}, let $L$ be an
effective line bundle on $Y$ and put $q=[L]$. Then
$o(\mathcal R(L))\in(\Ima\lambda_q)(K)\otimes\Qq$.
Consequently, for the section $s$ of Lemma~\ref{mkd:lem:restriction-section},
we have $cL-s(q)=\delta(L)\in\Ima A_q$.
\end{lemma}
\begin{proof}
\noindent First, we show that $o(\mathcal R(L))$ belongs to $(\Ima\lambda_q)(K)\otimes\Qq$.

For $y\in Y(\bar K)$, put
$M_y\coloneqq r_y^*L_{\bar K}$ and $P_y\coloneqq M_y-[-1]^*M_y\in B^\vee(\bar K)$.
By \eqref{mkd:eq:orbit-polarization}, $-\theta_{M_y}=(\lambda_q)_{\bar K}$
for every $y$. In particular,
the abelian subvariety $C=(\Ker\lambda_q)^0$ is independent of $y$.
Let $\kappa:C\hookrightarrow B$ be the inclusion. By
\eqref{eq:picard-expanded-annihilator},
$\Ima\lambda_q=(\Ker\kappa^\vee)^0$, where $\kappa^\vee$ is restriction
of algebraically trivial line bundles to $C$.

Choose a nonzero section of $L$. If its value at $y$ is nonzero, its
pullback to $B_{\bar K}$ is nonzero at the origin, so $M_y$ is effective.
Applying \eqref{eq:picard-expanded-restriction-trivial} to $M_y$ gives
$M_y|_{C_{\bar K}}\simeq\mathcal O_{C_{\bar K}}$. Hence
$\kappa^\vee(P_y)=0$, since inversion preserves $C$. We need this
vanishing also at the conjugates of the fixed point $y_0$, where the
chosen section might vanish. The action map $B_{\bar K}\times Y_{\bar K}
\to Y_{\bar K}$ gives the family of line bundles $M_y$, so
$y\mapsto\kappa^\vee(P_y)$ is a morphism $Y_{\bar K}\to C^\vee_{\bar K}$.
Its zero locus is closed and contains the dense open set on which the
section is nonzero. Thus $\kappa^\vee(P_y)=0$ for every $y$.

Write $d=[K':K]$. In additive Picard notation, the definitions of
$\mathcal R$ and $o$ give
\[
 2d\,o(\mathcal R(L))=\sum_{\sigma\in\Gal(K'/K)}P_{\sigma(y_0)}.
\]
The sum is Galois invariant, hence is a $K$-point of $\Ker\kappa^\vee$.
Since the component group $\Ker\kappa^\vee/(\Ker\kappa^\vee)^0$ is finite, a positive
multiple of this point lies in $(\Ker\kappa^\vee)^0=(\Ima\lambda_q)(K)$. Dividing by that
multiple and by $2d$ proves the first assertion.

Next, we show that $\delta(L)\in\Ima A_q$.

Apply the Galois-sum argument of \eqref{eq:picard-galois-point-lift}
to the surjection $\lambda_q:B\to\Ima\lambda_q$. It gives
$b\in B(K)\otimes\Qq$ with $\lambda_q(b)=o(\mathcal R(L))$.
Using $j=-\theta_H\lambda^{-1}$ from
Proposition~\ref{mkd:prop:picard-splitting}(3),
$\alpha_q=\lambda^{-1}\lambda_q$, and
Proposition~\ref{mkd:prop:translation-operators}(1), we obtain
\[
 \delta(L)=cj\lambda_q(b)
 =-c\bigl(\theta_H(\alpha_q b)\bigr)
 =-A_q\bigl(c(\theta_H(b))\bigr)\in\Ima A_q.
\]
\end{proof}

As before, we write $\Gamma_N$ for the image of $\Gamma$ in $\GL(N)$ under the quotient action.

\begin{proposition}[Polarized translation presentation of the effective cone]\label{mkd:prop:fibers}
Under the hypotheses of Lemma~\ref{mkd:lem:weak-inputs}, $\Eff(X/S)/U$ admits a polarized
translation presentation over $\Eff(Y)$ for $\Gamma_N$ satisfying the
nondegenerate quotient conditions of Definition~\ref{def:translation-presentation}.
In the splitting \eqref{mkd:eq:section-splitting}, we have
\[
 {\Eff(X/S)/U}=\{(w,q) \mid q\in\Eff(Y),\ w\in\Ima A_q\}.
\]
\end{proposition}
\begin{proof}
\noindent Step 1. We prove the inclusion
\[
 \Eff(X/S)/U\ \subset\
 \{(w,q)\mid q\in\Eff(Y),\ w\in\Ima A_q\}.
\]

In the coordinates of \eqref{mkd:eq:section-splitting}, 
$x\in N$ corresponds to $(x-s(\res x),\res x)$.
Every effective real divisor class is a finite sum
$x=\sum_i a_i c(L_i)$ with $a_i>0$ and $L_i$ effective line bundles
on $Y$. Put $q_i=[L_i]$ and
$q=\sum_i a_iq_i\in\Eff(Y)$. By
Lemma~\ref{mkd:lem:abelian-boundary}, $c(L_i)-s(q_i)\in\Ima A_{q_i}$. As $A_{q_i}$
are symmetric positive semidefinite, by Lemma~\ref{lem:psd}, we have
\[
 x-s(q)=\sum_i a_i\bigl(c(L_i)-s(q_i)\bigr)
 \in\sum_i\Ima A_{q_i}
 =\Ima\Bigl(\sum_i a_iA_{q_i}\Bigr)=\Ima A_q.
\]

\medskip
\noindent Step 2. For each $q\in\Eff(Y)$, we prove the reverse inclusion
\[
 s(q)+\Ima A_q\ \subset\
 (\Eff(X/S)/U)\cap\res^{-1}(q).
\]

By \eqref{mkd:eq:generic-fibers}, there exists $x \in  (\Eff(X/S)/U)\cap\res^{-1}(q)$.
By Proposition~\ref{mkd:prop:lattice}, the vectors
$(t-I)c(H_\eta)$, for $t\in T$, form a full lattice in $W_\eta$.
Its convex hull is $W_\eta$. Equation~\eqref{mkd:eq:displacement}
extends by real linearity to $(t-I)x=A_q((t-I)c(H_\eta))$.
Thus,
\[
 \Conv(Tx)
 =x+A_q\bigl(\Conv\{(t-I)c(H_\eta)\mid t\in T\}\bigr)
 =x+\Ima A_q.
\]
As the effective cone is convex and $T$ preserves it and fixes $q$, we have 
\[\Conv(Tx)\subset  (\Eff(X/S)/U)\cap\res^{-1}(q).\] By Step~1, $x-s(q)\in\Ima A_q$,
and hence $x+\Ima A_q=s(q)+\Ima A_q$. This proves the desired inclusion.

\medskip
\noindent Step 3. We give the coordinates of the polarized translation
presentation. 

Choose a $\Zz$-basis $t_1,\ldots,t_r$ of $T$.
By Proposition~\ref{mkd:prop:lattice}, $v_i\coloneqq (t_i-I)c(H_\eta)$ form
a rational basis of $W_\eta$. In this basis, we write $A_q$ also for the
matrix of the operator $A_q$. The Gram matrix of $h$ is
\[
 G_0=\bigl(h(v_i,v_j)\bigr)_{1\leq i,j\leq r}.
\]
It is rational, symmetric and positive
definite. Self-adjointness gives $A_q^{\mathsf T}G_0=G_0A_q$,
so $G_0A_q$ is symmetric. Since $q\mapsto A_q$ is rational linear,
we obtain a rational linear map
\begin{equation}\label{mkd:eq:gram-matrix-family}
 B:N^1(Y)_{\Rr}\longrightarrow\Sym_r(\Rr),\qquad
 B(q)\coloneqq G_0A_q.
\end{equation}
Since $u^{\mathsf T}B(q)u=h(u,A_qu)$,
Proposition~\ref{mkd:prop:translation-operators}(2) gives
\begin{equation}
 B(q)\geq0\quad(q\in\Eff(Y)) \quad \text{and} \quad
 B(q)>0\quad(q\in\Int\Eff(Y)).
\end{equation}
If $u$ is the coordinate column of $x-s(q)$, put $w=G_0u$. Since
$G_0$ is invertible, $u\in\Ima A_q$ if and only if
$w\in G_0(\Ima A_q)=\Ima B(q)$. Thus Steps~1 and~2 give, in the new
coordinates,
\begin{equation}\label{mkd:eq:polarized}
 \Eff(X/S)/U=\mathcal C_B(\Eff(Y))
 =\{(w,q)\mid q\in\Eff(Y),\ w\in\Ima B(q)\}.
\end{equation}
Finally, for $n=(n_1,\ldots,n_r)^{\mathsf T}\in\Zz^r$, put
$t_n=t_1^{n_1}\cdots t_r^{n_r}$. Evaluation at $[H_\eta]$ is a
homomorphism by Proposition~\ref{mkd:prop:lattice}, so
$(t_n-I)c(H_\eta)=\sum_i n_iv_i$ has coordinate column $n$.
By Proposition~\ref{mkd:prop:lattice} and \eqref{mkd:eq:displacement}, $t_n$ adds $A_qn$ to $u$.
It therefore adds $G_0A_qn=B(q)n$ to $w$. This shows
\begin{equation}
 t_n(w,q)=(w+B(q)n,q)\qquad(n\in\Zz^r).
\end{equation}
The group $\Gamma_N$ preserves $\Eff(X/S)/U$ and $W_\eta=\Ker(\res)$,
and Proposition~\ref{mkd:prop:lattice} gives $T$ as a normal subgroup
of finite index in the kernel of its action on $N^1(Y)_{\Rr}$.
This proves the existence of the polarized translation presentation.

\medskip
\noindent Step 4. We verify the nondegenerate quotient conditions.

The quotient cone is $D=\Eff(Y)$ in $N^1(Y)_{\Rr}$. Since $Y$ is
projective, $\overline D=\bEff(Y)$ is nondegenerate. Every effective class is a finite
nonnegative linear combination of rational prime divisor classes, so
\[
 D\subseteq\Conv\bigl(\bEff(Y)\cap N^1(Y)_{\Qq}\bigr)=D_+.
\]
Moreover, the
restrictions of integral Weil divisor classes on $X$ form a full lattice
in $N^1(Y)_{\Qq}$. The image of $\Gamma_N$ on $N^1(Y)_{\Rr}$ preserves
this lattice. This verifies the nondegenerate quotient conditions
in Definition~\ref{def:translation-presentation}.
\end{proof}

\subsubsection{The polarized translation presentation of the movable cone}
For the movable cone we now assume all four conditions in
Definition~\ref{mkd:def:fiber-space}. As in the proof of
Lemma~\ref{mkd:lem:vertical}, let
\[
 W_m=\bMov(X/S)\cap(-\bMov(X/S)),\qquad W_0=U\cap W_m.
\]
Let \[\pi_0:N^1(X/S)_{\Rr}\longrightarrow V'\coloneqq N^1(X/S)_{\Rr}/W_0\]
be the quotient map. In $V'$ we write
\[
 W=\pi_0(W_m)=W_m/W_0,\qquad C=\pi_0(\Mov(X/S)).
\]
Let \[p:V'\longrightarrow V'/W\] be the quotient by $W$. For a cone in
$N^1(X/S)_{\Rr}$, we also write $p$ for $p\circ\pi_0$.
Let \[\Gamma_{V'}\coloneqq\Ima(\Gamma\longrightarrow\GL(V'))\] be the numerical
group acting faithfully on $V'$.

\begin{proposition}[Polarized translation presentation of the movable cone]\label{mkd:prop:movable-presentation}
For an MKD fiber space $X/S$, the cone $C$ admits a polarized translation
presentation over $p(C)$ for the action of $\Gamma_{V'}$. Moreover,
the kernel of \(\Gamma\to\Gamma_{V'}\) is finite and
\(\Mov(X/S)+W_0=\Mov(X/S)\).
\end{proposition}
\begin{proof}
\noindent Step 1. We pass to the quotient by $W_0$.

The spaces $W_m$ and $U$ are rational by
\cite[Proposition~3.15(2)]{CLLZ25} and Lemma~\ref{mkd:lem:vertical},
respectively. Hence $W_0=W_m\cap U$ is rational. Since
$\Mov(X/S)=\bMov(X/S)\cap\Eff(X/S)$ by \cite[Proposition~3.8]{CLLZ25}, we have
$\Mov(X/S)+W_0=\Mov(X/S)$. Write
\[
 \sigma:V'\longrightarrow N \quad \text{with} \quad
 \Ker(\sigma)=U/W_0.
\]
Since $W_0\subseteq U$, the action of $\Gamma$ on $N$ factors through
$\Gamma_{V'}$. Thus $\Ker(\Gamma\to\Gamma_{V'})$ is contained in
$\Ker(\Gamma\to\Gamma_N)$, which is finite by Lemma~\ref{mkd:lem:vertical}.
As the restriction of $W$ to $N^1(Y)_{\Rr}$ is zero, the restriction map factors through $p$. For
$q=p(D)$, we write $\res(q)=\res(\sigma D)$. Moreover
$W\cap\Ker(\sigma)=0$, so $\sigma$ identifies $W$ with the rational
subspace
\begin{equation}\label{mkd:eq:movable-lineality-image}
 Z=\sigma(W)\subseteq W_\eta.
\end{equation}

\medskip
\noindent Step 2. We construct a full translation lattice in $W$.

For $g\in\Gamma_{V'}$, write $\bar g$ for its image in $\Gamma_N$.
Let $T$ be the translation lattice of Proposition~\ref{mkd:prop:lattice}
and put
\[
 \widetilde T\coloneqq
 \{g\in\Gamma_{V'}\mid g|_{U/W_0}=\Id,\ \bar g\in T\}.
\]
Then $\widetilde T$ has finite index in $\Ker(\Gamma_{V'}\to\GL(N^1(Y)_{\Rr}))$
by Lemma~\ref{mkd:lem:vertical} and Proposition~\ref{mkd:prop:lattice}.
For each $t\in\widetilde T$, $t-I$ lowers the filtration
\[
 0\subseteq U/W_0\subseteq\Ker(\res\circ\sigma)\subseteq V'.
\]
Indeed, $t$ acts trivially on $N^1(Y)_{\Rr}$ and fixes $U/W_0$
pointwise by construction. Its image $\bar t\in T$ fixes $W_\eta$
pointwise by Proposition~\ref{mkd:prop:lattice}: as shown in Step~1
of its proof, a generic representative in $\bAut^0_K(Y)(K)$ acts
trivially on $\Pic^0_{Y/K}$, and $c(\Pic^0(Y)_{\Qq})=(W_\eta)_{\Qq}$.
For $D\in\Ker(\res\circ\sigma)$ we have $\sigma D\in W_\eta$, so
$\sigma((t-I)D)=(\bar t-I)\sigma D=0$. Thus, $t-I$ maps $V'$ into
$\Ker(\res\circ\sigma)$, then into $\Ker(\sigma)=U/W_0$, and then
to zero. Hence $(t-I)^3=0$. Since $t$ preserves $W$ and
$\sigma(W)\subseteq W_\eta$, we also have
$(t-I)W\subseteq W\cap\Ker(\sigma)=0$.

Put $K_p=\Ker(\Gamma_{V'}\to\GL(V'/W))$. Since restriction to
$N^1(Y)_{\Rr}$ factors through $p$, the image $\bar g\in\Gamma_N$ of
each $g\in K_p$ lies in $\Kern=\Ker(\Gamma_N\to\GL(N^1(Y)_{\Rr}))$.
By Proposition~\ref{mkd:prop:lattice}, $T$ is normal in $\Kern$.
Thus we have a homomorphism
\[
 \Phi:K_p\longrightarrow\GL(U/W_0)\times(\Kern/T),\qquad
 g\longmapsto\bigl(g|_{U/W_0},\,\bar gT\bigr).
\]
By the definition of $\widetilde T$, we have
\[
 T_0\coloneqq K_p\cap\widetilde T=\Ker(\Phi)
 =\{g\in K_p\mid g|_{U/W_0}=\Id,\ \bar g\in T\}.
\]
The image on $U/W_0$ is finite by Lemma~\ref{mkd:lem:vertical}, and
$\Kern/T$ is finite by Proposition~\ref{mkd:prop:lattice}. Hence
$T_0$ is a finite index normal subgroup of $K_p$.

Fix an $S$-ample Cartier
divisor $H$ as in Proposition~\ref{mkd:prop:lattice}, and also denote
its class in $V'$ by $H$. Since $T_0$ acts trivially on both $V'/W$
and $W$, evaluation
\begin{equation}\label{mkd:eq:evaluation}
 T_0\longrightarrow W,\qquad t\longmapsto (t-I)H
\end{equation}
is a homomorphism. 

To prove injectivity of \eqref{mkd:eq:evaluation}, suppose $(t-I)H=0$.
The image $\bar t\in T$ of $t$ then satisfies
\[
 (\bar t-I)\sigma H=\sigma\bigl((t-I)H\bigr)=0.
\]
Since $H_\eta$ is ample, Proposition~\ref{mkd:prop:lattice} gives
injectivity of evaluation at $\sigma H$ on $T$. Hence $\bar t=I$,
so $t\in\Ker(\Gamma_{V'}\to\Gamma_N)$. This kernel is finite as the
image of $\Ker(\Gamma\to\Gamma_N)$. Thus $t$ has finite order.
We have already shown that $(t-I)^3=0$, so $t$ is also unipotent.
Thus $t=I$ by Lemma~\ref{lem:compact-stabilizer}(3), proving injectivity.

To prove that the image of \eqref{mkd:eq:evaluation} is full rank, fix $w\in W_{\Qq}$. The image of $\widetilde T$
in $\Gamma_N$ has finite index in $T$, so its evaluation at $\sigma H$
is a full lattice in $W_\eta$. Thus some $t\in\widetilde T$ and some integer
$m>0$ satisfy
\[
 \delta=(t-I)H,\qquad \delta-mw\in U/W_0.
\]
Since $t$ fixes $W$ and $U/W_0$ pointwise, it fixes $\delta$. Therefore
$t^nH=H+n\delta$ for all $n\in\Zz$. These classes lie in
$\pi_0(\bMov(X/S))$, a closed cone because $W_0$ lies in its
lineality before taking the quotient. Dividing by $|n|$ and taking
limits in both directions gives $\pm\delta\in\pi_0(\bMov(X/S))$.
Hence $\delta\in W$. As $W \cap U/W_0 = \{0\}$, we have $\delta=mw$. It follows that $t$ fixes $p(H)$.
This is an interior point of the closed nondegenerate cone
$p(\bMov(X/S))$. Its lattice-preserving stabilizer is finite by
Lemma~\ref{lem:compact-stabilizer}(2). Since the induced action of $t$
is unipotent, it is the identity on $V'/W$, so $t\in T_0$.
Thus evaluation spans $W_{\Qq}$. Its image lies in the lattice of
integral numerical classes modulo $W_0$, since $H$ is integral.

Consequently, evaluation \eqref{mkd:eq:evaluation} identifies $T_0$ with a full lattice in $W$.

\medskip
\noindent Step 3. We give the matrix family and the translation action.

For $t\in T_0$ and $D\in V'$, equation~\eqref{mkd:eq:displacement}
gives 
\[
 \sigma((t-I)D)=A_{\res(pD)}\bigl(\sigma((t-I)H)\bigr).
\]
Since $t\in T_0$ acts trivially on $V'/W$, we have $(t-I)D\in W$.
Thus the left side lies in $Z$ by
\eqref{mkd:eq:movable-lineality-image}. The vectors $\sigma((t-I)H)$ span $Z$
by Step~2. Since $\res\circ\sigma$ is surjective, every $A_d$
preserves $Z$. For $u\in Z^\perp$ and $z\in Z$, self-adjointness
with respect to $h$ (see Proposition~\ref{mkd:prop:translation-operators}(2))
gives $h(A_du,z)=h(u,A_dz)=0$, since $A_dz\in Z$.
Hence $A_du\in Z^\perp$. Let $\pr_Z:W_\eta\to Z$ be the
$h$-orthogonal projection. Writing $x=z+u$ with $z\in Z$ and
$u\in Z^\perp$, we obtain
\begin{equation}\label{mkd:eq:projection-commutes}
 \pr_Z(A_dx)=\pr_Z(A_dz+A_du)=A_dz=A_d(\pr_Zx).
\end{equation}

Let $\tau:N\to W_\eta$ be the projection in
\eqref{mkd:eq:section-splitting}. With $W$ identified with $Z$, the map
\[
 \omega=\pr_Z\circ\tau\circ\sigma:V'\longrightarrow Z
\]
restricts to the identity on $W$. Since $\Ker(p)=W$, we obtain the
rational linear isomorphism
\[
 V'\xrightarrow{\sim} Z\oplus (V'/W),\qquad
 D\longmapsto\bigl(\omega(D),p(D)\bigr).
\]
Choose a basis
$t_1,\ldots,t_r$ of $T_0$, where $r=\dim W$, and use the basis
$v_i=\sigma((t_i-I)H)$ of $Z$. Denote by $u$ the coordinate column
of $\omega(D)$ and by $G_m=(h(v_i,v_j))_{i,j}$ the Gram matrix of
$h|_Z$. As in \eqref{mkd:eq:gram-matrix-family}, put
\[
 q=p(D),\qquad w=G_m u,\qquad B_m(q)=G_m[A_{\res(q)}|_Z],
\]
where brackets denote the matrix in the basis $(v_i)$. Since $h|_Z$
is rational and positive definite, $G_m$ is rational and invertible.
Self-adjointness makes $B_m(q)$ symmetric, and $q\mapsto B_m(q)$
is rational linear.

For $q\in p(\bMov(X/S))$, the class $\res(q)$ is pseudoeffective.
By Proposition~\ref{mkd:prop:translation-operators}(2) and continuity,
$B_m(q)\geq0$. If $q$ is in the interior of $p(\bMov(X/S))$, then
$q-\varepsilon p(H)$ is still in this cone for some $\varepsilon>0$.
Since $A_{[H_\eta]}=I$, we obtain
\[
 B_m(q)=B_m(q-\varepsilon p(H))+\varepsilon G_m>0.
\]
These conclusions apply in particular on $p(C)$ and its interior.
For $n\in\Zz^r$ put $t_n=\prod_i t_i^{n_i}$. Its evaluation at $H$
has column $n$ in the evaluation basis. The displacement formula
above shows that $t_n$ adds $[A_{\res(q)}|_Z]n$ to $u$. In the
$w$-coordinate its action is therefore
\[
 t_n(w,q)=(w+B_m(q)n,q).
\]

\medskip
\noindent Step 4. We identify each fiber of the movable cone.

Fix $q\in p(C)$. We first prove
\[
 C\cap p^{-1}(q)\ \subseteq\ \Ima B_m(q)\times\{q\}.
\]
If $D\in C$ and $p(D)=q$, then $\sigma D\in\Eff(X/S)/U$.
In the splitting of Lemma~\ref{mkd:lem:restriction-section},
Proposition~\ref{mkd:prop:fibers} gives
$\tau(\sigma D)\in\Ima A_{\res(q)}$. Since $\pr_Z$ commutes with
$A_{\res(q)}$ by \eqref{mkd:eq:projection-commutes}, it follows that
\[
 \omega(D)\in\pr_Z(\Ima A_{\res(q)})=\Ima(A_{\res(q)}|_Z).
\]
Multiplication by $G_m$ now gives $w\in\Ima B_m(q)$.

For the reverse inclusion, choose $(w_0,q)\in C$, which is possible
since $q\in p(C)$. By Step~3,
\[
 \Conv\bigl(T_0(w_0,q)\bigr)
  =(w_0+\Ima B_m(q))\times\{q\}
  =\Ima B_m(q)\times\{q\},
\]
where the last equality uses the first inclusion. Convexity and
$T_0$-invariance of $C$ therefore give
\[
 \Ima B_m(q)\times\{q\}\ \subseteq\ C\cap p^{-1}(q).
\]
Together these inclusions give
$C=\{(w,q)\mid q\in p(C),\ w\in\Ima B_m(q)\}$. 

The group $\Gamma_{V'}$ preserves $C$ and $W$,
and Step~2 shows that $T_0$ is normal and of finite index in
$\Ker(\Gamma_{V'}\to\GL(V'/W))$. This verifies
Definition~\ref{def:translation-presentation}.
\end{proof}

\subsubsection{Fundamental domains for effective and movable cones}\label{mkd:sec:finish}

In this section, we complete the proof of Theorem~\ref{mkd:thm:main}.

\begin{proof}[Proof of Theorem~\ref{mkd:thm:main}]
First, we construct a rational polyhedral fundamental domain for the effective cone.

Let $\pi_U:N^1(X/S)_{\Rr}\to N=N^1(X/S)_{\Rr}/U$ be the quotient map,
and let $\bar\Gamma$ be the image of $\Gamma_N$ on $N^1(Y)_{\Rr}$.
By Lemma~\ref{mkd:lem:weak-inputs} and \eqref{mkd:eq:generic-fibers},
\[
 \Eff(X/S)=\bigcup_\alpha\Gamma Q_\alpha,\qquad
 \Eff(Y)=\res\bigl(\pi_U(\Eff(X/S))\bigr)
        =\bigcup_\alpha\bar\Gamma\,\res\bigl(\pi_U(Q_\alpha)\bigr).
\]
Let $P$ be the cone generated by the finitely many
$\res(\pi_U(Q_\alpha))$. Then $P$ is rational polyhedral and $\bar\Gamma P=\Eff(Y)$.
The closed cone $\bEff(Y)$ is nondegenerate. The group $\bar\Gamma$ preserves the
lattice of numerical classes obtained by restricting integral Weil
divisors to $Y$. Since $P\subseteq\bEff(Y)_+$ and $\bar\Gamma P$
contains $\Int\bEff(Y)$, Proposition~\ref{prop: prop-def} gives
\[
 \Eff(Y)=\bar\Gamma P=\bEff(Y)_+.
\]
Theorem~\ref{thm:looijenga-polyhedral-type} therefore gives a rational
polyhedral fundamental domain under the action of $\bar\Gamma$ on $\Eff(Y)$.
Apply Theorem~\ref{thm:common-domain} to the polarized translation
presentation of Proposition~\ref{mkd:prop:fibers}. We obtain a rational
polyhedral fundamental domain under the action of $\Gamma_N$ on $\pi_U(\Eff(X/S))$.

By Lemma~\ref{mkd:lem:vertical}, we have $|\Ker(\Gamma\to\Gamma_N)|<\infty$ and 
\[
\Eff(X/S)+U=\Eff(X/S).
\]
Hence, by Theorem~\ref{thm:finite kernel fun domain}, there exists a rational
polyhedral fundamental domain under the action of $\Gamma$ on $\Eff(X/S)$.

\medskip

Next, we construct a rational polyhedral fundamental domain for the movable cone.

Under the maps and cones of Proposition~\ref{mkd:prop:movable-presentation}, we have
\[
 N^1(X/S)_{\Rr}\xrightarrow{\pi_0} V'\xrightarrow{p}V'/W,
 \qquad C=\pi_0(\Mov(X/S)).
\]
Put $\widetilde p\coloneqq p\circ\pi_0$ and
$\bar\Gamma_m\coloneqq\Ima(\Gamma_{V'}\to\GL(V'/W))$.
Since $\Ker(\widetilde p)=W_m=\bMov(X/S)\cap(-\bMov(X/S))$,
\[
 \overline{p(C)}=\widetilde p(\bMov(X/S))
\] is a closed nondegenerate cone in $V'/W$. 
The rationality of $W_m$ gives a full lattice on the quotient
preserved by $\bar\Gamma_m$. By Definition~\ref{mkd:def:fiber-space}(3),
there is a rational polyhedral cone $\Pi\subseteq\Mov(X/S)$ with
$\Gamma\Pi=\Mov(X/S)$. Hence
\[
 \widetilde p(\Pi)\subseteq\overline{p(C)}_+ \quad \text{and} \quad
 \bar\Gamma_m\,\widetilde p(\Pi)=p(C)\supseteq\Int\overline{p(C)}.
\]
As in the case of the effective cone, Proposition~\ref{prop: prop-def} gives
$p(C)=\overline{p(C)}_+$, and Theorem~\ref{thm:looijenga-polyhedral-type}
gives a rational polyhedral fundamental domain under the action of $\bar\Gamma_m$ on
$p(C)$. Applying Theorem~\ref{thm:common-domain} to the movable presentation
of Proposition~\ref{mkd:prop:movable-presentation}, we obtain a rational
polyhedral fundamental domain under the action of $\Gamma_{V'}$ on $C$.
Finally, Proposition~\ref{mkd:prop:movable-presentation} gives
\[
\Mov(X/S)+W_0=\Mov(X/S) \quad \text{and} \quad
 |\Ker(\Gamma\longrightarrow\Gamma_{V'})|<\infty.
\]
Then
Theorem~\ref{thm:finite kernel fun domain} gives a rational polyhedral
fundamental domain under the action of $\Gamma$ on $\Mov(X/S)$.
\end{proof}

\subsection{Local factoriality for the effective cone}\label{subsec: local factoriality for eff}

In this section, we show that local factoriality of canonical models on
the single covering cone $\Pi$ implies local factoriality on the entire
effective cone $\Eff(X/S)$ (see Theorem~\ref{mkd:thm:globalization}).
This reinforces the philosophy that MKD fiber spaces can be viewed as gluings of
Mori dream spaces at the level of their cone decompositions. The absolute
case was proved in \cite[Corollary~3.18]{CLLZ25}.

For the weak Siegel property, we work under the hypotheses of
Lemma~\ref{mkd:lem:weak-inputs}. The lemma gives finitely many
rational polyhedral cones $Q_\alpha$
on which local factoriality holds and whose translates cover $\Eff(X/S)$.
To obtain condition~(4), we must control how many translates are needed
on a fixed rational polyhedral test cone. We do this by applying the weak
Siegel property to the effective presentation of Proposition~\ref{mkd:prop:fibers},
which was constructed under precisely these hypotheses.

The following proposition is analogous to Corollary~\ref{cor:geometric-interior} and Theorem~\ref{add:thm:finite-cover} for Calabi-Yau fibrations.

\begin{proposition}[Weak Siegel property for the effective cone]\label{mkd:prop:siegel}
Under the hypotheses of Lemma~\ref{mkd:lem:weak-inputs}, for any
polyhedral cones \(P,R\subset \Eff(X/S)\), the set
\[
 \{g\in\Gamma \mid gP\cap R\cap\Int \Eff(X/S)\ne\varnothing\}
\]
is finite. Moreover, let \(Q_1,\ldots,Q_m\subseteq\Eff(X/S)\) be
polyhedral cones such that
\[
 \Int\Eff(X/S)\subseteq\bigcup_{i=1}^m\ \bigcup_{g\in\Gamma}gQ_i.
\]
Then for every polyhedral cone \(P\subseteq\Eff(X/S)\), there is a
finite subset \(F\subseteq\Gamma\times\{1,\ldots,m\}\) such that
\[
 P\subseteq\bigcup_{(g,i)\in F}gQ_i.
\]
\end{proposition}
\begin{proof}
By Proposition~\ref{mkd:prop:fibers}, the polarized translation
presentation of $\Eff(X/S)/U$ for $\Gamma_N$ satisfies the nondegenerate
quotient conditions. Let $\pi_U:N^1(X/S)_{\Rr}\to N$ be the quotient map.
Applying Theorem~\ref{thm:translation-interior} to the polyhedral cones
$\pi_U(P)$ and $\pi_U(R)$, we obtain a finite set
\[
 \{h\in\Gamma_N\mid h\pi_U(P)\cap\pi_U(R)
       \cap\Int(\Eff(X/S)/U)\ne\varnothing\}.
\]
Since $\pi_U$ is open and $\Gamma$-equivariant, every $g\in\Gamma$
with $gP\cap R\cap\Int\Eff(X/S)\ne\varnothing$ maps into this set.
By Lemma~\ref{mkd:lem:vertical}, $\Ker(\Gamma\to\Gamma_N)$ is finite,
so the inverse image of this set in $\Gamma$ is finite. This proves
the first assertion.

For the second, enlarge a test cone \(P\) to a full-dimensional
polyhedral \(R\subset \Eff(X/S)\) by adjoining finitely many interior rational
vectors spanning \(N^1(X/S)_{\Rr}\). Set
\[
 F=\{(g,i)\in\Gamma\times\{1,\ldots,m\}\mid
       gQ_i\cap\Int R\ne\varnothing\}.
\]
Since \(\Int R\subseteq R\cap\Int\Eff(X/S)\), the first assertion
applied to \(Q_i\) and \(R\) gives only finitely many \(g\) for each
\(i\). Thus \(F\) is finite. By the covering hypothesis,
\(\Int R\subseteq\bigcup_{(g,i)\in F}gQ_i\). Taking closures gives
\[
 P\subseteq R=\overline{\Int R}
 \subseteq\overline{\bigcup_{(g,i)\in F}gQ_i}
 =\bigcup_{(g,i)\in F}gQ_i,
\]
where the last equality holds because each \(gQ_i\) is closed and
\(F\) is finite.
\end{proof}

\begin{theorem}[Local factoriality from one covering cone]
\label{mkd:thm:globalization}
Let \(f:X\to S\) be a projective morphism between normal
quasi-projective varieties.
Assume that \(X\) is \(\Qq\)-factorial and every effective real Cartier divisor on $X$ has a good minimal
model over \(S\).  Suppose that a rational polyhedral cone
\(\Pi\subset\Mov(X/S)\) satisfies
\(\PsAut(X/S)\cdot \Pi=\Mov(X/S)\), and that \(\Pi\) satisfies local
factoriality of canonical models over \(S\).
Then \(\Eff(X/S)\) satisfies local factoriality of canonical models.
Consequently, \(X/S\) is an MKD fiber space.
\end{theorem}

\begin{proof}
Take the Stein factorization $X\to T\to S$. As explained after
Theorem~\ref{mkd:thm:main}, under the identification $N^1(X/T)=N^1(X/S)$, the effective
and movable cones agree, as do the relative good minimal models and
canonical model maps. In particular, local factoriality on a given
cone over $T$ is equivalent to local factoriality on that cone over $S$.
Let $\Gamma_T$ be the numerical image of $\PsAut(X/T)$. Since
$[\Gamma:\Gamma_T]<\infty$, choose $g_1,\ldots,g_m$ with
$\Gamma=\bigcup_{i=1}^m\Gamma_Tg_i$. Then
\[
 \Mov(X/T)=\bigcup_{i=1}^m\Gamma_T(g_i\Pi).
\]
By \cite[Proposition~3.9(3)]{CLLZ25}, local factoriality over $S$ is
preserved by pseudo-automorphisms, so it holds on each $g_i\Pi$.
Thus it holds on each $g_i\Pi$ over $T$ as well.
Applying Lemma~\ref{mkd:lem:weak-inputs} to $X\to T$ with the cones
$g_1\Pi,\ldots,g_m\Pi$, we obtain a finite family of rational polyhedral
cones $(Q_\alpha)_{\alpha\in I}$ on which local factoriality holds over
$T$ and such that
\[
 \Eff(X/T)=\bigcup_{\alpha\in I}\Gamma_T Q_\alpha.
\]
For any rational polyhedral cone $P\subset\Eff(X/T)$,
Proposition~\ref{mkd:prop:siegel} applied over $T$ to this cover gives
a finite subset $F\subseteq\Gamma_T\times I$ such that
\[
 P=\bigcup_{(g,\alpha)\in F}(P\cap gQ_\alpha).
\]
Each $P\cap gQ_\alpha$ is a closed rational polyhedral cone on which
local factoriality holds over $T$. Since these cones form a finite cover
of $P$, local factoriality also holds on $P$.
This shows that $\Eff(X/T)$ satisfies local factoriality over $T$.
By the Stein factorization above, $\Eff(X/S)$ satisfies local factoriality
over $S$, proving condition~(4) of Definition~\ref{mkd:def:fiber-space}.
Thus \(X/S\) is an MKD fiber space.
\end{proof}

\bibliographystyle{alpha}
\bibliography{bibfile_standard}

\newcommand{\etalchar}[1]{$^{#1}$}
\begin{thebibliography}{AMRT10}

\bibitem[AA20]{AichingerAichinger}
Erhard Aichinger and Florian Aichinger.
\newblock {Dickson}'s lemma, {Higman}'s theorem and beyond: A survey of some
  basic results in order theory.
\newblock {\em Expo. Math.}, 38:537--547, 2020.

\bibitem[Amb05]{Amb05}
Florin Ambro.
\newblock The moduli b-divisor of an lc-trivial fibration.
\newblock {\em Compos. Math.}, 141(2):385--403, 2005.

\bibitem[AMRT10]{AMRT10}
Avner Ash, David Mumford, Michael Rapoport, and Yung-sheng Tai.
\newblock {\em Smooth compactifications of locally symmetric varieties}.
\newblock Cambridge Mathematical Library. Cambridge University Press, 2010.

\bibitem[BCHM10]{BCHM10}
Caucher Birkar, Paolo Cascini, Christopher Hacon, and James McKernan.
\newblock Existence of minimal models for varieties of log general type.
\newblock {\em J. Amer. Math. Soc.}, 23(2):405--468, 2010.

\bibitem[Bri10]{BrionAction}
Michel Brion.
\newblock Some basic results on actions of nonaffine algebraic groups.
\newblock In {\em Symmetry and Spaces: In Honor of Gerry Schwarz}, pages 1--20.
  Birkh{\"a}user Boston, 2010.

\bibitem[Bri17]{Bri17}
Michel Brion.
\newblock Some structure theorems for algebraic groups.
\newblock In {\em Algebraic groups: structure and actions}, volume~94 of {\em
  Proc. Sympos. Pure Math.}, pages 53--125. American Mathematical Society,
  2017.

\bibitem[Bri18]{Brion}
Michel Brion.
\newblock Notes on automorphism groups of projective varieties.
\newblock Lecture notes, Warsaw School and Workshop on Varieties and Group
  Actions, 2018.
\newblock
  \url{https://www-fourier.univ-grenoble-alpes.fr/~mbrion/autos_final.pdf}.

\bibitem[BSU13]{BSU13}
Michel Brion, Preena Samuel, and V.~Uma.
\newblock {\em Lectures on the structure of algebraic groups and geometric
  applications}, volume~1 of {\em CMI Lecture Series in Mathematics}.
\newblock Hindustan Book Agency, 2013.

\bibitem[CLLZ25]{CLLZ25}
Sung~Rak Choi, Xingying Li, Zhan Li, and Chuyu Zhou.
\newblock On the {M}orrison-{K}awamata dream space and its applications.
\newblock arXiv:2512.01516, 2025.

\bibitem[CLS11]{CLS11}
David Cox, John Little, and Henry Schenck.
\newblock {\em Toric varieties}, volume 124 of {\em Graduate Studies in
  Mathematics}.
\newblock American Mathematical Society, Providence, RI, 2011.

\bibitem[Con15]{ConradFeng}
Brian Conrad.
\newblock Abelian varieties.
\newblock Stanford University course notes by Tony Feng, 2015.
\newblock
  \url{https://math.stanford.edu/~conrad/249CS15Page/handouts/abvarnotes.pdf}.

\bibitem[dlH00]{dlH00}
Pierre de~la Harpe.
\newblock {\em Topics in geometric group theory}.
\newblock Chicago Lectures in Mathematics. University of Chicago Press,
  Chicago, IL, 2000.

\bibitem[EFG{\etalchar{+}}25]{EFGMS25}
Philip Engel, Stefano Filipazzi, Fran{\c{c}}ois Greer, Mirko Mauri, and Roberto
  Svaldi.
\newblock Boundedness of some fibered {K}-trivial varieties.
\newblock arXiv:2507.00973, 2025.

\bibitem[FHS25]{FHS25}
Stefano Filipazzi, Christopher Hacon, and Roberto Svaldi.
\newblock Boundedness of elliptic {C}alabi-{Y}au threefolds.
\newblock {\em J. Eur. Math. Soc.}, 27(9):3583--3650, 2025.

\bibitem[Fil24]{Fil}
Stefano Filipazzi.
\newblock On the boundedness of {$n$}-folds with {$\kappa(X)=n-1$}.
\newblock {\em Algebr. Geom.}, 11(3):318--345, 2024.

\bibitem[GLSW26]{GLSW24}
C{\'e}cile Gachet, Hsueh-Yung Lin, Isabel Stenger, and Long Wang.
\newblock The effective cone conjecture for {C}alabi-{Y}au pairs.
\newblock {\em J. Reine Angew. Math.}, 838:255--285, 2026.

\bibitem[HK00]{HK00}
Yi~Hu and Sean Keel.
\newblock Mori dream spaces and {GIT}.
\newblock {\em Michigan Math. J.}, 48:331--348, 2000.
\newblock Dedicated to William Fulton on the occasion of his 60th birthday.

\bibitem[HPX24]{HPX24}
Andreas H{\"o}ring, Gianluca Pacienza, and Zhixin Xie.
\newblock On the relative cone conjecture for families of {IHS} manifolds.
\newblock arXiv:2410.11987, 2024.

\bibitem[Kaw97]{Kaw97}
Yujiro Kawamata.
\newblock On the cone of divisors of {C}alabi-{Y}au fiber spaces.
\newblock {\em Internat. J. Math.}, 8:665--687, 1997.

\bibitem[Kle05]{Kle05}
Steven Kleiman.
\newblock The {P}icard scheme.
\newblock In {\em Fundamental algebraic geometry}, volume 123 of {\em Math.
  Surveys Monogr.}, pages 235--321. Amer. Math. Soc., Providence, RI, 2005.

\bibitem[KM98]{KM98}
J\'anos Koll\'ar and Shigefumi Mori.
\newblock {\em Birational geometry of algebraic varieties}, volume 134 of {\em
  Cambridge Tracts in Mathematics}.
\newblock Cambridge University Press, 1998.
\newblock With the collaboration of Herbert Clemens and Alessio Corti.
  Translated from the 1998 Japanese original.

\bibitem[Laz04]{Laz04II}
Robert Lazarsfeld.
\newblock {\em Positivity in algebraic geometry. {II}}, volume~49 of {\em
  Results in Mathematics and Related Areas. 3rd Series.}
\newblock Springer-Verlag, Berlin, 2004.

\bibitem[Li27]{Li26}
Zhan Li.
\newblock On the relative {M}orrison-{K}awamata cone conjecture ({II}).
\newblock {\em J. Algebraic Geom.}, 36(1):1--50, 2027.

\bibitem[Loo14]{Loo14}
Eduard Looijenga.
\newblock Discrete automorphism groups of convex cones of finite type.
\newblock {\em Compos. Math.}, 150(11):1939--1962, 2014.

\bibitem[LX26]{LX26}
Zhan Li and Jinsong Xu.
\newblock Automorphism groups and homogeneous fibrations on projective
  varieties with nef anticanonical divisors.
\newblock arXiv:2609.09976, 2026.

\bibitem[LZ25]{LZ25}
Zhan Li and Hang Zhao.
\newblock On the relative {M}orrison-{K}awamata cone conjecture.
\newblock {\em Proc. Lond. Math. Soc.}, 131(5):e70099, 2025.

\bibitem[Mil08]{Milne}
James Milne.
\newblock Abelian varieties.
\newblock Course notes, version 2.0, 2008.
\newblock \url{https://www.jmilne.org/math/CourseNotes/AVc.pdf}.

\bibitem[Mil17a]{MilneAG17}
James Milne.
\newblock {\em Algebraic groups: The theory of group schemes of finite type
  over a field}, volume 170 of {\em Cambridge Studies in Advanced Mathematics}.
\newblock Cambridge University Press, 2017.

\bibitem[Mil17b]{MilneShimura}
James Milne.
\newblock Introduction to {Shimura} varieties.
\newblock Revised notes, originally published in Clay Math. Proc. 4 (2005),
  265--378, 2017.
\newblock \url{https://www.jmilne.org/math/xnotes/svi.pdf}.

\bibitem[Mor93]{Mor93}
David Morrison.
\newblock Compactifications of moduli spaces inspired by mirror symmetry.
\newblock In {\em Journ\'ees de g\'eom\'etrie alg\'ebrique d'Orsay -- Juillet
  1992}, number 218 in Ast\'erisque, pages 243--271. Soci\'et\'e Math\'ematique
  de France, 1993.

\bibitem[Mor96]{Mor96}
David Morrison.
\newblock Beyond the {K}\"{a}hler cone.
\newblock In {\em Proceedings of the {H}irzebruch 65 {C}onference on
  {A}lgebraic {G}eometry ({R}amat {G}an, 1993)}, volume~9 of {\em Israel Math.
  Conf. Proc.}, pages 361--376. Bar-Ilan Univ., Ramat Gan, 1996.

\bibitem[Mum70]{Mum70}
David Mumford.
\newblock {\em Abelian varieties}, volume~5 of {\em Tata Institute of
  Fundamental Research Studies in Mathematics}.
\newblock Oxford University Press, 1970.

\bibitem[MZ18]{MZ18}
Sheng Meng and De-Qi Zhang.
\newblock Jordan property for non-linear algebraic groups and projective
  varieties.
\newblock {\em Amer. J. Math.}, 140(4):1133--1145, 2018.

\bibitem[Nit05]{Nit05}
Nitin Nitsure.
\newblock Construction of {H}ilbert and {Q}uot schemes.
\newblock In {\em Fundamental algebraic geometry}, volume 123 of {\em Math.
  Surveys Monogr.}, pages 105--137. Amer. Math. Soc., Providence, RI, 2005.

\bibitem[PS12]{PS12}
Artie Prendergast-Smith.
\newblock The cone conjecture for abelian varieties.
\newblock {\em J. Math. Sci. Univ. Tokyo}, 19(2):243--261, 2012.

\bibitem[{Sta}22]{Sta22}
The {Stacks project authors}.
\newblock The {Stacks} project.
\newblock \url{https://stacks.math.columbia.edu}, 2022.

\bibitem[Tot10]{Tot09}
Burt Totaro.
\newblock The cone conjecture for {C}alabi-{Y}au pairs in dimension 2.
\newblock {\em Duke Math. J.}, 154(2):241--263, 2010.

\bibitem[Vor08]{Voronoi1908}
Georges Voronoi.
\newblock Nouvelles applications des param\`etres continus \`a la th\'eorie des
  formes quadratiques. {D}euxi\`eme m\'emoire. {R}echerches sur les
  parall\'ello\`edres primitifs.
\newblock {\em J. Reine Angew. Math.}, 134:198--287, 1908.

\bibitem[Xu20]{Xu20}
Jinsong Xu.
\newblock Homogeneous fibrations on log {C}alabi-{Y}au varieties.
\newblock {\em Manuscripta Math.}, 162(3--4):389--401, 2020.

\bibitem[Xu24]{Xu24}
Fulin Xu.
\newblock On the cone conjecture for pairs of large {K}odaira dimension.
\newblock arXiv:2405.20899, 2024.

\bibitem[Zha97]{Zha97}
Fuzhen Zhang.
\newblock Quaternions and matrices of quaternions.
\newblock {\em Linear Algebra Appl.}, 251:21--57, 1997.

\end{thebibliography}
\end{document}